\documentclass{article}

\usepackage[preprint]{neurips_2025}
\usepackage[utf8]{inputenc}

\usepackage{amsfonts}
\usepackage{amssymb}
\usepackage{amsmath}
\usepackage{xcolor}
\usepackage{graphicx}
\usepackage{booktabs}
\usepackage{longtable}

\usepackage[T1]{fontenc}
\usepackage{hyperref}
\usepackage{url}    
\usepackage{nicefrac}
\usepackage{microtype}
\usepackage{multirow}
\usepackage{enumitem}
\usepackage{listings}
\usepackage{todonotes}
\usepackage{float}
\usepackage{subcaption}
\usepackage[normalem]{ulem}

\usepackage{amsthm}

\theoremstyle{definition}
\newtheorem{theorem}{Theorem}[section]
\newtheorem{corollary}[theorem]{Corollary}
\newtheorem{lemma}[theorem]{Lemma}
\newtheorem{assumption}{Assumption}
\newtheorem{definition}{Definition}
\newtheorem{proposition}[theorem]{Proposition}
\newtheorem{example}[theorem]{Example}

\theoremstyle{remark}
\newtheorem{remark}[theorem]{Remark}

\definecolor{lightblue}{RGB}{50,120,220}
\definecolor{codegreen}{rgb}{0,0.6,0}
\definecolor{codegray}{rgb}{0.5,0.5,0.5}
\definecolor{codepurple}{rgb}{0.58,0,0.82}
\definecolor{backcolour}{rgb}{0.95,0.95,0.92}
\usepackage{color}  
\definecolor{darkGreen}{rgb}{0,0.45,0}
\definecolor{dark Blue}{rgb}{0,0,0.7}
\definecolor{darkRed}{rgb}{0.76, 0.13, 0.28}

\lstdefinestyle{mystyle}{
    backgroundcolor=\color{backcolour},   
    commentstyle=\color{codegreen},
    keywordstyle=\color{magenta},
    numberstyle=\tiny\color{codegray},
    stringstyle=\color{codepurple},
    basicstyle=\ttfamily\footnotesize,
    breakatwhitespace=false,         
    breaklines=true,                 
    captionpos=b,                    
    keepspaces=true,                 
    numbers=left,                    
    numbersep=5pt,                  
    showspaces=false,                
    showstringspaces=false,
    showtabs=false,                  
    tabsize=2
}

\title{Finite-Inner-Loop Analysis for Bilevel Optimization  \thanks{This manuscript is a pre-print. This work was supported by the NSF CAREER Award CCF2144985 and the AFOSR Young Investigator Program
Award FA9550-22-1-0192.}
}

\author{%
  Yuqian Zhang \\
  University of Southern California \\
  \texttt{yuqianz@usc.edu}
  \And
  Meisam Razaviyayn \\
  University of Southern California \\
  \texttt{razaviya@usc.edu}
}

\begin{document}

\maketitle
\raggedbottom

\begin{abstract}
 Bilevel optimization models are mainly used for hierarchical learning problems, but when lower-level problems are nonconvex, the exact bilevel objective is often intractable and not well-defined. In practice, people circumvent this by using the unrolling method in a lower level for a finite number of steps before differentiating through the resulting trajectories. However, a complete complexity characterization of this procedure remains obscured when the lower-level problem is nonconvex. In particular, it is unclear how the combination of inner horizon, stepsize, lower-level curvature, and choice of inner algorithm can determine the smoothness of the algorithm-induced objective and the resulting total computational cost. Hence, we developed an end-to-end analysis for applying the unrolling method to the surrogate objective, using either gradient descent or proximal point as the inner method. Across the different settings, the analysis is governed by two main parts: the inner horizon required to achieve the desired lower-level accuracy and the smoothness bound of the corresponding unrolled objective. To handle different classes of convexity, we start from a weakly convex lower level, which covers general smooth nonconvex lower levels and can be extended to convex and strongly convex lower levels. For lower-level problems, a single difficulty parameter separates the complexity into polynomial and exponential regimes, with explicit thresholds determined by the problem constants. For each setting, we characterize how curvature shapes the complexity regimes and compare the total inner-update budgets of gradient descent and proximal point under common inner and outer accuracy requirements. As a special case, our framework recovers and extends existing complexity results for nonconvex-nonconcave min-max optimization.
\end{abstract}
\section{Introduction}
\label{sec:intro}

\paragraph{Bilevel optimization and applications.}
Many learning problems have a hierarchical structure in which one decision determines the environment in which another optimization problem is solved. In bilevel optimization, an upper-level decision maker chooses $x\in\mathcal X$, and a lower-level procedure responds with $y\in\mathcal Y$:
\begin{equation}
\label{eq:bilevel_exact}
\min_{x\in\mathcal X}\;H(x):=F\bigl(x,y^\star(x)\bigr),\qquad y^\star(x)\in\arg\min_{y\in\mathcal Y}G(x,y),
\end{equation}
where $F$ is the upper-level objective and $G$ is the lower-level objective. This structure originates in Stackelberg games and mathematical programs with optimization problems in the constraints~\citep{stackelberg1952theory,bracken1973mathematical}. This structure is widely used in the real world, with lots of application including hyperparameter optimization, meta-learning, neural architecture search, dataset selection, adversarial robustness, and model pruning~\citep{franceschi2017forward,franceschi2018bilevel,finn2017model,shaban2019truncated,zhang2023introduction}. In these problems, the upper-level variable is a design, hyperparameter, or meta-parameter, and the lower level is a training, adaptation, or adversarial process. The nonconvex--nonconcave min--max problem $\min_{x}\max_{y}f(x,y)$, which underlies adversarial learning, is the special case $F=f$ and $G=-f$, in which a single function governs both levels, which is also widely used in the real world. \citet{razaviyayn2020nonconvex} discusses min-max formulations for generative adversarial networks, adversarially robust learning, and fair beamforming.

\paragraph{Difficulty of the nonconvex lower-level problem}
Even with so many applications, the bilevel optimization problem is not always easy to solve. Many smooth methods for solving~\eqref{eq:bilevel_exact} assume that $G(x,\cdot)$ is strongly convex. In this case, the lower-level solution is unique and its response can be differentiated through the lower-level optimality condition. For example, past works have found that implicit-differentiation methods obtain finite-time guarantees under lower-level strong convexity but they typically require Hessian-inverse-vector products~\citep{ghadimi2018approximation,ji2021bilevel}. Iterative differentiation provides another way to approximate the exact response or its hypergradient under suitable stability assumptions~\citep{franceschi2018bilevel,shaban2019truncated}. \citet{grazzi2020iteration} compare iterative and implicit differentiation when the lower-level update is a contraction.

However, in many modern applications, the lower-level problem is itself nonconvex. For example, the training problems in hyperparameter optimization and meta learning~\citep{finn2017model,franceschi2018bilevel}, as well as the nonconcave adversaries appearing in adversarial learning~\citep{goodfellow2014generative,madry2018towards}. When the lower-level problem is nonconvex, we cannot use these established methods directly.

We just analyzed the inner problem under uniqueness assumptions, but the map from $x$ to the optimal value $y^*$ may not be single-valued or continuous in the nonconvex case. If $\arg\min_y G(x,y)$ is not a singleton, different choices of $y^\star(x)$ may produce different values of $F(x,y^\star(x))$. Also, even if a local solution is selected, different initializations often lead to different solutions, and a small perturbation of $x$ may change the selected branch, potentially making the induced objective discontinuous. In overparameterized bilevel problems, the inner initialization and the choice of hypergradient approximation can affect which solution is selected~\citep{vicol2022implicit}. These difficulties have been recognized in the bilevel-optimization literature, and several approaches have been proposed to handle nonconvexity or multiple lower-level solutions. For example, \citet{liu2020generic} aggregates upper- and lower-level information to move beyond the lower-level singleton assumption, \citet{liu2021value} introduces a value-function-based interior-point formulation for nonconvex bilevel optimization, \citet{liu2022bome} developed a fully first-order BOME method for nonconvex objectives, and \citet{sow2022constrained} uses a primal-dual constrained reformulation to address multiple inner minima. These works demonstrate that nonconvex lower-level problems can be treated under alternate formulations, algorithms, and notions of convergence. More recent methods use a lower-level Moreau envelope to obtain a constrained reformulation that is often treated by first-order or primal-dual methods~\citep{liu2024moreau,lu2025tsp}. For the exact hyperobjective problem, \citet{chen2024small} shows that finding small hypergradients can be intractable for zero-respecting algorithms even with a convex lower level. They also provided and emphasized finite-time guarantees under a lower-level Polyak--{\L}ojasiewicz condition. Similarly, another recent work also used lower-level second-order stationarity to address saddle points~\citep{zhang2026secondorder}.

The special case under bilevel optimization problem is the smooth min--max special case, with the value function
\begin{equation}
\label{eq:minmax_value_function}
\phi(x)=\max_{y\in\mathcal Y}f(x,y)
\end{equation}
However, it is still not easy to solve the special case directly. For the corresponding game on $[0,1]^d\times[0,1]^d$, \citet{bernasconi2026minmax} show that finding an approximate joint first-order stationary pair $(x,y)$ can require exponentially many queries to $f$ and its gradient in the worst case.

\paragraph{Finite unrolling as a practical method}
Thus, when the lower-level problem is nonconvex, people usually do not handle $y^\star(x)$ directly. Instead, they use the finite unrolling method. The lower-level solver starts from a fixed initialization $y_0$ and runs for a prescribed number $M$ of steps. For example, in gradient descent (GD),
\begin{equation}
\label{eq:lower_gd_update}
y_{t+1}(x)=y_t(x)-\beta_t\nabla_yG\bigl(x,y_t(x)\bigr),\qquad t=0,\ldots,M-1,
\end{equation}
so, the upper-level loss can be differentiated by the resulting trajectory. This procedure is the standard way to compute hypergradients in practice~\citep{franceschi2017forward,franceschi2018bilevel,shaban2019truncated}, and the same finite-step mechanism underlies adversarial training with iterative attacks~\citep{shafahi2019adversarial,wong2020fast}. In energy-based learning~\citep{domke2012generic}, people computes outer gradients by applying the chain rule through a fixed number of inner optimization steps. Other applications like DARTS uses a single inner gradient step to approximate the architecture hypergradient~\citep{liu2019darts}. Besides, in unrolled GANs, people compute generator gradients via a finite sequence of discriminator updates, and let the generator explain the discriminator's response~\citep{metz2017unrolled}.

Finite unrolling implicitly replaces the exact objective $H$ by an algorithm-induced surrogate. Writing $y_M(x)$ for the output of the $M$ inner steps, the objective actually optimized is
\begin{equation}
\label{eq:unrolled_bilevel_objective}
H_M(x):=F\bigl(x,y_M(x)\bigr).
\end{equation}
Unlike $H$, this surrogate is always well defined. Once the inner algorithm, initialization, stepsize, and number of steps are fixed, the map $x\mapsto y_M(x)$ is single-valued even when the lower-level solution set is not. Hence, we can set $H_M$, rather than $H$, as the object of analysis and solve this bilevel problem through a finite lower-level computational process.

\paragraph{Complexity of solutions in different methods and applications}
 When using unrolling methods, researchers use numerous different methods for the inner solvers. The most popular ones are gradient descent and proximal point methods. 

In gradient-based meta-learning, one-step MAML achieves an expected meta-gradient norm of at most $\epsilon$ in $O(\epsilon^{-2})$ outer iterations for smooth nonconvex task losses, with task and data batch sizes chosen for the target accuracy~\citep{fallah2020convergence}. For multi-step MAML with $M$ inner GD steps, \citep{ji2022multistep} uses a stepsize of $1/(8ML)$, where $L$ is the task-loss smoothness constant. In the resampling setting, they obtain the same $O(\epsilon^{-2})$ outer iteration bound with $O(M\epsilon^{-4}+\epsilon^{-2})$ gradient evaluations and $O(M\epsilon^{-2})$ Hessian evaluations per outer iteration. ANIL applies the $M$ inner steps only to the task-adapted parameter block. With a nonconvex inner loss, \citep{ji2020partial} report $O(M^2\epsilon^{-2})$ gradient evaluations for that block, $O(M\epsilon^{-2})$ for the shared block, and $O(M^2\epsilon^{-2})$ second-order evaluations to reach an $\epsilon$-accurate meta point.

Proximal point (PP) provides an alternate definition of the inner response. In implicit MAML, each task response is one proximal step centered at the learned initialization. For a strongly convex regularized task loss with condition number $\kappa$, \citep{rajeswaran2019implicit} give a cost of $\widetilde{O}(\sqrt{\kappa}\log(C/\epsilon))$ gradient-equivalent evaluations per $\epsilon$-accurate task hypergradient, where $C$ depends on problem constants. Their full-batch method reaches $\epsilon$-stationarity in $O(\epsilon^{-2})$ outer iterations. In personalized federated learning, pFedMe computes an inexact proximal response for each client~\citep{dinh2020personalized}. For a strongly convex client subproblem of condition number $\kappa$, the paper gives $O(\kappa\log(d/\nu))$ gradient evaluations with GD and $O(\sqrt{\kappa}\log(d/\nu))$ with accelerated GD to reduce its squared gradient norm to $\nu$, where $d$ is the search-space diameter. With full client participation and other problem parameters fixed, the expected squared gradient norm of the nonconvex server objective at an iterate drawn uniformly from the first $T$ communication rounds is bounded by $O(T^{-1}+T^{-2/3}+\lambda^2\delta^2)$, where $\lambda$ is the proximal regularization weight and $\delta^2$ bounds the mean squared proximal-solve error. In meta inverse constrained reinforcement learning, \citep{liu2024metainverse} use proximal regularization for task-specific constraint adaptation and obtain an expected outer gradient norm of at most $\epsilon+O(q^K+q^{\bar K}+\delta+n_{\min}^{-1/2})$ in $O(\epsilon^{-2})$ outer iterations for a fixed task batch size. Here, $q<1$ is the contraction factor, $K$ and $\bar K$ are the truncation lengths for the inner solve and the implicit-gradient approximation, $\delta$ is the finite-difference stepsize, and $n_{\min}$ is the smallest task training-set size. Repeated proximal updates have also been unrolled for image restoration through a Douglas--Rachford construction, with differentiation through two selected stages per backward pass in the reported implementation~\citep{lebon2023stochastic}.

Other work studies how the unrolled Jacobian approaches the derivative of the limiting solution map. \citep{scieur2022curse} analyze the effect of the inner stepsize on this approximation for quadratic objectives, and \citep{mehmood2026understanding} study the transient behavior of the derivative error for smooth contractive maps.

However, complexity results use different cost measures and accuracy criteria in almost every study.To our knowledge, the total inner-update budgets for finite GD and PP unrolling have yet to be compared for the same pair of objectives $F$ and $G$, with a common tolerance for the best lower-level residual and a common tolerance for stationarity of each method's induced upper-level objective. To study this, we choose the inner stepsize and horizon for each method and compare the resulting certified budgets, counting each exact proximal solve as one PP update. 

\paragraph{Measuring nonconvexity by negative curvature}
The two sides of this tradeoff are controlled by different parts of the lower-level curvature. How fast the inner loop makes progress is limited by the smoothness constant $L^G_{yy}$, i.e., by the upper bound $\nabla^2_{yy}G\preceq L^G_{yy}I$. The growth of the sensitivity of $y_M(x)$ along the trajectory, in contrast, comes only from directions of negative curvature: along a direction with $\nabla^2_{yy}G\succeq0$ a gradient step does not amplify perturbations. We therefore measure how nonconvex the lower level is by a lower bound
$$
  \nabla^2_{yy}G(x,y)\succeq-m_GI,\qquad 0<m_G\le L^G_{yy},
$$
i.e., $G(x,\cdot)$ is $m_G$-weakly convex. This is our only curvature assumption, and it does not restrict the problem class: every $L^G_{yy}$-smooth lower level satisfies it with $m_G=L^G_{yy}$, so the general nonconvex lower level is the case $\omega_G:=m_G/L^G_{yy}=1$. Nor does it make the lower level convex: $G(x,\cdot)$ may still have multiple local minima and saddle points, and all the difficulties described above remain. What the bound adds is resolution. Separating $m_G$ from $L^G_{yy}$ shows that the exponential part of the cost is driven by the negative curvature $m_G$ rather than by $L^G_{yy}$, and it lets us compare inner methods beyond the worst case $\nabla^2_{yy}G=-L^G_{yy}I$. For instance, a smaller $m_G$ arises when an $\ell_2$ regularizer $\frac\lambda2\|y\|^2$ is added to a lower level with negative curvature at most $m$: the negative curvature becomes $\max\{m-\lambda,0\}$, while the smoothness constant increases by $\lambda$.

\paragraph{Questions we are going to answer:}
Concretely, we address three questions. 
\begin{itemize}
    \item[Q1:] How should the inner horizon $M$ and the inner stepsize $\beta_t$ be chosen to reach a prescribed lower-level accuracy while keeping $H_M$ smooth enough for the outer method?\\
    We answer this in Section~\ref{sec:gd} for gradient descent and in
    Section~\ref{sec:pp} for proximal point for nonconvex lower levels with
    negative curvature at most $m_G$, which include the general nonconvex case
    $m_G=L^G_{yy}$. We then revisit it under convexity and strong convexity in
    Sections~\ref{sec:convex_inner} and~\ref{sec:strongly_convex_case}.
    \item[Q2:] Which inner method, gradient descent or proximal point, leads to the lower total computational cost (i.e., the total number of gradient descent or proximal point updates)?  
    WWe compare them in each curvature class, in Section~\ref{sec:pp-compare} for
    nonconvex lower levels and in Sections~\ref{subsec:cvx_compare}
    and~\ref{subsec:sc_compare} for convex and strongly convex ones.
    \item[Q3:] What is the resulting total computational cost, and how does it depend on the problem parameters and target accuracies? \\
    We derive this in Sections~\ref{sec:gd-bounds} and~\ref{sec:pp-bounds} for
    nonconvex lower levels, with the counterparts for convex and strongly convex
    lower levels in Sections~\ref{sec:convex_inner} and~\ref{sec:strongly_convex_case}.
\end{itemize}

The following part is the main structure of the paper to answer these questions.
\paragraph{Research objective and main contributions}
Our objective is a non-asymptotic complexity theory for optimizing the algorithm-induced objective $H_M$. The theory should require neither lower-level convexity nor uniqueness of $y^\star(x)$, and it should make explicit how the number of inner steps, the inner stepsize, the curvature of the lower level, and the choice of inner algorithm jointly determine the total cost. Beyond smoothness, the only curvature information we use is the lower
Hessian bound $m_G$, which every smooth lower level satisfies with $m_G=L^G_{yy}$. Our Our contributions are as follows.
\begin{enumerate}
\item[(1)] \textbf{A unified finite-inner-loop framework} (Section~\ref{sec:problem_formulation}). We formalize $H_M$ for gradient-descent and proximal-point inner loops, separate the upper- and lower-level constants, and show that every setting reduces to two quantities: an inner horizon that certifies lower-level accuracy and a smoothness bound for $H_M$.
\item[(2)] \textbf{Complexity and regimes for nonconvex lower levels
(Sections~\ref{sec:gd}--\ref{sec:pp}).} We bound the smoothness of $H_M$,
select the inner stepsize and horizon, and show that the total cost is
governed by two interpretable difficulty parameters:
$c_G=D^G_wL^G_{yy}/\epsilon_y^2$, which sets the inner horizon, and
$s_G=m_GD^G_w/\epsilon_y^2$, which sets the exponential growth. The resulting
partition into polynomial and exponential regimes is explicit and computable
from problem constants. The general nonconvex lower level is the special case
$m_G=L^G_{yy}$, where $s_G=c_G$.
\item[(3)] \textbf{The role of lower-level curvature
(Sections~\ref{sec:convex_inner}--\ref{sec:strongly_convex_case}).} Under lower-level convexity, the
exponential dependence becomes polynomial. Under strong convexity, the
smoothness of $H_M$ no longer degrades with the number of inner steps, and
stationarity of $H_M$ transfers to the exact objective $H$.
\item[(4)] \textbf{Gradient descent versus proximal point
(Sections~\ref{sec:pp-compare}, \ref{subsec:cvx_compare},
and~\ref{subsec:sc_compare}).} We compare the two inner algorithms across
curvature classes. For nonconvex lower levels, gradient descent is cheaper
when $m_G>L^G_{yy}/3$ and proximal point is cheaper when $m_G<L^G_{yy}/3$, as
$\epsilon_y\to0$; in every class, the curvature, rather than the inner
algorithm, determines the complexity regime.
\item[(5)] \textbf{Min--max as a special case (Section~\ref{sec:minmax_reduction}).} For
$F=f$ and $G=-f$, the framework recovers the nonconvex--nonconcave min--max
analysis, isolates the features that are specific to bilevel problems, and
identifies tractable instances that small-domain approaches
\citep{ostrovskii2021nonconvex} do not cover.
\end{enumerate}
Section~\ref{sec:summary_results} summarizes the main results, and all proofs are deferred to the appendix.

\section{Unified bilevel framework}
\label{sec:problem_formulation}

In this section, we will first calculate the parameters shared by Sections~\ref{sec:gd}--\ref{sec:minmax_reduction}. 

\subsection{Exact and surrogate objectives} \label{subsec:problem_setting}
The exact bilevel optimization is ~\eqref{eq:bilevel_exact} with $\mathcal X\subseteq\mathbb R^{d_x}$, $\mathcal Y\subseteq\mathbb R^{d_y}$, where neither $F$ nor $G(x,\cdot)$ is assumed convex. Given $y_0\in\operatorname{int}\mathcal Y$ independent of $x$ and $\beta>0$, we consider two inner solvers, gradient descent
\begin{equation}\label{eq:inner_gd}
  y_{t+1}(x)=y_t(x)-\beta\nabla_yG\big(x,y_t(x)\big),\qquad t=0,\dots,M-1.
\end{equation}
and proximal point
\begin{equation}\label{eq:inner_pp}
  y_{t+1}(x)=\arg\min_{y\in\mathcal Y}\Big\{G(x,y)+\frac{1}{2\beta}\|y-y_t(x)\|^2\Big\},\qquad t=0,\dots,M-1.
\end{equation}
For both solvers, we use the surrogate problem 
\begin{equation}\label{eq:unrolled_objective}
  H_M(x):=F\big(x,y_M(x)\big),\qquad \min_{x\in\mathcal X}H_M(x).
\end{equation}
as the objective function. 

\begin{assumption}[Set conditions] \label{ass:set conditions}
Throughout the paper, we require that the outer feasible set $\mathcal X\subseteq\mathbb R^{d_x}$ is nonempty, closed, and convex, and the lower feasible set $\mathcal Y\subseteq\mathbb R^{d_y}$ is nonempty, closed, and convex, with $\operatorname{int}\mathcal Y\neq\varnothing$.

The outer initialization satisfies $x_0\in\mathcal X$ and
\[
\Delta_x := H_M(x_0)-\inf_{x\in\mathcal X}H_M(x) < \infty.
\]
The inner initialization is a fixed point $y_0\in\operatorname{int}\mathcal Y$ chosen independently of $x$.

For every $x\in\mathcal X$, every inner stepsize and horizon, and every corresponding inner iterate, we have the unprojected recursion
\[
y_{t+1}(x) = y_t(x)-\beta\nabla_yG(x,y_t(x))
\]
satisfying
\[
y_t(x)\in\operatorname{int}\mathcal Y, \qquad t=0,\ldots,M.
\]
In particular, for a constant normalized stepsize $b$, we have
\[
y_t^{(b)}(x)\in\operatorname{int}\mathcal Y,
\qquad t=0,\ldots,M(b).
\]

For the proximal map~\eqref{eq:inner_pp}, we use the condition for each iteration. For every
$x\in\mathcal X$, every stepsize admissible in the corresponding section, and every
horizon, the minimizer $y_{t+1}(x)$ of~\eqref{eq:inner_pp} lies in
$\operatorname{int}\mathcal Y$, $t=0,\ldots,M-1$. Thus, both interiority conditions will hold when $\mathcal Y=\mathbb R^{d_y}$.

Also, set $\mathcal U:=\mathcal X\times\mathcal Y$, and let $\mathcal V$ be an open neighborhood of $\mathcal U$ on which $F$ and $G$ are defined.
\end{assumption}

Since $\mathcal{Y}$ is convex and $\operatorname{int} \mathcal{Y} \neq \varnothing $, the set $\operatorname{int} \mathcal{Y}$ is convex. Thus, for any two relevant interior iterates, $[y_t^{(b)}(x), y_s^{(\tilde b)}(\tilde x)] \subseteq \operatorname{int} \mathcal{Y}$. With this, same and cross trajectory line segments remain inside the domain, all of which possess uniform derivative bounds without assuming $G(x, \cdot)$ to be convex.

\subsection{Constants, accuracy parameters, and derived coefficients}\label{subsec:constants}

For the following calculations, all the suprema and the Lipschitz constants are taken over  $\mathcal{U}$.

\begin{assumption}[Upper-level smoothness]\label{ass:upper_smoothness}
$F$ is twice continuously differentiable, and the following constants are finite:
\begin{equation}\label{eq:F_constants}
  L^F_{ij}:=\sup\|\nabla^2_{ij}F\|\;\;(i,j\in\{x,y\}),\qquad L^{0,F}_y:=\sup\|\nabla_yF\|.
\end{equation}
\end{assumption}

\begin{assumption}[Lower-level smoothness]\label{ass:lower_smoothness}
$G$ is three times continuously differentiable, and the following constants are finite:
\begin{equation}\label{eq:G_second_constants}
  L^G_{yy}:=\sup\|\nabla^2_{yy}G\|,\qquad L^G_{yx}:=\sup\|\nabla^2_{yx}G\|,\qquad \bar L^G_2:=\max\{L^G_{yxx},L^G_{yxy},L^G_{yyy}\},
\end{equation}
where $L^G_{yxx}$, $L^G_{yxy}$, and $L^G_{yyy}$ denote the Lipschitz constants of the relevant second-order derivatives with respect to $x$ and $y$. By symmetry of mixed partial derivatives, equivalent permutations of the indices are represented by the same constant $L^G_{yxy}$.
\end{assumption}

For a constant inner stepsize $\beta>0$, we use the normalized stepsize
\[
b:=\beta L_{yy}^G.
\]
And we choose the admissible range depending on the inner solver and the curvature condition in the corresponding section.

\begin{assumption}[Lower-level gap]\label{ass:lower_gap}
The lower-level initialization gap
\begin{equation}\label{eq:Dw_definition}
  D^G_w:=\sup_{x\in\mathcal X}\Big(G(x,y_0)-\inf_{y\in\mathcal Y}G(x,y)\Big)
\end{equation}
is finite.
\end{assumption}

The gap $D^G_w$ measures how much objective improvement the lower-level dynamics can extract from the initialization. The definition~\eqref{eq:Dw_definition} takes a supremum over $x$ for simplicity of exposition and the analysis only invokes the gap at the current outer iterate.

To control the accuracy of the inner target and the outer target, we introduce two accuracy parameters:  the outer target $\epsilon_x$ and the inner target $\epsilon_y$, which calibrates the lower-level stationarity criterion
\begin{equation}
\label{eq:inner_accuracy}
r_M(x):=\min_{0\le t<M}\|\nabla_yG(x,y_t(x))\|\le\epsilon_y,\qquad \hat t_M(x)\in\arg\min_{0\le t<M}\|\nabla_yG(x,y_t(x))\|.
\end{equation}
The inner accuracy $\epsilon_y$ controls how accurately the lower-level problem is solved and the horizon $M$ required by the inner algorithm.

\begin{remark}[Inner accuracy]
\label{rem:inner_accuracy}
In the nonconvex lower-level setting, the standard descent argument certifies only a best-inner-iterate residual: 
Lemmas~\ref{lem:gd-horizon} and~\ref{lem:pp-horizon} show that $r_M(x)\le\epsilon_y$ once $M$ is chosen appropriately (for~\eqref{eq:inner_pp}, the minimum is over $1\le t\le M$). However, we must note that the unrolled objective always uses the final iterate $y_M(x)$. Since $F$ and $G$ are distinct functions, a bound on $\|\nabla_yG(x,y_M(x))\|$ does not imply a bound on $\|\nabla_yF(x,y_M(x))\|$ in the general bilevel setting, so the smoothness and hypergradient bounds keep the global quantity $L^{0,F}_y$. Therefore, we do not generally claim that the final iterate satisfies $\|\nabla_yG(x,y_M(x))\|\le\epsilon_y$. Final-iterate certificates are established only under lower-level convexity and strong convexity (Sections~\ref{sec:convex_inner}--\ref{sec:strongly_convex_case}).
\end{remark}

\subsection{Hypergradient, Jacobian recursions, and smoothness transfer}\label{subsec:hypergradient_transfer}
\begin{lemma}[Hypergradient and Jacobian recursion]\label{lem:hypergradient}
Suppose $F$ is differentiable and $G(x,\cdot)$ is twice continuously differentiable. Then $H_M$ is differentiable with
\begin{equation}\label{eq:hypergradient}
  \nabla H_M(x)=\nabla_xF\big(x,y_M(x)\big)+J_M(x)^\top\nabla_yF\big(x,y_M(x)\big),\qquad J_M(x):=\frac{\partial y_M(x)}{\partial x},
\end{equation}
with $J_0(x)=\partial y_0(x)/\partial x$, which is $0$ when $y_0$ is independent of $x$.

(i) For the GD map~\eqref{eq:inner_gd},
\begin{equation}\label{eq:jacobian_recursion}
  J_{t+1}(x)=\big(I-\beta\nabla^2_{yy}G(x,y_t(x))\big)J_t(x)-\beta\nabla^2_{yx}G(x,y_t(x)).
\end{equation}
(ii) For the PP map~\eqref{eq:inner_pp} with interior iterates and any $\beta>0$ such
that $I+\beta\nabla^2_{yy}G$ is uniformly positive definite on $\mathcal U$. In particular
$b\in(0,1)$ in general, $b\in(0,1/\omega_G)$ under Assumption~\ref{ass:wc}, and every
$b>0$ under lower-level convexity,
\begin{equation}\label{eq:pp_jacobian_recursion}
  J_{t+1}(x)=\big(I+\beta\nabla^2_{yy}G(x,y_{t+1}(x))\big)^{-1}\big(J_t(x)-\beta\nabla^2_{yx}G(x,y_{t+1}(x))\big).
\end{equation}

\end{lemma}

The chain rule~\eqref{eq:hypergradient} involves $F$, and $J_t$ is propagated by $G$. Without any curvature assumption, the propagation factors satisfy $\|I-\beta\nabla^2_{yy}G\|\le1+b$ and $\|(I+\beta\nabla^2_{yy}G)^{-1}\|\le(1-b)^{-1}$, so perturbations may grow geometrically in $t$. Convexity makes the GD factor nonexpansive and $\alpha$-strong convexity a contraction with factor $1-b/\kappa_G$ (Sections~\ref{sec:convex_inner}--\ref{sec:strongly_convex_case}). 

\begin{lemma}[Smoothness]\label{lem:smoothness_transfer}
Suppose Assumptions~\ref{ass:set conditions}--\ref{ass:lower_smoothness} hold, $y_M$ is differentiable on $\mathcal X$, and $\operatorname{Lip}_{\mathcal X}(y_M)$, $\sup_{x\in\mathcal X}\|J_M(x)\|$, and $\operatorname{Lip}_{\mathcal X}(J_M)$ are finite. Then $\nabla H_M$ is Lipschitz on $\mathcal X$ with
\begin{equation}\label{eq:smoothness_transfer}
  L_{H_M}\le L^F_{xx}+L^F_{xy}\operatorname{Lip}_{\mathcal X}(y_M)+\sup_{x\in\mathcal X}\|J_M(x)\|\big(L^F_{yx}+L^F_{yy}\operatorname{Lip}_{\mathcal X}(y_M)\big)+L^{0,F}_y\operatorname{Lip}_{\mathcal X}(J_M).
\end{equation}
\end{lemma}

The Theorems~\ref{thm:gd-smooth}, \ref{thm:pp-smooth}, \ref{thm:cvx-smoothness}, and~\ref{thm:sc-smoothness} in the following sections all follow by inserting the corresponding response bounds.

\subsection{Outer method, Stationarity, and the budget identity}\label{subsec:outer_budget}

\begin{definition}[Type-I and Type-II $\epsilon$-stationarity]\label{def:stationarity}
For differentiable $Q:\mathcal X\to\mathbb R$ and $\ell>0$, let
\begin{equation}\label{eq:type-II}
  \mathcal D_\ell Q(x):=-2\ell\min_{u\in\mathcal X}\Big\{\langle\nabla Q(x),u-x\rangle+\frac{\ell}{2}\|u-x\|^2\Big\}.
\end{equation}
$x\in\mathcal X$ is a projected Type-II $\epsilon$-stationary point of $Q$ if $\mathcal D_\ell Q(x)\le\epsilon^2$, and a projected Type-I one if $\ell\,\|x-\Pi_{\mathcal X}(x-\tfrac1\ell\nabla Q(x))\|\le\epsilon$.
\end{definition}

Since the projection minimizes the expression in~\eqref{eq:type-II}, $\ell^2\|x-\Pi_{\mathcal X}(x-\frac1\ell\nabla Q(x))\|^2\le\mathcal D_\ell Q(x)$, we can know Type-II implies Type-I, giving a stronger assumption, for $\mathcal X=\mathbb R^{d_x}$, $\mathcal D_\ell Q=\|\nabla Q\|^2$. The outer method is
\begin{equation}\label{eq:outer_gd}
  x_{k+1}=\Pi_{\mathcal X}\Big(x_k-\frac1\ell\nabla H_M(x_k)\Big),\qquad \ell\ge L_{H_M}.
\end{equation}
We therefore consider the stronger case for our analysis.

\begin{theorem}[Outer convergence]\label{thm:total_budget}
Suppose Assumption~\ref{ass:set conditions} holds, $M\ge1$, and $\nabla H_M$ is $\ell$-Lipschitz on $\mathcal X$ with $\ell>0$. Then the iterates of~\eqref{eq:outer_gd} satisfy $\min_{0\le k<K}\mathcal D_\ell H_M(x_k)\le 2\ell\Delta_x/K$ for every integer $K\ge1$.
\end{theorem}

\begin{corollary}[Budget identity]\label{cor:budget_identity}
In the setting of Theorem~\ref{thm:total_budget}, let
\begin{equation}\label{eq:outer_K_bound}
  K=\max\Big\{1,\Big\lceil\frac{2\ell\Delta_x}{\epsilon_x^2}\Big\rceil\Big\},\qquad N:=KM.
\end{equation}
Then $x_{\mathrm{out}}\in\arg\min_{x\in\{x_0,\dots,x_{K-1}\}}\mathcal D_\ell H_M(x)$ satisfies $\mathcal D_\ell H_M(x_{\mathrm{out}})\le\epsilon_x^2$ using at most
$N\le M(1+2\ell\Delta_x/\epsilon_x^2)$ inner steps. Moreover, since the inner guarantees associated with $M$ hold uniformly over $x$, $x_{\mathrm{out}}$ meets all the inner accuracy requirements.
\end{corollary}

\begin{remark}[Well-posedness of the exact and unrolled objectives]
\label{rem:HM_vs_H_stationarity}
When the lower-level solution is nonunique, the exact bilevel objective $H(x)=F(x,y^\star(x))$ depends on the chosen selection $y^\star(x)$ and  may not be well defined or continuous.
However, once the initialization, inner map, stepsize, and horizon are fixed, the finite response $y_M(x)$ becomes single-valued and $H_M(x)=F(x,y_M(x))$ is well defined.
\end{remark}

\section{Summary of the main results}
\label{sec:summary_results}

We give the explicit choices of the inner stepsize and horizon that can reach $\epsilon_y$-accuracy at the lower level while allowing the outer method to find an $\epsilon_x$-stationary point of the unrolled objective $H_M$. Across the settings considered, the total computational cost follows the same general template:
\[
  \text{total cost}\ \approx\ \frac{\Delta_x}{\epsilon_x^2} \times(\text{inner horizon})\times(\text{smoothness envelope of }H_M).
\]
The inner method and stepsize affect both the inner horizon and the smoothness envelope, while lower-level curvature governs the sensitivity growth through the inner iterations. We quantify lower-level difficulty through the single parameter
\begin{equation}\label{eq:cG_definition}
  c_G:=\frac{D^G_wL^G_{yy}}{\epsilon_y^2},
\end{equation}
which combines the initialization gap, lower-level smoothness, and target inner accuracy. For convex and strongly convex lower-level problems, we use the polynomial envelope
\begin{equation}\label{eq:summary-Ppoly}
  \mathcal P(s):=\max\left\{L^F_{xx},\ sB_{\mathrm{BLO}},\ s^3A_{\mathrm{BLO}}\right\}, \qquad s>0.
\end{equation}
Here $B_{\mathrm{BLO}}:=\bigl(L^F_{xy}+L^F_{yx}\bigr)R_G$ and $A_{\mathrm{BLO}}:=L_y^{0,F}A_J^G+2L_{yy}^F R_G^2$. These coefficients are discussed further in Section~\ref{sec:gd-smooth}.

In each setting, the dominant term of the smoothness envelope determines one of three regimes: the outer-level term $L^F_{xx}$ (regime P), the first-order coupling term $B_{\mathrm{BLO}}$ (regime E1), or the second-order sensitivity term $A_{\mathrm{BLO}}$ (regime E2). The dependence is exponential in E1 and E2 for nonconvex or weakly convex lower levels, but polynomial for convex lower levels. Each regime has a recommended stepsize. Table~\ref{tab:summary} reports the candidate stepsizes and resulting total costs for each setting.

\begingroup
\footnotesize
\renewcommand{\arraystretch}{1.35}
\setlength{\tabcolsep}{5pt}
\setlength{\LTcapwidth}{\linewidth}

\begin{longtable}{@{}cccl@{}}
\caption{Stepsize and total inner-step cost in each regime.}
\label{tab:summary} \\
\toprule
Regime & Condition & Stepsize & Total cost \\
\midrule
\endfirsthead

\caption[]{Stepsize and total inner-step cost in each regime (continued).} \\
\toprule
Regime & Condition & Stepsize & Total cost \\
\midrule
\endhead

\bottomrule
\endfoot

\bottomrule
\endlastfoot

\multicolumn{4}{@{}l@{}}{%
  \textbf{Nonconvex, gradient descent}
  (Corollary~\ref{cor:gd-nonconvex});
  $b^\star_M,b^\star_D=\Theta(c_G^{-1/2})$ in~\eqref{eq:cand-nc}} \\*
P (endpoint) &
  \begin{tabular}{@{}c@{}}
    $B_{\mathrm{BLO}}\,2^{2c_G}\le L^F_{xx}$, \\
    $A_{\mathrm{BLO}}\,2^{4c_G-1}\le L^F_{xx}$
  \end{tabular}
  & $b^\star_P=1$
  & $\asymp \tfrac{\Delta_x}{\epsilon_x^2}\,c_G\,L^F_{xx}$ \\*
P & $c_G\le\min\{c_{12},c_{13}\}$ & $b^\star_M$
  & $\asymp \tfrac{\Delta_x}{\epsilon_x^2}\,c_G^{3/2}L^F_{xx}$ \\*
E1 & $c_{12}\le c_G\le c_{23}$ & $b^\star_M$
   & $\asymp \tfrac{\Delta_x}{\epsilon_x^2}\,c_G^{3/2}B_{\mathrm{BLO}}e^{c_G}$ \\*
E2 & $c_G\ge\max\{c_{13},c_{23}\}$ & $b^\star_D$
   & $\asymp \tfrac{\Delta_x}{\epsilon_x^2}\,c_G^{3/2}A_{\mathrm{BLO}}e^{2c_G}$ \\[3pt]

\multicolumn{4}{@{}l@{}}{%
  \textbf{Nonconvex, proximal point}
  (Corollary~\ref{cor:pp-nonconvex});
  $b^{\mathrm{PP}}_M,b^{\mathrm{PP}}_D=\Theta(c_G^{-1})$
  in~\eqref{eq:pp-cand-nc}} \\*
P & $c_G\le\min\{c_{12},c_{13}\}$ & $b^{\mathrm{PP}}_M$
  & $\asymp \tfrac{\Delta_x}{\epsilon_x^2}\,c_G^{2}L^F_{xx}$ \\*
E1 & $c_{12}\le c_G\le c_{23}$ & $b^{\mathrm{PP}}_M$
   & $\asymp \tfrac{\Delta_x}{\epsilon_x^2}\,c_G^{2}B_{\mathrm{BLO}}e^{c_G}$ \\*
E2 & $c_G\ge\max\{c_{13},c_{23}\}$ & $b^{\mathrm{PP}}_D$
   & $\asymp \tfrac{\Delta_x}{\epsilon_x^2}\,c_G^{2}A_{\mathrm{BLO}}e^{2c_G}$ \\[3pt]

\multicolumn{4}{@{}l@{}}{%
  \textbf{Weakly convex, gradient descent}
  (Theorem~\ref{thm:gd-regimes});
  $b^\omega_M,b^\omega_D$ in~\eqref{eq:three-cand}} \\*
P (endpoint) &
  \begin{tabular}{@{}c@{}}
    $\tfrac{B_{\mathrm{BLO}}}{\omega_G}(1+\omega_G)^{2c_G}\le L^F_{xx}$, \\
    $\tfrac{A_{\mathrm{BLO}}}{\omega_G^3}(1+\omega_G)^{4c_G-1}\le L^F_{xx}$
  \end{tabular}
  & $b^\star_P=1$
  & $\asymp \tfrac{\Delta_x}{\epsilon_x^2}\,c_G\,L^F_{xx}$ \\*
P & $\omega_Gc_G\le\min\{c^\omega_{12},c^\omega_{13}\}$ & $b^\omega_M$
  & $\asymp \tfrac{\Delta_x}{\epsilon_x^2}\,c_G\nu_\omega\,L^F_{xx}$ \\*
E1 & $c^\omega_{12}\le\omega_Gc_G\le c^\omega_{23}$ & $b^\omega_M$
   & $\asymp \tfrac{\Delta_x}{\epsilon_x^2}\,c_G\nu_\omega\,
      (B_{\mathrm{BLO}}/\omega_G)\,e^{\omega_Gc_G}$ \\*
E2 & $\omega_Gc_G\ge\max\{c^\omega_{13},c^\omega_{23}\}$ & $b^\omega_D$
   & $\asymp \tfrac{\Delta_x}{\epsilon_x^2}\,c_G\nu_\omega\,
      (A_{\mathrm{BLO}}/\omega_G^3)\,e^{2\omega_Gc_G}$ \\[3pt]

\multicolumn{4}{@{}l@{}}{%
  \textbf{Weakly convex, proximal point}
  (Theorem~\ref{thm:pp-regimes});
  $b^{\mathrm{PP}}_M,b^{\mathrm{PP}}_D=
    \Theta\bigl(1/(\omega_G^2c_G)\bigr)$ in~\eqref{eq:pp-cand}} \\*
P & $\omega_Gc_G\le\min\{c^\omega_{12},c^\omega_{13}\}$ & either candidate
  & $\asymp \tfrac{\Delta_x}{\epsilon_x^2}\,\omega_G^2c_G^2\,L^F_{xx}$ \\*
E1 & $c^\omega_{12}\le\omega_Gc_G\le c^\omega_{23}$ & $b^{\mathrm{PP}}_M$
   & $\asymp \tfrac{\Delta_x}{\epsilon_x^2}\,\omega_G^2c_G^2\,
      (B_{\mathrm{BLO}}/\omega_G)\,e^{\omega_Gc_G}$ \\*
E2 & $\omega_Gc_G\ge\max\{c^\omega_{13},c^\omega_{23}\}$ & $b^{\mathrm{PP}}_D$
   & $\asymp \tfrac{\Delta_x}{\epsilon_x^2}\,\omega_G^2c_G^2\,
      (A_{\mathrm{BLO}}/\omega_G^3)\,e^{2\omega_Gc_G}$ \\[3pt]

\multicolumn{4}{@{}l@{}}{%
  \textbf{Convex, gradient descent}
  (Theorem~\ref{thm:cvx-regime})} \\*
P & $c_G\le\min\{s_{12},s_{13}\}$ & $b=1$
  & $\asymp \tfrac{\Delta_x}{\epsilon_x^2}\,c_G\,L^F_{xx}$ \\*
E1 & $s_{12}\le c_G\le s_{23}$ & $b=1$
   & $\asymp \tfrac{\Delta_x}{\epsilon_x^2}\,c_G^2\,B_{\mathrm{BLO}}$ \\*
E2 & $c_G\ge\max\{s_{13},s_{23}\}$ & $b=1$
   & $\asymp \tfrac{\Delta_x}{\epsilon_x^2}\,c_G^4\,A_{\mathrm{BLO}}$ \\[3pt]

\multicolumn{4}{@{}l@{}}{%
  \textbf{Convex, proximal point}
  (Proposition~\ref{prop:pp-cvx-stepsize});
  $b=c_G$ gives $M^{\mathrm{cvx}}_{\mathrm{PP}}(c_G)=1$
  in~\eqref{eq:pp-cvx-horizon}} \\*
P & $c_G\le\min\{s_{12},s_{13}\}$ & $b=c_G$
  & $\asymp \tfrac{\Delta_x}{\epsilon_x^2}\,L^F_{xx}$ \\*
E1 & $s_{12}\le c_G\le s_{23}$ & $b=c_G$
   & $\asymp \tfrac{\Delta_x}{\epsilon_x^2}\,c_G\,B_{\mathrm{BLO}}$ \\*
E2 & $c_G\ge\max\{s_{13},s_{23}\}$ & $b=c_G$
   & $\asymp \tfrac{\Delta_x}{\epsilon_x^2}\,c_G^3\,A_{\mathrm{BLO}}$ \\[3pt]

\multicolumn{4}{@{}l@{}}{%
  \textbf{Strongly convex, gradient descent}
  (Theorem~\ref{thm:sc-complexity});
  $\ell_G:=1+\log_+(2\kappa_Gc_G)$} \\*
P & $\kappa_G\le\min\{s_{12},s_{13}\}$ & $b=1$
  & $\lesssim \tfrac{\Delta_x}{\epsilon_x^2}\,\kappa_G\ell_G\,L^F_{xx}$ \\*
E1 & $s_{12}\le\kappa_G\le s_{23}$ & $b=1$
   & $\lesssim \tfrac{\Delta_x}{\epsilon_x^2}\,\kappa_G^2\ell_G\,B_{\mathrm{BLO}}$ \\*
E2 & $\kappa_G\ge\max\{s_{13},s_{23}\}$ & $b=1$
   & $\lesssim \tfrac{\Delta_x}{\epsilon_x^2}\,\kappa_G^4\ell_G\,A_{\mathrm{BLO}}$ \\[3pt]

\multicolumn{4}{@{}l@{}}{%
  \textbf{Strongly convex, proximal point}
  (Theorem~\ref{thm:pp-sc-complexity});
  $b^{\mathrm{sc}}_{\mathrm{PP}}:=\kappa_G\bigl(\sqrt{2\kappa_Gc_G}-1\bigr)$
  in~\eqref{eq:pp-sc-one-step}} \\*
P & $\kappa_G\le\min\{s_{12},s_{13}\}$ & $b\ge b^{\mathrm{sc}}_{\mathrm{PP}}$
  & $\asymp \tfrac{\Delta_x}{\epsilon_x^2}\,L^F_{xx}$ \\*
E1 & $s_{12}\le\kappa_G\le s_{23}$ & $b\ge b^{\mathrm{sc}}_{\mathrm{PP}}$
   & $\asymp \tfrac{\Delta_x}{\epsilon_x^2}\,\kappa_G\,B_{\mathrm{BLO}}$ \\*
E2 & $\kappa_G\ge\max\{s_{13},s_{23}\}$ & $b\ge b^{\mathrm{sc}}_{\mathrm{PP}}$
   & $\lesssim \tfrac{\Delta_x}{\epsilon_x^2}\,\kappa_G^3\,A_{\mathrm{BLO}}$ \\
\end{longtable}
\endgroup

{\small
\noindent\textit{Table~\ref{tab:summary} notes.}
The results assume $c_G\ge1$ ($\omega_Gc_G\ge1$ in the weakly convex blocks)
and $L^F_{xx},B_{\mathrm{BLO}},A_{\mathrm{BLO}}>0$.
Here $\omega_G=m_G/L^G_{yy}$,
$\nu_\omega=\max\{1,(1-\omega_G)\omega_Gc_G,\omega_G\sqrt{\omega_Gc_G}\}$,
and $\kappa_G=L^G_{yy}/\alpha$.
Each condition identifies the largest term of the block's envelope.
For the nonconvex envelope $G_{\mathrm{BLO}}(c_G)$, the thresholds are
$c_{12}=\log\tfrac{L^F_{xx}}{B_{\mathrm{BLO}}}$,
$c_{23}=\log\tfrac{B_{\mathrm{BLO}}}{A_{\mathrm{BLO}}}$, and
$c_{13}=\tfrac12\log\tfrac{L^F_{xx}}{A_{\mathrm{BLO}}}$.
For the weakly convex envelope~\eqref{eq:Gomega}, they are
$c^\omega_{12}=\log\tfrac{\omega_GL^F_{xx}}{B_{\mathrm{BLO}}}$,
$c^\omega_{23}=\log\tfrac{\omega_G^2B_{\mathrm{BLO}}}{A_{\mathrm{BLO}}}$, and
$c^\omega_{13}=\tfrac12\log\tfrac{\omega_G^3L^F_{xx}}{A_{\mathrm{BLO}}}$.
For the polynomial envelope $\mathcal P(s)$ in~\eqref{eq:summary-Ppoly}, they are
$s_{12}=\tfrac{L^F_{xx}}{B_{\mathrm{BLO}}}$,
$s_{23}=\bigl(\tfrac{B_{\mathrm{BLO}}}{A_{\mathrm{BLO}}}\bigr)^{1/2}$, and
$s_{13}=\bigl(\tfrac{L^F_{xx}}{A_{\mathrm{BLO}}}\bigr)^{1/3}$,
with $s=c_G$ under convexity and $s=\kappa_G$ under strong convexity.

\noindent The intermediate regime E1 is nonempty only when
$B_{\mathrm{BLO}}^2>L^F_{xx}A_{\mathrm{BLO}}$ (nonconvex),
$\omega_GB_{\mathrm{BLO}}^2>L^F_{xx}A_{\mathrm{BLO}}$ (weakly convex),
or $B_{\mathrm{BLO}}^3>(L^F_{xx})^2A_{\mathrm{BLO}}$
(convex and strongly convex). Otherwise, regime P transitions directly to E2.
At a threshold, both adjacent rows apply.

\noindent For gradient descent in regime P, the cost is always at least
$\tfrac{\Delta_x}{\epsilon_x^2}c_GL^F_{xx}$.
The endpoint $b^\star_P=1$ attains this rate under the stated endpoint
conditions, which imply the regime-P condition. Otherwise, the candidate
$b^\star_M$ (resp.\ $b^\omega_M$) gives the upper bound.
\par}

\paragraph{Curvature determines the complexity regime.}
Comparing the E1 and E2 regimes across curvature classes reveals a transition from exponential to polynomial dependence on the lower-level accuracy. For a general nonconvex lower level, the cost in regime E2 grows like $e^{2c_G}$. Under weak convexity, the exponent instead depends on $\omega_Gc_G=m_GD^G_w/\epsilon_y^2$, so the negative-curvature bound $m_G$ controls the exponential growth. Convexity removes the exponential terms because the inner update is nonexpansive; the E2 cost then scales as $A_{\mathrm{BLO}}c_G^4$, up to the common outer factor. Under strong convexity, the smoothness bound for $H_M$ is independent of the inner horizon, and the gradient-descent horizon depends only logarithmically on the target inner accuracy, up to condition-number factors. The endpoint choice $b=1$ is then optimal for gradient descent. In this setting, stationarity of $H_M$ also transfers to the exact objective $H$ with a sufficiently large logarithmic horizon (Corollary~\ref{cor:sc-transfer}). The inner algorithm affects the certified cost without changing the curvature-driven form of the smoothness bound.

\paragraph{Gradient descent versus proximal point.}
The relative costs depend on the lower-level curvature class.
\begin{itemize}
\item \emph{Nonconvex.} Gradient descent is cheaper by a factor of $c_G^{1/2}$ in regimes E1 and E2 (Corollaries~\ref{cor:gd-nonconvex} and~\ref{cor:pp-nonconvex}).
\item \emph{Weakly convex.} As $\epsilon_y\to0$, the ratio of the minimized GD cost to the minimized PP cost tends to $(1-\omega_G)/(2\omega_G)$ (Proposition~\ref{prop:compare-limit}). Thus, gradient descent has the smaller certified budget when $m_G>L^G_{yy}/3$, whereas proximal point has the smaller budget when $0<m_G<L^G_{yy}/3$.
\item \emph{Convex and strongly convex.} Proximal point permits large stepsizes that reduce the inner horizon to a single proximal step per outer iteration. This saves a factor of order $c_G$ under convexity (Proposition~\ref{prop:pp-cvx-stepsize}) and a factor of order $\kappa_G[1+\log_+(2\kappa_Gc_G)]$ under strong convexity (Theorem~\ref{thm:pp-sc-complexity}), when counting exact inner steps. These comparisons do not account for the cost of solving each proximal subproblem.
\end{itemize}

\paragraph{Min--max as a special case.}
Finally, consider nonconvex--nonconcave min--max optimization, which fits our bilevel framework by taking $F=f$ and $G=-f$. Under this specialization, the coefficients satisfy $B_{\mathrm{BLO}}=B=2L_{yx}^2/L_{yy}$ and $A_{\mathrm{BLO}}=A+B$ (Theorem~\ref{thm:minmax_recovery}). Since $A+B\ge B$, the intermediate regime E1 is absent, and only two regimes remain:
\[
  \frac{\Delta_x}{\epsilon_x^2}\,c\,L_{xx}\ \lesssim\ N^\star\ \lesssim\ \frac{\Delta_x}{\epsilon_x^2}\,c^{3/2}L_{xx} \quad\text{(P)}, \qquad N^\star\asymp\frac{\Delta_x}{\epsilon_x^2}\,(A+B)\,c^{3/2}e^{2c} \quad\text{(E2)}.
\]
Here $c=D_wL_{yy}/\epsilon_y^2$, and regime P is characterized by $L_{xx}\ge(A+B)e^{2c}$. This polynomial regime is determined by the function-value gap $D_w$, the inner smoothness $L_{yy}$, and the inner accuracy $\epsilon_y$, rather than directly by the diameter of the maximization domain. Consequently, our analysis covers instances outside the small-domain framework of \citet{ostrovskii2021nonconvex}: a large domain over which the adversary can change the objective only slightly, lower-level curvature in the balance window of Proposition~\ref{prop:balance-window}, or a relaxed inner accuracy requirement. Examples~\ref{ex:regime1}--\ref{ex:regime3} provide explicit instances in our polynomial regime that violate the small-domain condition~\eqref{eq:small-domain-threshold}.
\section{Lower level with Hessian bounded below: gradient descent}
\label{sec:gd}

We first look at the the gradient-descent inner method~\eqref{eq:inner_gd}.
Without any curvature assumption, the propagation factor in the Jacobian
recursion~\eqref{eq:jacobian_recursion} is bounded by
$\|I-\beta\nabla^2_{yy}G\|\le 1+b$, which is attained only when
$\nabla^2_{yy}G=-L^G_{yy}I$ along the trajectory. Thus, we can measure the
negative curvature of the lower level separately from its smoothness.

\begin{assumption}[Lower-level Hessian bounded below]\label{ass:wc}
There exists $m_G\in(0,L^G_{yy}]$ such that
\[
  \nabla^2_{yy}G(x,y)\succeq -m_G I \qquad\text{for every }(x,y)\in\mathcal U .
\]
We write $\omega_G:=m_G/L^G_{yy}\in(0,1]$.
\end{assumption}

Equivalently, $G(x,\cdot)+\tfrac{m_G}{2}\|\cdot\|^2$ is convex on $\mathcal Y$
for every $x\in\mathcal X$, i.e., $G(x,\cdot)$ is $m_G$-weakly convex. The
analysis only uses the bound on the inner trajectories and on the segments
joining inner iterates, so without loss of generality, we consider the restriction $m_G\le L^G_{yy}$. By Assumption~\ref{ass:lower_smoothness}, Assumption~\ref{ass:wc}
always holds with $m_G=L^G_{yy}$, which is the general nonconvex case
(Section~\ref{sec:gd-nonconvex}), and combining with Assumption~\ref{ass:lower_smoothness}, we get the expression
\[
  -m_G I\preceq \nabla^2_{yy}G(x,y)\preceq L^G_{yy}I .
\]
Besides $c_G$ in \eqref{eq:cG_definition}, the negative curvature appears in
\[
  s_G:=\omega_G c_G=\frac{m_G D^G_w}{\epsilon_y^2},
  \qquad
  q_\omega:=1+\omega_G b ,
\]

In this section, we first determine how many inner steps are needed for the lower-level
trajectory to reach an iterate satisfying the inner target $\epsilon_y$
(Section~\ref{sec:gd-horizon}). We then bound the response sensitivities and the gradient Lipschitz constant of $H_M$
(Sections~\ref{sec:gd-sens}--\ref{sec:gd-smooth}) to get an envelope
that contains the three terms
\[
  L^F_{xx},\qquad B^\omega_{\mathrm{BLO}}\,q_\omega^{M},\qquad
  A^\omega_{\mathrm{BLO}}\,q_\omega^{2M-1}.
\]
Finally, we select the step-size and horizon, bound the resulting budget from
above and below, and partition the problem class into regimes
(Sections~\ref{sec:gd-budget}--\ref{sec:gd-partition}).
Section~\ref{sec:gd-nonconvex} sets $\omega_G=1$ and specifies the resulting statements for a general nonconvex lower level. Throughout the entire section, we will consider
$0<\beta\le 1/L^G_{yy}$, i.e., $b=\beta L^G_{yy}\in(0,1]$, and $y_0$ is independent of $x$, so $J_0(x)=0$.

\subsection{Inner progress and horizon}\label{sec:gd-horizon}

For a fixed upper-level variable $x$, the inner loop is a gradient descent on
$G(x,\cdot)$. Since $G(x,\cdot)$ is $L^G_{yy}$-smooth
(Assumption~\ref{ass:lower_smoothness}) and $0<\beta\le 1/L^G_{yy}$, the standard
nonconvex descent analysis applies with the lower-level gap $D^G_w$ of
\eqref{eq:Dw_definition}. We give the proof in Appendix~\ref{app:proof_inner_horizon}.

\begin{lemma}[Best-inner-iterate residual and horizon]\label{lem:gd-horizon}
Suppose Assumptions~\ref{ass:set conditions}, \ref{ass:lower_smoothness}, and
\ref{ass:lower_gap} hold and $0<\beta\le 1/L^G_{yy}$. Then for every
$x\in\mathcal X$, the iterates of \eqref{eq:inner_gd} satisfy
\begin{equation}\label{eq:gd-best-res}
  \min_{0\le t<M}\|\nabla_yG(x,y_t(x))\|^2
  \le \frac{D^G_w}{M\bigl(\beta-\frac{L^G_{yy}}{2}\beta^2\bigr)} .
\end{equation}
Consequently, the inner stationarity criterion \eqref{eq:inner_accuracy} is
guaranteed when
\begin{equation}\label{eq:gd-M-beta}
  M\ge \frac{D^G_w}{\epsilon_y^2\bigl(\beta-\frac{L^G_{yy}}{2}\beta^2\bigr)} .
\end{equation}
In terms of the normalized stepsize $b=\beta L^G_{yy}$, the required horizon is
\begin{equation}\label{eq:Mb}
  M\ge M(b)=\frac{c_G}{b(1-b/2)} .
\end{equation}
\end{lemma}

For a fixed accuracy, $M(b)$ is minimized at the boundary $b=1$ with
$M(1)=2c_G$, the shortest horizon that guarantees \eqref{eq:inner_accuracy}.
As the stepsize shrinks, the horizon grows, and $M(b)\approx c_G/b$ for small $b$. We consider the upper curvature bound, so
Assumption~\ref{ass:wc} does not shorten the gradient-descent horizon which is governed by $c_G$ but the growth of the response is governed
by $s_G$ (Section~\ref{sec:gd-sens}). This leads to the comparison with the proximal method in Section~\ref{sec:pp} that depends on $\omega_G$. We can also see the tradeoff that the stepsize must balance: 
a faster inner progress against a resulting increase in outer smoothness, a tradeoff that we will analyze further in Section~\ref{sec:gd-budget}.

\subsection{Response and Jacobian sensitivity}\label{sec:gd-sens}

We now bound the gradient Lipschitz constant of $H_M$. By the hypergradient formula \eqref{eq:hypergradient}, we need to control the sensitivity of the response map $x\mapsto y_M(x)$, the size and sensitivity of the response Jacobian $x\mapsto J_M(x)$, and lastly, the assembled variation of
$\nabla H_M$.

Under Assumptions~\ref{ass:lower_smoothness} and \ref{ass:wc} and $b\le 1$, every eigenvalue of $I-\beta\nabla^2_{yy}G(x,y_t(x))$ lies in $[1-b,\,1+\omega_G b]\subset[0,q_\omega]$, so the propagation factor in \eqref{eq:jacobian_recursion} is
\begin{equation}\label{eq:gd-prop}
  \bigl\|I-\beta\nabla^2_{yy}G(x,y_t(x))\bigr\|\le 1+\omega_G b=q_\omega
\end{equation}
which is proved in Appendix~\ref{app:proof_response_lipschitz}.
Perturbations are amplified by at most $q_\omega$ per inner step and by $q_\omega^M$ over the horizon. In addition, we can get the Jacobian bounds from geometric sums of the growth factor, e.g.
$\beta L^G_{yx}\sum_{j<t}q_\omega^j=\beta L^G_{yx}(q_\omega^t-1)/(q_\omega-1)$. Since $q_\omega-1=\omega_G b$, each such summation carries an extra factor $1/\omega_G$, so the norm bound involves one summation, and the Lipschitz bound involves the squared norm inside a further summation. The
following lemma is proved in Appendix~\ref{app:proof_response_lipschitz}.

\begin{lemma}[Lipschitz bound for the response map and Jacobian norm]
\label{lem:gd-jac-norm}
Suppose Assumptions~\ref{ass:set conditions}, \ref{ass:lower_smoothness}, and
\ref{ass:wc} hold, $0<\beta\le 1/L^G_{yy}$, and $y_0$ is independent of $x$.
Define the response ratio
\begin{equation}\label{eq:RG}
  R_G:=\frac{L^G_{yx}}{L^G_{yy}} .
\end{equation}
Then for all $x,x_1,x_2\in\mathcal X$ and all $0\le t\le M$,
\begin{equation}\label{eq:gd-Jt}
  \|J_t(x)\|\le\frac{R_G}{\omega_G}\bigl(q_\omega^t-1\bigr)
  \le\frac{R_G}{\omega_G}\,q_\omega^t ,
\end{equation}
and
\begin{equation}\label{eq:gd-Lip-y}
  \|y_t(x_1)-y_t(x_2)\|\le\frac{R_G}{\omega_G}\,q_\omega^t\|x_1-x_2\|,
  \qquad\text{i.e.}\qquad
  \operatorname{Lip}(y_M)\le\frac{R_G}{\omega_G}\,q_\omega^M .
\end{equation}
\end{lemma}

To obtain the smoothness of $H_M$, we need to control the Lipschitz continuity of
$J_M$. Since $J_M$ is built from the blocks
$\nabla^2_{yy}G$ and $\nabla^2_{yx}G$ evaluated along $(x,y_t(x))$, these two parameters move with $x$, so we need the third-order constant $\bar L^G_2$ of
Assumption~\ref{ass:lower_smoothness}. The following lemma is proved in Appendix~\ref{app:proof_jacobian_lipschitz}.

\begin{lemma}[Lipschitz bound for the response Jacobian]\label{lem:gd-jac-lip}
Under the conditions of Lemma~\ref{lem:gd-jac-norm}, define the Jacobian
sensitivity constant
\begin{equation}\label{eq:AJ}
  A^G_J:=\frac{\bar L^G_2}{L^G_{yy}}\max\{1,R_G^2\}
  =\frac{\bar L^G_2}{L^G_{yy}}
   \max\Bigl\{1,\Bigl(\frac{L^G_{yx}}{L^G_{yy}}\Bigr)^2\Bigr\}.
\end{equation}
Then for all $x_1,x_2\in\mathcal X$,
\begin{equation}\label{eq:gd-Lip-J}
  \|J_M(x_1)-J_M(x_2)\|\le\frac{A^G_J}{\omega_G^3}\,q_\omega^{2M-1}\|x_1-x_2\|,
  \qquad\text{i.e.}\qquad
  \operatorname{Lip}(J_M)\le\frac{A^G_J}{\omega_G^3}\,q_\omega^{2M-1}.
\end{equation}
\end{lemma}

The exponent doubles the one in Lemma~\ref{lem:gd-jac-norm} because the
forcing term in the Jacobian-difference recursion at inner time $t$ is the
product of the response and Jacobian sensitivities, each of order
$q_\omega^t/\omega_G$, so it is bounded by a multiple of
$q_\omega^{2t}/\omega_G^2$. 

\subsection{Smoothness of the unrolled objective}\label{sec:gd-smooth}

We now calculate the smoothness. Inserting Lemmas~\ref{lem:gd-jac-norm} and \ref{lem:gd-jac-lip} into
Lemma~\ref{lem:smoothness_transfer}, we can get the smoothness envelope. With $R_G$ and
$A^G_J$ from \eqref{eq:RG} and \eqref{eq:AJ}, we can define
\begin{equation}\label{eq:BBLO}
B_{\mathrm{BLO}}:=\bigl(L^F_{xy}+L^F_{yx}\bigr)R_G ,
\end{equation}
\begin{equation}\label{eq:ABLO}
A_{\mathrm{BLO}}:=L^{0,F}_yA^G_J+2L^F_{yy}R_G^2 ,
\end{equation}
and the effective coefficients
\begin{equation}\label{eq:BA-omega}
  B^\omega_{\mathrm{BLO}}:=\frac{B_{\mathrm{BLO}}}{\omega_G}
  =\bigl(L^F_{xy}+L^F_{yx}\bigr)\frac{L^G_{yx}}{m_G},
  \qquad
  A^\omega_{\mathrm{BLO}}:=\frac{A_{\mathrm{BLO}}}{\omega_G^3}.
\end{equation}
The following theorem is proved in Appendix~\ref{app:proof_HM_smoothness}.

\begin{theorem}[Smoothness of the unrolled objective]\label{thm:gd-smooth}
Suppose Assumptions~\ref{ass:set conditions}, \ref{ass:upper_smoothness},
\ref{ass:lower_smoothness}, and \ref{ass:wc} hold. Let $M\ge1$ be an integer, let
$0<\beta\le1/L^G_{yy}$, and set $b=\beta L^G_{yy}$. Then
$H_M(x)=F(x,y_M(x))$ has a Lipschitz continuous gradient on $\mathcal X$,
whose Lipschitz constant satisfies
\begin{equation}\label{eq:gd-envelope}
  L_{H_M}\le L^F_{xx}+B^\omega_{\mathrm{BLO}}\,q_\omega^{M}
  +A^\omega_{\mathrm{BLO}}\,q_\omega^{2M-1}
  =L^F_{xx}+\bigl(L^F_{xy}+L^F_{yx}\bigr)\frac{L^G_{yx}}{m_G}\,q_\omega^{M}
  +\frac{L^{0,F}_yA^G_J+2L^F_{yy}R_G^2}{\omega_G^3}\,q_\omega^{2M-1}.
\end{equation}
\end{theorem}

The constant $L^F_{xx}$ describes the curvature of $F$ in $x$, and the
coefficient $B^\omega_{\mathrm{BLO}}$ collects the first-order coupling: the
cross-derivative blocks $L^F_{xy}$ and $L^F_{yx}$ of the upper objective, each
transported through the response sensitivity of
Lemma~\ref{lem:gd-jac-norm}. It is a product of constants of the two
functions: the $F$-factor describes how strongly the outer objective couples
$x$ and $y$, and the $G$-factor $L^G_{yx}/m_G$ measures how strongly the
lower-level dynamics transmit $x$-perturbations into $y$. Compared with the
worst case, the response ratio $R_G=L^G_{yx}/L^G_{yy}$ becomes
$L^G_{yx}/m_G$, so smaller negative curvature slows the amplification per step,
but the response accumulates over more steps before the exponential growth
takes over. The coefficient $A^\omega_{\mathrm{BLO}}$ describes the
second-order sensitivity through two terms while the term $2L^F_{yy}R_G^2$ is a
quadratic response contribution coming from $L^F_{yy}\|J_M\|^2$, where
$L^F_{yy}R_G^2\omega_G^{-2}q_\omega^{2M}
\le 2L^F_{yy}R_G^2\omega_G^{-3}q_\omega^{2M-1}$ uses $q_\omega\le2$ and
$\omega_G\le1$. The term $L^{0,F}_yA^G_J$ comes from the Jacobian-difference
term $\bigl(J_M(x_1)-J_M(x_2)\bigr)^\top\nabla_yF(x_1,y_M(x_1))$, combined
with $\|\nabla_yF\|\le L^{0,F}_y$ and Lemma~\ref{lem:gd-jac-lip}. The uniform
bound $L^{0,F}_y$ is necessary because approximate lower-level stationarity
controls $\|\nabla_yG\|$ but does not generally control $\|\nabla_yF\|$.

\subsection{Total budget}\label{sec:gd-budget}
From the Theorem~\ref{thm:gd-smooth} in the previous subsection, we can see the tradeoff between stepsize and the number of steps: larger inner steps and longer horizons improve the lower-level response but inflate the smoothness of $H_M$ through the growth of the response Jacobian. Since we want to determine the parameters for unrolling algorithm, which are the inner stepsize schedule $\{\beta_i\}_{i=0}^{M-1}$, the inner horizon $M$, and the outer
stepsize $1/\ell$, we want to consider the change of stepsize over each $t$. We will thus show that for a fixed horizon, a constant inner schedule is
optimal for this tradeoff in this section. We will also give the total budget in terms of stepsize $b$ as the minimized objective in the end of the section.

We first allow various stepsizes for the unrolling algorithm and normalize the inner schedule by
\begin{equation}\label{eq:schedule}
  b_i:=\beta_iL^G_{yy}\in(0,1],\quad i=0,\dots,M-1,
  \qquad \phi(b):=b-\frac{b^2}{2}.
\end{equation}
The argument of Lemma~\ref{lem:gd-horizon} shows that $M$ lower-level
gradient steps with schedule $\{b_i\}$ reach the inner target
$\min_t\|\nabla_yG(x,y_t(x))\|\le\epsilon_y$ when the aggregate progress
satisfies
\begin{equation}\label{eq:progress}
  \sum_{i=0}^{M-1}\phi(b_i)\ge c_G .
\end{equation}
On the other side of the tradeoff, by \eqref{eq:gd-prop} the sensitivity of
the inner response to $x$ accumulates through the growth factor
\begin{equation}\label{eq:growth}
  \Gamma(\{b_i\}):=\prod_{i=0}^{M-1}(1+\omega_Gb_i).
\end{equation}
For a general schedule, the argument of Theorem~\ref{thm:gd-smooth} gives
\begin{equation}\label{eq:sched-envelope}
  L_{H_M}\le L^F_{xx}+B^\omega_{\mathrm{BLO}}\,\Gamma(\{b_i\})
  +A^\omega_{\mathrm{BLO}}\,\Gamma(\{b_i\})^2
\end{equation}
(the corresponding variable-stepsize derivation is given in the appendix),
so the moderate
factor in the smoothness envelope is $\Gamma$ and the dominant factor is at
most $\Gamma^2$. For a constant schedule, \eqref{eq:gd-envelope} gives the
dominant factor $\Gamma^2/q_\omega\in[\Gamma^2/2,\Gamma^2]$. By
Corollary~\ref{cor:budget_identity}, the outer loop needs
$K\gtrsim 2\Delta_xL_{H_M}/\epsilon_x^2$ iterations, each of which
differentiates through $M$ lower-level steps, so we minimize the total budget
$N=K\cdot M$ over $(\{b_i\}_{i=0}^{M-1},M,\ell)$ subject to \eqref{eq:progress}.

\paragraph{Reduction to constant inner stepsizes}
For fixed $M$, the budget is minimized by minimizing the growth factor
\eqref{eq:growth} subject to the progress constraint \eqref{eq:progress},
which is equivalent to solving
\begin{equation}\label{eq:schedule-problem}
  \min_{\{b_i\}\subset(0,1]}\ \sum_{i=0}^{M-1}\log(1+\omega_Gb_i)
  \quad\text{s.t.}\quad \sum_{i=0}^{M-1}\phi(b_i)=c_G .
\end{equation}
The following lemma is proved in Appendix~\ref{app:proof_constant_optimal}.

\begin{lemma}[Optimal inner schedule for a fixed horizon]\label{lem:const-sched}
Let $\omega_G\in(0,1]$ and fix $M\ge 2c_G$, so that
\eqref{eq:schedule-problem} is feasible. Then the constant schedule
$b^\star_0=\dots=b^\star_{M-1}=:b^\star(M)$ is the unique global minimizer of
\eqref{eq:schedule-problem} over the entire feasible set
$\{b_i\}\subset(0,1]$, boundary points included, and the constraint gives
its common value:
\begin{equation}\label{eq:bstarM}
  b^\star(M)=1-\sqrt{1-\frac{2c_G}{M}},
  \qquad
  \beta^\star(M)=\frac{1}{L^G_{yy}}\Bigl(1-\sqrt{1-\frac{2c_G}{M}}\Bigr).
\end{equation}
If $M<2c_G$, problem \eqref{eq:schedule-problem} is infeasible since
$\phi\le1/2$ on $(0,1]$, so the smallest feasible integer horizon is
$M_{\min}=\lceil 2c_G\rceil$, and $M=2c_G$ (attained by $b_i\equiv1$) is the
minimal feasible horizon.
\end{lemma}

The proof works on the entire feasible
set, including the boundary points. At the minimal feasible horizon $M=2c_G$, the
minimizer $b_i\equiv1$ lies on the boundary of $(0,1]^M$ and cannot be
verified by a first-order interior analysis. The common value
\eqref{eq:bstarM} does not depend on $\omega_G$, because it is fixed by the
progress constraint, which involves only $L^G_{yy}$. Lemma~\ref{lem:const-sched} minimizes the moderate factor $\Gamma(\{b_i\})$ in
\eqref{eq:sched-envelope} exactly, and the constant schedule minimizes the dominant
factor within an absolute factor of $2$
(Appendix~\ref{app:proof_constant_optimal}), which is the
resolution of the regime-wise $\Theta(\cdot)$ analysis in
Section~\ref{sec:gd-bounds}. No $F$-constant appears in
\eqref{eq:schedule-problem} or \eqref{eq:bstarM} so it is clear that the growth--progress tradeoff is caused solely by the lower-level Jacobian recursion.

\paragraph{Reduced total cost}
With a constant normalized stepsize $b$, we can rewrite the smoothness envelope of
Theorem~\ref{thm:gd-smooth} as
\begin{equation}\label{eq:ell}
  \ell(m,b):=L^F_{xx}+B^\omega_{\mathrm{BLO}}\,q_\omega^{m}
  +A^\omega_{\mathrm{BLO}}\,q_\omega^{2m-1},
  \qquad m>0,\ b\in(0,1].
\end{equation}
For an integer horizon $M$, $H_M$ is $\ell(M,b)$-smooth, and we take
$\ell=\ell(M,b)$ in Theorem~\ref{thm:total_budget} and
Corollary~\ref{cor:budget_identity}.
When comparing different choices of $b$ and $M$, we use a common positive
upper bound $\Delta_x$ on the outer initialization gaps of the corresponding
unrolled objectives. Substituting the continuous horizon $M(b)$ of
\eqref{eq:Mb} (we use $\lceil M(b)\rceil$ when implementing the algorithm) and
omitting integer rounding, we define the reduced total cost
\begin{equation}\label{eq:NBLO}
  N_{\mathrm{BLO}}(b):=\frac{2\Delta_x}{\epsilon_x^2}\,M(b)\,
  \ell\bigl(M(b),b\bigr).
\end{equation}
It accounts both for the inner work per outer iteration and for the number of
outer iterations required by \eqref{eq:outer_K_bound}. To minimize the total cost, we thus focus on the optimization problem
\begin{equation}\label{eq:design}
  \min_{b\in(0,1]}N_{\mathrm{BLO}}(b).
\end{equation}

\subsection{Three candidate stepsizes}\label{sec:gd-candidates}

Since the stepsize affects both the horizon and the exponential factors in the
smoothness envelope, we define the growth exponent as
\begin{equation}\label{eq:Somega}
  S_\omega(b):=M(b)\log q_\omega=c_G\,\frac{\log(1+\omega_Gb)}{b(1-b/2)} .
\end{equation}
Substituting $M(b)$ into \eqref{eq:ell} and using
$q_\omega^{M(b)}=e^{S_\omega(b)}$, we have
\begin{equation}\label{eq:ell-S}
  \ell\bigl(M(b),b\bigr)=L^F_{xx}+B^\omega_{\mathrm{BLO}}e^{S_\omega(b)}
  +A^\omega_{\mathrm{BLO}}\frac{e^{2S_\omega(b)}}{q_\omega}.
\end{equation}
Thus, the reduced cost contains three contributions associated with the direct
upper-level curvature, the first-order response sensitivity, and the
second-order response sensitivity. These contributions suggest three candidate
stepsizes so we will choose the optimal stepsize which minimizes the combined reduced cost across these three candidates

Now we compute each candidate. The endpoint $b^\star_P=1$ minimizes the horizon $M(b)$ and the
polynomial contribution $L^F_{xx}M(b)$. For the exponential contributions,
an interior stationary point of $M(b)e^{qS_\omega(b)}$, $q\in\{1,2\}$,
satisfies
\begin{equation}\label{eq:stationarity}
  \frac{s_G}{1+\omega_Gb}=(1-b)\Bigl[\frac1q+S_\omega(b)\Bigr].
\end{equation}
Replacing $S_\omega(b)$ and $(1+\omega_Gb)^{-1}$ by their second-order
expansions in $b$ (the expansion of $S_\omega$ is \eqref{eq:S-expansion} in
Lemma~\ref{lem:exponent}) turns \eqref{eq:stationarity} into the quadratic
equation
\begin{equation}\label{eq:cand-quadratic}
  \Bigl(1+qs_G\frac{1-\omega_G}{2}\Bigr)b
  +qs_G\Bigl(\frac{1-\omega_G}{4}+\frac{2\omega_G^2}{3}\Bigr)b^2=1 ,
\end{equation}
whose unique positive root is
\begin{equation}\label{eq:bomega-q}
  b^\omega_q:=\frac{2}{1+qs_G\frac{1-\omega_G}{2}
  +\sqrt{\bigl(1+qs_G\frac{1-\omega_G}{2}\bigr)^2
  +4qs_G\bigl(\frac{1-\omega_G}{4}+\frac{2\omega_G^2}{3}\bigr)}},
  \qquad q\in\{1,2\}.
\end{equation}
The following theorem is proved in Appendix~\ref{app:proof_candidate_selection}, which also derives
\eqref{eq:stationarity} and \eqref{eq:cand-quadratic}.

\begin{theorem}[The chosen stepsize among three candidates]\label{thm:cand}
Suppose $c_G,\Delta_x,\epsilon_x>0$ and the coefficients $L^F_{xx}$,
$B^\omega_{\mathrm{BLO}}$, $A^\omega_{\mathrm{BLO}}$ are nonnegative and not
all zero. Define
\begin{equation}\label{eq:three-cand}
  b^\star_P=1,\qquad b^\omega_M:=b^\omega_1,\qquad b^\omega_D:=b^\omega_2,
\end{equation}
with $b^\omega_q$ given by \eqref{eq:bomega-q}. Then all three candidates lie
in $(0,1]$, and the minimum reduced cost over these candidates is attained by
\begin{equation}\label{eq:cand-select}
  b^\star_{\mathrm{cand}}\in\operatorname*{arg\,min}_{b\in\{b^\star_P,\,
  b^\omega_M,\,b^\omega_D\}}N_{\mathrm{BLO}}(b).
\end{equation}
\end{theorem}

The rule \eqref{eq:cand-select} minimizes the full continuous cost over the three
candidates even though it does not assert exact minimization over all $b\in(0,1]$. The next
lemma bounds the growth exponent uniformly and at the candidates. For the horizon at the candidates, we recall
\[
  \nu_\omega:=\max\bigl\{1,\ (1-\omega_G)s_G,\ \omega_G\sqrt{s_G}\bigr\}.
\]
Its proof is given in Appendix~\ref{app:proof_exponent_bounds}.

\begin{lemma}[Global and candidate bounds on the exponent]\label{lem:exponent}
Let $c_G>0$ and $\omega_G\in(0,1]$, and let $S_\omega$ be defined by
\eqref{eq:Somega}.
\begin{enumerate}
\item[(i)] For every $b\in(0,1]$,
\begin{equation}\label{eq:S-global}
  s_G\Bigl[1+\frac{1-\omega_G}{2}b-\frac{\omega_G}{4}b^2\Bigr]
  \le S_\omega(b)\le
  s_G\Bigl[1+\frac{\frac{1-\omega_G}{2}b+\frac{\omega_G^2}{3}b^2}{1-b/2}\Bigr],
  \qquad S_\omega(b)>s_G ,
\end{equation}
at the endpoint $S_\omega(1)=2c_G\log(1+\omega_G)\ge(2\log2)\,s_G$, and,
as $b\downarrow0$, $S_\omega(b)\to s_G$ with
\begin{equation}\label{eq:S-expansion}
  S_\omega(b)=s_G\Bigl[1+\frac{1-\omega_G}{2}\,b
  +\Bigl(\frac{1-\omega_G}{4}+\frac{\omega_G^2}{3}\Bigr)b^2+O(b^3)\Bigr].
\end{equation}
\item[(ii)] For $q\in\{1,2\}$, the candidates satisfy $b^\omega_q\in(0,1]$,
\begin{equation}\label{eq:S-cand}
  0\le S_\omega(b^\omega_M)-s_G\le1,\qquad
  0\le S_\omega(b^\omega_D)-s_G\le\frac12 ,
\end{equation}
the horizon satisfies
\begin{equation}\label{eq:M-cand}
  \tfrac12\,c_G\nu_\omega\le M(b^\omega_q)\le 10\,c_G\nu_\omega ,
\end{equation}
and, for $b_\bullet\in\{b^\omega_M,b^\omega_D\}$,
\begin{equation}\label{eq:Theta-growth}
  e^{s_G}\le q_\omega^{M(b_\bullet)}\le e^{s_G+1},\qquad
  \tfrac12e^{2s_G}\le q_\omega^{2M(b_\bullet)-1}\le e^{2s_G+2}.
\end{equation}
\end{enumerate}
\end{lemma}

The estimates \eqref{eq:M-cand} and \eqref{eq:Theta-growth} hold for every
$s_G>0$ and supply the polynomial and exponential factors of the regime-wise
analysis.

By Lemma~\ref{lem:exponent}(i), the exponent exceeds
$s_G=m_GD^G_w/\epsilon_y^2$ for every stepsize and approaches this value only
as $b\to0$. The irreducible
exponent is obtained from $c_G$ by replacing $L^G_{yy}$ with $m_G$ since
only the negative curvature drives the exponential growth. The normalized
excess $S_\omega(b)/s_G-1$ measures the additional growth caused by a positive
stepsize. For
$\omega_G<1$, the linear decrease of $\log(1+\omega_Gb)/(\omega_Gb)$ does not
cancel the linear increase of $(1-b/2)^{-1}$ because the horizon involves
$L^G_{yy}$ (through $1-b/2$) while the growth involves $m_G$. This linear
excess is the term $(1-\omega_G)s_G$ in $\nu_\omega$, and the quadratic term
gives $\omega_G\sqrt{s_G}$. At $\omega_G=1$ the linear term vanishes
(Section~\ref{sec:gd-nonconvex}). The following lemma is proved in the
appendix.

\begin{lemma}[Reference-envelope comparison]\label{lem:envelope}
Define
\begin{equation}\label{eq:Gomega}
  G^\omega_{\mathrm{BLO}}(s_G):=\max\bigl\{L^F_{xx},\
  B^\omega_{\mathrm{BLO}}e^{s_G},\ A^\omega_{\mathrm{BLO}}e^{2s_G}\bigr\}.
\end{equation}
Then, for every $b\in(0,1]$,
\begin{equation}\label{eq:env-lower}
  \ell\bigl(M(b),b\bigr)\ge\tfrac12G^\omega_{\mathrm{BLO}}(s_G).
\end{equation}
Moreover,
\begin{equation}\label{eq:env-upper}
  \ell\bigl(M(b^\omega_M),b^\omega_M\bigr)\le(1+e+e^2)\,
  G^\omega_{\mathrm{BLO}}(s_G),
  \qquad
  \ell\bigl(M(b^\omega_D),b^\omega_D\bigr)\le(1+\sqrt e+e)\,
  G^\omega_{\mathrm{BLO}}(s_G).
\end{equation}
\end{lemma}

Thus, $G^\omega_{\mathrm{BLO}}(s_G)$ is the reference scale for the smoothness component of the reduced cost. The lower
bound holds for every admissible $b$, and the candidates attain the same scale
up to absolute constants. Since
$N_{\mathrm{BLO}}(b)=\frac{2\Delta_x}{\epsilon_x^2}M(b)\ell(M(b),b)$, the
remaining difference in the total cost comes from the polynomial horizon
factor $M(b)$, and we can classify a problem by which term attains the maximum
in $G^\omega_{\mathrm{BLO}}(s_G)$.

\paragraph{Algorithm parameters}
For the selected stepsize, set $b^\star:=b^\star_{\mathrm{cand}}$ and
$\ell^\star:=\ell\bigl(\lceil M(b^\star)\rceil,b^\star\bigr)$. The algorithm is
run with
\begin{align}
  \beta^\star&=\frac{b^\star}{L^G_{yy}}, \label{eq:par-beta}\\
  M^\star&=\bigl\lceil M(b^\star)\bigr\rceil, \label{eq:par-M}\\
  \eta^\star&=\frac1{\ell^\star}, \label{eq:par-eta}\\
  K^\star&=\Bigl\lceil\frac{2\Delta_x\ell^\star}{\epsilon_x^2}\Bigr\rceil.
  \label{eq:par-K}
\end{align}
All quantities are explicit in the problem constants: $c_G$, $\omega_G$,
$s_G$, $R_G$, $A^G_J$, $B^\omega_{\mathrm{BLO}}$, and
$A^\omega_{\mathrm{BLO}}$ determine the three candidates, the reduced costs
\eqref{eq:NBLO}, and hence the optimal $b^\star$. With these parameters, the output
$x_{\mathrm{out}}$ of Corollary~\ref{cor:budget_identity} satisfies
$D_{\ell^\star}H_{M^\star}(x_{\mathrm{out}})\le\epsilon_x^2$ and
$r_{M^\star}(x_{\mathrm{out}})\le\epsilon_y$. The implemented inner-step cost
is $N^\star_{\mathrm{impl}}:=M^\star K^\star$. When both unrounded iteration
counts are at least one, i.e., $M(b^\star)\ge1$ and
$2\Delta_x\ell(M(b^\star),b^\star)/\epsilon_x^2\ge1$,
\begin{equation}\label{eq:rounding}
  N_{\mathrm{BLO}}(b^\star)\le N^\star_{\mathrm{impl}}
  \le 16\,N_{\mathrm{BLO}}(b^\star).
\end{equation}
Both claims are proved in the appendix.

\subsection{Upper and lower bounds on the budget}\label{sec:gd-bounds}

We now determine the cost in each regime by the selection rule. Let
\[
  N^\star_{\mathrm{BLO}}:=N_{\mathrm{BLO}}(b^\star_{\mathrm{cand}})
  =\min_{b\in\{b^\star_P,\,b^\omega_M,\,b^\omega_D\}}N_{\mathrm{BLO}}(b).
\]
The following theorem bounds this selected reduced cost depending on which
coefficient scale attains the maximum in \eqref{eq:Gomega}; it is proved in
Appendix~\ref{app:proof_regime_complexity}.

\begin{theorem}[Regime-wise complexity]\label{thm:gd-regimes}
In the setting of Theorem~\ref{thm:cand}, suppose $s_G=\omega_Gc_G\ge1$.
Then the selected reduced cost $N^\star_{\mathrm{BLO}}$ satisfies the
following bounds, with absolute comparison constants.
\begin{enumerate}
\item[(P)] \emph{Polynomial-dominated regime.} If
$L^F_{xx}\ge\max\{B^\omega_{\mathrm{BLO}}e^{s_G},
A^\omega_{\mathrm{BLO}}e^{2s_G}\}$, then
\begin{equation}\label{eq:rate-P}
  \frac{\Delta_x}{\epsilon_x^2}L^F_{xx}c_G\lesssim N^\star_{\mathrm{BLO}}
  \lesssim\frac{\Delta_x}{\epsilon_x^2}L^F_{xx}c_G\nu_\omega .
\end{equation}
The upper bound is attained by evaluating the cost at $b^\omega_M$. If,
\begin{equation}\label{eq:endpoint-cond}
  B^\omega_{\mathrm{BLO}}(1+\omega_G)^{2c_G}\le L^F_{xx},
  \qquad
  A^\omega_{\mathrm{BLO}}(1+\omega_G)^{4c_G-1}\le L^F_{xx},
\end{equation}
then the endpoint candidate $b^\star_P=1$ attains the sharper rate
\begin{equation}\label{eq:rate-P-sharp}
  N^\star_{\mathrm{BLO}}\asymp N_{\mathrm{BLO}}(b^\star_P)\asymp
  \frac{\Delta_x}{\epsilon_x^2}L^F_{xx}c_G .
\end{equation}
\item[(M)] \emph{Moderate-exponential regime.} If
$B^\omega_{\mathrm{BLO}}e^{s_G}\ge\max\{L^F_{xx},
A^\omega_{\mathrm{BLO}}e^{2s_G}\}$, then the candidate $b^\omega_M$ attains
the selected cost up to an absolute factor, and
\begin{equation}\label{eq:rate-M}
  N^\star_{\mathrm{BLO}}\asymp\frac{\Delta_x}{\epsilon_x^2}
  B^\omega_{\mathrm{BLO}}c_G\nu_\omega e^{s_G}
  =\frac{\Delta_x}{\epsilon_x^2}\bigl(L^F_{xy}+L^F_{yx}\bigr)
  \frac{L^G_{yx}}{m_G}\,c_G\nu_\omega e^{\omega_Gc_G}.
\end{equation}
\item[(D)] \emph{Dominant-exponential regime.} If
$A^\omega_{\mathrm{BLO}}e^{2s_G}\ge\max\{L^F_{xx},
B^\omega_{\mathrm{BLO}}e^{s_G}\}$, then the candidate $b^\omega_D$ attains the
selected cost up to an absolute factor, and
\begin{equation}\label{eq:rate-D}
  N^\star_{\mathrm{BLO}}\asymp\frac{\Delta_x}{\epsilon_x^2}
  A^\omega_{\mathrm{BLO}}c_G\nu_\omega e^{2s_G}
  =\frac{\Delta_x}{\epsilon_x^2}\Bigl[L^{0,F}_y\frac{\bar L^G_2}{L^G_{yy}}
  \max\{1,R_G^2\}+2L^F_{yy}R_G^2\Bigr]
  \Bigl(\frac{L^G_{yy}}{m_G}\Bigr)^3c_G\nu_\omega e^{2\omega_Gc_G}.
\end{equation}
\end{enumerate}
Moreover, the endpoint conditions \eqref{eq:endpoint-cond} imply the
condition of regime (P).
\end{theorem}

In regimes (M) and (D), the two-sided bound holds for the minimum over all
three candidates, including the endpoint $b^\star_P=1$. The endpoint
conditions \eqref{eq:endpoint-cond} distinguish the sharper endpoint rate
from the general P-regime bound. To assess this
selection, we now establish a lower bound on the reduced cost that holds for
every admissible stepsize. It follows from the uniform lower bound
$S_\omega(b)\ge s_G$ in Lemma~\ref{lem:exponent} with the proof in
Appendix~\ref{app:proof_proxy_lower_bound}.

\begin{proposition}[Uniform lower bound on the reduced budget]
\label{prop:gd-lower}
Suppose $c_G,\Delta_x,\epsilon_x>0$ and $L^F_{xx},B^\omega_{\mathrm{BLO}},
A^\omega_{\mathrm{BLO}}\ge0$. Then the reduced cost in \eqref{eq:NBLO}
satisfies
\begin{equation}\label{eq:gd-lower}
  N_{\mathrm{BLO}}(b)\ge\frac{2\Delta_x}{\epsilon_x^2}\,c_G\,
  G^\omega_{\mathrm{BLO}}(s_G)\qquad\text{for every }b\in(0,1].
\end{equation}
\end{proposition}

Combined with Theorem~\ref{thm:gd-regimes}, the three-candidate rule
approximates the minimum continuous reduced cost within a factor
$O(\nu_\omega)$, and under the endpoint conditions \eqref{eq:endpoint-cond}
within an absolute factor (Appendix~\ref{app:proof_proxy_lower_bound}).
These statements compare values of the reduced cost bound, rather than
establishing a lower bound for arbitrary optimization algorithms. The
remaining classification task is to determine which term attains the maximum
in $G^\omega_{\mathrm{BLO}}(s_G)$.

\subsection{Regime partition and the two coefficient scenarios}
\label{sec:gd-partition}

Theorem~\ref{thm:gd-regimes} assumes that we already know which term
dominates. We now turn this into explicit, input-only conditions. By
Proposition~\ref{prop:gd-lower} and Theorem~\ref{thm:gd-regimes}, the optimal
budget follows the envelope $G^\omega_{\mathrm{BLO}}(s_G)$ up to polynomial factors. So we classify the regime amounts to identify which of the three terms attains the maximum in \eqref{eq:Gomega} by comparing the single
parameter $s_G$ with the thresholds computed from $L^F_{xx}$,
$B^\omega_{\mathrm{BLO}}$, and $A^\omega_{\mathrm{BLO}}$. Define the pairwise
crossing thresholds
\begin{equation}\label{eq:thresholds-omega}
  c^\omega_{12}:=\log\frac{L^F_{xx}}{B^\omega_{\mathrm{BLO}}}
  =\log\frac{\omega_GL^F_{xx}}{B_{\mathrm{BLO}}},\quad
  c^\omega_{23}:=\log\frac{B^\omega_{\mathrm{BLO}}}{A^\omega_{\mathrm{BLO}}}
  =\log\frac{\omega_G^2B_{\mathrm{BLO}}}{A_{\mathrm{BLO}}},\quad
  c^\omega_{13}:=\frac12\log\frac{L^F_{xx}}{A^\omega_{\mathrm{BLO}}}
  =\frac12\log\frac{\omega_G^3L^F_{xx}}{A_{\mathrm{BLO}}},
\end{equation}
which satisfy the identity
\begin{equation}\label{eq:threshold-identity}
  c^\omega_{13}=\frac{c^\omega_{12}+c^\omega_{23}}{2}.
\end{equation}
The proof of the following theorem is in Appendix~\ref{app:proof_exact_partition}.

\begin{theorem}[Exact surrogate-envelope partition]\label{thm:gd-partition}
Assume $L^F_{xx},B_{\mathrm{BLO}},A_{\mathrm{BLO}}>0$.

\noindent\emph{Scenario A}
($\omega_GB_{\mathrm{BLO}}^2>L^F_{xx}A_{\mathrm{BLO}}$): then
$c^\omega_{12}<c^\omega_{13}<c^\omega_{23}$, and
\begin{equation}\label{eq:partition-A}
  G^\omega_{\mathrm{BLO}}(s_G)=
  \begin{cases}
    L^F_{xx}, & s_G\le c^\omega_{12}\quad\text{(regime P)},\\
    B^\omega_{\mathrm{BLO}}e^{s_G}, & c^\omega_{12}<s_G\le c^\omega_{23}
      \quad\text{(regime M)},\\
    A^\omega_{\mathrm{BLO}}e^{2s_G}, & s_G>c^\omega_{23}
      \quad\text{(regime D)}.
  \end{cases}
\end{equation}
\emph{Scenario B}
($\omega_GB_{\mathrm{BLO}}^2\le L^F_{xx}A_{\mathrm{BLO}}$): then
$c^\omega_{23}\le c^\omega_{13}\le c^\omega_{12}$, and
\begin{equation}\label{eq:partition-B}
  G^\omega_{\mathrm{BLO}}(s_G)=
  \begin{cases}
    L^F_{xx}, & s_G\le c^\omega_{13}\quad\text{(regime P)},\\
    A^\omega_{\mathrm{BLO}}e^{2s_G}, & s_G>c^\omega_{13}
      \quad\text{(regime D)}.
  \end{cases}
\end{equation}
In Scenario B, the moderate scale $B^\omega_{\mathrm{BLO}}e^{s_G}$ never
attains the envelope.
\end{theorem}

\begin{figure}[htbp]
\centering
\begin{subfigure}[t]{0.48\textwidth}
    \centering
    \includegraphics[width=\linewidth]{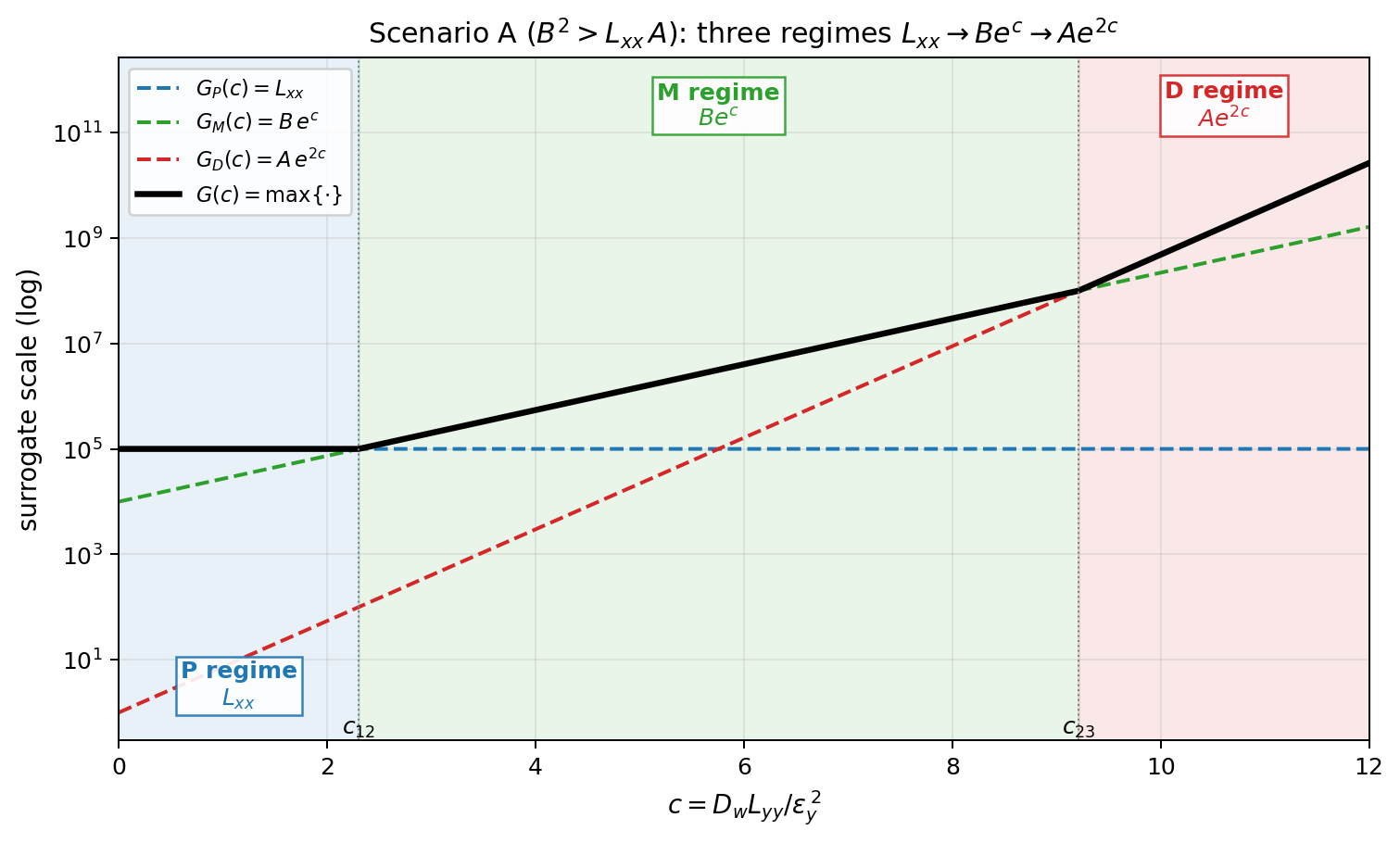}
    \caption{Scenario A}
    \label{fig:scenario-A}
\end{subfigure}
\hfill
\begin{subfigure}[t]{0.48\textwidth}
    \centering
    \includegraphics[width=\linewidth]{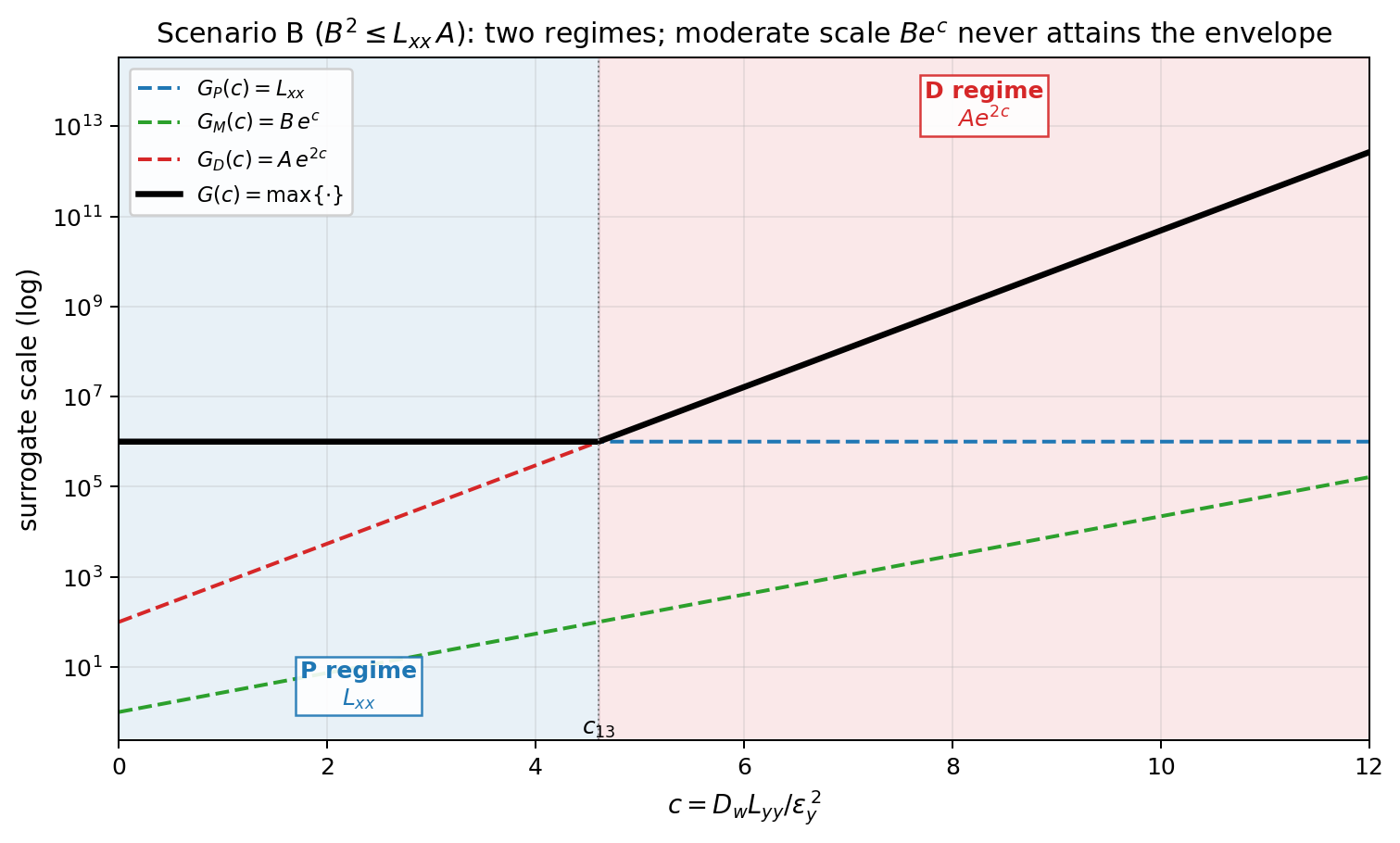}
    \caption{Scenario B}
    \label{fig:scenario-B}
\end{subfigure}
\caption{Regime partitions under Scenarios A and B.}
\label{fig:regime-partition-two-plots}
\end{figure}

The scenario condition is
$(B^\omega_{\mathrm{BLO}})^2\gtrless L^F_{xx}A^\omega_{\mathrm{BLO}}$, i.e.,
$\omega_GB_{\mathrm{BLO}}^2\gtrless L^F_{xx}A_{\mathrm{BLO}}$. It compares the
strength of the first-order coupling with the combined effect of outer-level
stiffness and higher-order lower-level sensitivity. When the coupling is
strong (Scenario A), the problem passes through an intermediate regime in
which the singly exponential coupling term dominates. When the coupling is
weak (Scenario B), the higher-order sensitivity term takes over directly.
Since $B^\omega_{\mathrm{BLO}}$ in \eqref{eq:BA-omega} is a product of
constants from both $F$ and $G$, a bilevel problem can be the Scenario B either
because the upper objective is weakly coupled, meaning $L^F_{xy}+L^F_{yx}$ is
small, or because the lower-level dynamics are weakly coupled, meaning
$L^G_{yx}/m_G$ is small. We can see these two scenarios in Figure~\ref{fig:scenario-A} and Figure~\ref{fig:scenario-B}.

The regime partition shows the polynomial dependence of the reduced cost on
the target accuracies. Combining the P-regime condition with
Theorem~\ref{thm:gd-regimes}, we have the following corollary, which is
proved in Appendix~\ref{app:proof_polynomial_tractability}.

\begin{corollary}[Polynomial tractability in regime P]\label{cor:gd-poly}
In the setting of Theorem~\ref{thm:gd-regimes}, suppose
$L^F_{xx},B_{\mathrm{BLO}},A_{\mathrm{BLO}}>0$ and
\begin{equation}\label{eq:poly-cond}
  1\le s_G=\frac{m_GD^G_w}{\epsilon_y^2}
  \le\min\{c^\omega_{12},c^\omega_{13}\}.
\end{equation}
Then the selected reduced cost satisfies
\begin{equation}\label{eq:poly-rate}
  \frac{\Delta_xL^F_{xx}D^G_wL^G_{yy}}{\epsilon_x^2\epsilon_y^2}
  \lesssim N^\star_{\mathrm{BLO}}\lesssim
  \frac{\Delta_xL^F_{xx}}{\epsilon_x^2}\max\Bigl\{
  \frac{D^G_wL^G_{yy}}{\epsilon_y^2},\
  \frac{(L^G_{yy}-m_G)\,m_G(D^G_w)^2}{\epsilon_y^4},\
  \frac{(m_GD^G_w)^{3/2}}{\epsilon_y^3}\Bigr\}.
\end{equation}
If the endpoint conditions \eqref{eq:endpoint-cond} also hold, the bound
sharpens to
\begin{equation}\label{eq:poly-rate-sharp}
  N^\star_{\mathrm{BLO}}\asymp
  \frac{\Delta_xL^F_{xx}D^G_wL^G_{yy}}{\epsilon_x^2\epsilon_y^2}.
\end{equation}
\end{corollary}

The three terms in \eqref{eq:poly-rate} are $c_G\cdot\nu_\omega$ written in
the problem data. Thus, under the threshold
$\min\{c^\omega_{12},c^\omega_{13}\}$, i.e., $s_G\le c^\omega_{12}$ in
Scenario A and $s_G\le c^\omega_{13}$ in Scenario B, the complexity is
polynomial, with all constants computable directly from the problem data.

\subsection{General nonconvex lower level}\label{sec:gd-nonconvex}

We now consider a general nonconvex lower level, for which no lower curvature bound is assumed beyond Assumption~\ref{ass:lower_smoothness}, which thus implies Assumption~\ref{ass:wc} with
\[
  m_G=L^G_{yy},\qquad \omega_G=1 ,
\]
uniformly in $x$, and $G(x,\cdot)$ is $L^G_{yy}$-weakly convex on
$\mathcal Y$ with a proof in the appendix. So we can generalize every result of
Sections~\ref{sec:gd-horizon}--\ref{sec:gd-partition} to an arbitrary
$L^G_{yy}$-smooth lower level. At $\omega_G=1$,
\[
  q_\omega=1+b,\quad s_G=c_G,\quad
  B^\omega_{\mathrm{BLO}}=B_{\mathrm{BLO}},\quad
  A^\omega_{\mathrm{BLO}}=A_{\mathrm{BLO}},\quad
  \nu_\omega=\max\{1,\sqrt{c_G}\},
\]
and $S_\omega(b)$ reduces to
\begin{equation}\label{eq:S-nc}
  S(b):=M(b)\log(1+b)=c_Gh(b),\qquad
  h(b):=\frac{\log(1+b)}{b(1-b/2)} .
\end{equation}
We record the resulting statements, to which Sections~\ref{sec:pp}
and~\ref{sec:minmax_reduction} refer. The following corollary is proved in
the appendix.

\begin{corollary}[General nonconvex lower level]\label{cor:gd-nonconvex}
Suppose Assumptions~\ref{ass:set conditions}--\ref{ass:lower_gap} hold, $0<\beta\le
1/L^G_{yy}$, and $y_0$ is independent of $x$. Then:
\begin{enumerate}
\item[(i)] \emph{Sensitivity and smoothness.} For all $x,x_1,x_2\in\mathcal X$
and $0\le t\le M$, $\|J_t(x)\|\le R_G((1+b)^t-1)$,
$\operatorname{Lip}(y_M)\le R_G(1+b)^M$,
$\operatorname{Lip}(J_M)\le A^G_J(1+b)^{2M-1}$, and
\begin{equation}\label{eq:smooth-nc}
  L_{H_M}\le L^F_{xx}+B_{\mathrm{BLO}}(1+b)^M+A_{\mathrm{BLO}}(1+b)^{2M-1}.
\end{equation}
\item[(ii)] \emph{Candidates.} The candidates \eqref{eq:bomega-q} reduce to
\begin{equation}\label{eq:cand-nc}
  b^\star_P=1,\qquad
  b^\star_M=\frac{2}{1+\sqrt{1+\frac{8c_G}{3}}},\qquad
  b^\star_D=\frac{2}{1+\sqrt{1+\frac{16c_G}{3}}},
\end{equation}
which satisfy $0\le S(b^\star_M)-c_G\le1$ and $0\le S(b^\star_D)-c_G\le\frac12$.
Moreover, $c_G\le S(b)\le(2\log2)\,c_G$ for every $b\in(0,1]$, and as
$c_G\to\infty$, $b^\star_M,b^\star_D=\Theta(c_G^{-1/2})$ and
$M(b^\star_M),M(b^\star_D)=\Theta(c_G^{3/2})$, while $M(b^\star_P)=2c_G$.
\item[(iii)] \emph{Regime-wise complexity.} With
\begin{equation}\label{eq:G-nc}
  G_{\mathrm{BLO}}(c_G):=\max\bigl\{L^F_{xx},\ B_{\mathrm{BLO}}e^{c_G},\
  A_{\mathrm{BLO}}e^{2c_G}\bigr\},
\end{equation}
we have $N_{\mathrm{BLO}}(b)\ge\frac{2\Delta_x}{\epsilon_x^2}c_G
G_{\mathrm{BLO}}(c_G)$ for every $b\in(0,1]$, and, if $c_G\ge1$,
\begin{equation}\label{eq:rates-nc}
  N^\star_{\mathrm{BLO}}\asymp\frac{\Delta_x}{\epsilon_x^2}c_G^{3/2}\times
  \begin{cases}
    B_{\mathrm{BLO}}e^{c_G} &\text{in regime (M)},\\
    A_{\mathrm{BLO}}e^{2c_G} &\text{in regime (D)},
  \end{cases}
  \qquad
  \frac{\Delta_x}{\epsilon_x^2}L^F_{xx}c_G\lesssim N^\star_{\mathrm{BLO}}
  \lesssim\frac{\Delta_x}{\epsilon_x^2}L^F_{xx}c_G^{3/2}
  \ \text{in regime (P)}.
\end{equation}
Under $B_{\mathrm{BLO}}2^{2c_G}\le L^F_{xx}$ and
$A_{\mathrm{BLO}}2^{4c_G-1}\le L^F_{xx}$, the endpoint $b^\star_P=1$ gives
$N^\star_{\mathrm{BLO}}\asymp\frac{\Delta_x}{\epsilon_x^2}L^F_{xx}c_G$.
\item[(iv)] \emph{Partition.} Theorem~\ref{thm:gd-partition} holds with $s_G=c_G$,
the scenario condition $B_{\mathrm{BLO}}^2\gtrless L^F_{xx}A_{\mathrm{BLO}}$,
and the thresholds
\begin{equation}\label{eq:thresholds-nc}
  c_{12}:=\log\frac{L^F_{xx}}{B_{\mathrm{BLO}}},\qquad
  c_{23}:=\log\frac{B_{\mathrm{BLO}}}{A_{\mathrm{BLO}}},\qquad
  c_{13}:=\frac12\log\frac{L^F_{xx}}{A_{\mathrm{BLO}}}.
\end{equation}
\item[(v)] \emph{Polynomial tractability.} If
$1\le c_G\le\min\{c_{12},c_{13}\}$, then
\begin{equation}\label{eq:poly-nc}
  \frac{\Delta_xL^F_{xx}D^G_wL^G_{yy}}{\epsilon_x^2\epsilon_y^2}\lesssim
  N^\star_{\mathrm{BLO}}\lesssim
  \frac{\Delta_xL^F_{xx}(D^G_wL^G_{yy})^{3/2}}{\epsilon_x^2\epsilon_y^3},
\end{equation}
which sharpens to $N^\star_{\mathrm{BLO}}\asymp
\Delta_xL^F_{xx}D^G_wL^G_{yy}/(\epsilon_x^2\epsilon_y^2)$ under the endpoint
conditions of (iii).
\end{enumerate}
\end{corollary}

In the rate \eqref{eq:rates-nc}, the factor $c_G\nu_\omega$ of
Theorem~\ref{thm:gd-regimes} becomes $c_G^{3/2}$, and the three-candidate rule
is within a factor $O(c_G^{1/2})$ of the minimum continuous reduced cost.
The claims of the following remark are verified in the appendix.

\begin{remark}[The case $\omega_G=1$ and the choice of curvature certificate]
\label{rem:omega1}
At $\omega_G=1$, the linear term of the expansion~\eqref{eq:S-expansion}
vanishes and
\[
  S(b)=c_G\Bigl(1+\frac{b^2}{3}+O(b^3)\Bigr),
\]
so the excess exponent is only quadratic in $b$. Consequently, the candidates
\eqref{eq:cand-nc} are of order $b^\star_M,b^\star_D=\Theta(c_G^{-1/2})$, and
the horizon is of order $c_G^{3/2}$. This is not the limit of the case
$\omega_G<1$: for every fixed $\omega_G<1$ and $\epsilon_y\to0$, the linear
term dominates, $\nu_\omega=(1-\omega_G)s_G$, and the polynomial factor is
$c_G\nu_\omega=\Theta(c_G^2)$, compared with $c_G^{3/2}$ at $\omega_G=1$.
Hence the polynomial factor is not uniform in $\omega_G$.

Since every smooth lower level admits both certificates $m_G$ and
$L^G_{yy}$, one may also compare the two resulting bounds. If
$c_G\ge s_G\ge1$ and both certificates place the problem in regime~(M), the
ratio of the selected cost certified with $L^G_{yy}$ to the one certified
with $m_G$ is, up to absolute factors,
\[
  \frac{\omega_G\sqrt{c_G}}{\nu_\omega}\,e^{(1-\omega_G)c_G},
\]
and in regime~(D) it is
$\frac{\omega_G^3\sqrt{c_G}}{\nu_\omega}\,e^{2(1-\omega_G)c_G}$. The
exponential factor favors the sharper certificate $m_G$ whenever
$\omega_G<1$ and $c_G$ is large, even though $L^G_{yy}$ gives the smaller
polynomial factor.
\end{remark}
\section{Lower level with Hessian bounded below: proximal point}
\label{sec:pp}

We analyzed the gradient descent as the inner method in the previous Section~\ref{sec:gd}. A natural question is whether the regime structure extends
to other first-order inner methods, and how the complexity changes. In this
section, we repeat the template of Section~\ref{sec:gd} in the same order for the proximal point method~\eqref{eq:inner_pp}, and we replace the explicit gradient step by a regularized inner solver under the same
Assumption~\ref{ass:wc}. We will soon see that we can actually reach a similar intermediate conclusion: the envelope
$G^\omega_{\mathrm{BLO}}(s_G)$, the thresholds \eqref{eq:thresholds-omega},
and the exact partition of Theorem~\ref{thm:gd-partition} are unchanged, and
only the polynomial prefactor changes. Section~\ref{sec:pp-nonconvex} sets
$\omega_G=1$, and Section~\ref{sec:pp-compare} compares the two inner methods
across the curvature ratio $\omega_G$. All proofs are given in
Appendix~\ref{app:proofs_section5_reordered}.

\paragraph{The proximal inner solver}
Under Assumptions~\ref{ass:lower_smoothness} and \ref{ass:wc}, the subproblem
objective in \eqref{eq:inner_pp} is $(1/\beta-m_G)$-strongly convex whenever
$\beta m_G<1$ (Appendix~\ref{app:proof_pp_horizon}). In this section we therefore always
take
\begin{equation}\label{eq:pp-range}
  b=\beta L^G_{yy}\in(0,1/\omega_G),
\end{equation}
so the proximal step is well defined and single-valued for nonconvex
$G(x,\cdot)$, and $H_M(x)=F(x,y_M(x))$ of \eqref{eq:unrolled_objective} remains the
primary objective. Unlike the gradient step, the proximal step is a global minimization over $\mathcal Y$, so we apply the lower bound of Assumption~\ref{ass:wc} on all of $\mathcal Y$.
For \eqref{eq:inner_pp} is
\[
  0\in\nabla_yG\bigl(x,y_{t+1}(x)\bigr)
  +\frac1\beta\bigl(y_{t+1}(x)-y_t(x)\bigr)
  +N_{\mathcal Y}\bigl(y_{t+1}(x)\bigr).
\]
Since by
Assumption~\ref{ass:set conditions}, $y_{t+1}(x)\in\operatorname{int}\mathcal Y$, the normal cone
$N_{\mathcal Y}(y_{t+1}(x))=\{0\}$, and the condition can be reduced to
\begin{equation}\label{eq:pp-implicit}
  y_{t+1}(x)=y_t(x)-\beta\nabla_yG\bigl(x,y_{t+1}(x)\bigr).
\end{equation}
And the per-step growth is described by
\begin{equation}\label{eq:rho-omega}
  \rho_\omega:=\frac{1}{1-\omega_Gb},
\end{equation}
which replaces the role of $q_\omega=1+\omega_Gb$ in Section~\ref{sec:gd}.
Throughout the whole section, we still keep $y_0$ independent of $x$ and $J_0(x)=0$.

\subsection{Inner progress and horizon}\label{sec:pp-horizon}

For gradient descent, the lower curvature bound did not change the horizon
(Lemma~\ref{lem:gd-horizon}). For the proximal method it changes both the
admissible stepsizes \eqref{eq:pp-range} and the progress since we only subtract $m_G$ rather than $L^G_{yy}$. The following
lemma is proved in Appendix~\ref{app:proof_pp_horizon}.

\begin{lemma}[Proximal inner progress]\label{lem:pp-horizon}
Suppose Assumptions~\ref{ass:set conditions}, \ref{ass:lower_smoothness}, \ref{ass:lower_gap},
and \ref{ass:wc} hold, and let $y_t(x)$ be the iterates of \eqref{eq:inner_pp}
with $b=\beta L^G_{yy}\in(0,1/\omega_G)$. Then every step satisfies
\begin{equation}\label{eq:pp-descent}
  G\bigl(x,y_t(x)\bigr)-G\bigl(x,y_{t+1}(x)\bigr)
  \ge\beta\Bigl(1-\frac{\omega_Gb}{2}\Bigr)
  \bigl\|\nabla_yG\bigl(x,y_{t+1}(x)\bigr)\bigr\|^2 .
\end{equation}
Consequently, if $\epsilon_y>0$ and the integer horizon $M\ge1$ satisfies
\begin{equation}\label{eq:MPP}
  M\ge M_{\mathrm{PP}}(b):=\frac{c_G}{b(1-\omega_Gb/2)}
  =\frac{s_G}{(\omega_Gb)(1-\omega_Gb/2)},
\end{equation}
then $\min_{1\le t\le M}\|\nabla_yG(x,y_t(x))\|\le\epsilon_y$ for every
$x\in\mathcal X$. Moreover, $M_{\mathrm{PP}}(b)>2s_G$ for every admissible
$b$.
\end{lemma}

The best iterate is now taken over $1\le t\le M$ rather than $0\le t<M$,
since each proximal step provides the required gradient bound at the point it
produces. By the second form of \eqref{eq:MPP}, the horizon depends on
$(c_G,b)$ only through $s_G=\omega_Gc_G$ and the scaled stepsize
$\omega_Gb\in(0,1)$.

\subsection{Response and Jacobian sensitivity}\label{sec:pp-sens}

The main difference between the proximal point method and the gradient
descent method is in the smoothness analysis. Since the proximal update is
implicit, differentiating \eqref{eq:pp-implicit} with respect to $x$ gives the
Jacobian recursion \eqref{eq:pp_jacobian_recursion}, which contains the inverse matrix
$\bigl(I+\beta\nabla^2_{yy}G(x,y_{t+1}(x))\bigr)^{-1}$. Under
Assumption~\ref{ass:wc} its norm is at most $\rho_\omega$, and it takes the
place of the forward-propagation factor bounded in \eqref{eq:gd-prop}. As in
Section~\ref{sec:gd-sens}, the geometric sums now have ratio
$\rho_\omega-1=\omega_Gb\rho_\omega$, so each summation carries a factor
$1/\omega_G$. The following lemma is proved in Appendix~\ref{app:proof_pp_jacobian}.

\begin{lemma}[Proximal Jacobian Lipschitz bound]\label{lem:pp-jac}
Suppose Assumptions~\ref{ass:set conditions}, \ref{ass:lower_smoothness}, and \ref{ass:wc}
hold. Let $b=\beta L^G_{yy}\in(0,1/\omega_G)$, let $\rho_\omega$ be given by
\eqref{eq:rho-omega}, and let $M\ge1$ be an integer. Assume that $y_0$ is
independent of $x$. Then the response maps $y_t$ are continuously
differentiable, $J_t$ satisfies \eqref{eq:pp_jacobian_recursion} with
$\|(I+\beta\nabla^2_{yy}G)^{-1}\|\le\rho_\omega$, and for all
$x,x_1,x_2\in\mathcal X$ and $0\le t\le M$,
\begin{equation}\label{eq:pp-Jt}
  \|J_t(x)\|\le\frac{R_G}{\omega_G}\bigl(\rho_\omega^t-1\bigr)
  \le\frac{R_G}{\omega_G}\rho_\omega^t,
  \qquad
  \|y_t(x_1)-y_t(x_2)\|\le\frac{R_G}{\omega_G}\rho_\omega^t\|x_1-x_2\|.
\end{equation}
Moreover, the Jacobian satisfies
\begin{equation}\label{eq:pp-Lip-J}
  \|J_M(x_1)-J_M(x_2)\|\le\frac{A^G_J}{\omega_G^3}\,
  \rho_\omega^{2M+1}\|x_1-x_2\|\qquad\text{for all }x_1,x_2\in\mathcal X,
\end{equation}
where $R_G$ and $A^G_J$ are defined in \eqref{eq:RG} and \eqref{eq:AJ}.
\end{lemma}

The bounds \eqref{eq:pp-Jt}--\eqref{eq:pp-Lip-J} are the explicit-step bounds
of Lemmas~\ref{lem:gd-jac-norm}--\ref{lem:gd-jac-lip} with the base $q_\omega$
replaced by $\rho_\omega$ and the same constants $R_G$, $A^G_J$. The constant
in \eqref{eq:pp-Lip-J} is $1$, which is an improvement over the constant $C_J=6$ of the
previous version of this bound. Since $\rho_\omega>q_\omega$
(Appendix~\ref{app:proof_pp_jacobian}), at equal
normalized stepsizes, the implicit step propagates perturbations at least as
strongly as the explicit one. However, unless $\omega_G=1$, the two methods
do not have the same horizon at equal $b$ (compare \eqref{eq:Mb} with
\eqref{eq:MPP}).

\subsection{Smoothness of the proximally unrolled objective}
\label{sec:pp-smooth}

Substituting Lemma~\ref{lem:pp-jac} into the same decomposition that we used for
Theorem~\ref{thm:gd-smooth} (Lemma~\ref{lem:smoothness_transfer}), we obtain the
proximal smoothness envelope. The following theorem is proved in
Appendix~\ref{app:proof_pp_envelopen}.

\begin{theorem}[Smoothness of the proximally unrolled objective]
\label{thm:pp-smooth}
In the setting of Lemma~\ref{lem:pp-jac}, suppose that
Assumption~\ref{ass:upper_smoothness} holds. Then $\nabla H_M$ is Lipschitz with
\begin{equation}\label{eq:pp-envelope}
  L_{H_M}\le L^F_{xx}+B^\omega_{\mathrm{BLO}}\,\rho_\omega^{M}
  +A^\omega_{\mathrm{BLO}}\,\rho_\omega^{2M+1}
  =L^F_{xx}+\bigl(L^F_{xy}+L^F_{yx}\bigr)\frac{L^G_{yx}}{m_G}\,\rho_\omega^{M}
  +\frac{L^{0,F}_yA^G_J+2L^F_{yy}R_G^2}{\omega_G^3}\,\rho_\omega^{2M+1},
\end{equation}
with the same coefficients $B^\omega_{\mathrm{BLO}}$ and
$A^\omega_{\mathrm{BLO}}$ as in \eqref{eq:BA-omega}.
\end{theorem}

The three terms have the same interpretation as in
Theorem~\ref{thm:gd-smooth}. Only the growth base and the exponent of the
dominant term change. For a constant normalized stepsize $b$, we write the
right-hand side of \eqref{eq:pp-envelope} as
\begin{equation}\label{eq:ell-PP}
  \ell_{\mathrm{PP}}(m,b):=L^F_{xx}+B^\omega_{\mathrm{BLO}}\,\rho_\omega^{m}
  +A^\omega_{\mathrm{BLO}}\,\rho_\omega^{2m+1},
  \qquad m>0,\ b\in(0,1/\omega_G).
\end{equation}

\subsection{Total budget and two candidate stepsizes}
\label{sec:pp-budget}

We now give the proximal version of Sections~\ref{sec:gd-budget}
and~\ref{sec:gd-candidates}. By Lemma~\ref{lem:pp-horizon}, the horizon is
$M_{\mathrm{PP}}(b)$, and by Theorem~\ref{thm:pp-smooth}, $H_M$ is smooth
with the proximal envelope \eqref{eq:ell-PP}. As in \eqref{eq:NBLO},
Corollary~\ref{cor:budget_identity} leads to the reduced budget
\begin{equation}\label{eq:NPP}
  N^{\mathrm{PP}}_{\mathrm{BLO}}(b):=\frac{2\Delta_x}{\epsilon_x^2}\,
  M_{\mathrm{PP}}(b)\,\ell_{\mathrm{PP}}\bigl(M_{\mathrm{PP}}(b),b\bigr)
  =\frac{2\Delta_x}{\epsilon_x^2}M_{\mathrm{PP}}(b)\Bigl[L^F_{xx}
  +B^\omega_{\mathrm{BLO}}e^{S^{\mathrm{PP}}_\omega(b)}
  +A^\omega_{\mathrm{BLO}}\,\rho_\omega\,e^{2S^{\mathrm{PP}}_\omega(b)}\Bigr],
\end{equation}
for $b\in(0,1/\omega_G)$, where, in analogy with \eqref{eq:Somega}, the growth
exponent is
\begin{equation}\label{eq:SPP}
  S^{\mathrm{PP}}_\omega(b):=M_{\mathrm{PP}}(b)\log\rho_\omega
  =s_G\,h_{\mathrm{PP}}(\omega_Gb),
  \qquad
  h_{\mathrm{PP}}(u):=\frac{-\log(1-u)}{u(1-u/2)},\quad u\in(0,1).
\end{equation}

By \eqref{eq:MPP} and \eqref{eq:SPP}, the horizon and the growth exponent
depend on $(c_G,b)$ only through $(s_G,\omega_Gb)$, and
$\rho_\omega=(1-\omega_Gb)^{-1}$ depends only on $\omega_Gb$. So
\eqref{eq:NPP} is one fixed function of the scaled stepsize $\omega_Gb$, with
$s_G$ in place of $c_G$ and the coefficients $(L^F_{xx},
B^\omega_{\mathrm{BLO}},A^\omega_{\mathrm{BLO}})$ of the envelope
\eqref{eq:Gomega}. All proximal statements below are proved once in the variable $\omega_Gb$. 

Now we compute the candidates for each case. For $q\in\{1,2\}$, the moderate and dominant contributions in
\eqref{eq:NPP} are carried by the single-term proxies
$M_{\mathrm{PP}}(b)e^{qS^{\mathrm{PP}}_\omega(b)}$. Replacing
$S^{\mathrm{PP}}_\omega$ by its first-order approximation
$s_G(1+\omega_Gb)$ (Lemma~\ref{lem:pp-exponent}(i)), the stationarity
condition of the proxy in the scaled stepsize $u=\omega_Gb$ is
\begin{equation}\label{eq:pp-stationarity}
  qs_G\,u^2-2(1+qs_G)\,u+2=0 ,
\end{equation}
whose root in $(0,1)$ is $u=2/\bigl((1+qs_G)+\sqrt{1+q^2s_G^2}\bigr)$. We
use the rational value $u=2/(2qs_G+1)$, which agrees with this root to second
order in $1/s_G$ (Appendix~\ref{app:proof_pp_exponent}). In the original stepsize, the two
candidates are
\begin{equation}\label{eq:pp-cand}
  b^{\mathrm{PP}}_M:=\frac{2}{\omega_G(2s_G+1)},\qquad
  b^{\mathrm{PP}}_D:=\frac{2}{\omega_G(4s_G+1)} ,
\end{equation}
and the corresponding inner stepsizes are
$\beta=b^{\mathrm{PP}}_\bullet/L^G_{yy}=2/\bigl(m_G(2qs_G+1)\bigr)$, which
depend on the lower level only through $m_G$ and $s_G$. The following lemma,
the proximal counterpart of Lemmas~\ref{lem:exponent}
and~\ref{lem:envelope}, is proved in Appendix~\ref{app:proof_pp_exponent}.

\begin{lemma}[Proximal exponent bounds, candidate bounds, and envelope
comparison]\label{lem:pp-exponent}
\begin{enumerate}
\item[(i)] The function $h_{\mathrm{PP}}$ in \eqref{eq:SPP} is strictly
increasing on $(0,1)$, $\lim_{u\downarrow0}h_{\mathrm{PP}}(u)=1$,
$\lim_{u\uparrow1}h_{\mathrm{PP}}(u)=+\infty$, and
\begin{equation}\label{eq:hPP-bounds}
  1+u\le h_{\mathrm{PP}}(u)\le1+\frac{u}{1-u},
  \qquad
  h_{\mathrm{PP}}(u)=1+u+O(u^2)\ \ (u\downarrow0).
\end{equation}
Consequently, for every $b\in(0,1/\omega_G)$,
\begin{equation}\label{eq:SPP-bounds}
  s_G<s_G(1+\omega_Gb)\le S^{\mathrm{PP}}_\omega(b)
  \le s_G\Bigl(1+\frac{\omega_Gb}{1-\omega_Gb}\Bigr),
\end{equation}
and
\begin{equation}\label{eq:pp-env-lower}
  \ell_{\mathrm{PP}}\bigl(M_{\mathrm{PP}}(b),b\bigr)\ge
  G^\omega_{\mathrm{BLO}}(s_G).
\end{equation}
\item[(ii)] Suppose $s_G\ge1$, and let $b_\bullet\in\{b^{\mathrm{PP}}_M,
b^{\mathrm{PP}}_D\}$. Then $0<\omega_Gb_\bullet\le\frac23$, so $b_\bullet$ is
admissible and $\rho_\omega\le3$ at $b_\bullet$. Moreover,
\begin{equation}\label{eq:pp-cand-bounds}
  0\le S^{\mathrm{PP}}_\omega(b_\bullet)-s_G\le2,
  \qquad
  s_G^2\le M_{\mathrm{PP}}(b_\bullet)\le\frac{25}{8}\,s_G^2 ,
\end{equation}
\begin{equation}\label{eq:pp-Theta-growth}
  e^{s_G}\le\rho_\omega^{M_{\mathrm{PP}}(b_\bullet)}\le e^{s_G+2},\qquad
  e^{2s_G}\le\rho_\omega^{2M_{\mathrm{PP}}(b_\bullet)+1}\le3e^{2s_G+4},
\end{equation}
and
\begin{equation}\label{eq:pp-env-upper}
  \ell_{\mathrm{PP}}\bigl(M_{\mathrm{PP}}(b_\bullet),b_\bullet\bigr)\le
  (1+e^2+3e^4)\,G^\omega_{\mathrm{BLO}}(s_G).
\end{equation}
\end{enumerate}
\end{lemma}

Two features are special in the proximal case. First, $h_{\mathrm{PP}}$
diverges as $\omega_Gb\to1$, so there is no analogue of the aggressive
endpoint $b^\star_P=1$ of gradient descent; the right end of the admissible
range \eqref{eq:pp-range} is never a good stepsize. Second, by
\eqref{eq:hPP-bounds}, the excess exponent
$S^{\mathrm{PP}}_\omega(b)/s_G-1=\omega_Gb+O((\omega_Gb)^2)$ has a linear term
in $\omega_Gb$ for every $\omega_G$, unlike the gradient-descent excess, whose
linear coefficient $(1-\omega_G)/2$ vanishes at $\omega_G=1$ (see
\eqref{eq:S-expansion}). As a result, the budget-minimizing proximal
candidates are of the scale $\omega_Gb=\Theta(1/s_G)$, and their horizon
$M_{\mathrm{PP}}(b_\bullet)=\Theta(s_G^2)$ is of a different order than the
gradient-descent horizon $\Theta(c_G\nu_\omega)$ of
Lemma~\ref{lem:exponent}. This difference accounts fully for the
prefactor gap derived below.

\paragraph{Algorithm parameters}
Set $b^\star\in\operatorname*{arg\,min}_{b\in\{b^{\mathrm{PP}}_M,
b^{\mathrm{PP}}_D\}}N^{\mathrm{PP}}_{\mathrm{BLO}}(b)$ and
$\ell^\star:=\ell_{\mathrm{PP}}\bigl(\lceil M_{\mathrm{PP}}(b^\star)\rceil,
b^\star\bigr)$. The algorithm is run with
\begin{equation}\label{eq:pp-params}
  \beta^\star=\frac{b^\star}{L^G_{yy}},\qquad
  M^\star=\bigl\lceil M_{\mathrm{PP}}(b^\star)\bigr\rceil,\qquad
  \eta^\star=\frac1{\ell^\star},\qquad
  K^\star=\Bigl\lceil\frac{2\Delta_x\ell^\star}{\epsilon_x^2}\Bigr\rceil .
\end{equation}

\subsection{Regime-wise bounds}\label{sec:pp-bounds}

By the candidates in \eqref{eq:pp-cand}, we define the selected reduced cost
\[
  N^{\star,\mathrm{PP}}_{\mathrm{BLO}}:=\min_{b\in\{b^{\mathrm{PP}}_M,\,
  b^{\mathrm{PP}}_D\}}N^{\mathrm{PP}}_{\mathrm{BLO}}(b).
\]
The following theorem bounds this cost in the regimes defined by
\eqref{eq:Gomega}, which is proved in Appendix~\ref{app:proof_pp_regime_rates}.

\begin{theorem}[Regime-wise complexity for proximal unrolling]
\label{thm:pp-regimes}
Suppose the assumptions of Theorem~\ref{thm:pp-smooth} and
Assumption~\ref{ass:lower_gap} hold, $\Delta_x,\epsilon_x>0$,
$L^F_{xx},B_{\mathrm{BLO}},A_{\mathrm{BLO}}\ge0$ are not all zero, and
$s_G=\omega_Gc_G\ge1$. Then both candidates attain the selected cost up to an
absolute factor, and
\begin{equation}\label{eq:pp-rates}
  N^{\star,\mathrm{PP}}_{\mathrm{BLO}}\asymp\frac{\Delta_x}{\epsilon_x^2}\,
  s_G^2\times
  \begin{cases}
    L^F_{xx}, & \text{if } G^\omega_{\mathrm{BLO}}(s_G)=L^F_{xx}
      \quad\text{(P)},\\[2pt]
    B^\omega_{\mathrm{BLO}}e^{s_G}
      =\bigl(L^F_{xy}+L^F_{yx}\bigr)\dfrac{L^G_{yx}}{m_G}\,e^{\omega_Gc_G},
      & \text{if } G^\omega_{\mathrm{BLO}}(s_G)=B^\omega_{\mathrm{BLO}}e^{s_G}
      \quad\text{(M)},\\[8pt]
    A^\omega_{\mathrm{BLO}}e^{2s_G}
      =\dfrac{A_{\mathrm{BLO}}}{\omega_G^3}\,e^{2\omega_Gc_G},
      & \text{if } G^\omega_{\mathrm{BLO}}(s_G)=A^\omega_{\mathrm{BLO}}e^{2s_G}
      \quad\text{(D)},
  \end{cases}
\end{equation}
with absolute comparison constants. Equivalently,
$N^{\star,\mathrm{PP}}_{\mathrm{BLO}}\asymp\frac{\Delta_x}{\epsilon_x^2}
s_G^2G^\omega_{\mathrm{BLO}}(s_G)$. In particular, under the P-regime
condition \eqref{eq:poly-cond},
\begin{equation}\label{eq:pp-poly}
  N^{\star,\mathrm{PP}}_{\mathrm{BLO}}\asymp
  \frac{\Delta_xL^F_{xx}\bigl(m_GD^G_w\bigr)^2}{\epsilon_x^2\epsilon_y^4}.
\end{equation}
\end{theorem}

For every admissible stepsize, we have the following lower bound, proved in
Appendix~\ref{app:proof_pp_uniform_lower_bound}.

\begin{proposition}[Uniform lower bound on the proximal reduced budget]
\label{prop:pp-lower}
Suppose $c_G,\Delta_x,\epsilon_x>0$ and $L^F_{xx},B_{\mathrm{BLO}},
A_{\mathrm{BLO}}\ge0$. Then, for every $b\in(0,1/\omega_G)$,
\begin{equation}\label{eq:pp-lower}
  N^{\mathrm{PP}}_{\mathrm{BLO}}(b)\ge\frac{4\Delta_x}{\epsilon_x^2}\,s_G\,
  G^\omega_{\mathrm{BLO}}(s_G).
\end{equation}
Consequently, for $s_G\ge1$,
\[
  \frac{\Delta_x}{\epsilon_x^2}s_G\,G^\omega_{\mathrm{BLO}}(s_G)\lesssim
  \inf_{b\in(0,1/\omega_G)}N^{\mathrm{PP}}_{\mathrm{BLO}}(b)\le
  N^{\star,\mathrm{PP}}_{\mathrm{BLO}}\asymp\frac{\Delta_x}{\epsilon_x^2}
  s_G^2\,G^\omega_{\mathrm{BLO}}(s_G).
\]
\end{proposition}

We have the same envelope and crossing thresholds for this classification as
for the gradient analysis. So we can apply the thresholds \eqref{eq:thresholds-omega} and two scenarios of Theorem~\ref{thm:gd-partition} to this proximal budget. These statements are for the continuous reduced cost, and the integer counts are in
\eqref{eq:pp-params}.

However, we cannot carry over every part of Section~\ref{sec:gd}. Firstly,
Proposition~\ref{prop:pp-lower} leaves a factor $s_G$ between
$\inf_bN^{\mathrm{PP}}_{\mathrm{BLO}}(b)$ and
$N^{\star,\mathrm{PP}}_{\mathrm{BLO}}$, compared with the factor $\nu_\omega$
for gradient descent in Proposition~\ref{prop:gd-lower} and
Theorem~\ref{thm:gd-regimes}. Secondly, the P-regime endpoint rate
\eqref{eq:rate-P-sharp} has no proximal version, because $h_{\mathrm{PP}}$
diverges at the right end of the admissible range \eqref{eq:pp-range}
(Lemma~\ref{lem:pp-exponent}(i)). In regime P, the proximal cost is of order $s_G^2L^F_{xx}$, but gradient descent attains $c_GL^F_{xx}$ under
the endpoint conditions \eqref{eq:endpoint-cond}.

\subsection{General nonconvex lower level}\label{sec:pp-nonconvex}

As in Section~\ref{sec:gd-nonconvex}, Assumption~\ref{ass:lower_smoothness} implies
Assumption~\ref{ass:wc} with $m_G=L^G_{yy}$, i.e., $\omega_G=1$, so every
result of Sections~\ref{sec:pp-horizon}--\ref{sec:pp-bounds} can be applied to an
arbitrary $L^G_{yy}$-smooth lower level. At $\omega_G=1$, the admissible
range \eqref{eq:pp-range} becomes $b\in(0,1)$, and
\begin{equation}\label{eq:pp-nc-dict}
  \rho:=\rho_\omega=\frac1{1-b},\qquad
  M_{\mathrm{PP}}(b)=M(b)=\frac{c_G}{b(1-b/2)},\qquad
  S_{\mathrm{PP}}(b):=S^{\mathrm{PP}}_\omega(b)=c_G\,h_{\mathrm{PP}}(b),
\end{equation}
so the proximal method has the same horizon as gradient descent. We record
the resulting statements, to which Sections~\ref{sec:pp-compare}
and~\ref{sec:minmax_reduction} refer. The following corollary is proved in
the appendix.

\begin{corollary}[General nonconvex lower level, proximal point]
\label{cor:pp-nonconvex}
Suppose Assumptions~\ref{ass:set conditions}--\ref{ass:lower_gap} hold, $b\in(0,1)$, and
$y_0$ is independent of $x$. Then:
\begin{enumerate}
\item[(i)] \emph{Sensitivity and smoothness.} For all
$x,x_1,x_2\in\mathcal X$ and $0\le t\le M$,
$\|J_t(x)\|\le R_G(\rho^t-1)$,
$\|y_t(x_1)-y_t(x_2)\|\le R_G\rho^t\|x_1-x_2\|$,
$\|J_M(x_1)-J_M(x_2)\|\le A^G_J\rho^{2M+1}\|x_1-x_2\|$, and
\begin{equation}\label{eq:pp-smooth-nc}
  L_{H_M}\le L^F_{xx}+B_{\mathrm{BLO}}\,\rho^{M}
  +A_{\mathrm{BLO}}\,\rho^{2M+1}.
\end{equation}
\item[(ii)] \emph{Candidates and exponents.} The candidates \eqref{eq:pp-cand}
reduce to
\begin{equation}\label{eq:pp-cand-nc}
  b^{\mathrm{PP}}_M=\frac{2}{2c_G+1},\qquad
  b^{\mathrm{PP}}_D=\frac{2}{4c_G+1},
\end{equation}
which are $\Theta(c_G^{-1})$, and for $c_G\ge1$ they satisfy
$0\le S_{\mathrm{PP}}(b_\bullet)-c_G\le2$ and
$c_G^2\le M(b_\bullet)\le\frac{25}{8}c_G^2$. Moreover, with $h$ as in
\eqref{eq:S-nc},
\begin{equation}\label{eq:hPP-vs-h}
  h_{\mathrm{PP}}(b)>h(b)>1\qquad\text{for every }b\in(0,1).
\end{equation}
\item[(iii)] \emph{Regime-wise complexity.} For every $b\in(0,1)$,
\begin{equation}\label{eq:pp-vs-gd-nc}
  N^{\mathrm{PP}}_{\mathrm{BLO}}(b)\ge N_{\mathrm{BLO}}(b)\ge
  \frac{2\Delta_x}{\epsilon_x^2}\,c_G\,G_{\mathrm{BLO}}(c_G),
\end{equation}
and, if $c_G\ge1$,
\begin{equation}\label{eq:pp-rates-nc}
  N^{\star,\mathrm{PP}}_{\mathrm{BLO}}\asymp\frac{\Delta_x}{\epsilon_x^2}\,
  c_G^2\,G_{\mathrm{BLO}}(c_G),
\end{equation}
with $G_{\mathrm{BLO}}(c_G)$ as in \eqref{eq:G-nc}. The regimes are those of
Corollary~\ref{cor:gd-nonconvex}(iv), and under
$1\le c_G\le\min\{c_{12},c_{13}\}$,
$N^{\star,\mathrm{PP}}_{\mathrm{BLO}}\asymp
\Delta_xL^F_{xx}(D^G_wL^G_{yy})^2/(\epsilon_x^2\epsilon_y^4)$.
\end{enumerate}
\end{corollary}

The first inequality in \eqref{eq:pp-vs-gd-nc} is specific to $\omega_G=1$. 
At equal $b$, the proximal reduced cost never falls below the explicit one.
The following remark is proved in the appendix.

\begin{remark}[Why the proximal prefactor is larger at $\omega_G=1$]
\label{rem:pp-omega1}
At $\omega_G=1$, the local expansion $h_{\mathrm{PP}}(b)=1+b+O(b^2)$ has a
linear correction in $b$, whereas $h(b)=1+\frac{b^2}{3}+O(b^3)$ has only a
quadratic one (Remark~\ref{rem:omega1}). So the proximal candidates are of
the scale $b=\Theta(c_G^{-1})$, with horizon $\Theta(c_G^2)$, while the
gradient-descent candidates are at $b=\Theta(c_G^{-1/2})$, with horizon
$\Theta(c_G^{3/2})$. This additional factor $c_G^{1/2}$ accounts entirely for
the prefactor gap between \eqref{eq:pp-rates-nc} and \eqref{eq:rates-nc}.
The endpoint $b=1$ is inadmissible here, but it is optimal for gradient descent under the endpoint
conditions of Corollary~\ref{cor:gd-nonconvex}(iii). For $\omega_G<1$, the pointwise comparison \eqref{eq:pp-vs-gd-nc} fails, because the proximal horizon \eqref{eq:MPP} is shorter than \eqref{eq:Mb}.
\end{remark}

\subsection{Gradient descent versus proximal point}\label{sec:pp-compare}

Over all $L^G_{yy}$-smooth lower levels ($\omega_G=1$), gradient descent wins
by a factor of $c_G^{1/2}$ (Corollaries~\ref{cor:gd-nonconvex}
and~\ref{cor:pp-nonconvex}). This comparison is made in the worst case of the
propagation factors in \eqref{eq:jacobian_recursion} and \eqref{eq:pp_jacobian_recursion}: the bounds
$\|I-\beta\nabla^2_{yy}G\|\le1+b$ and
$\|(I+\beta\nabla^2_{yy}G)^{-1}\|\le(1-b)^{-1}$ are attained only when
$\nabla^2_{yy}G=-L^G_{yy}I$ along the trajectory. Sections~\ref{sec:gd}
and~\ref{sec:pp} allow us to ask whether the advantage is reflected in the methods
themselves or only in the worst case. Let $N^\star_{\mathrm{BLO}}$ and
$N^{\star,\mathrm{PP}}_{\mathrm{BLO}}$ be the selected costs of
Theorems~\ref{thm:gd-regimes} and~\ref{thm:pp-regimes}. The following
corollary is proved in the appendix.

\begin{corollary}[Order of the comparison]\label{cor:compare-order}
Suppose $s_G\ge1$. In regimes (M) and (D) of Theorems~\ref{thm:gd-regimes}
and~\ref{thm:pp-regimes},
\begin{equation}\label{eq:compare-order}
  \frac{N^\star_{\mathrm{BLO}}}{N^{\star,\mathrm{PP}}_{\mathrm{BLO}}}
  \asymp\frac{c_G\nu_\omega}{s_G^2}
  =\max\Bigl\{\frac1{\omega_G^2c_G},\ \frac{1-\omega_G}{\omega_G},\
  \frac1{\sqrt{\omega_Gc_G}}\Bigr\}.
\end{equation}
\end{corollary}

At $\omega_G=1$, the ratio is $\asymp c_G^{-1/2}$, which recovers the advantage of
gradient descent. As $\omega_G\to0$, while maintaining $\omega_Gc_G\ge1$, the
ratio is $\asymp1/\omega_G$, so the proximal method has the smaller selected
cost. For each fixed $\omega_G\in(0,1)$, both selected costs have the same
asymptotic order as $\epsilon_y\to0$, and the leading constants determine
their ordering. The next result identifies the limiting ratio for the costs
minimized over all admissible stepsizes; it is proved in
the appendix.

\begin{theorem}[Where gradient descent wins]\label{prop:compare-limit}
Fix all problem constants except $\epsilon_y$, with $D^G_w>0$,
$\omega_G\in(0,1]$, and $A_{\mathrm{BLO}}>0$. Then the minima below exist and
\begin{equation}\label{eq:compare-limit}
  \lim_{\epsilon_y\to0}\frac{\min_{b\in(0,1]}N_{\mathrm{BLO}}(b)}
  {\min_{b\in(0,1/\omega_G)}N^{\mathrm{PP}}_{\mathrm{BLO}}(b)}
  =\frac{1-\omega_G}{2\omega_G}.
\end{equation}
Consequently, for all sufficiently small $\epsilon_y$, gradient descent has
the smaller minimized budget if $\omega_G>1/3$, and the proximal point method
has the smaller one if $\omega_G<1/3$. The same limit holds when
$A_{\mathrm{BLO}}=0<B_{\mathrm{BLO}}$.
\end{theorem}

The two first-order excess slopes explain the threshold. The excess exponent
is $\frac{1-\omega_G}{2}b$ for gradient descent, by \eqref{eq:S-expansion},
and $\omega_Gb$ for the proximal method, by \eqref{eq:hPP-bounds}. The
gradient-descent horizon depends on $L^G_{yy}$ through $1-b/2$ while its
growth depends on $m_G$, whereas the proximal method has its admissible range,
progress bound, and growth all controlled by $m_G$. The two slopes coincide
when $\frac{1-\omega_G}{2}=\omega_G$, i.e., $\omega_G=1/3$. The advantage of
gradient descent at $\omega_G=1$ comes from the vanishing of its slope there
(Remark~\ref{rem:omega1}). For fixed $\omega_G$ and sufficiently small
$\epsilon_y$, its minimized certified budget remains smaller when
$m_G>L^G_{yy}/3$, whereas the proximal budget is smaller when
$m_G<L^G_{yy}/3$. These conditions concern the curvature bound used in the
certificates, rather than the curvature attained by every problem in the
class. As in Section~\ref{sec:pp-budget}, exact proximal steps are counted as
single oracle calls.

\section{Convex lower level}
\label{sec:convex_inner}

With a lack of assumptions about the curvature of $G(x,\cdot)$, the propagation factors in the Jacobian recursions~\eqref{eq:jacobian_recursion} and~\eqref{eq:pp_jacobian_recursion} are controlled only by $1+b$ and $(1-b)^{-1}$, and repeated propagation produces the exponential factors in~\eqref{eq:gd-envelope} and~\eqref{eq:pp-envelope}. We now assume that the lower-level objective is convex. Convexity makes both propagation factors nonexpansive. As a result, the response sensitivities grow only polynomially in the inner horizon, the final inner iterate satisfies a residual guarantee, and the exponential envelope $G_{\mathrm{BLO}}(c_G)$ is replaced by the polynomial envelope $\mathcal P(c_G)$. We still do not assume convexity of the outer objective $H_M(x)=F(x,y_M(x))$, and the initialization $y_0$ remains independent of $x$. So we have the new assumption that 

\begin{assumption}[Lower-level convexity]
\label{ass:convex_inner}
For every $x\in\mathcal X$, the function $G(x,\cdot)$ is convex on $\mathcal Y$. The uniform derivative bounds in Assumptions~\ref{ass:upper_smoothness} and~\ref{ass:lower_smoothness} hold on the trajectories of the inner map and on the line segments used to compare their points, which means
\[
0\preceq\nabla^2_{yy}G(x,y)\preceq L^G_{yy}I
\]
on every segment joining successive inner iterates and on the trajectory domain.
\end{assumption}

\subsection{Gradient descent}
\label{subsec:cvx_gd}
In this subsection, the inner map becomes~\eqref{eq:inner_gd} with $b=\beta L^G_{yy}\in(0,1]$.

\paragraph{Inner progress: a final-iterate case}
For $\epsilon_y>0$ and $c_G=D^G_wL^G_{yy}/\epsilon_y^2$, define the sufficient integer number of steps
\begin{equation}
\label{eq:cvx-horizon}
M^{\mathrm{cvx}}(b):=\max\bigl\{1,\lceil M(b)\rceil\bigr\},\qquad M(b)=\frac{c_G}{b(1-b/2)}.
\end{equation}

\begin{lemma}[Final-iterate residual under convexity]
\label{lem:cvx-horizon}
Suppose Assumptions~\ref{ass:set conditions}, \ref{ass:lower_smoothness}, \ref{ass:lower_gap}, and~\ref{ass:convex_inner} hold and $0<\beta\le1/L^G_{yy}$. If $\epsilon_y>0$ and the integer horizon satisfies $M\ge M^{\mathrm{cvx}}(b)$, then
\[
\|\nabla_yG(x,y_M(x))\|\le\epsilon_y\qquad\text{for every }x\in\mathcal X.
\]
\end{lemma}

The proof is given in Appendix~\ref{app:proof_cvx_final_residual}. Under convexity, the gradient norms are nonincreasing along the inner iterations. Thus, the best-iterate guarantee in Lemma~\ref{lem:gd-horizon} also holds for the final iterate without increasing the iteration cost. For the horizon in~\eqref{eq:cvx-horizon}, we further have $bM^{\mathrm{cvx}}(b)\le 2c_G+1$.

\paragraph{Response and Jacobian sensitivity.}
Under Assumption~\ref{ass:convex_inner} and $b\le1$, every eigenvalue of $I-\beta\nabla^2_{yy}G$ lies in $[0,1]$, so the propagation factor in~\eqref{eq:jacobian_recursion} is nonexpansive instead of just bounded by $1+b$.

\begin{lemma}[Response and Jacobian bounds for convexity case]
\label{lem:cvx-response}
Suppose Assumptions~\ref{ass:set conditions}, \ref{ass:lower_smoothness}, and~\ref{ass:convex_inner} hold. If $y_0$ is independent of $x$ and $0<\beta\le1/L^G_{yy}$, then, for every integer $M\ge1$, $y_M$ is differentiable and
\[
\operatorname{Lip}_{\mathcal X}(y_M)\le R_GbM,\qquad \sup_{x\in\mathcal X}\|J_M(x)\|\le R_GbM,
\]
with
\begin{equation}
\label{eq:cvx-jacobian-lipschitz}
\|J_M(x_1)-J_M(x_2)\|\le A_J^GbM(1+bM)^2\|x_1-x_2\|\qquad(x_1,x_2\in\mathcal X).
\end{equation}
\end{lemma}

The proof is given in Appendix~\ref{app:proof_cvx_response_jacobian}. The norm and response bounds grow at most linearly in $M$, and, for fixed $b$, the Jacobian Lipschitz bound grows at most cubically in $M$. The linear bound becomes that for $G(x,y)=\frac14y^4-xy$ with $y_0=0$, we has $\|J_M(0)\|=\beta L^G_{yx}M=R_GbM$ exactly, so $M$-independent bound does not hold under convexity alone.

\paragraph{Smoothness.}
Taking Lemma~\ref{lem:cvx-response} into Lemma~\ref{lem:smoothness_transfer} we get the following bound.

\begin{theorem}[Smoothness under convexity]
\label{thm:cvx-smoothness}
Under the assumptions of Lemma~\ref{lem:cvx-response}, suppose additionally that Assumption~\ref{ass:upper_smoothness} holds. Then $H_M$ has a Lipschitz continuous gradient on $\mathcal X$, with
\begin{equation}
\label{eq:cvx-smoothness}
L_{H_M}\le L^F_{xx}+B_{\mathrm{BLO}}bM+A_{\mathrm{BLO}}bM(1+bM)^2.
\end{equation}
\end{theorem}

The proof is given in Appendix~\ref{app:proof_cvx_smoothness}. Because of convexity, the exponential sensitivity bound~\eqref{eq:gd-envelope} is now polynomial in the product $bM$. Unlike the strongly convex case of Section~\ref{sec:strongly_convex_case}, the estimate still depends on $M$. We write $\ell_{\rm cvx}(M,b)$ for the right-hand side of~\eqref{eq:cvx-smoothness}; it depends on $(M,b)$ only through $bM$ and is increasing in $bM$.

\paragraph{Total budget.}
By Lemma~\ref{lem:cvx-horizon}, $bM^{\mathrm{cvx}}(b)\le2c_G+1$, so Theorem~\ref{thm:cvx-smoothness} gives the uniform smoothness bound
\begin{equation}
\label{eq:cvx-uniform-smoothness}
\widehat L^{\mathrm{cvx}}:=L^F_{xx}+B_{\mathrm{BLO}}(2c_G+1)+A_{\mathrm{BLO}}(2c_G+1)(2c_G+2)^2.
\end{equation}
For $b\in(0,1]$, we choose
\[
\beta=\frac{b}{L^G_{yy}},\qquad M=M^{\mathrm{cvx}}(b),\qquad \ell=\widehat L^{\mathrm{cvx}}>0.
\]
Let $\Delta_x\ge0$ bound $H_M(x_0)-\inf_{x\in\mathcal X}H_M(x)$, and run~\eqref{eq:outer_gd} for
\begin{equation}
\label{eq:cvx-outer-horizon}
K=\max\left\{1,\left\lceil\frac{2\Delta_x\widehat L^{\mathrm{cvx}}}{\epsilon_x^2}\right\rceil\right\}
\end{equation}
iterations. We use $N^{\mathrm{cvx}}(b):=KM^{\mathrm{cvx}}(b)$ as the inner-gradient count.

\begin{theorem}[Complexity under lower-level convexity]
\label{thm:cvx-complexity}
Suppose the assumptions of Theorem~\ref{thm:cvx-smoothness} and Lemma~\ref{lem:cvx-horizon} hold, and let $\epsilon_x,\epsilon_y>0$. Then the parameter choices above give an iterate $x_{\mathrm{out}}\in\{x_0,\ldots,x_{K-1}\}$ satisfying
\[
\mathcal D_\ell H_M(x_{\mathrm{out}})\le\epsilon_x^2,\qquad \|\nabla_yG(x_{\mathrm{out}},y_M(x_{\mathrm{out}}))\|\le\epsilon_y,
\]
with
\begin{equation}
\label{eq:cvx-budget}
N^{\mathrm{cvx}}(b)\le\left(1+\frac{2\Delta_x\widehat L^{\mathrm{cvx}}}{\epsilon_x^2}\right)\frac{2c_G+1}{b}.
\end{equation}
\end{theorem}

The proof is given in Appendix~\ref{app:proof_cvx_complexity}. Different from~\eqref{eq:inner_accuracy}, the inner certificate now becomes a final-iterate certificate at the point $y_M(x_{\mathrm{out}})$ used by $H_M$.

\paragraph{Stepsize selection and regime-wise complexity.}
We then use polynomial rather than exponential scales for the $c_G$-dependent analysis of Section~\ref{sec:gd-bounds}. Define the convex reduced cost that
\begin{equation}
\label{eq:cvx-red}
N^{\mathrm{cvx}}_{\mathrm{red}}(b):=\frac{2\Delta_x}{\epsilon_x^2}M(b)\,\ell_{\mathrm{cvx}}\bigl(M(b),b\bigr),\qquad M(b)=\frac{c_G}{b(1-b/2)},\quad b\in(0,1].
\end{equation}
The following proposition is the convex analogue of Proposition~\ref{prop:gd-lower}, and its proof is in Appendix~\ref{app:proof_cvx_uniform_lower_bound}.

\begin{proposition}[Uniform lower bound on the convex reduced cost]
\label{prop:cvx-lb}
Suppose $c_G,\Delta_x,\epsilon_x>0$ and $L^F_{xx},B_{\mathrm{BLO}},A_{\mathrm{BLO}}\ge0$. Then
\begin{equation}
\label{eq:cvx-lb}
N^{\mathrm{cvx}}_{\mathrm{red}}(b)\ge\frac{4\Delta_x}{\epsilon_x^2}c_G\,\mathcal P(c_G)\qquad\text{for every }b\in(0,1].
\end{equation}
\end{proposition}

Unlike the nonconvex case, we do not need the candidate comparison and the endpoint $b=1$ is optimal up to an absolute factor.

\begin{theorem}[Regime-wise complexity under convexity]
\label{thm:cvx-regime}
Suppose the assumptions of Theorem~\ref{thm:cvx-complexity} hold and $c_G\ge1$. Then:
\begin{enumerate}
\item[(i)] The endpoint $b=1$ minimizes the convex reduced cost up to an absolute factor:
\begin{equation}
\label{eq:cvx-red-2s}
\frac{4\Delta_x}{\epsilon_x^2}c_G\,\mathcal P(c_G)\le\inf_{b\in(0,1]}N^{\mathrm{cvx}}_{\mathrm{red}}(b)\le N^{\mathrm{cvx}}_{\mathrm{red}}(1)\le\frac{84\Delta_x}{\epsilon_x^2}c_G\,\mathcal P(c_G).
\end{equation}
\item[(ii)] The prescribed count $N^{\mathrm{cvx}}(1)$ of Theorem~\ref{thm:cvx-complexity} satisfies $N^{\mathrm{cvx}}(1)\ge(4\Delta_x/\epsilon_x^2)c_G\mathcal P(c_G)$, and, if $2\Delta_x\widehat L^{\mathrm{cvx}}/\epsilon_x^2\ge1$,
\begin{equation}
\label{eq:cvx-int-2s}
N^{\mathrm{cvx}}(1)\le\frac{624\Delta_x}{\epsilon_x^2}c_G\,\mathcal P(c_G).
\end{equation}
\item[(iii)] In particular,
\begin{equation}
\label{eq:cvx-envelope-rate}
N^{\mathrm{cvx}}_{\mathrm{red}}(1)\asymp\frac{\Delta_x}{\epsilon_x^2}c_G\,\mathcal P(c_G),
\end{equation}
where the comparison constants are absolute and independent of $c_G$. Consequently, the three possible regime-wise rates are
\begin{equation}
\label{eq:cvx-rates}
N^{\mathrm{cvx}}_{\mathrm{red}}(1)\asymp\frac{\Delta_x}{\epsilon_x^2}
\begin{cases}
L^F_{xx}\,c_G, & \mathcal P(c_G)=L^F_{xx}\quad\text{(regime P)},\\
B_{\mathrm{BLO}}\,c_G^2, & \mathcal P(c_G)=c_GB_{\mathrm{BLO}}\quad\text{(regime M)},\\
A_{\mathrm{BLO}}\,c_G^4, & \mathcal P(c_G)=c_G^3A_{\mathrm{BLO}}\quad\text{(regime D)}.
\end{cases}
\end{equation}
\end{enumerate}
\end{theorem}

The proof is given in Appendix~\ref{app:proof_cvx_regime_rates}. Theorem~\ref{thm:cvx-regime} gives the two-sided envelope estimate and the endpoint guarantee.

\paragraph{The polynomial coefficient partition.}
As the way we handle the problem in Section~\ref{sec:gd-partition}, classifying the regimes amounts to locating the maximizer of the envelope, now we look at the polynomial envelope $\mathcal P(s)$. The following lemma is the polynomial version of Theorem~\ref{thm:gd-partition}. It is stated for a generic scale $s>0$ because it is used twice: with $s=c_G$ under convexity, and with $s=\kappa_G$ under strong convexity in Section~\ref{sec:strongly_convex_case}. Its proof of the convex version is given in Appendix~\ref{app:proof_polynomial_envelope_partition}.

\begin{lemma}[Partition of the polynomial envelope]
\label{lem:poly-env}
Assume $L^F_{xx}>0$, $B_{\mathrm{BLO}}>0$, and $A_{\mathrm{BLO}}>0$, and define
\begin{equation}
\label{eq:poly-thr}
s_{12}:=\frac{L^F_{xx}}{B_{\mathrm{BLO}}},\qquad s_{23}:=\Bigl(\frac{B_{\mathrm{BLO}}}{A_{\mathrm{BLO}}}\Bigr)^{1/2},\qquad s_{13}:=\Bigl(\frac{L^F_{xx}}{A_{\mathrm{BLO}}}\Bigr)^{1/3},
\end{equation}
which satisfy $s_{13}^3=s_{12}s_{23}^2$. Now we give the new polynomial envelope
\begin{equation}
\label{eq:Ppoly}
\mathcal P(s) := \max\left\{ L^F_{xx}, sB_{\mathrm{BLO}}, s^3A_{\mathrm{BLO}} \right\}.
\end{equation}

\emph{Scenario A} $\bigl(B_{\mathrm{BLO}}^3>(L^F_{xx})^2A_{\mathrm{BLO}}\bigr)$: then $s_{12}<s_{13}<s_{23}$, and
\[
\mathcal P(s)=
\begin{cases}
L^F_{xx}, & s\le s_{12}\quad\text{(polynomial-envelope regime $\mathrm P_{\mathrm{poly}}$)},\\
sB_{\mathrm{BLO}}, & s_{12}<s\le s_{23}\quad\text{(polynomial-envelope regime $\mathrm M_{\mathrm{poly}}$)},\\
s^3A_{\mathrm{BLO}}, & s>s_{23}\quad\text{(polynomial-envelope regime $\mathrm D_{\mathrm{poly}}$)}.
\end{cases}
\]

\emph{Scenario B} $\bigl(B_{\mathrm{BLO}}^3\le(L^F_{xx})^2A_{\mathrm{BLO}}\bigr)$: then $s_{23}\le s_{13}\le s_{12}$, and
\[
\mathcal P(s)=
\begin{cases}
L^F_{xx}, & s\le s_{13}\quad\text{(polynomial-envelope regime $\mathrm P_{\mathrm{poly}}$)},\\
s^3A_{\mathrm{BLO}}, & s>s_{13}\quad\text{(polynomial-envelope regime $\mathrm D_{\mathrm{poly}}$)}.
\end{cases}
\]
\end{lemma}

The scenario condition $B_{\mathrm{BLO}}^3\gtrless(L^F_{xx})^2A_{\mathrm{BLO}}$ differs from $B_{\mathrm{BLO}}^2\gtrless L^F_{xx}A_{\mathrm{BLO}}$ in Theorem~\ref{thm:gd-partition} because the third scale is cubic not quadratic. With $s=c_G$, the exact partition of the convex budget is as follows.

\begin{theorem}[Exact convex regime partition]
\label{thm:cvx-exact-partition}
Suppose the assumptions of Theorem~\ref{thm:cvx-regime} hold and $L^F_{xx},B_{\mathrm{BLO}},A_{\mathrm{BLO}}>0$. Let $s_{12},s_{23},s_{13}$ be the thresholds in~\eqref{eq:poly-thr}.

\emph{Scenario A} $\bigl(B_{\mathrm{BLO}}^3>(L^F_{xx})^2A_{\mathrm{BLO}}\bigr)$. Then $s_{12}<s_{13}<s_{23}$, the moderate regime is nonempty, and
\begin{equation}
\label{eq:cvx-rates-scenario-a}
N^{\mathrm{cvx}}_{\mathrm{red}}(1)\asymp\frac{\Delta_x}{\epsilon_x^2}
\begin{cases}
L^F_{xx}\,c_G, & 1\le c_G\le s_{12}\quad\text{(regime P)},\\
B_{\mathrm{BLO}}\,c_G^2, & s_{12}<c_G\le s_{23}\quad\text{(regime M)},\\
A_{\mathrm{BLO}}\,c_G^4, & c_G>s_{23}\quad\text{(regime D)}.
\end{cases}
\end{equation}

\emph{Scenario B} $\bigl(B_{\mathrm{BLO}}^3\le(L^F_{xx})^2A_{\mathrm{BLO}}\bigr)$. Then $s_{23}\le s_{13}\le s_{12}$, the moderate scale never dominates, and
\begin{equation}
\label{eq:cvx-rates-scenario-b}
N^{\mathrm{cvx}}_{\mathrm{red}}(1)\asymp\frac{\Delta_x}{\epsilon_x^2}
\begin{cases}
L^F_{xx}\,c_G, & 1\le c_G\le s_{13}\quad\text{(regime P)},\\
A_{\mathrm{BLO}}\,c_G^4, & c_G>s_{13}\quad\text{(regime D)}.
\end{cases}
\end{equation}
If a threshold is smaller than $1$, the corresponding interval is empty under the restriction $c_G\ge1$.
\end{theorem}

The proof is given in Appendix~\ref{app:proof_cvx_exact_partition}. Since $c_G=D^G_wL^G_{yy}/\epsilon_y^2$, the partition still depends on the inner accuracy, as in the nonconvex case, but every regime is now polynomial in $1/\epsilon_y$: the worst rate is $A_{\mathrm{BLO}}c_G^4=O(\epsilon_y^{-8})$, compared with $e^{2c_G}$ in~\eqref{eq:partition-A}--\eqref{eq:partition-B}.

\subsection{Proximal point}
\label{subsec:cvx_pp}

We now replace~\eqref{eq:inner_gd} by the proximal iteration~\eqref{eq:inner_pp}. Under Assumption~\ref{ass:convex_inner}, the subproblem objective in~\eqref{eq:inner_pp} is $(1/\beta)$-strongly convex for every $\beta>0$. Unlike in Section~\ref{sec:pp}, every normalized stepsize $b=\beta L^G_{yy}\in(0,\infty)$ is admissible. In particular, we now allow $b>1$. The iterates are interior by Assumption~\ref{ass:set conditions}, so~\eqref{eq:pp-implicit} holds. Throughout this subsection, the counts $M$ and $N$ stand for the proximal steps case, each of which solves one subproblem~\eqref{eq:inner_pp} exactly. Finally, we discuss the difference from the gradient method in Section~\ref{subsec:cvx_compare}.

\paragraph{Inner progress: a shorter final-iterate horizon.}
For $b>0$, define
\begin{equation}
\label{eq:pp-cvx-horizon}
M^{\mathrm{cvx}}_{\mathrm{PP}}(b):=\max\left\{1,\left\lceil\frac{c_G}{b}\right\rceil\right\}.
\end{equation}

\begin{lemma}[Proximal final-iterate residual under convexity]
\label{lem:pp-cvx-horizon}
Suppose Assumptions~\ref{ass:set conditions}, \ref{ass:lower_smoothness}, \ref{ass:lower_gap}, and~\ref{ass:convex_inner} hold, and let $y_t(x)$ be the iterates of~\eqref{eq:inner_pp} with $b=\beta L^G_{yy}>0$. Then, for every $x\in\mathcal X$ and every integer $M\ge1$,
\begin{equation}
\label{eq:pp-cvx-final}
\|\nabla_yG(x,y_M(x))\|^2\le\frac{D^G_w}{\beta M}.
\end{equation}
Consequently, if $\epsilon_y>0$ and $M\ge M^{\mathrm{cvx}}_{\mathrm{PP}}(b)$, then $\|\nabla_yG(x,y_M(x))\|\le\epsilon_y$ for every $x\in\mathcal X$.
\end{lemma}

The proof is given in Appendix~\ref{app:proof_cvx_pp_residual}. Here, two convexity effects combine: first, each proximal step decreases $G(x,\cdot)$ by at least $\beta\|\nabla_yG(x,y_{t+1}(x))\|^2$, instead of the $\beta(1-b/2)$ factor available without convexity. Second, the gradient norms are non-increasing along the proximal iteration. Thus, the certified horizon satisfies $bM^{\mathrm{cvx}}_{\mathrm{PP}}(b)\ge c_G$ and $bM^{\mathrm{cvx}}_{\mathrm{PP}}(b)<c_G+b$, but for gradient descent $bM^{\mathrm{cvx}}(b)\ge c_G/(1-b/2)$, which equals $2c_G$ at $b=1$.

\paragraph{Response and Jacobian sensitivity.}
Under Assumption~\ref{ass:convex_inner}, the linearized resolvent $(I+\beta\nabla^2_{yy}G)^{-1}$ in~\eqref{eq:pp_jacobian_recursion} has norm at most $1$ for every $\beta>0$, rather than $(1-b)^{-1}$. We can bring the same explicit-step bounds of Lemma~\ref{lem:cvx-response} but for every $b>0$.

\begin{lemma}[Proximal response and Jacobian bounds under convexity]
\label{lem:pp-cvx-response}
Suppose Assumptions~\ref{ass:set conditions}, \ref{ass:lower_smoothness}, and~\ref{ass:convex_inner} hold for the iterates of~\eqref{eq:inner_pp}, $y_0$ is independent of $x$, and $b=\beta L^G_{yy}>0$. Then, for every integer $M\ge1$, $y_M$ is differentiable and
\[
\operatorname{Lip}_{\mathcal X}(y_M)\le R_GbM,\qquad\sup_{x\in\mathcal X}\|J_M(x)\|\le R_GbM,
\]
and $\|J_M(x_1)-J_M(x_2)\|\le A^G_JbM(1+bM)^2\|x_1-x_2\|$ for all $x_1,x_2\in\mathcal X$.
\end{lemma}

The proof is given in Appendix~\ref{app:proof_cvx_pp_response_jacobian}. Unlike Lemma~\ref{lem:pp-jac}, the constant is $1$ rather than $C_J=6$, because the resolvent is nonexpansive.

\begin{theorem}[Proximal smoothness under convexity]
\label{thm:pp-cvx-smoothness}
Under the assumptions of Lemma~\ref{lem:pp-cvx-response}, suppose additionally that Assumption~\ref{ass:upper_smoothness} holds. Then, for every $b>0$ and every integer $M\ge1$, $H_M$ has a Lipschitz continuous gradient on $\mathcal X$ with $L_{H_M}\le\ell_{\rm cvx}(M,b))$, the right-hand side of~\eqref{eq:cvx-smoothness}.
\end{theorem}

The proof is given in Appendix~\ref{app:proof_cvx_pp_smoothness}; it is the proof of Theorem~\ref{thm:cvx-smoothness} with Lemma~\ref{lem:pp-cvx-response} in place of Lemma~\ref{lem:cvx-response}.

\paragraph{Total budget.}
For $b>0$, set $M=M^{\mathrm{cvx}}_{\mathrm{PP}}(b)$ and $\ell=\ell_{\rm cvx}(M,b)$, run~\eqref{eq:outer_gd} for $K=\max\{1,\lceil2\Delta_x\ell/\epsilon_x^2\rceil\}$ iterations, and denote the proximal-step count by $N^{\mathrm{cvx}}_{\mathrm{PP}}(b):=KM^{\mathrm{cvx}}_{\mathrm{PP}}(b)$.

\begin{theorem}[Proximal complexity under convexity]
\label{thm:pp-cvx-complexity}
With the assumptions of Lemma~\ref{lem:pp-cvx-horizon} and Theorem~\ref{thm:pp-cvx-smoothness}, and assume $\epsilon_x,\epsilon_y>0$ and $b>0$. Then, the parameter choices above yield an iterate $x_{\mathrm{out}}\in\{x_0,\ldots,x_{K-1}\}$ satisfying
\[
\mathcal D_\ell H_M(x_{\mathrm{out}})\le\epsilon_x^2,\qquad\|\nabla_yG(x_{\mathrm{out}},y_M(x_{\mathrm{out}}))\|\le\epsilon_y,
\]
with $N^{\mathrm{cvx}}_{\mathrm{PP}}(b)\le\bigl(1+2\Delta_x\ell/\epsilon_x^2\bigr)M^{\mathrm{cvx}}_{\mathrm{PP}}(b)$.
\end{theorem}

The proof is given in Appendix~\ref{app:proof_cvx_pp_complexity}.

\paragraph{Stepsize selection.}
Both the horizon and the smoothness bound depend on $b$ through the product $bM$, and the horizon forces $bM\ge c_G$. Increasing $b$ decreases $M$, while $bM$ remains at least $c_G$, until the horizon reaches the minimum value $M=1$. The choice $b=c_G$ give the exact $M=1$ and $bM=c_G$.

\begin{proposition}[Proximal stepsize choice under convexity]
\label{prop:pp-cvx-stepsize}
Under the assumptions of Theorem~\ref{thm:pp-cvx-complexity}:
\begin{enumerate}
\item[(i)] For every $b>0$, $N^{\mathrm{cvx}}_{\mathrm{PP}}(b)\ge\frac{2\Delta_x}{\epsilon_x^2}\mathcal P(c_G)$.
\item[(ii)] Let $c_G\ge1$ and $b=c_G$. Then $M^{\mathrm{cvx}}_{\mathrm{PP}}(c_G)=1$, $\mathcal P(c_G)\le\ell_{\mathrm{cvx}}(1,c_G)\le6\,\mathcal P(c_G)$, and, if $2\Delta_x\ell_{\mathrm{cvx}}(1,c_G)/\epsilon_x^2\ge1$,
\begin{equation}
\label{eq:pp-cvx-rate}
\frac{2\Delta_x}{\epsilon_x^2}\mathcal P(c_G)\le N^{\mathrm{cvx}}_{\mathrm{PP}}(c_G)\le\frac{24\Delta_x}{\epsilon_x^2}\mathcal P(c_G).
\end{equation}
\end{enumerate}
In particular, $b=c_G$ minimizes the proximal-step count $N^{\mathrm{cvx}}_{\mathrm{PP}}(b)$ over all $b>0$ up to an absolute factor $12$.
\end{proposition}

The proof is given in Appendix~\ref{app:proof_cvx_pp_stepsize}. As with Proposition~\ref{prop:gd-lower}, part~(i) is a lower bound on the prescribed count derived from our smoothness bound, not a lower bound for arbitrary algorithms.

\paragraph{Regime partition.}
The envelope is again $\mathcal P(c_G)$, so Lemma~\ref{lem:poly-env} with $s=c_G$ gives the same thresholds~\eqref{eq:poly-thr} and the same scenarios as Theorem~\ref{thm:cvx-exact-partition}. By~\eqref{eq:pp-cvx-rate}, $N^{\mathrm{cvx}}_{\mathrm{PP}}(c_G)\asymp(\Delta_x/\epsilon_x^2)\{L^F_{xx},\,c_GB_{\mathrm{BLO}},\,c_G^3A_{\mathrm{BLO}}\}$ in regimes P, M, and D, respectively, which are different by having one power of $c_G$ fewer than~\eqref{eq:cvx-rates}.

\subsection{Comparison under convexity}
\label{subsec:cvx_compare}

\paragraph{What is the same.} Both inner maps are nonexpansive in the Jacobian recursion, share the smoothness bound $\ell_{\rm cvx}(M,b)$ in the product $bM$, and require $bM\gtrsim c_G$ for a final-iterate certificate. So both are governed by the same envelope $\mathcal P(c_G)$ and the same partition (Lemma~\ref{lem:poly-env} with $s=c_G$). This is different from the nonconvex case, where Proposition~\ref{prop:pp-lower} shows that the proximal reduced cost never falls below the explicit one at equal $b$. Under convexity, for the same $b\in(0,1]$, the proximal horizon $\left\lceil \frac{c_G}{b}\right\rceil$ does not exceed the explicit horizon $\left\lceil \frac{c_G}{b(1-b/2)}\right\rceil$. As a result, the quantity $bM$, which also implies that $\ell\_{\mathrm{cvx}}$, is no larger for the proximal method/ So the proximal bounds are never worse than the explicit ones at equal stepsize.

\paragraph{What is different.} The explicit method is restricted to $b\le1$, so its count is $N^{\mathrm{cvx}}(1)\asymp(\Delta_x/\epsilon_x^2)c_G\mathcal P(c_G)$ gradient steps. The proximal method allows $b=c_G$, and its count becomes $N^{\mathrm{cvx}}_{\mathrm{PP}}(c_G)\asymp(\Delta_x/\epsilon_x^2)\mathcal P(c_G)$ proximal steps. The two counts are in different units. At $b=c_G$, each subproblem~\eqref{eq:inner_pp} is $(1/\beta)$-strongly convex and $(L^G_{yy}+1/\beta)$-smooth, i.e., has condition number $1+c_G$. Solving it by a gradient method costs roughly $c_G$ gradient steps per proximal step, and the Jacobian~\eqref{eq:pp_jacobian_recursion} then requires a linear solve with $I+\beta\nabla^2_{yy}G$. Our analysis assumes exact proximal steps and exact Jacobians, so it does not account for this cost. Therefore, the factor $c_G$ improvement of the proximal method results in a reduction in the number of proximal steps. This does not necessarily imply a reduction in the number of gradient evaluations, since solving one proximal subproblem may itself require multiple gradient evaluations.

\section{Strongly convex lower level}
\label{sec:strongly_convex_case}
In this section, we are going to replace the convex condition by the strongly convex case, which will results in two consequences. First, the propagation matrices of both inner maps become strict contractions, which gives response and Jacobian bounds independent of the inner horizon $M$. Second, when the exact lower-level minimizer lies in the interior, the final inner iterate reaches the raw-gradient accuracy target within a number of iterations that depends logarithmically on the required accuracy.

\begin{assumption}[Lower-level strong convexity]
\label{ass:strong_convexity}
There exists $\alpha>0$ such that
\[
\nabla^2_{yy}G(x,y)\succeq\alpha I
\]
for every $(x,y)\in\mathcal U$.
\end{assumption}

Under Assumptions~\ref{ass:lower_smoothness} and~\ref{ass:strong_convexity}, we define
\begin{equation}
\label{eq:strong-convexity-constants}
\kappa_G:=\frac{L^G_{yy}}{\alpha}\ge1,\qquad\rho:=1-\beta\alpha=1-\frac{b}{\kappa_G}\in[0,1),\qquad R_\alpha:=\frac{L^G_{yx}}{\alpha}=\kappa_GR_G.
\end{equation}
In this section, $\rho$ is the contraction factor of~\eqref{eq:inner_gd}, not the proximal growth factor of~\eqref{eq:rho-omega}. The condition number $\kappa_G$ controls both the contraction and response sensitivity. The $c_G$ for describing initialization and accuracy does not completely disappear, but it appears in the inner horizon only logarithmically by $\log(\kappa_Gc_G)$.

\subsection{Gradient descent: contractive dynamics and smoothness}
\label{subsec:sc_gd_smoothness}
Strong convexity gives the following uniform sensitivity bounds for the unrolled response.

\begin{lemma}[Contractive response and Jacobian bounds]
\label{lem:sc-contract}
Suppose Assumptions~\ref{ass:set conditions}, \ref{ass:lower_smoothness}, and~\ref{ass:strong_convexity} hold. Let $y_0$ be independent of $x$ and $0<\beta\le1/L^G_{yy}$. Then, for every integer horizon $M\ge1$, the response map $y_M$ is differentiable and satisfies
\[
\operatorname{Lip}_{\mathcal X}(y_M)\le R_\alpha,\qquad\sup_{x\in\mathcal X}\|J_M(x)\|\le R_\alpha,
\]
and for all $x_1,x_2\in\mathcal X$,
\begin{equation}
\label{eq:sc-jaclip-exact}
\|J_M(x_1)-J_M(x_2)\|\le\frac{\bar L_2^G}{\alpha}(1+R_\alpha)^2\|x_1-x_2\|\le4\kappa_G^3A_J^G\|x_1-x_2\|.
\end{equation}
\end{lemma}

These bounds are independent of $M$. In each sensitivity recursion, the influence of a perturbation introduced at a given inner step decreases geometrically over the remaining iterations. As a result, the total accumulated effect remains bounded independently of $M$. Combining Lemma~\ref{lem:sc-contract} with Lemma~\ref{lem:smoothness_transfer}, define
\begin{equation}
\label{eq:sc-constant}
\widehat L^{\mathrm{sc}}:=L^F_{xx}+(L^F_{xy}+L^F_{yx})R_\alpha+L^F_{yy}R_\alpha^2+L_y^{0,F}\frac{\bar L_2^G}{\alpha}(1+R_\alpha)^2.
\end{equation}

\begin{theorem}[Strongly-convex case smoothness]
\label{thm:sc-smoothness}
Under the assumptions of Lemma~\ref{lem:sc-contract}, suppose additionally that Assumption~\ref{ass:upper_smoothness} holds. Then, for every integer horizon $M\ge1$, $H_M$ has a Lipschitz continuous gradient on $\mathcal X$, with
\begin{equation}
\label{eq:sc-smooth-exact}
L_{H_M}\le\widehat L^{\mathrm{sc}},
\end{equation}
where $\widehat L^{\mathrm{sc}}$ is independent of $M$ and $b$.
\end{theorem}

The proof is given in Appendix~\ref{app:proof_sc_smoothness}. To compare with the general bilevel envelope, we define
\[
\mathcal G^{\mathrm{sc}}:=L^F_{xx}+\kappa_GB_{\mathrm{BLO}}+\kappa_G^3A_{\mathrm{BLO}}.
\]
The comparison $\widehat L^{\mathrm{sc}}\le4\mathcal G^{\mathrm{sc}}\le12\,\mathcal P(\kappa_G)$ in~\eqref{eq:sc-smooth-simple}, is given in the same appendix, which shows that the smoothness bound is polynomial in the lower-level condition number $\kappa_G$ and uniform in the inner horizon $M$.

\subsection{Gradient descent: logarithmic horizon and budget}
\label{subsec:sc_gd_budget}

In the nonconvex setting, Lemma~\ref{lem:gd-horizon} can only guarantee a best-inner-iterate residual, and the horizon $M(b)=c_G/(b(1-b/2))$ is linear in $c_G$. Strong convexity on the closed convex set $\mathcal Y$ guarantees that the constrained lower-level minimizer exists and is unique.

\begin{lemma}[Exact lower-level response]
\label{lem:sc-exact-response}
Suppose $\mathcal Y$ is nonempty, closed, and convex. If for every relevant $x$, the function $G(x,\cdot)$ is continuous and $\alpha$-strongly convex on $\mathcal Y$, with $\alpha>0$, then the exact response
\[
y^\star(x):=\arg\min_{y\in\mathcal Y}G(x,y)
\]
exists and is unique.
\end{lemma}

The proof is given in Appendix~\ref{app:proof_sc_exact_response}. Existence and uniqueness do not imply interiority, so we assume separately.

\begin{assumption}[Interior exact lower-level response]
\label{ass:interior_exact_response}
For every $x$ in the open neighborhood of $\mathcal X$ used in Assumptions~\ref{ass:upper_smoothness}--\ref{ass:lower_smoothness}, the exact response satisfies
\[
y^\star(x)\in\operatorname{int}\mathcal Y.
\]
\end{assumption}

By first-order optimality, this condition implies $\nabla_yG(x,y^\star(x))=0$. For $\epsilon_y>0$, we define the sufficient integer number of steps
\begin{equation}
\label{eq:sc-horizon-safe}
M^{\mathrm{sc}}(b):=\max\left\{1,\left\lceil\frac{\kappa_G}{2b}\log_+(2\kappa_Gc_G)\right\rceil\right\},
\end{equation}
where $\log_+(u):=\log(\max\{1,u\})$ for $u\ge0$.

\begin{lemma}[Final-iterate residual and number of steps]
\label{lem:sc-horizon}
Suppose Assumptions~\ref{ass:set conditions}, \ref{ass:lower_smoothness}, \ref{ass:lower_gap}, \ref{ass:strong_convexity}, and~\ref{ass:interior_exact_response} hold. Let $\epsilon_y>0$ and $b=\beta L^G_{yy}\in(0,1]$. Assume the lower-level smoothness and curvature bounds hold on the segments joining $y^\star(x)$ to the inner iterates. If the integer horizon satisfies $M\ge M^{\mathrm{sc}}(b)$, then for every $x\in\mathcal X$,
\[
\|\nabla_yG(x,y_M(x))\|\le\epsilon_y.
\]
\end{lemma}

The proof is given in Appendix~\ref{app:proof_sc_horizon}; it also shows $\|y_t(x)-y^\star(x)\|\le\rho^tD_0$ with $D_0:=\sqrt{2D^G_w/\alpha}$. For fixed problem constants and large accuracy demand,
\[
M^{\mathrm{sc}}(b)=O\!\left(\frac{\kappa_G}{b}\log(\kappa_Gc_G)\right)=O\!\left(\frac{\kappa_G}{b}\log\frac1{\epsilon_y}\right).
\]
Thus, the dependence on $\epsilon_y$ improves from $O(\epsilon_y^{-2})$ in~\eqref{eq:Mb} to logarithmic when $\kappa_G$ and the remaining problem data are fixed.

\paragraph{Outer convergence and total budget.}
Theorem~\ref{thm:sc-smoothness} removes the tradeoff responsible for the three-candidate rule~\eqref{eq:cand-select} in the general analysis. Since $\widehat L^{\mathrm{sc}}$ is independent of $b$ and $M$, the outer iteration count is also independent of $b$, and within the derived worst-case bound the stepsize affects the total budget only through $M^{\mathrm{sc}}(b)$. Fix $\epsilon_x,\epsilon_y>0$. For each $b\in(0,1]$, set
\[
\beta=\frac{b}{L^G_{yy}},\qquad M=M^{\mathrm{sc}}(b),\qquad\ell=\widehat L^{\mathrm{sc}}>0.
\]
Let $\Delta_x\ge0$ bound $H_M(x_0)-\inf_{x\in\mathcal X}H_M(x)$; for comparisons across $b$, use a common bound $\Delta_x$ valid for all compared objectives. Run the projected outer uodate~\eqref{eq:outer_gd} for
\begin{equation}
\label{eq:sc-outer-horizon}
K=\max\left\{1,\left\lceil\frac{2\Delta_x\widehat L^{\mathrm{sc}}}{\epsilon_x^2}\right\rceil\right\}
\end{equation}
iterations, and define $N^{\mathrm{sc}}(b):=KM^{\mathrm{sc}}(b)$.

\begin{theorem}[Complexity under lower-level strong convexity]
\label{thm:sc-complexity}
Suppose the assumptions of Theorem~\ref{thm:sc-smoothness} and Lemma~\ref{lem:sc-horizon} hold. Then the parameter choices above yield an iterate $x_{\mathrm{out}}\in\{x_0,\ldots,x_{K-1}\}$ satisfying
\[
\mathcal D_\ell H_M(x_{\mathrm{out}})\le\epsilon_x^2,\qquad\|\nabla_yG(x_{\mathrm{out}},y_M(x_{\mathrm{out}}))\|\le\epsilon_y,
\]
with total inner-gradient count bounded by
\begin{equation}
\label{eq:sc-budget-safe}
N^{\mathrm{sc}}(b)\le\left(1+\frac{2\Delta_x\widehat L^{\mathrm{sc}}}{\epsilon_x^2}\right)\frac{\kappa_G}{b}\left[1+\log_+(2\kappa_Gc_G)\right].
\end{equation}
\end{theorem}

The proof is given in Appendix~\ref{app:proof_sc_complexity}. With a common gap bound $\Delta_x$, the outer horizon $K$ is independent of $b$, while $M^{\mathrm{sc}}(b)$ is nonincreasing in $b$. Thus, the endpoint choice
\begin{equation}
\label{eq:sc-parameter-choice}
b^{\mathrm{sc}}=1,\qquad\beta^{\mathrm{sc}}=\frac1{L^G_{yy}}
\end{equation}
minimizes this prescribed budget; integer rounding may permit other minimizing stepsizes. Write $N^{\star,\mathrm{sc}}:=N^{\mathrm{sc}}(1)$. If $2\Delta_x\widehat L^{\mathrm{sc}}/\epsilon_x^2\ge1$, Appendix~\ref{app:proof_sc_complexity} gives the simplified endpoint bound
\begin{equation}
\label{eq:sc-rate-main}
N^{\star,\mathrm{sc}}\lesssim\frac{\Delta_x}{\epsilon_x^2}\kappa_G\bigl[1+\log_+(2\kappa_Gc_G)\bigr]\mathcal P(\kappa_G),
\end{equation}

\subsection{From unrolled to exact-objective stationarity}
\label{subsec:sc_transfer}

Under Assumption~\ref{ass:interior_exact_response}, the exact response is now characterized by the unconstrained stationarity equation $\nabla_yG(x,y^\star(x))=0$. The uniform positive definiteness in Assumption~\ref{ass:strong_convexity}  allows us to use the implicit-function theorem, and the exact objective $H(x)=F(x,y^\star(x))$ of~\eqref{eq:bilevel_exact} becomes well defined and differentiable. Without the strong convexity, $H$ may fail to be well defined (Remark~\ref{rem:HM_vs_H_stationarity}). With $D_0=\sqrt{2D^G_w/\alpha}$, we define
\begin{equation}
\label{eq:transfer-constant}
\Theta_{\mathrm{sc}}:=(L^F_{xy}+R_\alpha L^F_{yy})D_0+L_y^{0,F}R_\alpha+\frac{2e}{\alpha}L_y^{0,F}\bar L_2^G(1+R_\alpha)D_0.
\end{equation}
Throughout this subsection, the derivative and curvature bounds are assumed to hold on the segments joining the inner iterates to the exact response.

\begin{proposition}[Gradient transfer to the exact objective]
\label{prop:sc-transfer}
Under the assumptions of Lemma~\ref{lem:sc-horizon}, suppose additionally that Assumption~\ref{ass:upper_smoothness} holds. Then $H$ is continuously differentiable and, for every integer horizon $M\ge1$,
\begin{equation}
\label{eq:transfer-geometric}
\|\nabla H(x)-\nabla H_M(x)\|\le\Theta_{\mathrm{sc}}\exp\left(-\frac{bM}{2\kappa_G}\right)\qquad(x\in\mathcal X).
\end{equation}
\end{proposition}

The proof is given in Appendix~\ref{app:proof_sc_transfer}. The bound accounts for both the response error and the Jacobian error, including the factor $L_y^{0,F}$ arising from the upper-level objective. For $\epsilon_{\rm tr}>0$, define
\begin{equation}
\label{eq:transfer-horizon}
M^{\mathrm{tr}}(\delta;b):=\max\left\{1,\left\lceil\frac{2\kappa_G}{b}\log_+\left(\frac{\Theta_{\mathrm{sc}}}{\epsilon_{\rm tr}}\right)\right\rceil\right\}.
\end{equation}

\begin{corollary}[Explicit horizon]
\label{cor:sc-transfer}
Under the assumptions of Proposition~\ref{prop:sc-transfer}, if $\delta>0$ and the integer horizon satisfies $M\ge M^{\mathrm{tr}}(\delta;b)$, then
\[
\|\nabla H(x)-\nabla H_M(x)\|\le \epsilon_{\rm tr}
\qquad\text{for every }x\in\mathcal X.
\]
\end{corollary}

The proof is given in Appendix~\ref{app:sc-corollary}. In particular, running Theorem~\ref{thm:sc-complexity} with $M\ge\max\{M^{\mathrm{sc}}(b),M^{\mathrm{tr}}(\delta;b)\}$ controls the gradient of $H$ at $x_{\mathrm{out}}$ up to $\delta$; in the unconstrained case, $\|\nabla H(x_{\mathrm{out}})\|\le\epsilon_x+\epsilon_{\rm tr}$.

\subsection{Proximal point}
\label{subsec:sc_pp}

We now replace~\eqref{eq:inner_gd} by~\eqref{eq:inner_pp}. Under Assumption~\ref{ass:strong_convexity}, the subproblem is $(1/\beta+\alpha)$-strongly convex for every $\beta>0$, so every $b>0$ is admissible, and the linearized resolvent in~\eqref{eq:pp_jacobian_recursion} is a contraction with factor
\[
\bigl\|\bigl(I+\beta\nabla^2_{yy}G\bigr)^{-1}\bigr\|\le\frac1{1+\beta\alpha}=\Bigl(1+\frac{b}{\kappa_G}\Bigr)^{-1}<1\qquad\text{for every }b>0.
\]
As in Section~\ref{subsec:cvx_pp}, counts refer to exact proximal steps.

\paragraph{Contraction and smoothness.}
The sensitivity bounds of Lemma~\ref{lem:sc-contract} are the same for the proximal iterates, but now we apply it for every $b>0$.

\begin{lemma}[Proximal contractive response and Jacobian bounds]
\label{lem:pp-sc-contract}
Suppose Assumptions~\ref{ass:set conditions}, \ref{ass:lower_smoothness}, and~\ref{ass:strong_convexity} hold for the iterates of~\eqref{eq:inner_pp}, $y_0$ is independent of $x$, and $b>0$. Then, for every integer $M\ge1$, $y_M$ is differentiable,
\[
\operatorname{Lip}_{\mathcal X}(y_M)\le R_\alpha,\qquad\sup_{x\in\mathcal X}\|J_M(x)\|\le R_\alpha,
\]
and $J_M$ satisfies~\eqref{eq:sc-jaclip-exact}.
\end{lemma}

\begin{theorem}[Proximal smoothness under strong convexity]
\label{thm:pp-sc-smoothness}
Under the assumptions of Lemma~\ref{lem:pp-sc-contract}, suppose additionally that Assumption~\ref{ass:upper_smoothness} holds. Then, for every $b>0$ and every integer $M\ge1$, $L_{H_M}\le\widehat L^{\mathrm{sc}}$.
\end{theorem}

The proofs are given in Appendices~\ref{app:proof_sc_pp_response_jacobian} and~\ref{app:proof_sc_pp_smoothness}. The proximal smoothness bound has the same horizon- and stepsize-independent constant as for the gradient descent case.

\paragraph{Inner progress.}
The distance to $y^\star(x)$ contracts by $(1+b/\kappa_G)^{-1}$ per proximal step. For $\epsilon_y>0$ and $b>0$, define
\begin{equation}
\label{eq:pp-sc-horizon}
M^{\mathrm{sc}}_{\mathrm{PP}}(b):=\max\left\{1,\left\lceil\frac{\log_+(2\kappa_Gc_G)}{2\log(1+b/\kappa_G)}\right\rceil\right\}.
\end{equation}

\begin{lemma}[Proximal final-iterate residual under strong convexity]
\label{lem:pp-sc-horizon}
Suppose Assumptions~\ref{ass:set conditions}, \ref{ass:lower_smoothness}, \ref{ass:lower_gap}, \ref{ass:strong_convexity}, and~\ref{ass:interior_exact_response} hold for the iterates of~\eqref{eq:inner_pp}, with the bounds holding on the segments joining $y^\star(x)$ to the iterates. Let $\epsilon_y>0$ and $b>0$. Then $\|y_t(x)-y^\star(x)\|\le(1+b/\kappa_G)^{-t}D_0$ for all $t\ge0$, and if $M\ge M^{\mathrm{sc}}_{\mathrm{PP}}(b)$, then $\|\nabla_yG(x,y_M(x))\|\le\epsilon_y$ for every $x\in\mathcal X$.
\end{lemma}

The proof is given in Appendix~\ref{app:proof_sc_pp_residual}. Since $\log(1+u)\ge u/2$ for $u\in[0,1]$, for $b\le\kappa_G$ we have $M^{\mathrm{sc}}_{\mathrm{PP}}(b)\le\max\{1,\lceil(\kappa_G/b)\log_+(2\kappa_Gc_G)\rceil\}$, at most about twice $M^{\mathrm{sc}}(b)$. Moreover, $M^{\mathrm{sc}}_{\mathrm{PP}}(b)=1$ as soon as
\begin{equation}
\label{eq:pp-sc-one-step}
b\ge\kappa_G\Bigl(\sqrt{2\kappa_Gc_G}-1\Bigr).
\end{equation}

\paragraph{Total budget.}
Since $\widehat L^{\mathrm{sc}}$ is independent of $b$, the outer horizon $K$ of~\eqref{eq:sc-outer-horizon} is also the proximal outer horizon. For $b>0$, set $M=M^{\mathrm{sc}}_{\mathrm{PP}}(b)$, $\ell=\widehat L^{\mathrm{sc}}$, and let the proximal-step count by $N^{\mathrm{sc}}_{\mathrm{PP}}(b):=KM^{\mathrm{sc}}_{\mathrm{PP}}(b)$.

\begin{theorem}[Proximal complexity under strong convexity]
\label{thm:pp-sc-complexity}
Suppose the assumptions of Theorem~\ref{thm:pp-sc-smoothness} and Lemma~\ref{lem:pp-sc-horizon} hold. Then the parameter choices above give an iterate $x_{\mathrm{out}}\in\{x_0,\ldots,x_{K-1}\}$ with $\mathcal D_\ell H_M(x_{\mathrm{out}})\le\epsilon_x^2$ and $\|\nabla_yG(x_{\mathrm{out}},y_M(x_{\mathrm{out}}))\|\le\epsilon_y$, and
\[
N^{\mathrm{sc}}_{\mathrm{PP}}(b)\le\left(1+\frac{2\Delta_x\widehat L^{\mathrm{sc}}}{\epsilon_x^2}\right)M^{\mathrm{sc}}_{\mathrm{PP}}(b).
\]
Under~\eqref{eq:pp-sc-one-step}, $N^{\mathrm{sc}}_{\mathrm{PP}}(b)=K$, and if $2\Delta_x\widehat L^{\mathrm{sc}}/\epsilon_x^2\ge1$,
\begin{equation}
\label{eq:pp-sc-rate}
\frac{2\Delta_x}{\epsilon_x^2}\max\bigl\{L^F_{xx},\kappa_GB_{\mathrm{BLO}}\bigr\}\le N^{\mathrm{sc}}_{\mathrm{PP}}(b)\le\frac{48\Delta_x}{\epsilon_x^2}\mathcal P(\kappa_G).
\end{equation}
\end{theorem}

The proof is given in Appendix~\ref{app:proof_sc_pp_complexity}.

\paragraph{Exact-objective transfer.}
The transfer bound also holds for the proximal response, with the geometric factor of the proximal contraction.

\begin{proposition}[Proximal gradient transfer]
\label{prop:pp-sc-transfer}
Under the assumptions of Lemma~\ref{lem:pp-sc-horizon}, suppose additionally that Assumption~\ref{ass:upper_smoothness} holds. Then, for every $b>0$ and every integer $M\ge1$,
\begin{equation}
\label{eq:pp-transfer-geometric}
\|\nabla H(x)-\nabla H_M(x)\|\le\Theta_{\mathrm{sc}}\Bigl(1+\frac{b}{\kappa_G}\Bigr)^{-M/2}\qquad(x\in\mathcal X).
\end{equation}
\end{proposition}

The proof is given in Appendix~\ref{app:proof_sc_pp_gradient_transfer}. For $b\le\kappa_G$, $(1+b/\kappa_G)^{-M/2}\le\exp(-bM/(4\kappa_G))$, so the proximal rate is at most a factor $2$ slower in the exponent than~\eqref{eq:transfer-geometric} at equal $b$. For large $b$ it is much faster, and as $b\to\infty$ a single proximal step approaches $y^\star(x)$ and its Jacobian approaches $J^\star(x)$.

\subsection{Comparison under strong convexity}
\label{subsec:sc_compare}

Both inner maps give the same smoothness constant $\widehat L^{\mathrm{sc}}$, hence they are the same outer horizon $K$ and the same coefficient scale $\mathcal P(\kappa_G)$; they differ only in the inner horizon. For gradient descent, $b\le1$ and the horizon is $M^{\mathrm{sc}}(1)\approx\frac{\kappa_G}{2}\log(2\kappa_Gc_G)$ gradient steps. For the proximal method, at equal $b\le1$ the certified horizon is at most about twice as long, because $(1+b/\kappa_G)^{-1}\ge1-b/\kappa_G$. However, the proximal method admits $b\ge\kappa_G(\sqrt{2\kappa_Gc_G}-1)$, for which one proximal step suffices. The factor $\kappa_G[1+\log_+(2\kappa_Gc_G)]$ in~\eqref{eq:sc-budget-safe} then disappears from the count in~\eqref{eq:pp-sc-rate}. As in Section~\ref{subsec:cvx_compare}, this is a statement about proximal-oracle calls. For such $b$, the subproblem~\eqref{eq:inner_pp} has condition number $(L^G_{yy}+1/\beta)/(\alpha+1/\beta)$, which tends to $\kappa_G$, and solving it is as hard as solving the lower-level problem itself. In the limit $b\to\infty$, the proximal step tends to exact lower-level minimization, and its Jacobian tends to the implicit-differentiation Jacobian $J^\star(x)$. Proximal unrolling interpolates between explicit unrolling ($b\le1$) and implicit differentiation ($b\to\infty$), with the same smoothness constant in the whole process.

\section{Extension: Min–max special case}
\label{sec:minmax_reduction}

This section specializes the bilevel theory to the nonconvex--nonconcave min--max problem, in which a single function governs both levels. We first show that the reduction is exact at the level of trajectories, Jacobians, and constants, and then record the resulting specializations of Sections~\ref{sec:gd}--\ref{sec:strongly_convex_case}. The specialization also shows how the two-function formulation separates features intrinsic to bilevel optimization from those that arise only from the identity $G=-F$.

\subsection{Reduction to the min--max problem}
\label{subsec:minmax_reduction}

Consider the min--max problem
\begin{equation}
\label{eq:minmax_problem}
\min_{x\in\mathcal X}\max_{y\in\mathcal Y}f(x,y),\qquad \phi(x):=\max_{y\in\mathcal Y}f(x,y),
\end{equation}
with $f$ twice continuously differentiable, and the standard unrolling algorithm: $M$ steps of inner gradient ascent
\begin{equation}
\label{eq:inner_ga}
y_{t+1}(x)=y_t(x)+\beta\nabla_yf\bigl(x,y_t(x)\bigr),\qquad t=0,\dots,M-1,
\end{equation}
followed by projected outer gradient descent over $\mathcal X$ on the unrolled objective
\begin{equation}
\label{eq:minmax_unrolled}
\widehat h_M(x):=f\bigl(x,y_M(x)\bigr).
\end{equation}
The min--max constants are those of the original analysis:
\begin{equation}
\label{eq:minmax_constants}
L_{xx},\quad L_{yx},\quad L_{yy},\quad L^0_y:=\sup_{x,y}\|\nabla_yf(x,y)\|,\quad\bar L_2:=\max\bigl\{L^{yxx}_2,L^{yxy}_2,L^{yyy}_2\bigr\},
\end{equation}
together with the inner gap $D_w:=\sup_x\bigl(\max_yf(x,y)-f(x,y_0)\bigr)$, the difficulty parameter $c:=D_wL_{yy}/\epsilon_y^2$, and the two coefficient scales
\begin{equation}
\label{eq:minmax_BA}
B:=\frac{2L_{yx}^2}{L_{yy}},\qquad A:=L^0_y\,\frac{\bar L_2}{L_{yy}}\max\left\{1,\left(\frac{L_{yx}}{L_{yy}}\right)^2\right\}.
\end{equation}
The min--max problem is obtained from the bilevel formulation by the identification
\begin{equation}
\label{eq:minmax_identification}
F(x,y):=f(x,y),\qquad G(x,y):=-f(x,y).
\end{equation}
Indeed, whenever the inner optimum is achieved, $\arg\min_{y\in\mathcal Y}G(x,y)=\arg\max_{y\in\mathcal Y}f(x,y)$, and every selection from this set gives $H(x)=\phi(x)$. The identification also preserves the finite inner trajectory, its derivatives, and the constants used in the complexity analysis.

\begin{lemma}[Exactness of the reduction]
\label{lem:minmax_identification}
Assume that $f$ satisfies the differentiability and uniform derivative bounds underlying~\eqref{eq:minmax_constants}, with $L_{yy}>0$ and $D_w<\infty$. Under~\eqref{eq:minmax_identification}, use the same fixed initialization $y_0$, independent of $x$, the same stepsize $0<\beta\le1/L_{yy}$, and the same integer horizon $M\ge1$. Assume that the inner iterates remain in the domain on which these bounds hold, as required by Assumption~\ref{ass:set conditions}. Use the same domains, norms, and corresponding derivative bounds to define the bilevel and min--max constants. Then the following identities hold:
\begin{enumerate}
\item[(i)] \textbf{Trajectories, objectives, and inner accuracy.} For every $x\in\mathcal X$, the gradient-descent recursion~\eqref{eq:inner_gd} and the gradient-ascent recursion~\eqref{eq:inner_ga} generate identical iterates for $t=0,\ldots,M$. In particular, $H_M(x)=\widehat h_M(x)$, and the inner criterion~\eqref{eq:inner_accuracy} is equivalent to $\min_{0\le t<M}\|\nabla_yf(x,y_t(x))\|\le\epsilon_y$.
\item[(ii)] \textbf{Jacobian and hypergradient.} Writing $J_t(x)=\partial y_t(x)/\partial x$, the derivative recursion and the outer gradient are
\[
J_{t+1}(x)=\bigl(I+\beta\nabla^2_{yy}f(x,y_t(x))\bigr)J_t(x)+\beta\nabla^2_{yx}f(x,y_t(x)),\qquad J_0(x)=0,
\]
for $0\le t<M$,
and $\nabla H_M(x)=\nabla\widehat h_M(x)=\nabla_xf(x,y_M(x))+J_M(x)^\top\nabla_yf(x,y_M(x))$.
\item[(iii)] \textbf{Constants and normalized parameters.} The constants in Assumptions~\ref{ass:upper_smoothness}--\ref{ass:lower_gap} satisfy
\begin{equation}
\label{eq:minmax_dictionary}
\begin{aligned}
L^F_{xx}&=L_{xx}, & L^F_{xy}=L^F_{yx}&=L_{yx}, & L^F_{yy}&=L_{yy},\\
L^{0,F}_y&=L^0_y, & L^G_{yy}&=L_{yy}, & L^G_{yx}&=L_{yx},\\
\bar L^G_2&=\bar L_2, & D^G_w&=D_w.
\end{aligned}
\end{equation}
For $\epsilon_y>0$, the associated parameters therefore satisfy
\[
b=\beta L_{yy},\qquad R_G=\frac{L_{yx}}{L_{yy}},\qquad c_G=c=\frac{D_wL_{yy}}{\epsilon_y^2},\qquad M(b)=\frac{c}{b(1-b/2)},
\]
and $A_J^G=\frac{\bar L_2}{L_{yy}}\max\bigl\{1,(L_{yx}/L_{yy})^2\bigr\}$, $A=L_y^0A_J^G$. Here $M(b)$ denotes the continuous horizon used in the reduced budget.
\end{enumerate}
\end{lemma}

The proof is given in Appendix~\ref{app:proof_minmax_identification}. In particular, identical outer initializations and outer stepsizes result in identical projected outer iterates, because the two unrolled objectives have the same gradient. The same identification maps the proximal iteration~\eqref{eq:inner_pp} to the proximal-ascent iteration $y_{t+1}(x)=\arg\max_{y\in\mathcal Y}\{f(x,y)-\frac1{2\beta}\|y-y_t(x)\|^2\}$, lower-level convexity (Assumption~\ref{ass:convex_inner}) to concavity of $f(x,\cdot)$, and lower-level $\alpha$-strong convexity (Assumption~\ref{ass:strong_convexity}) to $\alpha$-strong concavity of $f(x,\cdot)$. Under strong concavity, $\kappa_G=L_{yy}/\alpha$ and $R_\alpha=L_{yx}/\alpha$.

\subsection{Recovery of the nonconvex--nonconcave results}
\label{subsec:minmax_recovery}

Substituting~\eqref{eq:minmax_dictionary} into~\eqref{eq:BBLO}--\eqref{eq:ABLO} gives the min--max coefficients:
\begin{equation}
\label{eq:B_recovery}
B_{\mathrm{BLO}}=\bigl(L^F_{xy}+L^F_{yx}\bigr)\frac{L^G_{yx}}{L^G_{yy}}=2L_{yx}\cdot\frac{L_{yx}}{L_{yy}}=\frac{2L_{yx}^2}{L_{yy}}=B,
\end{equation}
which exactly recovers the min--max coupling coefficient, and
\begin{equation}
\label{eq:A_recovery}
A_{\mathrm{BLO}}=L_y^0\frac{\bar L_2}{L_{yy}}\max\left\{1,\left(\frac{L_{yx}}{L_{yy}}\right)^2\right\}+2L^F_{yy}\left(\frac{L^G_{yx}}{L^G_{yy}}\right)^2=A+\frac{2L_{yx}^2}{L_{yy}}=A+B,
\end{equation}
together with $L^F_{xx}=L_{xx}$ and $c_G=c$. The following theorem records the resulting smoothness bound, reduced budget, and regime partition.

\begin{theorem}[Recovery of the min--max results]
\label{thm:minmax_recovery}
Suppose the assumptions of the bilevel smoothness and complexity results hold under~\eqref{eq:minmax_identification}, with the constant dictionary~\eqref{eq:minmax_dictionary}. Let $L_{yy}>0$, $\epsilon_x,\epsilon_y>0$, $c=D_wL_{yy}/\epsilon_y^2>0$, and $b=\beta L_{yy}\in(0,1]$. Then, for every integer horizon $M\ge1$, the unrolled objective $\widehat h_M$ satisfies the following.
\begin{enumerate}
\item[(i)] \textbf{Envelope.} Theorem~\ref{thm:gd-smooth} specializes to
\begin{equation}
\label{eq:minmax_envelope_recovered}
L_{\widehat h_M}\le L_{xx}+B\,(1+b)^M+(A+B)\,(1+b)^{2M-1},
\end{equation}
which upper-bounds the four-term min--max smoothness envelope
\[
L_{xx}+\frac{2L_{yx}^2}{L_{yy}}(1+b)^M+\frac{L_{yx}^2}{L_{yy}}(1+b)^{2M}+A\,(1+b)^{2M-1}
\]
of the original analysis, with the quadratic response term $\frac{L_{yx}^2}{L_{yy}}(1+b)^{2M}\le B(1+b)^{2M-1}$ folded into the dominant coefficient.
\item[(ii)] \textbf{Rates.} Suppose $c\ge1$, and let $N^\star$ be the selected reduced cost of Theorem~\ref{cor:gd-nonconvex} with the same candidates $b^\star_P,b^\star_M,b^\star_D$ as functions of $c$. In the polynomial-dominated regime $L_{xx}\ge(A+B)e^{2c}$,
\[
\frac{\Delta_x}{\epsilon_x^2}L_{xx}c\lesssim N^\star\lesssim\frac{\Delta_x}{\epsilon_x^2}L_{xx}c^{3/2},
\]
and $N^\star\asymp(\Delta_x/\epsilon_x^2)L_{xx}c$ if, in addition, $B\,2^{2c}\le L_{xx}$ and $(A+B)\,2^{4c-1}\le L_{xx}$. In the dominant-exponential regime $(A+B)e^{2c}\ge L_{xx}$,
\[
N^\star\asymp\frac{\Delta_x}{\epsilon_x^2}(A+B)\,c^{3/2}e^{2c}.
\]
\item[(iii)] \textbf{Classifier.} Suppose $L_{xx},A,B>0$. The envelope $\max\{L_{xx},Be^c,(A+B)e^{2c}\}$ has pairwise crossing thresholds
\[
c_{12}=\log\frac{L_{xx}}{B},\qquad c_{23}=\log\frac{B}{A+B}<0,\qquad c_{13}=\frac12\log\frac{L_{xx}}{A+B}.
\]
On $c>0$, the exact partition of Theorem~\ref{thm:gd-partition} specializes to
\[
\mathrm P:\ 0<c\le c_{13},\qquad \mathrm M:\ \varnothing,\qquad \mathrm D:\ c>\max\{0,c_{13}\}.
\]
\end{enumerate}
\end{theorem}

The proof is given in Appendix~\ref{app:proof_minmax_recovery}. The specialization preserves the unrolled objective, its gradient, and the projected outer stationarity guarantee. The complexity statements concern the continuous reduced budget; integer implementation follows the ceiling comparison of Section~\ref{sec:gd-candidates}. Although the moderate-exponential regime is empty in this specialization, because $A_{\mathrm{BLO}}=A+B\ge B$ (with $A>0$), the candidate selection rule still compares all three candidates. Note that $c_{12}$ coincides with the original min--max threshold, while $c_{23}$ and $c_{13}$ are the original thresholds shifted downward by $\log(1+B/A)$ and $\frac12\log(1+B/A)$, respectively, because the quadratic response term is folded into $A_{\mathrm{BLO}}$.

\subsection{Other inner maps and curvature classes}
\label{subsec:minmax_curvature}

The same dictionary specializes Sections~\ref{sec:pp}--\ref{sec:strongly_convex_case}. We state the specializations with the min--max envelope $\max\{L_{xx},Be^c,(A+B)e^{2c}\}$ and the polynomial envelope~\eqref{eq:Ppoly} with $B_{\mathrm{BLO}}=B$ and $A_{\mathrm{BLO}}=A+B$, namely $\mathcal P(s)=\max\{L_{xx},sB,s^3(A+B)\}$. The proof is given in Appendix~\ref{app:proof_minmax_curvature_specializations}.

\begin{corollary}[Min--max specializations of Sections~\ref{sec:pp}--\ref{sec:strongly_convex_case}]
\label{cor:minmax_curvature}
Under~\eqref{eq:minmax_identification} and the assumptions of the cited bilevel results, with $c\ge1$:
\begin{enumerate}
\item[(i)] \emph{Nonconcave, proximal ascent.} The selected proximal reduced cost satisfies
\[
\frac{\Delta_x}{\epsilon_x^2}\,c\max\{L_{xx},Be^c,(A+B)e^{2c}\}\lesssim N^{\star,\mathrm{PP}}_{\mathrm{BLO}}\lesssim\frac{\Delta_x}{\epsilon_x^2}\,c^2\max\{L_{xx},Be^c,(A+B)e^{2c}\}.
\]
\item[(ii)] \emph{Concave $f(x,\cdot)$.} Gradient ascent with $b=1$ gives $N^{\mathrm{cvx}}_{\mathrm{red}}(1)\asymp(\Delta_x/\epsilon_x^2)\,c\,\mathcal P(c)$, and proximal ascent with $b=c$ gives $N^{\mathrm{cvx}}_{\mathrm{PP}}(c)\asymp(\Delta_x/\epsilon_x^2)\mathcal P(c)$ proximal steps when $2\Delta_x\ell_{\mathrm{cvx}}(1,c)/\epsilon_x^2\ge1$.
\item[(iii)] \emph{$\alpha$-strongly concave $f(x,\cdot)$ with interior maximizer.} The primal function $\phi$ is continuously differentiable, and for both gradient ascent ($b\in(0,1]$) and proximal ascent ($b>0$), and every $M\ge1$,
\[
L_{\widehat h_M}\le L_{xx}+2L_{yx}R_\alpha+L_{yy}R_\alpha^2+L^0_y\frac{\bar L_2}{\alpha}(1+R_\alpha)^2,
\]
while $\|\nabla\phi(x)-\nabla\widehat h_M(x)\|\le\Theta_{\mathrm{sc}}\exp(-bM/(2\kappa_G))$ for gradient ascent and $\le\Theta_{\mathrm{sc}}(1+b/\kappa_G)^{-M/2}$ for proximal ascent, with $\Theta_{\mathrm{sc}}$ of~\eqref{eq:transfer-constant} under~\eqref{eq:minmax_dictionary}.
\end{enumerate}
Moreover, in every case the coupling scale never exceeds the dominant scale: $Be^c\le(A+B)e^{2c}$ for $c\ge0$, and $sB\le s^3(A+B)$ for $s\ge1$.
\end{corollary}

Part~(iii) is the one place where the min--max specialization says more than the bilevel theory: because $H=\phi$ under~\eqref{eq:minmax_identification}, the exact-objective transfer of Proposition~\ref{prop:sc-transfer} controls the gradient of the primal function $\phi$ itself.

\subsection{Implications of the reduction}
\label{subsec:minmax_implications}

Beyond validation, the reduction reveals the anatomy of the min--max coefficients when interpreted through the two-function bilevel formulation.

Firstly, consider the coupling coefficient. In the bilevel theory, $B_{\mathrm{BLO}}=(L^F_{xy}+L^F_{yx})R_G$ combines constants associated with two different functions. The $F$-factor measures how strongly the upper-level objective couples $x$ and $y$, while the $G$-factor measures how strongly perturbations in $x$ propagate through the lower-level dynamics. Equation~\eqref{eq:B_recovery} shows that the squared term $2L_{yx}^2/L_{yy}$ of the min--max analysis is precisely this product under the identification $G=-F$, where the same cross-curvature constant appears both in the outer chain rule and in the Jacobian recursion. The identification also forces $A_{\mathrm{BLO}}=A+B\ge B_{\mathrm{BLO}}$, which is why the moderate regime is empty in Theorem~\ref{thm:minmax_recovery} and Corollary~\ref{cor:minmax_curvature}. In a general bilevel problem, the two factors of $B_{\mathrm{BLO}}$ are independent of $A_{\mathrm{BLO}}$, so the coupling-dominated regime M of Theorem~\ref{thm:gd-partition} is a genuinely bilevel phenomenon.

Secondly, consider the dominant coefficient. Under~\eqref{eq:minmax_identification}, $\nabla_yF(x,y)=-\nabla_yG(x,y)$, so $\|\nabla_yG(x,y)\|=\|\nabla_yf(x,y)\|$ pointwise, and a residual bound for $G$ at a particular inner iterate is the same as a residual bound for $f$ at that iterate. In the nonconcave case, however, Lemma~\ref{lem:gd-horizon} only certifies the best-inner-iterate residual $\min_{0\le t<M}\|\nabla_yf(x,y_t(x))\|\le\epsilon_y$ and gives no bound on the final-iterate residual. Since $\widehat h_M(x)=f(x,y_M(x))$ is defined through the final response, the smoothness bound of Theorem~\ref{thm:gd-smooth} must keep the zeroth-order factor $L^0_y$. The replacement $L^0_y\mapsto\epsilon_y$ becomes available only when the residual certificate is attached to the iterate used by the outer objective. This happens in two situations. One may modify the algorithm so that the response is defined by an inner iterate carrying the certificate, for example $\widehat t\in\arg\min_{0\le t<M}\|\nabla_yf(x,y_t(x))\|$, which changes the response map and is no longer the plain unrolled recursion. Alternatively, under concavity or strong concavity of $f(x,\cdot)$, Lemmas~\ref{lem:cvx-horizon}, \ref{lem:sc-horizon}, \ref{lem:pp-cvx-horizon}, and~\ref{lem:pp-sc-horizon} attach the certificate to the final iterate itself, uniformly in $x$. In the general bilevel problem, even this replacement is unavailable: the inner loop controls $\nabla_yG$, whereas the hypergradient contains $\nabla_yF$, and the two are unrelated at an approximate lower-level stationary point.

Thirdly, consider well-posedness. The value function $\phi(x)=\max_yf(x,y)$ is independent of the choice of maximizer, since every maximizer produces the same value. Thus the exact outer objective remains well defined even when the inner solution is nonunique. The exact bilevel objective $H$ does not generally possess this property, as discussed in Remark~\ref{rem:HM_vs_H_stationarity}, which motivates treating $H_M$ as the primary object of analysis. The reduction shows that the two viewpoints are compatible: on min--max instances, the $H_M$-based guarantees and the value-function formulation of the original analysis describe the same algorithm and the same unrolled objective~\eqref{eq:minmax_unrolled}.

\subsection{Comparison with the small-domain framework}
\label{subsec:discussion_examples}

\paragraph{Two tractability frameworks.}
The small-domain framework~\citep{ostrovskii2021nonconvex} establishes polynomial-time tractability for finding first-order stationary points of the primal function $\varphi(x):=\max_{y\in Y}f(x,y)$ under the assumption that the maximization domain is small. Specifically, their Theorem~3.1 shows that a $k$-th order Taylor reduction produces an $(\epsilon,2\bar\lambda_k)$-FOSP whenever the Euclidean diameter $D:=\mathrm{diam}(Y)$ satisfies
\begin{equation}
\label{eq:small-domain-threshold}
\min\Bigg\{\underbrace{\mu D+\frac{2\sigma_kD^k}{k!}}_{\text{coupling branch}},\;\underbrace{\sqrt{\frac{\bar\lambda_k\rho_kD^{k+1}}{50\,(k+1)!}}}_{\text{higher-order branch}}\Bigg\}\;\lesssim\;\epsilon,
\end{equation}
where $\mu=L_{yx}$ and $\bar\lambda_k,\rho_k,\sigma_k$ are Lipschitz constants of $f$. The $\min$-structure in~\eqref{eq:small-domain-threshold} reflects two distinct failure modes of the Taylor reduction: the coupling branch binds when the cross-curvature $\nabla^2_{xy}f$ dominates, and the higher-order branch binds when the $y$-side nonlinearity dominates. The transition between the two branches occurs when $\mu^2\sim\bar\lambda_k\rho_k$.

Our regime classifier (Theorem~\ref{thm:minmax_recovery}) identifies which terms govern the cost of attaining stationarity of the finite-step objective $\widehat h_M$. Given that the inner maximization is solved by gradient-based inner iterations, it identifies the governing exponential scale of the selected total budget. The classifier is parameterized by the dimensionless inner-loop difficulty
\begin{equation}
\label{eq:c-def}
c:=\frac{D_w\,L_{yy}}{\epsilon_y^2},
\end{equation}
where $L_{yy}$ is the inner smoothness constant, $\epsilon_y$ is the inner-loop target gradient accuracy, and $D_w$ is the inner function-value suboptimality gap at the initialization, recalled in~\eqref{eq:Dw-def} below. The envelope $\max\{L_{xx},Be^c,(A+B)e^{2c}\}$ captures the three competing scales, and the polynomial-dominated regime is characterized by
\begin{equation}
\label{eq:poly-regime}
c\;\le\;\min\{c_{12},\,c_{13}\},\qquad c_{12}:=\log\Big(\frac{L_{xx}}{B}\Big),\qquad c_{13}:=\frac12\log\Big(\frac{L_{xx}}{A+B}\Big),
\end{equation}
with $B=2L_{yx}^2/L_{yy}$ and $A$ the higher-order inner-interaction constant. In this regime, the envelope equals $L_{xx}$. For $c\ge1$, the selected
reduced budget scales with $L_{xx}$ up to polynomial factors in $c$.

We need to notice that we focus on different stationarity from the paper's setting. The Taylor reduction of~\citet{ostrovskii2021nonconvex} certifies
$\|\nabla\phi_{2\bar\lambda_k}(x)\|\le\epsilon$ for the exact primal
objective $\phi(x)=\max_{y\in\mathcal Y}f(x,y)$, where
\[
\phi_{2\bar\lambda_k}(x)
:=\min_{u\in\mathcal X}
\bigl\{\phi(u)+\bar\lambda_k\|u-x\|^2\bigr\}.
\]
Our analysis follows projected Type-II stationarity of the finite-step objective, $\mathcal D_\ell\widehat h_M(x_{\mathrm{out}})\le\epsilon_x^2$ and $\min_{0\le t<M}\|\nabla_y f(x_{\mathrm{out}},y_t(x_{\mathrm{out}}))\|
\le\epsilon_y$. So the examples can compare the parameter conditions for the two guarantees at the Taylor orders checked. Also, comparison at the same primal accuracy requires a bound on the Moreau-envelope residual from the unrolled guarantee and must account for any additional inner steps. But under strong concavity, Corollary~\ref{cor:minmax_curvature}(iii) provides a uniform gradient error bound that can be used for this transfer.

\paragraph{Alignment of the regime selectors.}
The two frameworks share the same qualitative structure: both partition the tractable parameter region according to whether cross-variable coupling or higher-order nonlinearity is the dominant source of difficulty.

\begin{remark}[Regime-selector correspondence]
\label{rem:selector}
The small-domain threshold~\eqref{eq:small-domain-threshold} selects between its two branches by $\mu^2\gtrless\bar\lambda_k\rho_k$. In the general bilevel classifier, the corresponding selector is the scenario condition $B_{\mathrm{BLO}}^2\gtrless L^F_{xx}A_{\mathrm{BLO}}$ of Theorem~\ref{thm:gd-partition}, which under the min--max identification reads
\begin{equation}
\label{eq:selector}
B^2>L_{xx}(A+B)\iff\frac{4L_{yx}^4}{L_{yy}^2}>L_{xx}(A+B)\iff\Big(\frac{L_{yx}^2}{L_{yy}}\Big)^2>\frac14\,L_{xx}(A+B).
\end{equation}
The two conditions are not algebraically identical, but they play the same structural role: the squared coupling per unit of inner curvature is compared with the product of the outer stiffness and the higher-order inner nonlinearity. Both express that strong coupling pushes the problem toward a regime where adversarial feedback dominates, while weak coupling leaves higher-order nonconvexity as the binding difficulty. In the min--max specialization, however, $A+B\ge B$ makes the moderate regime empty on $c>0$ (Theorem~\ref{thm:minmax_recovery}(iii)), and Scenario~A of~\eqref{eq:selector} forces $L_{xx}<B^2/(A+B)\le A+B$, i.e., $c_{13}<0$, so that every $c>0$ lies in regime~D. The full three-way selection is therefore a feature of general bilevel problems, where $B_{\mathrm{BLO}}$ and $A_{\mathrm{BLO}}$ are independent; for min--max problems, the correspondence with~\eqref{eq:small-domain-threshold} is structural. Moreover, we expect parameter configurations that satisfy~\eqref{eq:small-domain-threshold} with a sufficient margin to also satisfy~\eqref{eq:poly-regime}, because the range of lower-level function values scales proportionally to $L_{yy}D^2$ (Lemma~\ref{lem:gap-diameter}).
\end{remark}

\paragraph{Function-value gap versus geometric diameter.}
The essential difference between the two frameworks is how they measure inner-loop difficulty. The small-domain threshold~\eqref{eq:small-domain-threshold} uses the Euclidean diameter $D=\mathrm{diam}(Y)$ of the maximization set, which is a purely geometric quantity. Our condition~\eqref{eq:poly-regime} instead uses the inner-loop function-value suboptimality gap
\begin{equation}
\label{eq:Dw-def}
D_w=\sup_{x\in\mathcal X}\Big(f\big(x,y^\star(x)\big)-f\big(x,y_0\big)\Big),\qquad y^\star(x)\in\arg\max_{y\in Y}f(x,y),
\end{equation}
where $y_0$ is the inner-loop initialization. The following lemma makes the relationship between the two quantities precise; its proof is given in Appendix~\ref{app:proof_gap_diameter}.

\begin{lemma}[Gap--diameter relation]
\label{lem:gap-diameter}
Suppose $f(x,\cdot)$ is $L_{yy}$-smooth on the convex set $Y$ for every $x\in\mathcal X$, and let $G_y:=\sup_{x\in\mathcal X,\,y\in Y}\|\nabla_yf(x,y)\|$ and $G_y^0:=\sup_{x\in\mathcal X}\|\nabla_yf(x,y_0)\|$. Then
\begin{equation}
\label{eq:gap-diam}
D_w\;\le\;\min\Big\{\,G_y\,D,\;\;G_y^0\,D+\frac{L_{yy}}{2}\,D^2\,\Big\}.
\end{equation}
Consequently, the map $D\mapsto D_w$ exhibits two regimes: a gradient-limited regime $D\lesssim G_y/L_{yy}$, in which $D_w\lesssim G_yD$ grows at most linearly in $D$, and a curvature-limited regime $D\gtrsim G_y/L_{yy}$, in which $D_w\lesssim L_{yy}D^2/2$ grows at most quadratically in $D$.
\end{lemma}

The two quantities are not equivalent. $G_y$ is problem-dependent and can be arbitrarily small, in which case $D_w$ remains small even when $D$ is large. The diameter $D$ measures how far the adversary could move, whereas the gap $D_w$ measures how much the adversary can actually change the objective by moving. The two coincide only when the adversary is at full strength across the entire domain.

\paragraph{Sensitivity to additional parameter dimensions.}
Our classifier captures dependencies on two parameters absent from~\eqref{eq:small-domain-threshold}: the inner smoothness $L_{yy}$ and the inner-loop accuracy $\epsilon_y$. The inner curvature $L_{yy}$ enters~\eqref{eq:poly-regime} in two opposing ways: linearly through the difficulty $c=D_wL_{yy}/\epsilon_y^2$, and inversely through the threshold $c_{12}=\log(L_{xx}L_{yy}/(2L_{yx}^2))$ via $B=2L_{yx}^2/L_{yy}$. This produces a balance window for $L_{yy}$; its proof is given in Appendix~\ref{app:proof_Lyy_balance_window}.

\begin{proposition}[$L_{yy}$ balance window]
\label{prop:balance-window}
Treat $D_w>0$, $\epsilon_y>0$, $L_{xx}>0$, and $L_{yx}>0$ as fixed. The condition $c\le c_{12}$, which is necessary for the polynomial-dominated regime~\eqref{eq:poly-regime}, reads, explicitly in $L_{yy}$,
\begin{equation}
\label{eq:balance-Lyy}
\frac{D_w\,L_{yy}}{\epsilon_y^2}\;\le\;\log\Big(\frac{L_{xx}\,L_{yy}}{2L_{yx}^2}\Big).
\end{equation}
A necessary condition for~\eqref{eq:balance-Lyy} is $L_{yy}>2L_{yx}^2/L_{xx}$ (positivity of the right-hand side), and since the left-hand side grows linearly while the right-hand side grows only logarithmically in $L_{yy}$, condition~\eqref{eq:balance-Lyy} additionally imposes a finite upper bound on $L_{yy}$. Hence~\eqref{eq:balance-Lyy} confines $L_{yy}$ to a (possibly empty) interval
\begin{equation}
\label{eq:balance-window}
\frac{2L_{yx}^2}{L_{xx}}\;<\;L_{yy}\;\le\;\overline L_{yy}\big(D_w,\epsilon_y,L_{xx},L_{yx}\big),
\end{equation}
where $\overline L_{yy}$ denotes the largest root of~\eqref{eq:balance-Lyy} viewed as an equation in $L_{yy}$.
\end{proposition}

Intuitively, the inner problem must be curved enough for outer stiffness to dominate the coupling (the lower bound), but not so curved that each inner step accumulates too much function-value progress and drives $c$ above the logarithmic threshold (the upper bound). The small-domain threshold~\eqref{eq:small-domain-threshold} does not use $L_{yy}$ as a regime-boundary parameter, so it cannot exploit this range.

\paragraph{Concrete examples.}
We now identify three parameter regimes in which the polynomial-dominated condition~\eqref{eq:poly-regime} holds even though the small-domain condition~\eqref{eq:small-domain-threshold} fails. For each regime, we specify the parameter configuration and provide an explicit example with the proof in appendix.

Several common settings have a large geometric domain in which the maximization variable $y$ can change the objective value only by a small amount. In adversarial training with a small perturbation budget $\delta$, the perturbation space may have a large diameter while the loss varies by only $O(\delta)$, so $D_w=O(\delta)$. For warm-started inner loops, the initialization $y_0$ is already close to optimal for $f(x,\cdot)$, so $D_w$ is small by construction. For a weakly coupled problem $f(x,y)=h(x)+\delta\,q(x,y)$ with bounded $q$, $D_w=O(\delta)$ uniformly. In all three settings, the small-domain condition~\eqref{eq:small-domain-threshold} measures difficulty through the domain diameter $D$, which need not be small, whereas our condition~\eqref{eq:poly-regime} depends on the effective function-value range $D_w$, which is small.

\emph{Regime 1: large domain with small fixed-start gap.} Consider problems where the adversary has limited leverage on the objective despite a large feasible set:
\begin{equation}
\label{eq:regime1-cond}
D=\mathrm{diam}(Y)\;\gg\;\frac{\epsilon}{\mu},\qquad D_w\;\ll\;L_{yy}\,D^2.
\end{equation}
The first condition violates the coupling branch of~\eqref{eq:small-domain-threshold}; the second states that the function-value gap is far smaller than the worst-case bound~\eqref{eq:gap-diam}, which occurs whenever $G_y$ is uniformly small or the inner loop is warm-started. Under~\eqref{eq:regime1-cond}, $c=D_wL_{yy}/\epsilon_y^2$ can be kept below $\min\{c_{12},c_{13}\}$ even when $D$ is arbitrarily large. A representative setting is adversarial training with a small perturbation budget $\delta$: $f(x,y)=\ell(x)+\delta\,q(x,y)$ with $q$ bounded, where the perturbation space $Y$ may be a large $\ell_\infty$-ball, yet $D_w=O(\delta)$ regardless of $\mathrm{diam}(Y)$.

\begin{example}
\label{ex:regime1}
Let $X=[0.1,1]$, $Y=[-50,50]$, $\epsilon=10^{-2}$, $\epsilon_y=1$, and
\[
f(x,y)=-45x^2+10\sin x+10^{-2}\,xy+50\cos y.
\]
We initialize the unprojected inner ascent at the fixed interior point $y_0=14\pi$, which is independent of $x$. The global inner maximizer is $y^\star(x)=14\pi+\theta_x$ with $\theta_x=\arcsin(10^{-2}x/50)\le2\times10^{-4}$, so the fixed-start gap satisfies $D_w\le1.1\times10^{-6}$, and each ascent trajectory stays in $[14\pi,\,14\pi+\theta_x]\subset\operatorname{int}Y$ for all $b\in(0,1]$. In this example, $L_{xx}$ dominates the envelope in~\eqref{eq:poly-regime}, and the $k=1$ Taylor reduction fails the sufficient condition~\eqref{eq:small-domain-threshold} at the stated tolerance. Since $0<c\le5.5\times10^{-5}$, choosing $b=1$ gives the
integer horizon $M=\lceil 2c\rceil=1$. The unrolled budget then follows directly from Corollary~\ref{cor:budget_identity}.See the verification in Appendix~\ref{app:example_1_ver}.
\end{example}

\emph{Regime 2: balanced $L_{yy}$ with moderate domain.} Consider problems where $L_{yy}$ lies in the balance window~\eqref{eq:balance-window} but $D$ exceeds the small-domain threshold:
\begin{equation}
\label{eq:regime2-cond}
\frac{2L_{yx}^2}{L_{xx}}\;<\;L_{yy}\;\lesssim\;\frac{\epsilon_y^2}{D_w}\,\log\Big(\frac{L_{xx}L_{yy}}{2L_{yx}^2}\Big),\qquad D\;\gg\;\frac{\epsilon}{\mu}.
\end{equation}
The first two inequalities place $L_{yy}$ in the window of Proposition~\ref{prop:balance-window}; the third violates the coupling branch of~\eqref{eq:small-domain-threshold}. Because $L_{yy}$ does not appear as an independent parameter in~\eqref{eq:small-domain-threshold}, the small-domain framework is insensitive to whether the inner curvature lies in the balance window, whereas our classifier exploits this window to certify polynomial-dominated scaling. Representative settings are min--max problems where $f(x,\cdot)$ has moderate, well-conditioned curvature (e.g., smoothed losses in robust optimization) but the feasible set $Y$ is naturally large (e.g., full ambiguity sets in distributionally robust optimization).

\begin{example}
\label{ex:regime2}
Let $X=[0.1,1]$, $Y=[-\tfrac12,\tfrac12]$, $\epsilon=10^{-2}$, $\epsilon_y=\tfrac98$, and
\[
f(x,y)=-45x^2+10\sin x+5xy-25y^2+\tfrac1{10}\cos y.
\]
Since $\partial^2_{yy}f\le-50.08$ on $Y$, the inner objective is strongly concave with inner smoothness $L_{yy}=50.1$, and the unique maximizer $y^\star(x)\in[5x/50.1,\,x/10]$ is interior. The cosine term keeps every finite Taylor expansion of the inner problem inexact. With the fixed initialization $y_0=\tfrac{11}{200}$, the gap satisfies $D_w<0.051$, and for every $b\in(0,1]$ the ascent trajectory moves monotonically between $y_0$ and $y^\star(x)$, staying in $[\tfrac5{501},\tfrac1{10}]\subset\operatorname{int}Y$. The example lies in the polynomial-dominated regime of~\eqref{eq:poly-regime}, but the sufficient conditions underlying the computationally tractable $k=1$ and $k=2$ Taylor reductions of the small-domain framework both fail: all four coupling and higher-order quantities exceed the threshold $\epsilon/24$ by at least two orders of magnitude. See the verification in Appendix~\ref{app:example_2_ver}.
\end{example}

\emph{Regime 3: large inner gap with decoupled inner accuracy.} Consider problems where the outer accuracy $\epsilon$ is tight but the inner accuracy $\epsilon_y$ can be relaxed independently:
\begin{equation}
\label{eq:regime3-cond}
\epsilon_y\;\gg\;\epsilon,\qquad D\;\gg\;\frac{\epsilon}{\mu},\qquad c=\frac{D_wL_{yy}}{\epsilon_y^2}\;\le\;\min\{c_{12},c_{13}\}.
\end{equation}
Under~\eqref{eq:regime3-cond}, the large $\epsilon_y$ keeps $c$ small through the quadratic denominator of~\eqref{eq:c-def}, while $D$ and the outer accuracy $\epsilon$ are free to take values that violate~\eqref{eq:small-domain-threshold}. The small-domain threshold does not expose an inner-accuracy parameter, because its Taylor reduction substitutes an exact surrogate for the inner problem.

\begin{example}
\label{ex:regime3}
Let $X=[0.1,1]$, $Y=[-1,1]$, $\epsilon=10^{-2}$, $\epsilon_y=3.5$, and
\[
f(x,y)=-45x^2+10\sin x+xy-\frac52y^2+\frac14\cos y.
\]
Since $f(x,\cdot)$ is strongly concave on $Y$ with $\partial^2_{yy}f\le-4.75$, the inner maximizer is interior, and the gradient-norm criterion $\min_t\|\nabla_yf(x,y_t)\|\le\epsilon_y$ applies. From the fixed inner initialization $y_0=-0.999$, the inner gap satisfies $D_w\le4.62$, and each unprojected ascent trajectory stays in $(-1,1)$ for all $b\in(0,1]$. The example lies in the polynomial-dominated regime of~\eqref{eq:poly-regime}, but fails the small-domain condition~\eqref{eq:small-domain-threshold}: the coupling branch fails by two orders of magnitude and the higher-order branch by more than one. See the verification in Appendix~\ref{app:example_3_ver}.
\end{example}

\paragraph{Summary.}
Regimes 1--3 are not mutually exclusive: one problem may simultaneously have small $D_w$ despite large $D$ (Regime~1), balanced $L_{yy}$ (Regime~2), and loose $\epsilon_y$ (Regime~3). What they share is that they vary along parameter dimensions, $D_w$, $L_{yy}$, and $\epsilon_y$, that are captured by our classifier but absent from the small-domain threshold. Examples~\ref{ex:regime2} and~\ref{ex:regime3} are strongly concave with interior maximizers, so they also satisfy the curvature hypotheses of Corollary~\ref{cor:minmax_curvature}(iii), which additionally controls $\nabla\phi$.

\section{Conclusion}
We developed a complexity theory for finite unrolling in bilevel optimization, taking the algorithm-induced objective \(H_M(x)=F(x,y_M(x))\), rather than the exact objective \(H\) as the object of analysis. For gradient-descent and proximal-point inner loops, we derived stepsize and horizon choices that optimize the certified computational cost up to the stated factors, while allowing separate control of inner and outer accuracies. Starting from weakly convex lower levels with a lower Hessian bound \(\nabla^2_{yy}G\succeq-m_GI\), we recover the general smooth nonconvex setting by taking \(m_G=L^G_{yy}\). We also extend the analysis to convex and strongly convex lower levels and identify when each inner method has the smaller certified cost, counting exact proximal steps as single oracle calls.

Our regime theorems follow from balancing the inner horizon against three contributions to the smoothness of \(H_M\): direct upper-level curvature, first-order coupling through the inner response, and higher-order sensitivity of that response. Their dominance yields the polynomial regime P and the two exponential regimes E1 and E2, with explicit thresholds determined by the problem constants. The lower Hessian bound then controls this amplification: smaller negative curvature reduces the exponential growth, convexity replaces it with polynomial dependence, and strong convexity gives smoothness bounds independent of the inner horizon.

\clearpage
\appendix
Throughout the appendix, we assume that $\mathcal X$ and $\mathcal Y$ are convex, $y_0\in\operatorname{int}\mathcal Y$ is fixed independently of $x$, and every relevant unprojected gradient iterate and every proximal iterate belongs to $\operatorname{int}\mathcal Y$. Since $\operatorname{int}\mathcal Y$ is convex, every line segment connecting relevant inner iterates remains in $\operatorname{int}\mathcal Y$. Also, since $\mathcal X$ is convex, every segment connecting points $(x_1,y_t(x_1))$ and $(x_2,y_t(x_2))$ stays in $\mathcal X\times\operatorname{int}\mathcal Y$. As a result, all
mean-value, Taylor, and smoothness arguments below take place in the open neighborhood specified in Assumption~\ref{ass:set conditions}.

\section{Proofs for Section~\ref{sec:problem_formulation}: Unified bilevel framework}
\label{app:proofs_section2}

\subsection{Proof of Lemma~\ref{lem:hypergradient}: Hypergradient and Jacobian recursion}
\label{app:proof_hypergradient}

\subsubsection{Gradient descent}

\begin{proof}
Define the lower-level update map that
\[
\mathcal{T}(x,y)
:=
y-\beta \nabla_y G(x,y).
\]
Since \(G\) is twice continuously differentiable in \((x,y)\), the map
\(\mathcal{T}\) is continuously differentiable. So we can write the inner recursion as
\[
y_{t+1}(x)=\mathcal{T}\bigl(x,y_t(x)\bigr).
\]
with \(y_0(x)\) differentiable. Suppose that \(y_t(x)\) is
differentiable for some \(t\). Since \(y_{t+1}\) is the composition of the
continuously differentiable map \(\mathcal{T}\) with the differentiable map
\(x\mapsto (x,y_t(x))\), it follows from the chain rule that \(y_{t+1}(x)\)
is differentiable. By induction, every iterate
\(y_t(x)\), \(t=0,\ldots,M\), is differentiable.

For each \(t\), define the response Jacobian
\[
J_t(x):=\frac{\partial y_t(x)}{\partial x}
\in \mathbb{R}^{d_y\times d_x}.
\]

Since 
\[
H_M(x)=F\bigl(x,y_M(x)\bigr).
\]

Let \(h\in\mathbb{R}^{d_x}\) be an arbitrary direction. Applying the
chain rule to the composition \(x\mapsto F(x,y_M(x))\), we get
\begin{align*}
D H_M(x)[h] &= \left\langle \nabla_x F\bigl(x,y_M(x)\bigr),h \right\rangle + \left\langle \nabla_y F\bigl(x,y_M(x)\bigr), D y_M(x)[h] \right\rangle.
\end{align*}
Since
\[
D y_M(x)[h]=J_M(x)h,
\]
we obtain
\begin{align*}
D H_M(x)[h]
&= \left\langle \nabla_x F\bigl(x,y_M(x)\bigr),h \right\rangle
+ \left\langle \nabla_y F\bigl(x,y_M(x)\bigr), J_M(x)h \right\rangle
\\
&= \left\langle \nabla_x F\bigl(x,y_M(x)\bigr) + J_M(x)^\top \nabla_y F\bigl(x,y_M(x)\bigr), h \right\rangle.
\end{align*}
Because this identity can be applied to every direction \(h\), the gradient of the unrolled objective is
\[
\nabla H_M(x)= \nabla_x F\bigl(x,y_M(x)\bigr) +J_M(x)^\top \nabla_y F\bigl(x,y_M(x)\bigr).
\]

The lower-level update is
\[y_{t+1}(x)= y_t(x) - \beta \nabla_y G\bigl(x,y_t(x)\bigr).
\]
Let \(h\in\mathbb{R}^{d_x}\) be arbitrary. Differentiating the identity in the direction \(h\), we have
\begin{align*}
D y_{t+1}(x)[h] &= D y_t(x)[h] - \beta\, D\!\left[ \nabla_y G\bigl(x,y_t(x)\bigr)
\right][h].
\end{align*}
The map \(x\mapsto \nabla_y G(x,y_t(x))\) depends on \(x\) due to its first argument and indirectly depends on $x$ through \(y_t(x)\).
Thus, with the chain rule we have 
\begin{align*}
D\!\left[ \nabla_y G\bigl(x,y_t(x)\bigr) \right][h] &= \nabla_{yx}^{2}G\bigl(x,y_t(x)\bigr)h + \nabla_{yy}^{2}G\bigl(x,y_t(x)\bigr) D y_t(x [h].
\end{align*}
With \(D y_t(x)[h]=J_t(x)h\), we obtain
\begin{align*}
J_{t+1}(x)h &= J_t(x)h - \beta \nabla_{yx}^{2}G\bigl(x,y_t(x)\bigr)h \\
&\quad - \beta \nabla_{yy}^{2}G\bigl(x,y_t(x)\bigr) J_t(x)h \\ &= \left[ \Bigl( I \beta\nabla_{yy}^{2}G\bigl(x,y_t(x)\bigr) \Bigr)J_t(x) - \beta\nabla_{yx}^{2}G\bigl(x,y_t(x)\bigr)
\right]h.
\end{align*}
Since this equality is the same to every \(h\in\mathbb{R}^{d_x}\), which follows that
\[ J_{t+1}(x) = \Bigl( I -\beta\nabla_{yy}^{2}G\bigl(x,y_t(x)\bigr)
\Bigr)J_t(x) - \beta\nabla_{yx}^{2}G\bigl(x,y_t(x)\bigr).
\]

Finally, we can get the initial Jacobian that
\[ J_0(x)=\frac{\partial y_0(x)}{\partial x}.
\]
When \(y_0\) is independent of \(x\), it becomes a constant
map and we now get \[J_0(x)=0.\]
\end{proof}

\subsubsection{Proximal point}

\begin{proof}
Fix $\beta>0$ such that
$\lambda_\beta:=\inf_{(x,u)\in\mathcal U}\lambda_{\min}\bigl(I+\beta\nabla^2_{yy}G(x,u)\bigr)>0$. In general, it also holds for the conditions that $b=\beta L^G_{yy}\in(0,1)$, $b\in(0,1/\omega_G)$ under
Assumption~\ref{ass:wc}, and every $b>0$ under lower-level convexity. The proximal
update is
\[
y_{t+1}(x)=y_t(x)-\beta\nabla_yG(x,y_{t+1}(x)).
\]
\[
\Psi(x,y_{t+1}(x),y_t(x))=0,
\qquad
\Psi(x,u,v):=u-v+\beta\nabla_yG(x,u).
\]
The derivative of $\Psi$ with respect to $u$ is
\[
D_u\Psi(x,u,v)=I+\beta\nabla^2_{yy}G(x,u).
\]
Since the smallest eigenvalue of $I+\beta\nabla^2_{yy}G(x,u)$ is at least $\lambda_\beta>0$, the matrix is positive definite and its inverse satisfies
\[
\left\|\left(I+\beta\nabla^2_{yy}G(x,u)\right)^{-1}\right\|\le\lambda_\beta^{-1},
\]
The bound $\lambda_\beta^{-1}$ is at most $(1-b)^{-1}$ in the general case,
$(1-\omega_G b)^{-1}$ under Assumption~\ref{ass:wc}, $1$ under convexity,
and $(1+b/\kappa_G)^{-1}$ under strong convexity. Since $b=\beta L^G_{yy}<1$, every eigenvalue of $I+\beta\nabla^2_{yy}G(x,u)$ is bounded from zero by $1-b$. Thus, the matrix is invertible and
\[
\left| \left(I+\beta\nabla^2_{yy}G(x,u)\right)^{-1}
\right|
\le
\frac{1}{1-\beta L^G_{yy}}
= \frac{1}{1-b}
= (1-b)^{-1} .
\]
Therefore, by the implicit function theorem, the proximal update is locally differentiable. Since $y_0$ is independent of $x$, $J_0(x)=0$, inductively, all response maps $x\mapsto y_t(x)$ are differentiable.
Now we differentiate the implicit identity
\[
y_{t+1}(x)=y_t(x)-\beta\nabla_yG(x,y_{t+1}(x))
\]
with respect to $x$. We obtain
\[
J_{t+1}(x)
= J_t(x) -\beta\nabla^2_{yx}G(x,y_{t+1}(x))
-\beta\nabla^2_{yy}G(x,y_{t+1}(x))J_{t+1}(x).
\]
\[
\left(I+\beta\nabla^2_{yy}G(x,y_{t+1}(x))\right)J_{t+1}(x) = J_t(x)-\beta\nabla^2_{yx}G(x,y_{t+1}(x)).
\]
So
\[
J_{t+1}(x)
= \left(I+\beta\nabla^2_{yy}G(x,y_{t+1}(x))\right)^{-1}
\left( J_t(x)-\beta\nabla^2_{yx}G(x,y_{t+1}(x)) \right),
\]
which proves the recursion.
\end{proof}

\subsection{Proof of Lemma~\ref{lem:smoothness_transfer}: Smoothness}
\label{app:proof_smoothness_transfer}

\begin{proof}
Fix $x_1,x_2\in\mathcal X$, and write
\[
y_i:=y_M(x_i),\qquad J_i:=J_M(x_i),\qquad i\in\{1,2\}.
\]
For simplicity, let
\[
R_M:=\operatorname{Lip}_{\mathcal X}(y_M),\qquad
Q_M:=\sup_{x\in\mathcal X}\|J_M(x)\|,\qquad
T_M:=\operatorname{Lip}_{\mathcal X}(J_M).
\]
By the hypergradient formula of Lemma~\ref{lem:hypergradient},
\[
\nabla H_M(x_1)-\nabla H_M(x_2)=T_A+T_B+T_C,
\]
where
\begin{align*}
T_A&:=\nabla_xF(x_1,y_1)-\nabla_xF(x_2,y_2),\\
T_B&:=(J_1-J_2)^\top\nabla_yF(x_2,y_2),\\
T_C&:=J_1^\top\bigl(\nabla_yF(x_1,y_1)-\nabla_yF(x_2,y_2)\bigr).
\end{align*}
We bound the three terms separately.

\paragraph{Bound on $T_A$.}
The derivative bounds for $F$ and the response Lipschitz bound give
\begin{align*}
\|T_A\|
&\le L_{xx}^F\|x_1-x_2\|+L_{xy}^F\|y_1-y_2\|\\
&\le\bigl(L_{xx}^F+L_{xy}^F R_M\bigr)\|x_1-x_2\|.
\end{align*}

\paragraph{Bound on $T_B$.}
Using the uniform bound on $\nabla_yF$, we obtain
\[
\|T_B\|\le L_y^{0,F}\|J_1-J_2\|
\le L_y^{0,F}T_M\|x_1-x_2\|.
\]

\paragraph{Bound on $T_C$.}
Similarly,
\begin{align*}
\|T_C\|
&\le Q_M\bigl(L_{yx}^F\|x_1-x_2\|+L_{yy}^F\|y_1-y_2\|\bigr)\\
&\le Q_M\bigl(L_{yx}^F+L_{yy}^F R_M\bigr)\|x_1-x_2\|.
\end{align*}

\paragraph{Combining the bounds.}
Adding the three estimates gives
\[
\|\nabla H_M(x_1)-\nabla H_M(x_2)\|
\le\left[L_{xx}^F+L_{xy}^F R_M
+Q_M\bigl(L_{yx}^F+L_{yy}^F R_M\bigr)
+L_y^{0,F}T_M\right]\|x_1-x_2\|.
\]
Substituting the definitions of $R_M,Q_M,T_M$ proves the claimed smoothness bound.
\end{proof}

\subsection{Proof of Theorem~\ref{thm:total_budget}: Outer convergence}
\label{app:proof_total_budget}

\begin{proof}
Let $d_k:=x_{k+1}-x_k$. The smoothness bound and $\ell\ge\ell(M,b)$ give
\[
H_M(x_{k+1}) \le H_M(x_k) + \langle\nabla H_M(x_k),d_k\rangle + \frac{\ell}{2}\|d_k\|^2.
\]
The projected update minimizes the quadratic model, so the definition of $\mathcal D_\ell$ implies
\[
H_M(x_{k+1}) \le H_M(x_k) - \frac{\mathcal D_\ell H_M(x_k)}{2\ell}.
\]
Summing over $k=0,\ldots,K-1$ yields
\[
\sum_{k=0}^{K-1}\mathcal D_\ell H_M(x_k) \le 2\ell \left[ H_M(x_0)-\inf_{x\in\mathcal X}H_M(x) \right] \le 2\ell\Delta_x.
\]
Dividing by $K$ proves the result.
\end{proof}

\subsection{Proof of Corollary~\ref{cor:budget_identity}: Budget identity}
\label{app:proof_budget_identity}

\begin{proof}
Let
\[
q:=\frac{2\ell\Delta_x}{\epsilon_x^2},\qquad
K=\max\{1,\lceil q\rceil\}.
\]
Since $q\ge0$, we have $K\ge1$, $K\ge q$, and $K\le1+q$.
By Theorem~\ref{thm:total_budget} and the choice of $x_{\mathrm{out}}$,
\[
\mathcal D_\ell H_M(x_{\mathrm{out}})
=\min_{0\le k<K}\mathcal D_\ell H_M(x_k)
\le\frac{2\ell\Delta_x}{K}
=\epsilon_x^2\frac qK
\le\epsilon_x^2.
\]
This also covers $\Delta_x=0$, for which $K=1$.

For each outer iteration, the response is generated by $M$ inner steps.
Thus the prescribed inner-step count is
\[
N:=KM\le M\left(1+\frac{2\ell\Delta_x}{\epsilon_x^2}\right).
\]
Finally, the inner accuracy guarantees associated with the selected horizon
$M$ hold uniformly over $x\in\mathcal X$. Since $x_{\mathrm{out}}\in\mathcal X$,
these same guarantees hold at $x_{\mathrm{out}}$.
\end{proof}

\section{Proofs for Section~\ref{sec:gd}}\label{app:proofs_section4_reordered}

Throughout this section, recall that $b=\beta L^G_{yy}\in(0,1]$, $\omega_G\in(0,1]$,
$q_\omega=1+\omega_Gb\in(1,2]$, $s_G=\omega_Gc_G$,
$\phi(b)=b(1-b/2)$, and $y_0$ is independent of $x$, so $J_0(x)=0$. For $x_1,x_2\in\mathcal X$ we write $d_x:=\|x_1-x_2\|$. All derivative bounds are used on the trajectories and on the segments joining them, and all of them lie in
$\mathcal X\times\operatorname{int}\mathcal Y$ under Assumption~\ref{ass:set conditions}.

\subsection{Proof of Lemma~\ref{lem:gd-horizon}}\label{app:proof_inner_horizon}

\begin{proof}
Fix any $x\in\mathcal X$. Since $G(x,\cdot)$ is $L^G_{yy}$-smooth and the
inner recursion is $y_{t+1}(x)=y_t(x)-\beta\nabla_yG(x,y_t(x))$, the descent
lemma gives
\begin{align*}
 G(x,y_{t+1}(x))
 &\le G(x,y_t(x))
 +\langle\nabla_yG(x,y_t(x)),y_{t+1}(x)-y_t(x)\rangle
 +\frac{L^G_{yy}}2\|y_{t+1}(x)-y_t(x)\|^2\\
 &=G(x,y_t(x))-
 \left(\beta-\frac{L^G_{yy}}2\beta^2\right)
 \|\nabla_yG(x,y_t(x))\|^2.
\end{align*}
The coefficient is $\beta(1-b/2)>0$ for $b\in(0,1]$. Summing over
$t=0,\ldots,M-1$ and using \eqref{eq:Dw_definition}, we obtain
\begin{align*}
 \left(\beta-\frac{L^G_{yy}}2\beta^2\right)
 \sum_{t=0}^{M-1}\|\nabla_yG(x,y_t(x))\|^2
 &\le G(x,y_0)-G(x,y_M(x))\\
 &\le G(x,y_0)-\inf_{y\in\mathcal Y}G(x,y)
 \le D^G_w.
\end{align*}
The sum on the left is at least
$M\min_{0\le t<M}\|\nabla_yG(x,y_t(x))\|^2$, which proves
\eqref{eq:gd-best-res}. To have its upper bound  at most $\epsilon_y^2$, we can get \eqref{eq:gd-M-beta}. Since
\[
 \beta-\frac{L^G_{yy}}2\beta^2
 =\frac{b(1-b/2)}{L^G_{yy}},
\]
this condition is equivalent to $M\ge c_G/[b(1-b/2)]=M(b)$
in \eqref{eq:Mb}.

Finally, $\phi'(b)=1-b\ge0$ implies that $M(b)=c_G/\phi(b)$ is
nonincreasing, with
\[
 M'(b)=-\frac{c_G(1-b)}{\phi(b)^2}\le0,
 \qquad M(1)=2c_G.
\]
Using $1/2\le1-b/2\le1$ also gives
$c_G/b\le M(b)\le2c_G/b$.
\end{proof}

\subsection{Proof of Lemma~\ref{lem:gd-jac-norm}}\label{app:proof_response_lipschitz}

\begin{proof}
Fix any $x\in\mathcal X$ and $0\le t<M$. Assumptions~\ref{ass:lower_smoothness}
and~\ref{ass:wc} imply
\[
 -m_GI\preceq\nabla^2_{yy}G(x,y_t(x))\preceq L^G_{yy}I.
\]
The eigenvalues of $I-\beta\nabla^2_{yy}G(x,y_t(x))$ then lie in
$[1-b,1+\omega_Gb]$. Because $b\le1$, these eigenvalues are nonnegative,
so
\[
 \|I-\beta\nabla^2_{yy}G(x,y_t(x))\|
 \le1+\omega_Gb=q_\omega,
\]
which is \eqref{eq:gd-prop}.

Differentiating the inner recursion as in Lemma~\ref{lem:hypergradient}(i)
and using \eqref{eq:jacobian_recursion}, we have
\[
 J_{t+1}(x)
 =\bigl(I-\beta\nabla^2_{yy}G(x,y_t(x))\bigr)J_t(x)
 -\beta\nabla^2_{yx}G(x,y_t(x)).
\]
Therefore
\[
 \|J_{t+1}(x)\|\le q_\omega\|J_t(x)\|+\beta L^G_{yx}.
\]
As $J_0(x)=0$, repeated substitution gives
\begin{align*}
 \|J_t(x)\|
 &\le\beta L^G_{yx}\sum_{j=0}^{t-1}q_\omega^j
 =\beta L^G_{yx}\frac{q_\omega^t-1}{q_\omega-1}\\
 &=\frac{R_G}{\omega_G}(q_\omega^t-1)
 \le\frac{R_G}{\omega_G}q_\omega^t,
\end{align*}
where $q_\omega-1=\omega_Gb$ and $b=\beta L^G_{yy}$. This proves
\eqref{eq:gd-Jt}.

For $x_1,x_2\in\mathcal X$, the segment joining them lies in
$\mathcal X$. Integrating $J_t$ along this we have 
\begin{align*}
 \|y_t(x_1)-y_t(x_2)\|
 &\le\int_0^1\|J_t(x_2+\tau(x_1-x_2))\|\,d\tau
 \|x_1-x_2\|\\
 &\le\frac{R_G}{\omega_G}(q_\omega^t-1)\|x_1-x_2\|
 \le\frac{R_G}{\omega_G}q_\omega^t\|x_1-x_2\|.
\end{align*}
Setting $t=M$ proves \eqref{eq:gd-Lip-y}.
\end{proof}

\subsection{Proof of Lemma~\ref{lem:gd-jac-lip}}\label{app:proof_jacobian_lipschitz}

\begin{proof}
Fix $x_1,x_2\in\mathcal X$ and write
$y_t^i=y_t(x_i)$, $J_t^i=J_t(x_i)$,
$H_t^i=\nabla^2_{yy}G(x_i,y_t^i)$, and
$C_t^i=\nabla^2_{yx}G(x_i,y_t^i)$ for $i\in\{1,2\}$.
Also put $\Delta_t=J_t^1-J_t^2$. The initialization is independent of $x$,
so $\Delta_0=0$. Subtracting the two Jacobian recursions gives
\[
 \Delta_{t+1}=(I-\beta H_t^1)\Delta_t
 -\beta(H_t^1-H_t^2)J_t^2
 -\beta(C_t^1-C_t^2).
\]
By \eqref{eq:gd-prop},
\begin{align*}
 \|\Delta_{t+1}\|
 &\le q_\omega\|\Delta_t\|
 +\beta\|H_t^1-H_t^2\|\,\|J_t^2\|
 +\beta\|C_t^1-C_t^2\|.
\end{align*}
Assumption~\ref{ass:lower_smoothness} and Lemma~\ref{lem:gd-jac-norm}
give
\begin{align*}
 \|H_t^1-H_t^2\|,\ \|C_t^1-C_t^2\|
 &\le\bar L^G_2\bigl(d_x+\|y_t^1-y_t^2\|\bigr)\\
 &\le\bar L^G_2\left(1+\frac{R_G}{\omega_G}(q_\omega^t-1)\right)d_x,
\end{align*}
where $d_x=\|x_1-x_2\|$, while
$\|J_t^2\|\le(R_G/\omega_G)(q_\omega^t-1)$.
Consequently,
\[
 \|\Delta_{t+1}\|
 \le q_\omega\|\Delta_t\|
 +\beta\bar L^G_2
 \left(1+\frac{R_G}{\omega_G}(q_\omega^t-1)\right)^2d_x.
\]
Since $q_\omega^t\ge1$ and $0<\omega_G\le1$,
\[
 1+\frac{R_G}{\omega_G}(q_\omega^t-1)
 \le\max\{1,R_G\}
 \frac{\omega_G+q_\omega^t-1}{\omega_G}
 \le\frac{\max\{1,R_G\}}{\omega_G}q_\omega^t.
\]
Using $\beta\bar L^G_2\max\{1,R_G^2\}=bA^G_J$, it follows that
\[
 \|\Delta_{t+1}\|
 \le q_\omega\|\Delta_t\|
 +\frac{bA^G_J}{\omega_G^2}q_\omega^{2t}d_x.
\]
Unrolling this inequality from $\Delta_0=0$ gives
\begin{align*}
 \|\Delta_M\|
 &\le\frac{bA^G_J}{\omega_G^2}
 \sum_{t=0}^{M-1}q_\omega^{M-1-t}q_\omega^{2t}d_x\\
 &=\frac{bA^G_J}{\omega_G^2}
 q_\omega^{M-1}\sum_{t=0}^{M-1}q_\omega^t d_x\\
 &=\frac{A^G_J}{\omega_G^3}
 q_\omega^{M-1}(q_\omega^M-1)d_x\\
 &\le\frac{A^G_J}{\omega_G^3}q_\omega^{2M-1}d_x.
\end{align*}
which gives the Lipschitz bound for the response Jacobian in \eqref{eq:gd-Lip-J}.
\end{proof}

\subsection{Proof of Theorem~\ref{thm:gd-smooth}}\label{app:proof_HM_smoothness}

\begin{proof}
By Lemma~\ref{lem:gd-jac-norm},
\[
 \operatorname{Lip}_{\mathcal X}(y_M)
 \le\frac{R_G}{\omega_G}q_\omega^M,
 \qquad
 \sup_{x\in\mathcal X}\|J_M(x)\|
 \le\frac{R_G}{\omega_G}q_\omega^M.
\]
Lemma~\ref{lem:gd-jac-lip} also gives
\[
 \operatorname{Lip}_{\mathcal X}(J_M)
 \le\frac{A^G_J}{\omega_G^3}q_\omega^{2M-1}.
\]
Substituting these estimates into the smoothness-transfer bound of
Lemma~\ref{lem:smoothness_transfer} yields
\begin{align*}
 L_{H_M}
 &\le L^F_{xx}
 +(L^F_{xy}+L^F_{yx})\frac{R_G}{\omega_G}q_\omega^M\\
 &\quad+L^F_{yy}\frac{R_G^2}{\omega_G^2}q_\omega^{2M}
 +L^{0,F}_y\frac{A^G_J}{\omega_G^3}q_\omega^{2M-1}.
\end{align*}
Since $q_\omega\le2$ and $\omega_G\le1$,
\[
 L^F_{yy}\frac{R_G^2}{\omega_G^2}q_\omega^{2M}
 \le\frac{2L^F_{yy}R_G^2}{\omega_G^3}q_\omega^{2M-1}.
\]
The definitions \eqref{eq:BBLO}--\eqref{eq:BA-omega} imply
\[
 L_{H_M}\le L^F_{xx}+B^\omega_{\mathrm{BLO}}q_\omega^M
 +A^\omega_{\mathrm{BLO}}q_\omega^{2M-1},
\]
which is \eqref{eq:gd-envelope}.
\end{proof}

\subsection{Proof of Lemma~\ref{lem:const-sched} and the schedule envelope}
\label{app:proof_constant_optimal}

We first prove \eqref{eq:sched-envelope} for a varying inner stepsize, and
then show that a constant schedule is the optimal results for fixed $M$.

\begin{lemma}[Smoothness for a general schedule]\label{lem:app-sched-env}
Under the assumptions of Theorem~\ref{thm:gd-smooth}, let the inner loop
use $\beta_i=b_i/L^G_{yy}$, where $b_i\in(0,1]$ for
$i=0,\ldots,M-1$, and let
$\Gamma_t=\prod_{i<t}(1+\omega_Gb_i)$, so that
$\Gamma_M=\Gamma(\{b_i\})$. Then
\[
 \|J_t(x)\|\le\frac{R_G}{\omega_G}(\Gamma_t-1),\qquad
 \operatorname{Lip}_{\mathcal X}(y_t)
 \le\frac{R_G}{\omega_G}\Gamma_t,
\]
\[
 \operatorname{Lip}_{\mathcal X}(J_M)
 \le\frac{A^G_J}{\omega_G^3}\Gamma_M^2,
\]
and \eqref{eq:sched-envelope} holds.
\end{lemma}

\begin{proof}
From \eqref{eq:jacobian_recursion} and the propagation bound
\eqref{eq:gd-prop} applied with $b_i$, we have
\[
 \|J_{t+1}\|\le(1+\omega_Gb_t)\|J_t\|+\beta_tL^G_{yx}.
\]
Since $\beta_tL^G_{yx}=(R_G/\omega_G)\omega_Gb_t$ and $J_0=0$,
iteration gives
\begin{align*}
 \|J_t\|
 &\le\frac{R_G}{\omega_G}
 \sum_{j=0}^{t-1}\omega_Gb_j
 \prod_{i=j+1}^{t-1}(1+\omega_Gb_i)\\
 &=\frac{R_G}{\omega_G}(\Gamma_t-1).
\end{align*}
The last identity follows by telescoping the products. Integrating the
Jacobian along the segment joining two points of $\mathcal X$ yields the
stated bound on $\operatorname{Lip}_{\mathcal X}(y_t)$.

Next, the same subtraction of Jacobian recursions gives
\[
 \|\Delta_{t+1}\|
 \le(1+\omega_Gb_t)\|\Delta_t\|
 +\beta_t\bar L^G_2
 \left(1+\frac{R_G}{\omega_G}(\Gamma_t-1)\right)^2d_x.
\]
Because $\Gamma_t\ge1$ and $\omega_G\le1$, the squared factor is at most
$\max\{1,R_G^2\}\Gamma_t^2/\omega_G^2$. Thus,
\[
 \|\Delta_{t+1}\|
 \le(1+\omega_Gb_t)\|\Delta_t\|
 +\frac{b_tA^G_J}{\omega_G^2}\Gamma_t^2d_x.
\]
Unrolling from $\Delta_0=0$ and using
$\Gamma_{t+1}=\Gamma_t(1+\omega_Gb_t)$, we obtain
\begin{align*}
 \|\Delta_M\|
 &\le\frac{A^G_J}{\omega_G^2}
 \sum_{t=0}^{M-1}b_t\Gamma_t^2
 \frac{\Gamma_M}{\Gamma_{t+1}}d_x\\
 &=\frac{A^G_J}{\omega_G^2}\Gamma_M
 \sum_{t=0}^{M-1}\frac{b_t\Gamma_t}{1+\omega_Gb_t}d_x\\
 &\le\frac{A^G_J}{\omega_G^2}\Gamma_M
 \sum_{t=0}^{M-1}b_t\Gamma_t\,d_x\\
 &=\frac{A^G_J}{\omega_G^3}\Gamma_M(\Gamma_M-1)d_x
 \le\frac{A^G_J}{\omega_G^3}\Gamma_M^2d_x,
\end{align*}
where $\sum_{t=0}^{M-1}\omega_Gb_t\Gamma_t=\Gamma_M-1$.
Applying Lemma~\ref{lem:smoothness_transfer} to the response and
Jacobian bounds, and using
\[
 L^F_{yy}\frac{R_G^2}{\omega_G^2}\Gamma_M^2
 \le\frac{2L^F_{yy}R_G^2}{\omega_G^3}\Gamma_M^2,
\]
proves \eqref{eq:sched-envelope} with the coefficients in
\eqref{eq:BA-omega}.
\end{proof}

\begin{proof}[Proof of Lemma~\ref{lem:const-sched}]
For the varying stepsizes $\beta_i$, the descent estimate requires
\[
 \sum_{i=0}^{M-1}\phi(b_i)\ge c_G.
\]
Since $\phi(b)$ and $\log(1+\omega_Gb)$ are strictly increasing
on $(0,1]$, a minimizing schedule must have
\[
 \sum_{i=0}^{M-1}\phi(b_i)=c_G.
\]
This is the equality constraint in \eqref{eq:schedule-problem}.
Indeed, if the inequality were strict, one of the positive stepsizes
could be decreased while keeping the schedule feasible and strictly
reducing its growth factor. Since $\phi(b)\le1/2$, feasibility requires
$M\ge2c_G$. Conversely, if $M\ge2c_G$, a constant admissible stepsize
satisfies the equality, so this condition is also sufficient.

To minimize the product $\Gamma$, we equivalently minimize its logarithm.
Set $z_i=\phi(b_i)\in(0,1/2]$ and
$w_i=\sqrt{1-2z_i}$, so that $b_i=1-w_i$ and
$\sum_i z_i=c_G$. The objective is
$\sum_i\tilde g(z_i)$, where
\[
 \tilde g(z)=\log\bigl(1+\omega_G-\omega_G\sqrt{1-2z}\bigr).
\]
Writing $w=\sqrt{1-2z}$, direct differentiation for $z\in(0,1/2)$ gives
\[
 \tilde g'(z)=\frac{\omega_G}{w(1+\omega_G-\omega_Gw)},
 \qquad
 \tilde g''(z)=
 \frac{\omega_G\bigl(1+\omega_G-2\omega_Gw\bigr)}
 {w^3(1+\omega_G-\omega_Gw)^2}.
\]
Here $0<w<1$ and $0<\omega_G\le1$, so the numerator is strictly
positive. Thus $\tilde g$ is strictly convex on $(0,1/2)$ and, by
continuity, on $(0,1/2]$. Jensen's inequality now implies
\[
 \sum_{i=0}^{M-1}\tilde g(z_i)
 \ge M\tilde g\left(\frac{1}{M}\sum_{i=0}^{M-1}z_i\right)
 =M\tilde g\left(\frac{c_G}{M}\right),
\]
with equality only when every $z_i=c_G/M$. Because $\phi$ is strictly
increasing, every $b_i$ must be equal. The unique minimizer is therefore
the constant schedule satisfying
\[
 M\left(b^\star(M)-\frac{(b^\star(M))^2}{2}\right)=c_G,
\]
whose admissible root is \eqref{eq:bstarM}. In particular,
$\beta^\star(M)=b^\star(M)/L^G_{yy}$.
\end{proof}

For completeness, the comparison with the constant-stepsize envelope
is as follows. By Lemma~\ref{lem:app-sched-env}, the right-hand side of
\eqref{eq:sched-envelope} is monotone in \(\Gamma\).
Since the minimizing schedule has
$\Gamma^\star=\Gamma(\{b_i^\star\})\le\Gamma(\{b_i\})$,
that right-hand side is minimized by the constant schedule.
At that schedule, \eqref{eq:ell} has the same constant and first-order
terms as \eqref{eq:sched-envelope}, while its last term is
$A^\omega_{\mathrm{BLO}}(\Gamma^\star)^2/q_\omega$. Since
$1\le q_\omega\le2$,
\[
 \ell(M,b^\star(M))
 \le L^F_{xx}+B^\omega_{\mathrm{BLO}}\Gamma^\star
 +A^\omega_{\mathrm{BLO}}(\Gamma^\star)^2
 \le2\ell(M,b^\star(M)).
\]

\subsection{Proof of Theorem~\ref{thm:cand}}\label{app:proof_candidate_selection}

\begin{proof}
First, we get the derivative that $M'(b)=-c_G(1-b)/\phi(b)^2\le0$ on $(0,1]$. So the
polynomial contribution $L^F_{xx}M(b)$ is minimized at $b_P^\star=1$.

For each $q\in\{1,2\}$, consider the corresponding exponential
contribution $M(b)e^{qS_\omega(b)}$. Differentiating
$M(b)=c_G/\phi(b)$ we have
\[
 M'(b)=-\frac{(1-b)M(b)^2}{c_G}.
\]
Since $S_\omega(b)=M(b)\log(1+\omega_Gb)$,
\[
 S_\omega'(b)
 =-\frac{(1-b)M(b)}{c_G}S_\omega(b)
 +\frac{\omega_GM(b)}{1+\omega_Gb}.
\]
Thus,
\begin{align*}
 \frac{d}{db}\log\bigl(M(b)e^{qS_\omega(b)}\bigr)
 &=\frac{M'(b)}{M(b)}+qS_\omega'(b)\\
 &=\frac{M(b)}{c_G}
 \left[-(1-b)\bigl(1+qS_\omega(b)\bigr)
 +\frac{q\omega_Gc_G}{1+\omega_Gb}\right].
\end{align*}
An interior stationary point must satisfy
\[
 \frac{s_G}{1+\omega_Gb}
 =(1-b)\left(\frac1q+S_\omega(b)\right),
\]
which is \eqref{eq:stationarity}.

By \eqref{eq:S-expansion}, expansion on the right side is
\[
 S_\omega(b)=s_G\left[1+\frac{1-\omega_G}{2}b
 +\left(\frac{1-\omega_G}{4}+\frac{\omega_G^2}{3}\right)b^2
 +O(b^3)\right].
\]
On the left side, we expand $(1+\omega_Gb)^{-1}$ to second order, and after cancelling the constant terms, the stationary equation becomes
\begin{align*}
 0={}&-\frac1q
 +\left(\frac1q+\frac{1-\omega_G}{2}s_G\right)b\\
 &+s_G\left(\frac{1-\omega_G}{4}
 +\frac{2\omega_G^2}{3}\right)b^2+O(s_Gb^3).
\end{align*}
Dropping the remainder and multiplying by $q$ gives precisely
\eqref{eq:cand-quadratic}. This is a second-order approximation to
\eqref{eq:stationarity}, not an identity for the stationary points of
the unapproximated exponential contributions.

The coefficient of $b$ in \eqref{eq:cand-quadratic} is
$a_1=1+qs_G(1-\omega_G)/2\ge1$, and the coefficient of $b^2$ is
$a_2=qs_G((1-\omega_G)/4+2\omega_G^2/3)>0$. Therefore that equation
has exactly one positive root,
\[
 b_q^\omega=\frac{2}{a_1+\sqrt{a_1^2+4a_2}},
\]
which is \eqref{eq:bomega-q}. Moreover,
\[
 0<b_q^\omega\le\frac1{a_1}\le1.
\]
Thus, $b_P^\star,b_M^\omega,b_D^\omega\in(0,1]$.
Because the candidate set is finite and $N_{\mathrm{BLO}}$ is finite
at each candidate, the minimum in \eqref{eq:cand-select} is attained.
The theorem selects the least costly candidate by evaluating the full
reduced cost; it does not assert global minimization over $(0,1]$.
\end{proof}

\subsection{Proof of Lemma~\ref{lem:exponent}}\label{app:proof_exponent_bounds}

\begin{proof}
For $b\in(0,1]$, recall that $s_G=\omega_Gc_G$ and
\[
 \frac{S_\omega(b)}{s_G}
 =\frac{\log(1+\omega_Gb)}{\omega_Gb(1-b/2)}.
\]
We first prove part (i). The elementary bound
$\log(1+u)\ge u-u^2/2$ for $0<u\le1$ gives
\begin{align*}
 \frac{S_\omega(b)}{s_G}
 &\ge\frac{1-\omega_Gb/2}{1-b/2}\\
 &\ge\left(1-\frac{\omega_Gb}{2}\right)
 \left(1+\frac b2\right)\\
 &=1+\frac{1-\omega_G}{2}b-\frac{\omega_G}{4}b^2.
\end{align*}
The first inequality is strict for $b>0$. In addition,
$1-\omega_Gb/2\ge1-b/2$ because $\omega_G\le1$,
so $S_\omega(b)>s_G$.

For the upper bound, the alternating-series inequality
$\log(1+u)\le u-u^2/2+u^3/3$ yields
\begin{align*}
 \log(1+\omega_Gb)
 -\omega_Gb\left(1-\frac b2\right)
 &\le\frac{\omega_G(1-\omega_G)}2b^2
 +\frac{\omega_G^3}{3}b^3.
\end{align*}
Dividing by $\omega_Gb(1-b/2)$ and adding $1$ we can get the upper inequality in \eqref{eq:S-global}. This upper bound tends to $1$
when divided by $s_G$ as $b\downarrow0$, proving
$S_\omega(b)\to s_G$.
At $b=1$, the identity $M(1)=2c_G$ gives
\[
 S_\omega(1)=2c_G\log(1+\omega_G)
 \ge(2\log2)s_G,
\]
where the inequality follows from concavity of $\log(1+u)$ between
$u=0$ and $u=1$.
Finally, multiplying
\[
 \frac{\log(1+\omega_Gb)}{\omega_Gb}
 =1-\frac{\omega_Gb}{2}+\frac{\omega_G^2b^2}{3}+O(b^3)
\]
by
$1/(1-b/2)=1+b/2+b^2/4+O(b^3)$ gives
\eqref{eq:S-expansion}.

For part (ii), let $q\in\{1,2\}$, and take $b=b_q^\omega$.
The coefficients $a_1,a_2$ from the proof of
Theorem~\ref{thm:cand} satisfy $a_1b+a_2b^2=1$. Rearranging this
equation gives
\begin{align*}
 qs_G\left(\frac{1-\omega_G}{2}b+\frac{\omega_G^2}{3}b^2\right)
 &=1-b-qs_G\left(\frac{1-\omega_G}{4}
 +\frac{\omega_G^2}{3}\right)b^2\\
 &\le1-b\le1-\frac b2.
\end{align*}
Inserting this inequality in the upper bound of
\eqref{eq:S-global}, we obtain
\[
 0<S_\omega(b_q^\omega)-s_G\le\frac1q.
\]
For $q=1$ and $q=2$, these are the two inequalities in
\eqref{eq:S-cand}.

It remains to bound the horizon. The quadratic root formula gives
\[
 \frac1{b_q^\omega}
 =\frac{a_1+\sqrt{a_1^2+4a_2}}2,
 \qquad
 \max\{a_1,\sqrt{a_2}\}
 \le\frac1{b_q^\omega}\le a_1+\sqrt{a_2}.
\]
Since $q\ge1$,
\[
 a_1\ge\max\left\{1,\frac{(1-\omega_G)s_G}{2}\right\},
 \qquad
 \sqrt{a_2}\ge\omega_G\sqrt{\frac{2s_G}{3}}
 \ge\frac{\omega_G\sqrt{s_G}}2.
\]
Thus $1/b_q^\omega\ge\nu_\omega/2$, with $\nu_\omega$ as in
Section~\ref{sec:gd}. Conversely, $q\le2$ implies
\[
 a_1\le1+(1-\omega_G)s_G,
 \qquad
 \sqrt{a_2}
 \le\sqrt{\frac{(1-\omega_G)s_G}{2}}
 +\frac{2\omega_G}{\sqrt3}\sqrt{s_G}.
\]
Using the definition of $\nu_\omega$ in each term shows that
\[
 \frac1{b_q^\omega}
 \le\left(3+\frac2{\sqrt3}\right)\nu_\omega
 \le5\nu_\omega.
\]
Together with $c_G/b\le M(b)\le2c_G/b$, these inequalities give
\eqref{eq:M-cand}.

Finally, $q_\omega^{M(b)}=e^{S_\omega(b)}$ and
$q_\omega^{2M(b)-1}=e^{2S_\omega(b)}/q_\omega$. At either
$b_M^\omega$ or $b_D^\omega$, the preceding bounds give
$s_G\le S_\omega(b)\le s_G+1$ and $1\le q_\omega\le2$, which implies \eqref{eq:Theta-growth}.
\end{proof}

\subsection{Proof of Lemma~\ref{lem:envelope}}\label{app:proof_envelope_comparison}

\begin{proof}
The expressions \eqref{eq:ell-S} and \eqref{eq:S-global} give, for every
$b\in(0,1]$,
\begin{align*}
 \ell(M(b),b)
 &=L^F_{xx}+B^\omega_{\mathrm{BLO}}e^{S_\omega(b)}
 +A^\omega_{\mathrm{BLO}}\frac{e^{2S_\omega(b)}}{q_\omega}\\
 &\ge L^F_{xx}+B^\omega_{\mathrm{BLO}}e^{s_G}
 +\frac12A^\omega_{\mathrm{BLO}}e^{2s_G}\\
 &\ge\frac12G^\omega_{\mathrm{BLO}}(s_G).
\end{align*}
Here we used $S_\omega(b)\ge s_G$, $q_\omega\le2$, and the
nonnegativity of all three coefficients, which is \eqref{eq:env-lower}.

At $b=b_M^\omega$, Lemma~\ref{lem:exponent}(ii) gives
$S_\omega(b)-s_G\le1$. Thus,
\begin{align*}
 \ell(M(b_M^\omega),b_M^\omega)
 &\le L^F_{xx}+eB^\omega_{\mathrm{BLO}}e^{s_G}
 +e^2A^\omega_{\mathrm{BLO}}e^{2s_G}\\
 &\le(1+e+e^2)G^\omega_{\mathrm{BLO}}(s_G).
\end{align*}
Similarly, at $b=b_D^\omega$ the stronger estimate
$S_\omega(b)-s_G\le1/2$ gives
\begin{align*}
 \ell(M(b_D^\omega),b_D^\omega)
 &\le L^F_{xx}+\sqrt e\,B^\omega_{\mathrm{BLO}}e^{s_G}
 +eA^\omega_{\mathrm{BLO}}e^{2s_G}\\
 &\le(1+\sqrt e+e)G^\omega_{\mathrm{BLO}}(s_G).
\end{align*}
We used $q_\omega\ge1$ in both upper bounds. This proves
\eqref{eq:env-upper}.
\end{proof}

\subsection{Proof of the algorithm guarantees and of \texorpdfstring{\eqref{eq:rounding}}{the rounding bound}}
\label{app:proof_algorithm_guarantees}

\begin{proof}
By Theorem~\ref{thm:cand}, the selected normalized stepsize
$b^\star\in(0,1]$, and $\beta^\star=b^\star/L^G_{yy}$ is admissible.
The integer horizon $M^\star=\lceil M(b^\star)\rceil$ satisfies
$M^\star\ge M(b^\star)$, so Lemma~\ref{lem:gd-horizon} implies
\[
 r_{M^\star}(x)\le\epsilon_y\qquad\text{for all }x\in\mathcal X.
\]
For this integer horizon, Theorem~\ref{thm:gd-smooth} gives
$L_{H_{M^\star}}\le\ell(M^\star,b^\star)=\ell^\star$.
Applying Corollary~\ref{cor:budget_identity} to the outer recursion
\eqref{eq:outer_gd} with $\eta^\star=1/\ell^\star$ and the prescribed
$K^\star$ yields
\[
 D_{\ell^\star}H_{M^\star}(x_{\mathrm{out}})\le\epsilon_x^2.
\]
Because the inner guarantee holds uniformly on $\mathcal X$, it also
holds at $x_{\mathrm{out}}$.

We next establish \eqref{eq:rounding}. By its stated hypotheses,
$M(b^\star)\ge1$ and
$2\Delta_x\ell(M(b^\star),b^\star)/\epsilon_x^2\ge1$.
Since $M^\star< M(b^\star)+1$ and the terms of $\ell(M,b^\star)$
are nonnegative, increasing $M$ to $M^\star$ multiplies each exponential
term by no more than $q_\omega^2\le4$. Hence
\[
 \ell(M(b^\star),b^\star)
 \le\ell^\star
 \le4\ell(M(b^\star),b^\star).
\]
It follows that
\begin{align*}
 M^\star&\le2M(b^\star),\\
 K^\star
 &=\left\lceil\frac{2\Delta_x\ell^\star}{\epsilon_x^2}\right\rceil
 \le\frac{4\Delta_x\ell^\star}{\epsilon_x^2}
 \le\frac{16\Delta_x\ell(M(b^\star),b^\star)}{\epsilon_x^2}.
\end{align*}
The unrounded product is
$N_{\mathrm{BLO}}(b^\star)=
2\Delta_xM(b^\star)\ell(M(b^\star),b^\star)/\epsilon_x^2$.
Using the last two inequalities gives
\[
 N_{\mathrm{BLO}}(b^\star)
 \le M^\star K^\star=N^\star_{\mathrm{impl}}
 \le16N_{\mathrm{BLO}}(b^\star),
\]
where the first inequality follows directly from the ceiling operations
and the monotonicity of $\ell$ in $M$.
\end{proof}

\subsection{Proof of Theorem~\ref{thm:gd-regimes}}\label{app:proof_regime_complexity}

\begin{proof}
Assume $s_G\ge1$. By Lemma~\ref{lem:exponent}(ii), for each
$q\in\{1,2\}$,
\[
 \frac12c_G\nu_\omega\le M(b_q^\omega)
 \le10c_G\nu_\omega.
\]
The lower bound \eqref{eq:env-lower} and the candidate upper bounds
\eqref{eq:env-upper} yield
\[
 \frac12G^\omega_{\mathrm{BLO}}(s_G)
 \le\ell(M(b_q^\omega),b_q^\omega)
 \le(1+e+e^2)G^\omega_{\mathrm{BLO}}(s_G).
\]
Multiplying by $2\Delta_xM(b_q^\omega)/\epsilon_x^2$ proves
\begin{equation}\label{eq:app-cand-two-sided}
 \frac{\Delta_x}{2\epsilon_x^2}c_G\nu_\omega
 G^\omega_{\mathrm{BLO}}(s_G)
 \le N_{\mathrm{BLO}}(b_q^\omega)
 \le\frac{20(1+e+e^2)\Delta_x}{\epsilon_x^2}c_G\nu_\omega
 G^\omega_{\mathrm{BLO}}(s_G).
\end{equation}

Then we consider the boundary candidate $b_P^\star=1$.
From Lemma~\ref{lem:exponent}(i),
\[
 M(1)=2c_G,
 \qquad S_\omega(1)\ge(2\log2)s_G.
\]
If regime (M) holds, then
$G^\omega_{\mathrm{BLO}}(s_G)=B^\omega_{\mathrm{BLO}}e^{s_G}$, and hence
\[
 \ell(M(1),1)
 \ge B^\omega_{\mathrm{BLO}}e^{S_\omega(1)}
 \ge G^\omega_{\mathrm{BLO}}(s_G)
 e^{(2\log2-1)s_G}.
\]
If regime (D) holds, then
$G^\omega_{\mathrm{BLO}}(s_G)=A^\omega_{\mathrm{BLO}}e^{2s_G}$,
and $q_\omega(1)=1+\omega_G\le2$ gives
\[
 \ell(M(1),1)
 \ge\frac12A^\omega_{\mathrm{BLO}}e^{2S_\omega(1)}
 \ge\frac12G^\omega_{\mathrm{BLO}}(s_G)
 e^{2(2\log2-1)s_G}.
\]
Because $s_G\ge1$, both cases imply
\[
 N_{\mathrm{BLO}}(1)
 \ge\frac{2\Delta_x}{\epsilon_x^2}c_G
 G^\omega_{\mathrm{BLO}}(s_G)e^{(2\log2-1)s_G}.
\]
Moreover, $e^t\ge et$ for $t\ge0$ and
\[
 \nu_\omega=\max\{1,(1-\omega_G)s_G,\omega_G\sqrt{s_G}\}
 \le s_G.
\]
Thus,
\[
 N_{\mathrm{BLO}}(1)
 \ge\frac{2e(2\log2-1)\Delta_x}{\epsilon_x^2}
 c_G\nu_\omega G^\omega_{\mathrm{BLO}}(s_G).
\]
Thus, in regimes (M) and (D), the endpoint and both exponential
candidates have costs bounded below by absolute multiples of
$\Delta_xc_G\nu_\omega G^\omega_{\mathrm{BLO}}(s_G)/\epsilon_x^2$,
while \eqref{eq:app-cand-two-sided} supplies the matching upper bound.
The selected minimum therefore has this two-sided order.
Substituting $G^\omega_{\mathrm{BLO}}(s_G)
=B^\omega_{\mathrm{BLO}}e^{s_G}$ and using \eqref{eq:BA-omega}
proves \eqref{eq:rate-M}; substituting
$G^\omega_{\mathrm{BLO}}(s_G)=A^\omega_{\mathrm{BLO}}e^{2s_G}$
and using \eqref{eq:ABLO}, \eqref{eq:AJ}, and \eqref{eq:BA-omega}
proves \eqref{eq:rate-D}. Either corresponding exponential candidate
is within an absolute factor of the selected cost.

In regime (P), the envelope equals $L^F_{xx}$. For every admissible
$b$, we have $M(b)\ge2c_G$ and $\ell(M(b),b)\ge L^F_{xx}$.
Thus
\[
 N_{\mathrm{BLO}}(b)\ge
 \frac{4\Delta_x}{\epsilon_x^2}c_GL^F_{xx}.
\]
This proves the lower bound in \eqref{eq:rate-P} without using the
later proposition. The upper bound follows by selecting $b_M^\omega$
in \eqref{eq:app-cand-two-sided}.
When the stronger conditions \eqref{eq:endpoint-cond} hold, the two
nonpolynomial terms of $\ell(M(1),1)$ are each at most $L^F_{xx}$, so
\[
 L^F_{xx}\le\ell(M(1),1)\le3L^F_{xx}.
\]
Since $M(1)=2c_G$,
\[
 \frac{4\Delta_x}{\epsilon_x^2}c_GL^F_{xx}
 \le N_{\mathrm{BLO}}(1)
 \le\frac{12\Delta_x}{\epsilon_x^2}c_GL^F_{xx}.
\]
The same uniform lower bound, applied to the minimum over all three
candidates, proves \eqref{eq:rate-P-sharp}.

Finally, we check that \eqref{eq:endpoint-cond} indeed implies regime (P).
By the endpoint bound on $S_\omega(1)$,
\[
 (1+\omega_G)^{2c_G}=e^{S_\omega(1)}\ge e^{s_G}.
\]
The first condition of \eqref{eq:endpoint-cond} thus implies
$B^\omega_{\mathrm{BLO}}e^{s_G}\le L^F_{xx}$.
For the second condition, note that
\begin{align*}
 (1+\omega_G)^{4c_G-1}
 &=\frac{e^{2S_\omega(1)}}{1+\omega_G}\\
 &\ge\frac12e^{(4\log2)s_G}
 =e^{2s_G}\frac12e^{(4\log2-2)s_G}
 \ge e^{2s_G}.
\end{align*}
The last inequality uses $s_G\ge1$ and
$4\log2-2\ge\log2$. Therefore
$A^\omega_{\mathrm{BLO}}e^{2s_G}\le L^F_{xx}$, proving
$G^\omega_{\mathrm{BLO}}(s_G)=L^F_{xx}$ as required.
\end{proof}

\subsection{Proof of Proposition~\ref{prop:gd-lower}}\label{app:proof_proxy_lower_bound}

\begin{proof}
For every admissible $b\in(0,1]$, we have
$\phi(b)=b(1-b/2)\le1/2$, so
\[
 M(b)=\frac{c_G}{\phi(b)}\ge2c_G.
\]
By Lemma~\ref{lem:envelope},
\[
 \ell(M(b),b)\ge\frac12G^\omega_{\mathrm{BLO}}(s_G).
\]
Multiplying the two bounds in the reduced budget formula gives
\begin{align*}
 N_{\mathrm{BLO}}(b)
 &=\frac{2\Delta_x}{\epsilon_x^2}M(b)\ell(M(b),b)\\
 &\ge\frac{2\Delta_x}{\epsilon_x^2}
 c_GG^\omega_{\mathrm{BLO}}(s_G).
\end{align*}
This proves the stated uniform lower bound, including its infimum
with respect to $b$. On the other hand,
\eqref{eq:app-cand-two-sided} bounds the selected candidate cost above
by an absolute multiple of
$\Delta_xc_G\nu_\omega G^\omega_{\mathrm{BLO}}(s_G)/\epsilon_x^2$.
Dividing by the uniform lower bound shows that the three-candidate
selection is within a factor $O(\nu_\omega)$ of
$\inf_{0<b\le1}N_{\mathrm{BLO}}(b)$.
When \eqref{eq:endpoint-cond} holds, Theorem~\ref{thm:gd-regimes}
and the same uniform lower bound give an absolute-factor comparison.
\end{proof}

\subsection{Proof of Theorem~\ref{thm:gd-partition}}\label{app:proof_exact_partition}

\begin{proof}
All three coefficients are positive under the assumptions of the
theorem. We consider the envelope
\[
 G^\omega_{\mathrm{BLO}}(s)
 =\max\left\{L^F_{xx},
 B^\omega_{\mathrm{BLO}}e^s,
 A^\omega_{\mathrm{BLO}}e^{2s}\right\}.
\]
Its pairwise equalities occur at
\begin{align*}
 L^F_{xx}=B^\omega_{\mathrm{BLO}}e^s
 &\quad\Longleftrightarrow\quad s=c_{12}^\omega,\\
 B^\omega_{\mathrm{BLO}}e^s=A^\omega_{\mathrm{BLO}}e^{2s}
 &\quad\Longleftrightarrow\quad s=c_{23}^\omega,\\
 L^F_{xx}=A^\omega_{\mathrm{BLO}}e^{2s}
 &\quad\Longleftrightarrow\quad s=c_{13}^\omega,
\end{align*}
where the thresholds are those in \eqref{eq:thresholds-omega}.
By \eqref{eq:BA-omega}, their representations in the original
coefficients are consistent with
$B^\omega_{\mathrm{BLO}}=B_{\mathrm{BLO}}/\omega_G$ and
$A^\omega_{\mathrm{BLO}}=A_{\mathrm{BLO}}/\omega_G^3$.
In particular,
\[
 c_{13}^\omega
 =\frac12\log\frac{L^F_{xx}}{A^\omega_{\mathrm{BLO}}}
 =\frac12\left(
 \log\frac{L^F_{xx}}{B^\omega_{\mathrm{BLO}}}
 +\log\frac{B^\omega_{\mathrm{BLO}}}{A^\omega_{\mathrm{BLO}}}
 \right)
 =\frac{c_{12}^\omega+c_{23}^\omega}{2},
\]
proving \eqref{eq:threshold-identity}.

Moreover, the condition
$\omega_G B_{\mathrm{BLO}}^2>L^F_{xx}A_{\mathrm{BLO}}$
is equivalent to
\[
 (B^\omega_{\mathrm{BLO}})^2
 >L^F_{xx}A^\omega_{\mathrm{BLO}}
 \quad\Longleftrightarrow\quad
 c_{12}^\omega<c_{23}^\omega.
\]
We can partition the envelope into two scenarios.

In Scenario A, the threshold identity gives
$c_{12}^\omega<c_{13}^\omega<c_{23}^\omega$.
If $s\le c_{12}^\omega$, then
\[
 B^\omega_{\mathrm{BLO}}e^s\le L^F_{xx},\qquad
 A^\omega_{\mathrm{BLO}}e^{2s}\le L^F_{xx}
\]
because $s\le c_{12}^\omega<c_{13}^\omega$.
If $c_{12}^\omega<s\le c_{23}^\omega$, then
\[
 B^\omega_{\mathrm{BLO}}e^s>L^F_{xx},\qquad
 A^\omega_{\mathrm{BLO}}e^{2s}
 \le B^\omega_{\mathrm{BLO}}e^s.
\]
Finally, if $s>c_{23}^\omega$, then
$A^\omega_{\mathrm{BLO}}e^{2s}$ exceeds both
$B^\omega_{\mathrm{BLO}}e^s$ and $L^F_{xx}$, since
$s>c_{23}^\omega>c_{13}^\omega$.
These are the three branches of \eqref{eq:partition-A}.

In Scenario B,
$c_{23}^\omega\le c_{13}^\omega\le c_{12}^\omega$.
For $s\le c_{13}^\omega$, both exponential terms are at most
$L^F_{xx}$. For $s>c_{13}^\omega$, the last exponential term
exceeds $L^F_{xx}$ and is no smaller than the first exponential
term because $s>c_{13}^\omega\ge c_{23}^\omega$.
This gives \eqref{eq:partition-B}, with no interval in which the
first exponential term alone dominates. Equality in the scenario
condition makes all three thresholds coincide, and the three
terms tie only at that crossing.
\end{proof}

\subsection{Proof of Corollary~\ref{cor:gd-poly}}\label{app:proof_polynomial_tractability}

\begin{proof}
By \eqref{eq:thresholds-omega},
\[
 s_G\le c_{12}^\omega
 \quad\Longleftrightarrow\quad
 B^\omega_{\mathrm{BLO}}e^{s_G}\le L^F_{xx},
\]
and
\[
 s_G\le c_{13}^\omega
 \quad\Longleftrightarrow\quad
 A^\omega_{\mathrm{BLO}}e^{2s_G}\le L^F_{xx}.
\]
Thus, \eqref{eq:poly-cond} implies
$G^\omega_{\mathrm{BLO}}(s_G)=L^F_{xx}$, with $s_G\ge1$.
The polynomial-regime bounds in Theorem~\ref{thm:gd-regimes}
give
\[
 \frac{\Delta_x}{\epsilon_x^2}c_GL^F_{xx}
 \lesssim N^\star_{\mathrm{BLO}}
 \lesssim\frac{\Delta_x}{\epsilon_x^2}c_G\nu_\omega L^F_{xx}.
\]
To express the upper bound in the original problem constants, use
$c_G=D^G_wL^G_{yy}/\epsilon_y^2$,
$s_G=m_GD^G_w/\epsilon_y^2$, and
$\omega_G=m_G/L^G_{yy}$. Then
\begin{align*}
 c_G\nu_\omega
 &=\max\{c_G,c_G(1-\omega_G)s_G,
 c_G\omega_G\sqrt{s_G}\}\\
 &=\max\left\{
 \frac{D^G_wL^G_{yy}}{\epsilon_y^2},
 \frac{(L^G_{yy}-m_G)m_G(D^G_w)^2}{\epsilon_y^4},
 \frac{(m_GD^G_w)^{3/2}}{\epsilon_y^3}\right\}.
\end{align*}
The last identity uses $c_G\omega_G=s_G$.
Substituting this expression proves \eqref{eq:poly-rate}.
Under \eqref{eq:endpoint-cond}, we use the sharper bound
\eqref{eq:rate-P-sharp}, which can give
\eqref{eq:poly-rate-sharp} by the same substitution.
\end{proof}

\subsection{Proofs for Section~\ref{sec:gd-nonconvex}}\label{app:proof_nonconvex_specialization}

\begin{lemma}[Lower curvature bounds and weak convexity]\label{lem:app-wc}
Let $m\ge0$, and suppose
$\nabla^2_{yy}G(x,y)\succeq-mI$ for all $y\in\mathcal Y$.
Then $G(x,\cdot)+\frac m2\|\cdot\|^2$ is convex on the convex set
$\mathcal Y$. In particular,
Assumption~\ref{ass:lower_smoothness} implies
Assumption~\ref{ass:wc} with $m_G=L^G_{yy}$, and
$G(x,\cdot)$ is $L^G_{yy}$-weakly convex on $\mathcal Y$ for every
$x\in\mathcal X$.
\end{lemma}

\begin{proof}
Fix $x\in\mathcal X$ and $y,y'\in\mathcal Y$. Convexity of
$\mathcal Y$ makes sure that the entire segment
$y+\tau(y'-y)$, $\tau\in[0,1]$, lies in $\mathcal Y$.
By the Hessian lower bound,
\[
 (y'-y)^\top\left[\nabla^2_{yy}G(x,y+\tau(y'-y))+mI\right](y'-y)
 \ge0.
\]
Thus, the second derivative along each segment of
$G(x,\cdot)+\frac m2\|\cdot\|^2$ is nonnegative, so the function is convex on $\mathcal Y$.

On the other hand, Assumption~\ref{ass:lower_smoothness} gives $\|\nabla^2_{yy}G(x,y)\|\le L^G_{yy}$. Since the Hessian is symmetric, all its eigenvalues belong to $[-L^G_{yy},L^G_{yy}]$, so
\[
 \nabla^2_{yy}G(x,y)\succeq-L^G_{yy}I
 \qquad\text{for every }(x,y)\in\mathcal U.
\]
This is Assumption~\ref{ass:wc} with $m_G=L^G_{yy}$.
The first part of the proof then establishes the weak convexity as we mentioned.
\end{proof}

\begin{proof}[Proof of Corollary~\ref{cor:gd-nonconvex}]
By Lemma~\ref{lem:app-wc}, Assumption~\ref{ass:wc} can be used with
$m_G=L^G_{yy}$ and thus $\omega_G=1$.
The notation from Section~\ref{sec:gd} consequently reduces to
\[
 q_\omega=1+b,\qquad s_G=c_G,\qquad
 B^\omega_{\mathrm{BLO}}=B_{\mathrm{BLO}},\qquad
 A^\omega_{\mathrm{BLO}}=A_{\mathrm{BLO}},
\]
\[
 G^\omega_{\mathrm{BLO}}=G_{\mathrm{BLO}},\qquad
 S_\omega=S,\qquad
 \frac{R_G}{\omega_G}=R_G,\qquad
 \frac{A_J^G}{\omega_G^3}=A_J^G.
\]
We verify each part of the corollary using these substitutions.

Part (i) follows directly from
Lemmas~\ref{lem:gd-jac-norm}, \ref{lem:gd-jac-lip}, and
Theorem~\ref{thm:gd-smooth}, with $\omega_G=1$.

For part (ii), the quadratic equation \eqref{eq:cand-quadratic} becomes
\[
 b+\frac{2qc_G}{3}b^2=1,\qquad q\in\{1,2\},
\]
whose positive root is \eqref{eq:cand-nc}.
The bounds at those candidates are already contained in
Lemma~\ref{lem:exponent}(ii).
To prove the global upper bound on $S(b)$, differentiate directly:
\[
 \frac{d}{db}\left(\frac{\log(1+b)}{\phi(b)}\right)
 =\frac{\phi(b)/(1+b)-(1-b)\log(1+b)}{\phi(b)^2}.
\]
The numerator is zero at $b=0$ and has derivative
\[
 \log(1+b)-\frac{\phi(b)}{(1+b)^2}
 \ge\phi(b)\left(1-\frac1{(1+b)^2}\right)>0,
\]
where we used $\log(1+b)\ge\phi(b)$.
This last inequality follows because both functions vanish at $b=0$
and
\[
 \frac{d}{db}\bigl[\log(1+b)-\phi(b)\bigr]
 =\frac{b^2}{1+b}\ge0.
\]
So $\log(1+b)/\phi(b)$ increases from $1$ as $b\downarrow0$
to $2\log2$ at $b=1$. It follows that
\[
 c_G\le S(b)\le(2\log2)c_G.
\]
The roots of \eqref{eq:cand-nc} also give
\[
 b_M^\star,b_D^\star=\Theta(c_G^{-1/2})
 \quad\text{as }c_G\to\infty.
\]
At $\omega_G=1$ and $c_G\ge1$,
$\nu_\omega=\sqrt{c_G}$. The horizon bound \eqref{eq:M-cand} gives
$M(b_M^\star),M(b_D^\star)=\Theta(c_G^{3/2})$, while
$M(1)=2c_G$. This completes part (ii).

Part (iii) follows from Proposition~\ref{prop:gd-lower} and
Theorem~\ref{thm:gd-regimes} at $\omega_G=1$, using
$c_G\nu_\omega=c_G^{3/2}$ for $c_G\ge1$.
In particular, the endpoint conditions \eqref{eq:endpoint-cond} become
\[
 B_{\mathrm{BLO}}2^{2c_G}\le L^F_{xx},\qquad
 A_{\mathrm{BLO}}2^{4c_G-1}\le L^F_{xx}.
\]

Part (iv) is Theorem~\ref{thm:gd-partition} with
$c_{ij}^\omega=c_{ij}$ and the scenario condition
$B_{\mathrm{BLO}}^2\gtrless L^F_{xx}A_{\mathrm{BLO}}$.

Finally, part (v) follows from Corollary~\ref{cor:gd-poly}.
When $m_G=L^G_{yy}$, the middle term in \eqref{eq:poly-rate}
vanishes, and its third term becomes
$(D^G_wL^G_{yy})^{3/2}/\epsilon_y^3$.
This term dominates the first when $c_G\ge1$, proving the
claimed specialization.
\end{proof}

\paragraph{Explanation of Remark~\ref{rem:omega1}.}
At $\omega_G=1$, the expansion \eqref{eq:S-expansion} becomes
\[
 S(b)=c_G\left(1+\frac{b^2}{3}+O(b^3)\right),
\]
so its linear term vanishes. The roots in \eqref{eq:cand-nc}
then give $b_M^\star,b_D^\star=\Theta(c_G^{-1/2})$ and,
by \eqref{eq:M-cand}, a horizon of order $c_G^{3/2}$.

For any fixed $\omega_G<1$, if $\epsilon_y\downarrow0$ while the
other problem constants remain fixed and positive, then
$s_G=m_GD^G_w/\epsilon_y^2\to\infty$ and
\[
 \frac{(1-\omega_G)s_G}{\omega_G\sqrt{s_G}}
 =\frac{1-\omega_G}{\omega_G}\sqrt{s_G}\longrightarrow\infty.
\]
Consequently $\nu_\omega=(1-\omega_G)s_G$ for all sufficiently
small $\epsilon_y$, giving $c_G\nu_\omega=\Theta(c_G^2)$
for fixed $\omega_G<1$. At $\omega_G=1$, the corresponding factor is
$c_G^{3/2}$. This establishes the stated nonuniformity.

For the comparison of curvature certificates, suppose
$c_G\ge s_G\ge1$ and that both the certificate $m_G$ and the
certificate $L^G_{yy}$ place the problem in regime (M).
By Theorem~\ref{thm:gd-regimes} and
Corollary~\ref{cor:gd-nonconvex}(iii), the ratio of their selected costs
is, up to absolute factors,
\[
 \frac{c_G^{3/2}B_{\mathrm{BLO}}e^{c_G}}
 {c_G\nu_\omega(B_{\mathrm{BLO}}/\omega_G)e^{\omega_Gc_G}}
 =\frac{\omega_G\sqrt{c_G}}{\nu_\omega}
 e^{(1-\omega_G)c_G}.
\]
Here $1\le\nu_\omega\le c_G$, so the prefactor lies between
$\omega_G/\sqrt{c_G}$ and $\omega_G\sqrt{c_G}$.
In regime (D), the corresponding comparison uses
$A^\omega_{\mathrm{BLO}}=A_{\mathrm{BLO}}/\omega_G^3$ and gives
\[
 \frac{\omega_G^3\sqrt{c_G}}{\nu_\omega}
 e^{2(1-\omega_G)c_G}.
\]

\section{Proofs for Section~\ref{sec:pp}}\label{app:proofs_section5_reordered}
We use the notation of Section~\ref{sec:pp} that
$b=\beta L^G_{yy}\in(0,1/\omega_G)$,
$u=\omega_Gb\in(0,1)$, $\rho=\rho_\omega=(1-u)^{-1}$, and $s_G=\omega_Gc_G$. Thus $\beta m_G=u$ and $\rho-1=u\rho$. For the sensitivity calculation we write $d_x=\|x_1-x_2\|$. Since $y_0$ is independent of $x$, $J_0=0$.

\subsection{Proof of Lemma~\ref{lem:pp-horizon}}\label{app:proof_pp_horizon}

\begin{proof}
To use the decrease inequality\eqref{eq:pp-descent}, we first verify that
the proximal update is uniquely defined and satisfies
\eqref{eq:pp-implicit}. Fix $x\in\mathcal X$. By
Assumption~\ref{ass:wc}, the Hessian of the
proximal subproblem satisfies
\[
 \nabla^2_{yy}G(x,y)+\frac1\beta I
 \succeq\left(\frac1\beta-m_G\right)I
 =\frac{1-\omega_Gb}{\beta}I\succ0.
\]
Thus, the proximal subproblem is strongly convex on the
closed convex set $\mathcal Y$ and has a unique minimizer. The interiority
condition in Assumption~\ref{ass:set conditions} gives the optimality
identity \eqref{eq:pp-implicit}.

We first notice that the factor we time in each step is One-step decrease. The lower Hessian bound compares $G$ at two consecutive inner iterates,
while the proximal identity converts their distance into a gradient norm. Let
$y_t:=y_t(x)$ and
$g_{t+1}:=\nabla_yG(x,y_{t+1})$. By \eqref{eq:pp-implicit},
\[
 y_t-y_{t+1}=\beta g_{t+1}.
\]
Since $G(x,\cdot)+\frac{m_G}{2}\|\cdot\|^2$ is convex by Assumption~\ref{ass:wc}, its first-order inequality at $y_{t+1}$ yields
\begin{align*}
 &G(x,y_t)+\frac{m_G}{2}\|y_t\|^2
    -G(x,y_{t+1})-\frac{m_G}{2}\|y_{t+1}\|^2\\
 &\qquad\ge
 \left\langle g_{t+1}+m_Gy_{t+1},y_t-y_{t+1}\right\rangle.
\end{align*}
Using
\[
 \|y_t\|^2-\|y_{t+1}\|^2
 =2\langle y_{t+1},y_t-y_{t+1}\rangle
 +\|y_t-y_{t+1}\|^2
\]
and then the proximal optimality identity gives
\begin{align*}
 G(x,y_t)-G(x,y_{t+1})
 &\ge \langle g_{t+1},y_t-y_{t+1}\rangle
       -\frac{m_G}{2}\|y_t-y_{t+1}\|^2\\
 &=\left(\beta-\frac{m_G\beta^2}{2}\right)
       \|g_{t+1}\|^2\\
 &=\beta\left(1-\frac{\omega_Gb}{2}\right)
       \|\nabla_yG(x,y_{t+1})\|^2.
\end{align*}
This is \eqref{eq:pp-descent}, and its coefficient is strictly positive because $\omega_Gb<1$.

We then sum over the decrease and choose the horizon. The decrease holds at every proximal step. Its sum bounds the smallest inner gradient among the points produced by those steps. Summing over $t=0,\ldots,M-1$ and applying the inner-gap bound
in Assumption~\ref{ass:lower_gap}, we obtain
\begin{align*}
 M\beta\left(1-\frac{\omega_Gb}{2}\right)
 \min_{1\le t\le M}\|\nabla_yG(x,y_t)\|^2
 &\le \beta\left(1-\frac{\omega_Gb}{2}\right)
       \sum_{t=1}^{M}\|\nabla_yG(x,y_t)\|^2\\
 &\le G(x,y_0)-G(x,y_M)\le D^G_w.
\end{align*}
Therefore,
\[
 \min_{1\le t\le M}\|\nabla_yG(x,y_t)\|^2
 \le\frac{D^G_wL^G_{yy}}{Mb(1-\omega_Gb/2)}.
\]
To guarantee the claimed inner accuracy, it is sufficient to make
this last expression at most $\epsilon_y^2$. This is equivalent to
\[
 M\ge \frac{c_G}{b(1-\omega_Gb/2)}
 =\frac{s_G}{\omega_Gb(1-\omega_Gb/2)}
 =M_{\mathrm{PP}}(b),
\]
which proves \eqref{eq:MPP}. Finally, since
$u(1-u/2)<1/2$ for $u=\omega_Gb\in(0,1)$,
\[
 M_{\mathrm{PP}}(b)=\frac{s_G}{u(1-u/2)}>2s_G.
\]
\end{proof}

\subsection{Proof of Lemma~\ref{lem:pp-jac}}\label{app:proof_pp_jacobian}

\begin{proof}
We are going to prove three claims in order. We first look at the differentiability of the proximal
response, then the geometric bound on $J_t$ and $y_t$, and show the Lipschitz bound
on $J_M$ in the end. 

Let's first differentiate the proximal recursion. The proximal optimality condition
\eqref{eq:pp-implicit} can be written as
\[
 y_{t+1}(x)-y_t(x)+\beta\nabla_yG(x,y_{t+1}(x))=0.
\]
For every $x$ and $t$, the derivative of the left-hand side with respect to $y_{t+1}$ is
\[
 I+\beta\nabla^2_{yy}G(x,y_{t+1}(x))
 \succeq(1-\omega_Gb)I\succ0.
\]
The implicit function theorem gives local continuous differentiability. We can show the 
uniqueness of the proximal minimizer with
Lemma~\ref{lem:pp-horizon}, and we identify the local solution with $y_{t+1}(x)$ whenever $y_t(x)$ is continuously differentiable. Since $y_0$ is independent of $x$, we can use induction to prove differentiability of all the response maps. Differentiating the optimality condition we have
\[
 \bigl(I+\beta\nabla^2_{yy}G(x,y_{t+1})\bigr)J_{t+1}(x)
 =J_t(x)-\beta\nabla^2_{yx}G(x,y_{t+1}),
\]
and \eqref{eq:pp_jacobian_recursion}. The same Hessian inequality implies
\[
 \left\|\bigl(I+\beta\nabla^2_{yy}G(x,y_{t+1})\bigr)^{-1}\right\|
 \le \frac1{1-\omega_Gb}=\rho.
\]

Then we control the Jacobian and the response. The inverse bound from derivative makes the Jacobian recursion a linear geometric-growth inequality. Using $\beta L^G_{yx}=bR_G$, we have
\[
 \|J_{t+1}(x)\|\le \rho\|J_t(x)\|+\rho bR_G.
\]
Since $J_0=0$, the geometric sum yields
\begin{align*}
 \|J_t(x)\|
 &\le bR_G\sum_{j=1}^{t}\rho^j
 =bR_G\rho\frac{\rho^t-1}{\rho-1}\\
 &=\frac{R_G}{\omega_G}(\rho^t-1)
 \le\frac{R_G}{\omega_G}\rho^t,
\end{align*}
where $\rho-1=\omega_Gb\rho$. Because $\mathcal X$ is convex, integrating
$J_t$ along the segment from $x_2$ to $x_1$ gives
\begin{align*}
 \|y_t(x_1)-y_t(x_2)\|
 &\le\sup_{x\in\mathcal X}\|J_t(x)\|\,\|x_1-x_2\|\\
 &\le\frac{R_G}{\omega_G}(\rho^t-1)d_x
 \le\frac{R_G}{\omega_G}\rho^t d_x.
\end{align*}
This proves \eqref{eq:pp-Jt}.

Now we calculate the Lipschitz continuity of the Jacobian. The preceding bounds control the size of each $J_t$ and the separation of the two corresponding inner trajectories. We use both estimates in the differentiated proximal optimality conditions at $x_1$ and $x_2$. Write $y_t^i=y_t(x_i)$ and $J_t^i=J_t(x_i)$ for $i=1,2$. For each $i$, we have
\[
 (I+\beta\nabla^2_{yy}G(x_i,y_{t+1}^i))J_{t+1}^i
 =J_t^i-\beta\nabla^2_{yx}G(x_i,y_{t+1}^i).
\]
Subtract the equation for $i=2$ from the one for $i=1$ and put the terms involving $J_{t+1}^1-J_{t+1}^2$ on the left. We can get
\begin{align*}
 &(I+\beta\nabla^2_{yy}G(x_1,y_{t+1}^1))
       (J_{t+1}^1-J_{t+1}^2)\\
 &\quad=J_t^1-J_t^2
 -\beta\bigl(\nabla^2_{yx}G(x_1,y_{t+1}^1)
              -\nabla^2_{yx}G(x_2,y_{t+1}^2)\bigr)\\
 &\qquad
 -\beta\bigl(\nabla^2_{yy}G(x_1,y_{t+1}^1)
              -\nabla^2_{yy}G(x_2,y_{t+1}^2)\bigr)J_{t+1}^2.
\end{align*}
The inverse of the matrix on the left at most $\rho$ in norm due to the lower Hessian bound. The definition of $\bar L_2^G$ bounds each
Hessian difference on the right by
\begin{align*}
 &\bar L_2^G\bigl(d_x+\|y_{t+1}^1-y_{t+1}^2\|\bigr)\\
 &\qquad\le\bar L_2^G
 \left(1+\frac{R_G}{\omega_G}(\rho^{t+1}-1)\right)d_x.
\end{align*}
Also we just showed that
\[
 \|J_{t+1}^2\|\le\frac{R_G}{\omega_G}(\rho^{t+1}-1).
\]
Combining the three inequalities, we obtain the single recursion
\begin{align*}
 \|J_{t+1}^1-J_{t+1}^2\|
 &\le\rho\|J_t^1-J_t^2\|\\
 &\quad+\rho\beta\bar L_2^G
 \left(1+\frac{R_G}{\omega_G}(\rho^{t+1}-1)\right)^2 d_x.
\end{align*}
To simplify its last term, note that $0<\omega_G\le1$ and $\rho>1$
imply
\[
 1+\frac{R_G}{\omega_G}(\rho^{t+1}-1)
 \le\frac{\max\{1,R_G\}}{\omega_G}\rho^{t+1}.
\]
Using $\beta\bar L_2^G\max\{1,R_G^2\}=bA_J^G$,
we have
\[
 \|J_{t+1}^1-J_{t+1}^2\|
 \le\rho\|J_t^1-J_t^2\|
 +\frac{bA_J^G}{\omega_G^2}\rho^{2t+3}d_x.
\]
As $J_0^1=J_0^2=0$, unrolling the recursion and summing the geometric
series gives
\begin{align*}
 \|J_M^1-J_M^2\|
 &\le\frac{bA_J^G}{\omega_G^2}
      \sum_{t=0}^{M-1}\rho^{M-1-t}\rho^{2t+3}d_x\\
 &=\frac{bA_J^G}{\omega_G^2}\rho^{M+2}
      \frac{\rho^M-1}{\rho-1}d_x\\
 &=\frac{A_J^G}{\omega_G^3}
      \rho^{M+1}(\rho^M-1)d_x\\
 &\le\frac{A_J^G}{\omega_G^3}\rho^{2M+1}d_x.
\end{align*}
This is \eqref{eq:pp-Lip-J}. Finally,
$(1-\omega_Gb)(1+\omega_Gb)=1-(\omega_Gb)^2<1$, so
$\rho>(1+\omega_Gb)=q_\omega$, giving the claimed comparison.
\end{proof}

\subsection{Proof of Theorem~\ref{thm:pp-smooth}}\label{app:proof_pp_envelopen}

\begin{proof}
Now we want to bound the smoothness of $H_M(x)=F(x,y_M(x))$. Lemma~\ref{lem:smoothness_transfer} reduces it to three response cases: the Lipschitz constant of $y_M$, the size of $J_M$, and
the Lipschitz constant of $J_M$. Lemma~\ref{lem:pp-jac} gives
\[
 \operatorname{Lip}_{\mathcal X}(y_M)
 \le\frac{R_G}{\omega_G}\rho^M,
 \qquad
 \sup_{x\in\mathcal X}\|J_M(x)\|
 \le\frac{R_G}{\omega_G}\rho^M,
\]
and
\[
 \operatorname{Lip}_{\mathcal X}(J_M)
 \le\frac{A^G_J}{\omega_G^3}\rho^{2M+1}.
\]
Substituting these three estimates into Lemma~\ref{lem:smoothness_transfer}
yields
\begin{align*}
 L_{H_M}
 &\le L^F_{xx}+(L^F_{xy}+L^F_{yx})\frac{R_G}{\omega_G}\rho^M\\
 &\quad+L^F_{yy}\frac{R_G^2}{\omega_G^2}\rho^{2M}
 +L^{0,F}_y\frac{A^G_J}{\omega_G^3}\rho^{2M+1}.
\end{align*}
The last two contributions can be controlled by a single
$\rho^{2M+1}$ term, so that the bound uses the same coefficient
$A^\omega_{\mathrm{BLO}}$ as Section~\ref{sec:gd}. And, by
$\rho\ge1$ and $\omega_G\le1$ we can get
\[
 L^F_{yy}\frac{R_G^2}{\omega_G^2}\rho^{2M}
 \le \frac{2L^F_{yy}R_G^2}{\omega_G^3}\rho^{2M+1}.
\]
Thus, the coefficients defined in \eqref{eq:BA-omega} give
\[
 L_{H_M}\le L^F_{xx}
 +B^\omega_{\mathrm{BLO}}\rho^M
 +A^\omega_{\mathrm{BLO}}\rho^{2M+1},
\]
which proves \eqref{eq:pp-envelope}.
\end{proof}

\subsection{Proof of Lemma~\ref{lem:pp-exponent} and derivation of the
candidates}\label{app:proof_pp_exponent}

\begin{proof}
We first show that the bounds valid for every admissible stepsize so we can establish an input-only lower envelope valid for every admissible $b$. We first control the exponent in
\eqref{eq:SPP}, then we can derive the envelope inequality.

We look at the monotonicity of this exponent. For $0<u<1$, use the positive-coefficient power series
\[
 h_{\mathrm{PP}}(u)
 =\left(\sum_{k=0}^{\infty}\frac{u^k}{k+1}\right)
   \frac{1}{1-u/2}.
\]
Both factors are positive and strictly increasing in $u$, so
$h_{\mathrm{PP}}$ is strictly increasing on $(0,1)$. For $0<u<1$, the power series gives
\[
 -\log(1-u)=u+\frac{u^2}{2}+\sum_{k\ge3}\frac{u^k}{k}
 \ge u+\frac{u^2}{2}.
\]
Thus,
\[
 h_{\mathrm{PP}}(u)
 \ge\frac{1+u/2}{1-u/2}\ge1+u,
\]
where the last inequality follows from
$(1+u)(1-u/2)=1+u/2-u^2/2\le1+u/2$.
For the upper bound, using $1/k\le1/2$ for $k\ge2$,
\[
 -\log(1-u)
 \le u+\frac12\sum_{k\ge2}u^k
 =u+\frac{u^2}{2(1-u)}.
\]
It follows that
\begin{align*}
 h_{\mathrm{PP}}(u)
 &\le\frac{1+u/[2(1-u)]}{1-u/2}
 =\frac{2-u}{2(1-u)}\frac{2}{2-u}
 =\frac1{1-u}=1+\frac{u}{1-u}.
\end{align*}
Therefore,
\[
 1+u\le h_{\mathrm{PP}}(u)\le1+u+\frac{u^2}{1-u}.
\]
In particular, $h_{\mathrm{PP}}(u)=1+u+O(u^2)$ as $u\downarrow0$,
so its limit there is $1$. As $u\uparrow1$, the numerator $-\log(1-u)$ diverges, while $u(1-u/2)\to1/2$ so $h_{\mathrm{PP}}(u)\to+\infty$. Now we can derive an envelope bound. Substituting $u=\omega_Gb$ into the bounds just proved gives
\[
 s_G(1+\omega_Gb)
 \le S^{\mathrm{PP}}_\omega(b)
 \le s_G\left(1+\frac{\omega_Gb}{1-\omega_Gb}\right),
\]
as we required in \eqref{eq:SPP-bounds}. Moreover, by the definition
\eqref{eq:ell-PP},
\begin{align*}
 \ell_{\mathrm{PP}}(M_{\mathrm{PP}}(b),b)
 &=L^F_{xx}+B^\omega_{\mathrm{BLO}}
 e^{S^{\mathrm{PP}}_\omega(b)}
 +A^\omega_{\mathrm{BLO}}\rho\,e^{2S^{\mathrm{PP}}_\omega(b)}\\
 &\ge L^F_{xx}+B^\omega_{\mathrm{BLO}}e^{s_G}
 +A^\omega_{\mathrm{BLO}}e^{2s_G}\\
 &\ge G^\omega_{\mathrm{BLO}}(s_G).
\end{align*}
Here we used $S^{\mathrm{PP}}_\omega(b)\ge s_G$, $\rho\ge1$, and the
nonnegativity of all three coefficients, which proves \eqref{eq:pp-env-lower}. The candidate formulas are obtained by minimizing approximations to the two exponential contributions, not by claiming that they exactly minimize the full reduced budget. We show the approximation and its
stationarity equation before verifying that the resulting rational stepsizes satisfy the lemma.
For each $q\in\{1,2\}$, the moderate and dominant contributions to the budget have the form $M_{\mathrm{PP}}(b)e^{qS^{\mathrm{PP}}_\omega(b)}$,
up to their coefficients and the additional factor $\rho$ in the latter term. Replacing the exponent by its first-order approximation $s_G(1+u)$, as justified by \eqref{eq:hPP-bounds}, gives
\[
 \log M_{\mathrm{PP}}(b)+qs_G(1+u)
 =\log s_G-\log u-\log(1-u/2)+qs_G(1+u).
\]
Differentiating with respect to $u$ we have
\[
 -\frac1u+\frac1{2-u}+qs_G.
\]
After multiplication by $u(2-u)>0$, we get the stationarity equation 
\[
 -2+2u+2qs_Gu-qs_Gu^2=0,
\]
which is equivalent to \eqref{eq:pp-stationarity}. Its two roots are
\[
 u_\pm=\frac{1+qs_G\pm\sqrt{1+q^2s_G^2}}{qs_G}.
\]
The larger root exceeds $1$ and is inadmissible. Rationalizing the smaller root gives
\[
 u_- =\frac{2}{1+qs_G+\sqrt{1+q^2s_G^2}}\in(0,1).
\]
Using
\[
 qs_G\le\sqrt{1+q^2s_G^2}
 \le qs_G+\frac{1}{2qs_G},
\]
we obtain
\[
 \frac{2}{2qs_G+1+1/(2qs_G)}
 \le u_-\le\frac{2}{2qs_G+1}.
\]
Thus, the rational value $2/(2qs_G+1)$ differs from $u_-$ by a relative
$O(s_G^{-2})$ term as $s_G\to\infty$. We use
$\omega_Gb=2/(2qs_G+1)$, with $q=1$ and $q=2$ respectively, to obtain
the candidates in \eqref{eq:pp-cand}. These are explicit candidates we can get from the first-order approximation.

Now we give the bounds for these two candidate stepsizes. We show first that their exponents differ from $s_G$ by at most an absolute constant, and then that their horizons grow like $s_G^2$.
Let $q\in\{1,2\}$, $a:=2qs_G$, and $u_\bullet:=\omega_Gb_\bullet=2/(a+1)$.
Since $s_G\ge1$, $a\ge2$ and $u_\bullet\le\frac23$, so $b_\bullet$ is
admissible and $\rho=(1-u_\bullet)^{-1}\le3$. From \eqref{eq:hPP-bounds},
\begin{align*}
 0\le S^{\mathrm{PP}}_\omega(b_\bullet)-s_G
 &=s_G\bigl(h_{\mathrm{PP}}(u_\bullet)-1\bigr)\\
 &\le\frac{s_Gu_\bullet}{1-u_\bullet}
 =\frac{2s_G}{2qs_G-1}\\
 &\le\frac{2s_G}{2s_G-1}\le2,
\end{align*}
where the last inequalities use $q\ge1$ and $s_G\ge1$. By the horizon formula \eqref{eq:MPP},
\[
 u_\bullet\left(1-\frac{u_\bullet}{2}\right)
 =\frac{2}{a+1}\frac{a}{a+1}=\frac{2a}{(a+1)^2}.
\]
Therefore,
\[
 M_{\mathrm{PP}}(b_\bullet)
 =\frac{s_G(a+1)^2}{2a}
 =\frac{(2qs_G+1)^2}{4q}.
\]
For $q=1$, this becomes
\[
 s_G^2\le M_{\mathrm{PP}}(b_M^{\mathrm{PP}})
 =\frac{(2s_G+1)^2}{4}\le\frac94s_G^2,
\]
while for $q=2$,
\[
 2s_G^2\le M_{\mathrm{PP}}(b_D^{\mathrm{PP}})
 =\frac{(4s_G+1)^2}{8}\le\frac{25}{8}s_G^2.
\]
Both upper bounds follow from $s_G\ge1$. Together with the exponent
bound, these inequalities prove \eqref{eq:pp-cand-bounds}.
Since
\[
 \rho^{M_{\mathrm{PP}}(b_\bullet)}
 =e^{S^{\mathrm{PP}}_\omega(b_\bullet)},
 \qquad
 \rho^{2M_{\mathrm{PP}}(b_\bullet)+1}
 =\rho\,e^{2S^{\mathrm{PP}}_\omega(b_\bullet)},
\]
the inequalities $s_G\le S^{\mathrm{PP}}_\omega(b_\bullet)\le s_G+2$
and $1\le\rho\le3$ imply
\[
 e^{s_G}\le\rho^{M_{\mathrm{PP}}(b_\bullet)}\le e^{s_G+2},
 \quad
 e^{2s_G}\le\rho^{2M_{\mathrm{PP}}(b_\bullet)+1}\le3e^{2s_G+4}.
\]
This proves \eqref{eq:pp-Theta-growth}. Bringing these inequalities into the definition of $\ell_{\mathrm{PP}}$ gives
\begin{align*}
 \ell_{\mathrm{PP}}(M_{\mathrm{PP}}(b_\bullet),b_\bullet)
 &\le L^F_{xx}+e^2B^\omega_{\mathrm{BLO}}e^{s_G}
      +3e^4A^\omega_{\mathrm{BLO}}e^{2s_G}\\
 &\le(1+e^2+3e^4)G^\omega_{\mathrm{BLO}}(s_G),
\end{align*}
which gives \eqref{eq:pp-env-upper}.
\end{proof}

\subsection{Proof of Theorem~\ref{thm:pp-regimes}}\label{app:proof_pp_regime_rates}

\begin{proof}
In this proof, we first derive the same two-sided bound for each candidate, then take their minimum.
We apply the uniform envelope bounds \eqref{eq:pp-env-lower} and \eqref{eq:pp-env-upper} to both proximal candidates. By Lemma~\ref{lem:pp-exponent}(ii), for each
$b_\bullet\in\{b_M^{\mathrm{PP}},b_D^{\mathrm{PP}}\}$,
\[
 s_G^2\le M_{\mathrm{PP}}(b_\bullet)
 \le\frac{25}{8}s_G^2,
\]
while Lemma~\ref{lem:pp-exponent}(i)--(ii) gives
\[
 G^\omega_{\mathrm{BLO}}(s_G)
 \le \ell_{\mathrm{PP}}(M_{\mathrm{PP}}(b_\bullet),b_\bullet)
 \le(1+e^2+3e^4)G^\omega_{\mathrm{BLO}}(s_G).
\]
Multiplying these two estimates and using the budget definition \eqref{eq:NPP}, we obtain
\begin{equation}\label{eq:app-pp-two-sided}
 \frac{2\Delta_x}{\epsilon_x^2}s_G^2G^\omega_{\mathrm{BLO}}(s_G)
 \le N^{\mathrm{PP}}_{\mathrm{BLO}}(b_\bullet)
 \le \frac{25(1+e^2+3e^4)\Delta_x}{4\epsilon_x^2}
 s_G^2G^\omega_{\mathrm{BLO}}(s_G).
\end{equation}
In particular, these bounds hold for each candidate separately and also for their minimum. Thus,
\[
 N^{\star,\mathrm{PP}}_{\mathrm{BLO}}
 \asymp\frac{\Delta_x}{\epsilon_x^2}s_G^2
 G^\omega_{\mathrm{BLO}}(s_G).
\]
Also, each candidate has a cost within an absolute factor of the smaller candidate cost. The two-sided bound depends on the problem constants only through
$G^\omega_{\mathrm{BLO}}(s_G)$. The regime partition already tells us which of its three terms is largest. We substitute that term. In regime (P), the preceding expression becomes
\[
 N^{\star,\mathrm{PP}}_{\mathrm{BLO}}
 \asymp\frac{\Delta_x}{\epsilon_x^2}s_G^2L^F_{xx}.
\]
In regime (E1), using \eqref{eq:BA-omega}, it becomes
\[
 N^{\star,\mathrm{PP}}_{\mathrm{BLO}}
 \asymp\frac{\Delta_x}{\epsilon_x^2}s_G^2
 B^\omega_{\mathrm{BLO}}e^{s_G}
 =\frac{\Delta_x}{\epsilon_x^2}s_G^2
 (L^F_{xy}+L^F_{yx})\frac{L^G_{yx}}{m_G}e^{\omega_Gc_G}.
\]
In regime (E2), the same argument gives
\[
 N^{\star,\mathrm{PP}}_{\mathrm{BLO}}
 \asymp\frac{\Delta_x}{\epsilon_x^2}s_G^2
 \frac{A_{\mathrm{BLO}}}{\omega_G^3}e^{2\omega_Gc_G}.
\]
These three cases prove \eqref{eq:pp-rates}.
Under the P-regime condition \eqref{eq:poly-cond}, we have
$G^\omega_{\mathrm{BLO}}(s_G)=L^F_{xx}$. Substituting
\[
 s_G^2=\omega_G^2c_G^2=\frac{(m_GD^G_w)^2}{\epsilon_y^4}
\]
into the polynomial-regime bound gives \eqref{eq:pp-poly}.
\end{proof}

\subsection{Proof of Proposition~\ref{prop:pp-lower}}\label{app:proof_pp_uniform_lower_bound}

\begin{proof}
Unlike Theorem~\ref{thm:pp-regimes}, we consider every admissible $b$ in this statement. So we use only the inequalities that hold uniformly over the entire stepsize interval. We do not use the candidate-dependent upper envelope. Let $b\in(0,1/\omega_G)$ be arbitrary. By
Lemma~\ref{lem:pp-horizon},
\[
 M_{\mathrm{PP}}(b)>2s_G.
\]
On the other hand, \eqref{eq:pp-env-lower} gives
\[
 \ell_{\mathrm{PP}}(M_{\mathrm{PP}}(b),b)
 \ge G^\omega_{\mathrm{BLO}}(s_G).
\]
Therefore, from \eqref{eq:NPP},
\begin{align*}
 N^{\mathrm{PP}}_{\mathrm{BLO}}(b)
 &=\frac{2\Delta_x}{\epsilon_x^2}
 M_{\mathrm{PP}}(b)\ell_{\mathrm{PP}}(M_{\mathrm{PP}}(b),b)\\
 &\ge\frac{4\Delta_x}{\epsilon_x^2}s_G
 G^\omega_{\mathrm{BLO}}(s_G),
\end{align*}
which proves \eqref{eq:pp-lower}. Since the lower bound holds for every
admissible $b$, it also holds for the infimum over that interval. Combining it with the candidate upper bound of Theorem~\ref{thm:pp-regimes} proves the stated comparison.
\end{proof}

\subsection{Proof of Corollary~\ref{cor:compare-order}}\label{app:proof_pp_comparison_order}

\begin{proof}
Both results concern budgets selected from their respective finite candidate sets. In regimes (M) and (E1), their exponential envelope is
the same. Only the polynomial prefactors need to be compared in this case. We first cancel the common envelope and then substitute the existing expression for $\nu_\omega$.
In regimes (E1) and (E2), Theorem~\ref{thm:gd-regimes} gives
\[
 N^\star_{\mathrm{BLO}}
 \asymp\frac{\Delta_x}{\epsilon_x^2}c_G\nu_\omega
 G^\omega_{\mathrm{BLO}}(s_G),
\]
while Theorem~\ref{thm:pp-regimes} gives
\[
 N^{\star,\mathrm{PP}}_{\mathrm{BLO}}
 \asymp\frac{\Delta_x}{\epsilon_x^2}s_G^2
 G^\omega_{\mathrm{BLO}}(s_G).
\]
Dividing and using $s_G=\omega_Gc_G$ yields
\[
 \frac{N^\star_{\mathrm{BLO}}}{N^{\star,\mathrm{PP}}_{\mathrm{BLO}}}
 \asymp\frac{c_G\nu_\omega}{s_G^2}
 =\frac{\nu_\omega}{\omega_Gs_G}.
\]
By the definition
$\nu_\omega=\max\{1,(1-\omega_G)s_G,\omega_G\sqrt{s_G}\}$,
\begin{align*}
 \frac{\nu_\omega}{\omega_Gs_G}
 &=\max\left\{
 \frac1{\omega_Gs_G},
 \frac{1-\omega_G}{\omega_G},
 \frac1{\sqrt{s_G}}\right\}\\
 &=\max\left\{
 \frac1{\omega_G^2c_G},
 \frac{1-\omega_G}{\omega_G},
 \frac1{\sqrt{\omega_Gc_G}}\right\}.
\end{align*}
This proves the claimed order comparison.
\end{proof}

\subsection{Proof of Theorem~\ref{prop:compare-limit}}\label{app:proof_pp_comparison_limit}

\begin{proof}
We give this theorem by comparing the minimum over all admissible stepsizes for each method. We prove the limit by obtaining matching lower and upper
asymptotic bounds for each minimum. The proof has three parts: (i) the case when the dominant exponential coefficient is positive, (ii) the endpoint caseb$\omega_G=1$, and (iii) the case in which only the moderate exponential coefficient is positive.

Throughout, all constants other than $\epsilon_y$ are fixed. Because
$D^G_w>0$ and $\omega_G>0$, as $\epsilon_y\downarrow0$,
\[
 c_G\longrightarrow\infty,
 \qquad s_G=\omega_Gc_G\longrightarrow\infty.
\]
The common factors $\Delta_x/\epsilon_x^2$ and the fixed positive exponential coefficient are retained below so that the limiting constant can be checked directly.

For either positive coefficient assumed in the proposition, both budgets are continuous on their admissible intervals. As $b\downarrow0$,
the horizons $M(b)$ and $M_{\mathrm{PP}}(b)$ diverge, while the corresponding smoothness envelopes are bounded below by positive
quantities; hence both budgets diverge. The GD domain includes its right endpoint $b=1$. For PP, as $\omega_Gb\uparrow1$, Lemma~\ref{lem:pp-exponent}(i) gives $S^{\mathrm{PP}}_\omega(b)\to\infty$, so its budget also diverges. So far we get each minimum in \eqref{eq:compare-limit}.

We frist look at the Case $A_{\mathrm{BLO}}>0$ to show a lower bound is valid for every proximal stepsize. For $u=\omega_Gb\in(0,1)$, the horizon and exponent estimates give
\[
 M_{\mathrm{PP}}(b)=\frac{s_G}{u(1-u/2)}\ge\frac{s_G}{u},
 \qquad S^{\mathrm{PP}}_\omega(b)\ge s_G(1+u).
\]
Keeping only the positive $A^\omega_{\mathrm{BLO}}$ term of \eqref{eq:NPP} and using $\rho_\omega\ge1$, we obtain
\begin{align*}
 N^{\mathrm{PP}}_{\mathrm{BLO}}(b)
 &\ge\frac{2\Delta_x}{\epsilon_x^2}
 A^\omega_{\mathrm{BLO}}e^{2s_G}
 \frac{s_G}{u}e^{2s_Gu}.
\end{align*}
With $v=2s_Gu$ and the elementary inequality $e^v/v\ge e$ for $v>0$, we can get
\[
 \frac{s_G}{u}e^{2s_Gu}\ge2es_G^2.
\]
So
\[
 \min_{0<b<1/\omega_G}N^{\mathrm{PP}}_{\mathrm{BLO}}(b)
 \ge\frac{4e\Delta_x}{\epsilon_x^2}
 A^\omega_{\mathrm{BLO}}s_G^2e^{2s_G}.
\]
To see that this bound is asymptotically sharp, we choose $u=1/(2s_G)$, or $b=1/(2\omega_Gs_G)$. This is admissible for all the sufficiently large $s_G$, and directly from \eqref{eq:MPP} and
\eqref{eq:SPP} we have
\[
 M_{\mathrm{PP}}(b)=2s_G^2(1+o(1)),\qquad
 \rho_\omega=1+o(1),\qquad
 S^{\mathrm{PP}}_\omega(b)=s_G+\frac12+o(1).
\]
The $A^\omega_{\mathrm{BLO}}$ term grows like $e^{2s_G}$, whereas the remaining terms grow at most like $e^{s_G}$, with fixed
coefficients. Substitution into \eqref{eq:NPP} we can get an upper bound, which is
\begin{equation}\label{eq:app-pp-min}
 \min_{0<b<1/\omega_G}N^{\mathrm{PP}}_{\mathrm{BLO}}(b)
 =\frac{4e\Delta_x}{\epsilon_x^2}
 A^\omega_{\mathrm{BLO}}s_G^2e^{2s_G}(1+o(1)).
\end{equation}

Then we look at the minimum of GD. We again derive a lower bound for \emph{every} admissible stepsize
before exhibiting a matching choice. By the lower estimate in
\eqref{eq:S-global},
\begin{align*}
 S_\omega(b)-s_G
 &\ge s_G\left(\frac{1-\omega_Gb/2}{1-b/2}-1\right)\\
 &=\frac{(1-\omega_G)s_Gb}{2(1-b/2)}
 \ge\frac{(1-\omega_G)s_Gb}{2}.
\end{align*}
Moreover, $M(b)\ge c_G/b$ and $(1+\omega_Gb)^{-1}\ge e^{-\omega_Gb}$. Keeping only the dominant term of \eqref{eq:NBLO} we can get
\[
 N_{\mathrm{BLO}}(b)
 \ge\frac{2\Delta_x}{\epsilon_x^2}
 A^\omega_{\mathrm{BLO}}c_Ge^{2s_G}
 \frac{\exp\bigl(((1-\omega_G)s_G-\omega_G)b\bigr)}{b}.
\]
For fixed $0<\omega_G<1$, the coefficient
$(1-\omega_G)s_G-\omega_G$ is positive for sufficiently large $s_G$. Applying $e^v/v\ge e$ once more we can get the uniform lower bound
\[
 \min_{0<b\le1}N_{\mathrm{BLO}}(b)
 \ge\frac{2e\Delta_x}{\epsilon_x^2}
 A^\omega_{\mathrm{BLO}}c_Ge^{2s_G}
 \bigl((1-\omega_G)s_G-\omega_G\bigr).
\]
For the upper bound, choose $ b=1/((1-\omega_G)s_G)$, admissible for all sufficiently large $s_G$. Using \eqref{eq:Mb} and the matching exponent bounds \eqref{eq:S-global}, we get
\[
 M(b)=(1-\omega_G)c_Gs_G(1+o(1)),\qquad
 S_\omega(b)=s_G+\frac12+o(1),\qquad
 q_\omega=1+o(1).
\]
At this stepsize, the dominant term in \eqref{eq:NBLO} exceeds both other terms asymptotically. It produces an upper bound matching
the preceding lower bound, namely
\begin{equation}\label{eq:app-gd-min}
 \min_{0<b\le1}N_{\mathrm{BLO}}(b)
 =\frac{2e\Delta_x}{\epsilon_x^2}
 (1-\omega_G)A^\omega_{\mathrm{BLO}}
 c_Gs_Ge^{2s_G}(1+o(1)).
\end{equation}
Dividing \eqref{eq:app-gd-min} by \eqref{eq:app-pp-min} cancels the common exponential and coefficient. Since $s_G=\omega_Gc_G$,
\[
 \frac{\min_{0<b\le1}N_{\mathrm{BLO}}(b)}{\min_{0<b<1/\omega_G}N^{\mathrm{PP}}_{\mathrm{BLO}}(b)}
 =\frac{(1-\omega_G)c_G}{2s_G}(1+o(1))
 \longrightarrow\frac{1-\omega_G}{2\omega_G}.
\]

Finally, let's check the situation when $A_{\mathrm{BLO}}>0$ and $\omega_G=1$.
The preceding GD stepsize is not defined at $\omega_G=1$ because its linear exponent correction vanishes. In this case the GD candidate bound from Theorem~\ref{thm:gd-regimes}, for all sufficiently large $c_G=s_G$, gives
\[
 \min_{0<b\le1}N_{\mathrm{BLO}}(b)
 \lesssim\frac{\Delta_x}{\epsilon_x^2}
 A_{\mathrm{BLO}}c_G^{3/2}e^{2c_G}.
\]
The proximal lower bound we just proved is of order
$c_G^2A_{\mathrm{BLO}}e^{2c_G}$. Their ratio is
$O(c_G^{-1/2})\to0$, which agrees with
$(1-\omega_G)/(2\omega_G)=0$ at $\omega_G=1$. And when $A_{\mathrm{BLO}}=0<B_{\mathrm{BLO}}$, with the similar steps, we can see that the $B^\omega_{\mathrm{BLO}}$ term determines the exponential scale, except that the exponent is $S_\omega$ instead of $2S_\omega$ and the extra factor $\rho_\omega$ or $q_\omega^{-1}$ is absent.

For proximal point, $M_{\mathrm{PP}}(b)\ge s_G/u$ and
$S^{\mathrm{PP}}_\omega(b)\ge s_G(1+u)$ imply
\[
 N^{\mathrm{PP}}_{\mathrm{BLO}}(b)
 \ge\frac{2\Delta_x}{\epsilon_x^2}
 B^\omega_{\mathrm{BLO}}e^{s_G}
 \frac{s_G}{u}e^{s_Gu}
 \ge\frac{2e\Delta_x}{\epsilon_x^2}
 B^\omega_{\mathrm{BLO}}s_G^2e^{s_G}.
\]
Choosing $u=1/s_G$ gives
$M_{\mathrm{PP}}(b)=s_G^2(1+o(1))$ and
$S^{\mathrm{PP}}_\omega(b)=s_G+1+o(1)$, hence
\[
 \min_{0<b<1/\omega_G}N^{\mathrm{PP}}_{\mathrm{BLO}}(b)
 =\frac{2e\Delta_x}{\epsilon_x^2}
 B^\omega_{\mathrm{BLO}}s_G^2e^{s_G}(1+o(1)).
\]
For GD and fixed $0<\omega_G<1$, we can get the same exponent lower bound as
\[
 N_{\mathrm{BLO}}(b)
 \ge\frac{2\Delta_x}{\epsilon_x^2}
 B^\omega_{\mathrm{BLO}}c_Ge^{s_G}
 \frac{e^{(1-\omega_G)s_Gb/2}}{b}
 \ge\frac{e\Delta_x}{\epsilon_x^2}
 (1-\omega_G)B^\omega_{\mathrm{BLO}}c_Gs_Ge^{s_G}.
\]
At the stepsize $b=2/((1-\omega_G)s_G)$,
\[
 M(b)=\frac12(1-\omega_G)c_Gs_G(1+o(1)),\qquad
 S_\omega(b)=s_G+1+o(1).
\]
Thus,
\[
 \min_{0<b\le1}N_{\mathrm{BLO}}(b)
 =\frac{e\Delta_x}{\epsilon_x^2}
 (1-\omega_G)B^\omega_{\mathrm{BLO}}c_Gs_Ge^{s_G}(1+o(1)).
\]
The ratio again converges to $(1-\omega_G)c_G/(2s_G)=(1-\omega_G)/(2\omega_G)$.
At $\omega_G=1$, Theorem~\ref{thm:gd-regimes} gives a GD candidate upper bound of order $c_G^{3/2}B_{\mathrm{BLO}}e^{c_G}$, while the proximal lower bound is of order $c_G^2B_{\mathrm{BLO}}e^{c_G}$. Thus the ratio tends to zero, which is again the stated limit.

Finally, the limit is smaller than $1$ precisely when $\omega_G>1/3$ and greater than $1$ precisely when $\omega_G<1/3$. At $\omega_G=1/3$ the limiting ratio equals $1$.
\end{proof}

\section{Proofs for Section~\ref{sec:convex_inner}: Convex lower level}
\label{app:proofs_section6_reordered}

\subsection{Proof of Lemma~\ref{lem:cvx-horizon}: Final-iterate residual under convexity}
\label{app:proof_cvx_final_residual}

\begin{proof}
Fix $x\in\mathcal X$, we write $g_t:=\nabla_yG(x,y_t(x))$, 
with the gradient-descent update $y_{t+1}=y_t-\beta g_t$. We apply the fundamental theorem of calculus to the segment joining these two iterates,
\[
g_{t+1}=g_t+\overline H_t(y_{t+1}-y_t)
=(I-\beta\overline H_t)g_t,
\]
where
\[
\overline H_t:=\int_0^1
\nabla_{yy}^2G\bigl(x,y_t+s(y_{t+1}-y_t)\bigr)\,ds.
\]
Convexity and lower-level smoothness give
\[
0\preceq\overline H_t\preceq L_{yy}^G I.
\]
Since $0<\beta\le1/L_{yy}^G$, every eigenvalue of
$I-\beta\overline H_t$ belongs to $[0,1]$. Consequently,
\[
\|g_{t+1}\|\le\|g_t\|.
\]
Thus the gradient norms are nonincreasing, and
\[
\|\nabla_yG(x,y_M(x))\|^2
\le\min_{0\le t<M}\|\nabla_yG(x,y_t(x))\|^2.
\]
By Lemma~\ref{lem:gd-horizon}, the right-hand side is at most $\epsilon_y^2$ when
\[
M\ge M(b)=\frac{c_G}{b(1-b/2)}.
\]
The prescribed integer horizon satisfies this inequality, and we have the final-iterate bound follows uniformly over $x$.

We can also show that the ceiling inequality 
\[
M^{\mathrm{cvx}}(b)
=\max\{1,\lceil M(b)\rceil\}\le1+M(b).
\]
Therefore,
\[
bM^{\mathrm{cvx}}(b)
\le b+\frac{c_G}{1-b/2}\le1+2c_G.
\]
\end{proof}

\subsection{Proof of Lemma~\ref{lem:cvx-response}: Response and Jacobian bounds for convexity case}
\label{app:proof_cvx_response_jacobian}

\begin{proof}
Because of the smoothness of the inner update and we start from a fixed initialization, by induction, we know
that every response map $y_t$ is continuously differentiable. Define
\[
H_t(x):=\nabla_{yy}^2G(x,y_t(x)),\qquad
C_t(x):=\nabla_{yx}^2G(x,y_t(x)).
\]
By convexity and when $0<\beta\le1/L_{yy}^G$, we have
\[
0\preceq H_t(x)\preceq L_{yy}^G I,
\qquad \|I-\beta H_t(x)\|\le1.
\]

\paragraph{Jacobian norm and response bound.}
The Jacobian recursion of Lemma~\ref{lem:hypergradient} gives
\[
J_{t+1}(x)=(I-\beta H_t(x))J_t(x)-\beta C_t(x).
\]
Since $J_0=0$ and $\|C_t(x)\|\le L_{yx}^G$,
\[
\|J_{t+1}(x)\|\le\|J_t(x)\|+\beta L_{yx}^G,
\qquad
\|J_t(x)\|\le\beta L_{yx}^G t=R_Gbt.
\]
Integrating $J_t$ along the segment in the convex set $\mathcal X$ gives
\[
\|y_t(x_1)-y_t(x_2)\|\le R_Gbt\|x_1-x_2\|.
\]
Taking $t=M$ we can get the first two estimates.

\paragraph{Jacobian Lipschitz bound.}
Fix $x_1,x_2\in\mathcal X$, and we write
\[
y_t^i:=y_t(x_i),\quad J_t^i:=J_t(x_i),\quad
H_t^i:=H_t(x_i),\quad C_t^i:=C_t(x_i),\quad i\in\{1,2\},
\]
Also, let $\Delta_t:=J_t^1-J_t^2$, $d_x:=\|x_1-x_2\|$.
Subtracting the two Jacobian recursions we have
\[
\Delta_{t+1}
=(I-\beta H_t^1)\Delta_t
-\beta(H_t^1-H_t^2)J_t^2
-\beta(C_t^1-C_t^2).
\]
The derivative Lipschitz bounds and the response estimate imply
\[
\|H_t^1-H_t^2\|,\ \|C_t^1-C_t^2\|
\le\bar L_2^G\bigl(d_x+\|y_t^1-y_t^2\|\bigr)
\le\bar L_2^G(1+R_Gbt)d_x.
\]
Using $\|J_t^2\|\le R_Gbt$, we obtain
\[
\|\Delta_{t+1}\|
\le\|\Delta_t\|+\beta\bar L_2^G(1+R_Gbt)^2d_x.
\]
Since $\Delta_0=0$, summing over $t=0,\ldots,M-1$ we get
\[
\|\Delta_M\|
\le\beta\bar L_2^G\sum_{t=0}^{M-1}(1+R_Gbt)^2d_x
\le\beta\bar L_2^G M(1+R_GbM)^2d_x.
\]
For every $u\ge0$,
\[
1+R_Gu\le\max\{1,R_G\}(1+u).
\]
Since
\[
A_J^G=\frac{\bar L_2^G}{L_{yy}^G}\max\{1,R_G^2\},
\qquad \beta=\frac b{L_{yy}^G},
\]
we conclude that
\[
\|J_M(x_1)-J_M(x_2)\|
\le A_J^G bM(1+bM)^2\|x_1-x_2\|.
\]
\end{proof}

\subsection{Proof of Theorem~\ref{thm:cvx-smoothness}: Smoothness under convexity}
\label{app:proof_cvx_smoothness}

\begin{proof}
Let $u:=bM$. Inserting Lemma~\ref{lem:cvx-response} into Lemma~\ref{lem:smoothness_transfer} gives
\begin{align*}
L_{H_M}
&\le L_{xx}^F+(L_{xy}^F+L_{yx}^F)R_Gu
+L_{yy}^F R_G^2u^2+L_y^{0,F}A_J^G u(1+u)^2\\
&=L_{xx}^F+B_{\mathrm{BLO}}u
+L_{yy}^F R_G^2u^2+L_y^{0,F}A_J^G u(1+u)^2.
\end{align*}
Since $u\ge0$, we have $u\le(1+u)^2$, so $u^2\le u(1+u)^2$. All constants are nonnegative. Thus,
\begin{align*}
L_{H_M}
&\le L_{xx}^F+B_{\mathrm{BLO}}u
+\bigl(L_{yy}^F R_G^2+L_y^{0,F}A_J^G\bigr)u(1+u)^2\\
&\le L_{xx}^F+B_{\mathrm{BLO}}u+A_{\mathrm{BLO}}u(1+u)^2,
\end{align*}
where we defined $A_{\mathrm{BLO}}:=L_y^{0,F}A_J^G+2L_{yy}^F R_G^2$.
Substituting $u=bM$ we can get the envelope.
\end{proof}

\subsection{Proof of Theorem~\ref{thm:cvx-complexity}: Complexity under lower-level convexity}
\label{app:proof_cvx_complexity}

\begin{proof}
Fix $b\in(0,1]$, and set $M=M^{\mathrm{cvx}}(b)$.
By Lemma~\ref{lem:cvx-horizon},
\[
\|\nabla_yG(x,y_M(x))\|\le\epsilon_y
\qquad\text{for every }x\in\mathcal X,
\]
and $bM\le2c_G+1$.
The mapping $u\mapsto L_{xx}^F+B_{\mathrm{BLO}}u+A_{\mathrm{BLO}}u(1+u)^2$
is nondecreasing on $[0,\infty)$. By, Theorem~\ref{thm:cvx-smoothness}, we know
\[
L_{H_M}\le\widehat L^{\mathrm{cvx}}
:=L_{xx}^F+B_{\mathrm{BLO}}(2c_G+1)
+A_{\mathrm{BLO}}(2c_G+1)(2c_G+2)^2.
\]
For $\ell=\widehat L^{\mathrm{cvx}}>0$ and
\[
K=\max\left\{1,\left\lceil\frac{2\Delta_x\widehat L^{\mathrm{cvx}}}
{\epsilon_x^2}\right\rceil\right\}.
\]
By Corollary~\ref{cor:budget_identity}, the selected outer iterate satisfies
\[
\mathcal D_\ell H_M(x_{\mathrm{out}})\le\epsilon_x^2,
\]
and the uniform inner guarantee gives
\[
\|\nabla_yG(x_{\mathrm{out}},y_M(x_{\mathrm{out}}))\|\le\epsilon_y.
\]
Finally, by the ceiling inequalities and Lemma~\ref{lem:cvx-horizon}, we have
\[
K\le1+\frac{2\Delta_x\widehat L^{\mathrm{cvx}}}{\epsilon_x^2},
\qquad M^{\mathrm{cvx}}(b)\le\frac{2c_G+1}{b}.
\]
Multiplying to get the total cost
\[
N^{\mathrm{cvx}}(b)=KM^{\mathrm{cvx}}(b)
\le\left(1+\frac{2\Delta_x\widehat L^{\mathrm{cvx}}}{\epsilon_x^2}\right)
\frac{2c_G+1}{b}.
\]
\end{proof}

\subsection{Proof of Proposition~\ref{prop:cvx-lb}: Uniform lower bound on the convex reduced cost}
\label{app:proof_cvx_uniform_lower_bound}

\begin{proof}
Fix $b\in(0,1]$. Since $b(1-b/2)\le1/2$,
\[
M(b)=\frac{c_G}{b(1-b/2)}\ge2c_G.
\]
Also, writing $u:=bM(b)$, we have
\[
u=\frac{c_G}{1-b/2}\ge c_G.
\]
Also, because $u(1+u)^2\ge u^3\ge c_G^3$
\begin{align*}
\ell_{\rm cvx}(M,b)
&=L_{xx}^F+B_{\mathrm{BLO}}u+A_{\mathrm{BLO}}u(1+u)^2\\
&\ge\max\{L_{xx}^F,c_GB_{\mathrm{BLO}},c_G^3A_{\mathrm{BLO}}\}
=\mathcal P(c_G),
\end{align*}
Thus,
\[
N_{\mathrm{red}}^{\mathrm{cvx}}(b)
=\frac{2\Delta_x}{\epsilon_x^2}M(b)\ell_{\rm cvx}(M,b)
\ge\frac{4\Delta_x}{\epsilon_x^2}c_G\mathcal P(c_G).
\]
\end{proof}

\subsection{Proof of Theorem~\ref{thm:cvx-regime}: Regime-wise complexity under convexity}
\label{app:proof_cvx_regime_rates}

\begin{proof}
Throughout this proof, set $c_G\ge1$ and 
\[
\mathcal P(c_G)=\max\{L_{xx}^F,c_GB_{\mathrm{BLO}},c_G^3A_{\mathrm{BLO}}\}.
\]

\paragraph{(i) Continuous reduced cost.}
Proposition~\ref{prop:cvx-lb} gives the lower bound uniformly over $b\in(0,1]$.
At $b=1$, we have $M(1)=2c_G$ and
\[
\ell_{\mathrm{cvx}}(M(1),1)
=L_{xx}^F+2c_GB_{\mathrm{BLO}}+2c_G(1+2c_G)^2A_{\mathrm{BLO}}.
\]
Since $1+2c_G\le3c_G$,
\[
\ell_{\mathrm{cvx}}(M(1),1)
\le L_{xx}^F+2c_GB_{\mathrm{BLO}}+18c_G^3A_{\mathrm{BLO}}
\le21\mathcal P(c_G).
\]
Therefore,
\[
N_{\mathrm{red}}^{\mathrm{cvx}}(1)
\le\frac{2\Delta_x}{\epsilon_x^2}(2c_G)\,21\mathcal P(c_G)
=\frac{84\Delta_x}{\epsilon_x^2}c_G\mathcal P(c_G).
\]
Combining with Proposition~\ref{prop:cvx-lb} we have the reduced cost
\[
\frac{4\Delta_x}{\epsilon_x^2}c_G\mathcal P(c_G)
\le\inf_{b\in(0,1]}N_{\mathrm{red}}^{\mathrm{cvx}}(b)
\le N_{\mathrm{red}}^{\mathrm{cvx}}(1)
\le\frac{84\Delta_x}{\epsilon_x^2}c_G\mathcal P(c_G).
\]

\paragraph{(ii) Number of inner steps}
Let
\[
q:=\frac{2\Delta_x\widehat L^{\mathrm{cvx}}}{\epsilon_x^2},\qquad
K=\max\{1,\lceil q\rceil\}.
\]
We have $K\ge q$, $M^{\mathrm{cvx}}(1)\ge2c_G$, and
$\widehat L^{\mathrm{cvx}}\ge\mathcal P(c_G)$. So
\[
N^{\mathrm{cvx}}(1)=KM^{\mathrm{cvx}}(1)
\ge\frac{4\Delta_x}{\epsilon_x^2}c_G\mathcal P(c_G).
\]
For the upper bound, use $2c_G+1\le3c_G$ and $2c_G+2\le4c_G$ to obtain
\begin{align*}
\widehat L^{\mathrm{cvx}}
&\le L_{xx}^F+3c_GB_{\mathrm{BLO}}+48c_G^3A_{\mathrm{BLO}}\\
&\le52\mathcal P(c_G).
\end{align*}
Also, $M^{\mathrm{cvx}}(1)=\lceil2c_G\rceil\le3c_G$.
If $q\ge1$, then $K=\lceil q\rceil\le2q$, and we know
\begin{align*}
N^{\mathrm{cvx}}(1)
&\le2\frac{2\Delta_x\widehat L^{\mathrm{cvx}}}{\epsilon_x^2}\,3c_G\\
&\le\frac{624\Delta_x}{\epsilon_x^2}c_G\mathcal P(c_G).
\end{align*}

\paragraph{(iii) Regime-wise rates.}
Part~(i) gives
\[
N_{\mathrm{red}}^{\mathrm{cvx}}(1)
\asymp\frac{\Delta_x}{\epsilon_x^2}c_G\mathcal P(c_G),
\]
with absolute comparison constants. Substituting the maximizing term of
$\mathcal P(c_G)$ gives, respectively,
\[
\frac{\Delta_x}{\epsilon_x^2}L_{xx}^F c_G,\qquad
\frac{\Delta_x}{\epsilon_x^2}B_{\mathrm{BLO}}c_G^2,\qquad
\frac{\Delta_x}{\epsilon_x^2}A_{\mathrm{BLO}}c_G^4.
\]
These are the three claimed regime-wise rates.
\end{proof}

\subsection{Proof of Lemma~\ref{lem:poly-env}: Partition of the polynomial envelope}
\label{app:proof_polynomial_envelope_partition}

\begin{proof}
For $s>0$, consider
\[
\mathcal P(s):=\max\{L_{xx}^F,sB_{\mathrm{BLO}},s^3A_{\mathrm{BLO}}\}.
\]
The pairwise comparisons give
\begin{align*}
sB_{\mathrm{BLO}}\le L_{xx}^F
&\quad\Longleftrightarrow\quad s\le s_{12},\\
s^3A_{\mathrm{BLO}}\le sB_{\mathrm{BLO}}
&\quad\Longleftrightarrow\quad s\le s_{23},\\
s^3A_{\mathrm{BLO}}\le L_{xx}^F
&\quad\Longleftrightarrow\quad s\le s_{13},
\end{align*}
where
\[
s_{12}:=\frac{L_{xx}^F}{B_{\mathrm{BLO}}},\qquad
s_{23}:=\left(\frac{B_{\mathrm{BLO}}}{A_{\mathrm{BLO}}}\right)^{1/2},\qquad
s_{13}:=\left(\frac{L_{xx}^F}{A_{\mathrm{BLO}}}\right)^{1/3}.
\]
These positive thresholds satisfy
\[
s_{13}^3=s_{12}s_{23}^2.
\]

\paragraph{Scenario A.}
Suppose $B_{\mathrm{BLO}}^3>(L_{xx}^F)^2A_{\mathrm{BLO}}$.
This condition is equivalent to $s_{12}<s_{23}$. The identity above then gives
\[
s_{12}<s_{13}<s_{23}.
\]
If $s\le s_{12}$, both $sB_{\mathrm{BLO}}$ and
$s^3A_{\mathrm{BLO}}$ are bounded by $L_{xx}^F$.
If $s_{12}<s\le s_{23}$, the moderate term exceeds $L_{xx}^F$
and is at least the dominant term.
If $s>s_{23}$, the dominant term exceeds the moderate term and,
since $s>s_{13}$, also exceeds $L_{xx}^F$.
Thus,
\[
\mathcal P(s)=
\begin{cases}
L_{xx}^F,&s\le s_{12},\\
sB_{\mathrm{BLO}},&s_{12}<s\le s_{23},\\
s^3A_{\mathrm{BLO}},&s>s_{23}.
\end{cases}
\]

\paragraph{Scenario B.}
Suppose $B_{\mathrm{BLO}}^3\le(L_{xx}^F)^2A_{\mathrm{BLO}}$.
Equivalently, $s_{23}\le s_{12}$, and
\[
s_{23}\le s_{13}\le s_{12}.
\]
For $s\le s_{13}$, the constant term is at least both other terms.
For $s>s_{13}$, we also have $s>s_{23}$, so the dominant term exceeds
both other terms. Consequently,
\[
\mathcal P(s)=
\begin{cases}
L_{xx}^F,&s\le s_{13},\\
s^3A_{\mathrm{BLO}},&s>s_{13}.
\end{cases}
\]
At equality $B_{\mathrm{BLO}}^3=(L_{xx}^F)^2A_{\mathrm{BLO}}$,
all three thresholds coincide and all three terms tie at that point.
There is no interval on which the moderate term is the unique maximizer.
\end{proof}

\subsection{Proof of Theorem~\ref{thm:cvx-exact-partition}: Exact convex regime partition}
\label{app:proof_cvx_exact_partition}

\begin{proof}
By Theorem~\ref{thm:cvx-regime}, we have
\[
N_{\mathrm{red}}^{\mathrm{cvx}}(1)
\asymp\frac{\Delta_x}{\epsilon_x^2}c_G\mathcal P(c_G)
\qquad(c_G\ge1),
\]
And we identify the maximizing term of $\mathcal P(c_G)$ by Lemma~\ref{lem:poly-env}.

\paragraph{Scenario A.}
If $B_{\mathrm{BLO}}^3>(L_{xx}^F)^2A_{\mathrm{BLO}}$, then
$s_{12}<s_{13}<s_{23}$ and
\[
\mathcal P(c_G)=
\begin{cases}
L_{xx}^F,&1\le c_G\le s_{12},\\
c_GB_{\mathrm{BLO}},&c_G\ge1,\ s_{12}<c_G\le s_{23},\\
c_G^3A_{\mathrm{BLO}},&c_G\ge1,\ c_G>s_{23}.
\end{cases}
\]
Multiplication by $(\Delta_x/\epsilon_x^2)c_G$ gives the rates
$L_{xx}^F c_G$, $B_{\mathrm{BLO}}c_G^2$, and $A_{\mathrm{BLO}}c_G^4$
on the respective intervals.

\paragraph{Scenario B.}
If $B_{\mathrm{BLO}}^3\le(L_{xx}^F)^2A_{\mathrm{BLO}}$, then
$s_{23}\le s_{13}\le s_{12}$ and
\[
\mathcal P(c_G)=
\begin{cases}
L_{xx}^F,&1\le c_G\le s_{13},\\
c_G^3A_{\mathrm{BLO}},&c_G\ge1,\ c_G>s_{13}.
\end{cases}
\]
This gives the claimed two-regime rates by the same multiplication.

All intervals are intersected with the standing domain $c_G\ge1$ so an interval that lies entirely below $1$ is empty. In Scenario~A the moderate interval is nonempty on $s>0$ and after restricting to $c_G\ge1$, it is nonempty when $s_{23}\ge1$. Only the endpoint $c_G=1$ remaining when $s_{23}=1$. When $s_{23}>1$, we have a moderate interval of positive length.
\end{proof}

\subsection{Proof of Lemma~\ref{lem:pp-cvx-horizon}: Proximal final-iterate residual under convexity}
\label{app:proof_cvx_pp_residual}

\begin{proof}
Fix $x\in\mathcal X$, and write $y_t:=y_t(x)$ and
$g_t:=\nabla_yG(x,y_t)$. Since the proximal iterates are interior,
the first-order optimality condition is
\[
y_t-y_{t+1}=\beta g_{t+1}.
\]
By the convexity of $G(x,\cdot)$, we have
\[
G(x,y_t)-G(x,y_{t+1}) \ge\langle g_{t+1},y_t-y_{t+1}\rangle
=\beta\|g_{t+1}\|^2.
\]
Summing over $t=0,\ldots,M-1$ gives
\[
\beta\sum_{t=0}^{M-1}\|g_{t+1}\|^2 \le G(x,y_0)-G(x,y_M)\le D_w^G.
\]

We then show that the gradient norms are nonincreasing.
The monotonicity of the gradient of the convex function $G(x,\cdot)$ gives
\[
0\le\langle g_t-g_{t+1},y_t-y_{t+1}\rangle =\beta\langle g_t-g_{t+1},g_{t+1}\rangle.
\]
Thus,
\[
\|g_{t+1}\|^2\le\langle g_t,g_{t+1}\rangle \le\|g_t\|\|g_{t+1}\|,
\]
which implies $\|g_{t+1}\|\le\|g_t\|$, which includes the case $g_{t+1}=0$.
Consequently,
\[
\beta M\|g_M\|^2
\le\beta\sum_{t=0}^{M-1}\|g_{t+1}\|^2\le D_w^G,
\]
gives the residual estimate.

Since $\beta=b/L_{yy}^G$ and $c_G=D_w^G L_{yy}^G/\epsilon_y^2$,
\[
\frac{D_w^G}{\beta M}=\epsilon_y^2\frac{c_G}{bM}.
\]
The selected number of steps $M\ge M_{\mathrm{PP}}^{\mathrm{cvx}}(b)
=\max\{1,\lceil c_G/b\rceil\}$ guarantees that $bM\ge c_G$.
So the final-iterate accuracy bound holds uniformly over $x$.
\end{proof}

\subsection{Proof of Lemma~\ref{lem:pp-cvx-response}: Proximal response and Jacobian bounds under convexity}
\label{app:proof_cvx_pp_response_jacobian}

\begin{proof}
For every $\beta>0$, the proximal objective is $(1/\beta)$-strongly convex. The interior optimality equation is
\[
y_{t+1}(x)-y_t(x)+\beta\nabla_yG(x,y_{t+1}(x))=0.
\]
Define
\[
H_{t+1}(x):=\nabla_{yy}^2G(x,y_{t+1}(x)),\qquad
C_{t+1}(x):=\nabla_{yx}^2G(x,y_{t+1}(x)).
\]
By convexity, $H_{t+1}(x)\succeq0$, so $I+\beta H_{t+1}(x)$
is invertible and the norm of its inverse is at most $1$.
Similarly, we use the induction from the fixed initialization and by the implicit-function theorem and the uniqueness of the proximal minimizer, we know that that every response map is continuously differentiable. So for every $b>0$, differentiating the optimality equation gives
\[
(I+\beta H_{t+1}(x))J_{t+1}(x)
=J_t(x)-\beta C_{t+1}(x).
\]

\paragraph{Jacobian norm and response bound.}
The inverse bound implies
\[
\|J_{t+1}(x)\|\le\|J_t(x)\|+\beta L_{yx}^G.
\]
Since $J_0=0$,
\[
\|J_t(x)\|\le\beta L_{yx}^G t=R_Gbt.
\]
Integrating $J_t$ along the segment joining $x_1$ and $x_2$ gives
\[
\|y_t(x_1)-y_t(x_2)\|\le R_Gbt\|x_1-x_2\|.
\]

\paragraph{Jacobian Lipschitz bound.}
Fix $x_1,x_2\in\mathcal X$, and we write
\[
y_t^i:=y_t(x_i),\quad J_t^i:=J_t(x_i),\quad
H_{t+1}^i:=H_{t+1}(x_i),\quad C_{t+1}^i:=C_{t+1}(x_i),
\quad i\in\{1,2\}.
\]
Let $\Delta_t:=J_t^1-J_t^2$ and $d_x:=\|x_1-x_2\|$.
Subtracting the two implicit Jacobian equations 
\[
(I+\beta H_{t+1}^1)\Delta_{t+1}
=\Delta_t-\beta(H_{t+1}^1-H_{t+1}^2)J_{t+1}^2
-\beta(C_{t+1}^1-C_{t+1}^2).
\]
With the derivative Lipschitz bounds and the response estimate we have
\[
\|H_{t+1}^1-H_{t+1}^2\|,\ \|C_{t+1}^1-C_{t+1}^2\|
\le\bar L_2^G(1+R_Gb(t+1))d_x.
\]
Using the inverse bound and $\|J_{t+1}^2\|\le R_Gb(t+1)$,
we obtain
\[
\|\Delta_{t+1}\|
\le\|\Delta_t\|+\beta\bar L_2^G(1+R_Gb(t+1))^2d_x.
\]
Since $\Delta_0=0$, summing gives
\begin{align*}
\|\Delta_M\|
&\le\beta\bar L_2^G\sum_{t=0}^{M-1}(1+R_Gb(t+1))^2d_x\\
&\le\beta\bar L_2^G M(1+R_GbM)^2d_x\\
&\le A_J^G bM(1+bM)^2d_x,
\end{align*}
where the last step uses
\[
1+R_Gu\le\max\{1,R_G\}(1+u),\qquad
A_J^G=\frac{\bar L_2^G}{L_{yy}^G}\max\{1,R_G^2\}.
\]
This gives all the claimed estimates.
\end{proof}

\subsection{Proof of Theorem~\ref{thm:pp-cvx-smoothness}: Proximal smoothness under convexity}
\label{app:proof_cvx_pp_smoothness}

\begin{proof}
Let $u:=bM$. By Lemmas~2.2 and~6.9,
\begin{align*}
L_{H_M}
&\le L_{xx}^F+(L_{xy}^F+L_{yx}^F)R_Gu
+L_{yy}^F R_G^2u^2+L_y^{0,F}A_J^G u(1+u)^2\\
&=L_{xx}^F+B_{\mathrm{BLO}}u
+L_{yy}^F R_G^2u^2+L_y^{0,F}A_J^G u(1+u)^2.
\end{align*}
Since $u^2\le u(1+u)^2$ for $u\ge0$, and
\[
A_{\mathrm{BLO}}=4L_y^{0,F}A_J^G+2L_{yy}^F R_G^2
\ge L_y^{0,F}A_J^G+L_{yy}^F R_G^2,
\]
we conclude that
\[
L_{H_M}\le L_{xx}^F+B_{\mathrm{BLO}}bM
+A_{\mathrm{BLO}}bM(1+bM)^2
=\ell_{\rm cvx}(M,b).
\]
which holds for every $b>0$ and every integer $M\ge1$.
\end{proof}

\subsection{Proof of Theorem~\ref{thm:pp-cvx-complexity}: Proximal complexity under convexity}
\label{app:proof_cvx_pp_complexity}

\begin{proof}
Fix $b>0$, set $M=M_{\mathrm{PP}}^{\mathrm{cvx}}(b)$, and choose
$\ell=\ell_{\mathrm{cvx}}(M,b)>0$ due to the requirement of the outer method. Lemma~\ref{lem:pp-cvx-horizon} gives the uniform final-iterate residual bound
\[
\|\nabla_yG(x,y_M(x))\|\le\epsilon_y
\qquad(x\in\mathcal X).
\]
By Theorem~\ref{thm:pp-cvx-smoothness}, $\ell\ge L_{H_M}$. With Corollary~\ref{cor:budget_identity} and
\[
K=\max\left\{1,\left\lceil\frac{2\Delta_x\ell}{\epsilon_x^2}
\right\rceil\right\},
\]
we have an output $x_{\mathrm{out}}\in\{x_0,\ldots,x_{K-1}\}$ satisfying
\[
\mathcal D_\ell H_M(x_{\mathrm{out}})\le\epsilon_x^2,
\qquad
\|\nabla_yG(x_{\mathrm{out}},y_M(x_{\mathrm{out}}))\|\le\epsilon_y.
\]
Since $K\le1+2\Delta_x\ell/\epsilon_x^2$, the prescribed count satisfies
\[
N_{\mathrm{PP}}^{\mathrm{cvx}}(b)
=KM_{\mathrm{PP}}^{\mathrm{cvx}}(b)
\le\left(1+\frac{2\Delta_x\ell}{\epsilon_x^2}\right)
M_{\mathrm{PP}}^{\mathrm{cvx}}(b).
\]
\end{proof}

\subsection{Proof of Proposition~\ref{prop:pp-cvx-stepsize}: Proximal stepsize choice under convexity}
\label{app:proof_cvx_pp_stepsize}

\begin{proof}
For the comparisons across $b$, we use the same gap bound $\Delta_x$ for all
compared unrolled objectives.
We write
\[
\mathcal P(c_G):=\max\{L_{xx}^F,c_GB_{\mathrm{BLO}},c_G^3A_{\mathrm{BLO}}\}.
\]

\paragraph{(i) Uniform lower bound.}
For every $b>0$, let $M=M_{\mathrm{PP}}^{\mathrm{cvx}}(b)$ and $u=bM$.
The horizon ensures $M\ge1$ and $u\ge c_G$. Thus,
\[
\ell_{\mathrm{cvx}}(M,b)
=L_{xx}^F+B_{\mathrm{BLO}}u+A_{\mathrm{BLO}}u(1+u)^2
\ge\mathcal P(c_G).
\]
Since $K\ge2\Delta_x\ell_{\mathrm{cvx}}(M,b)/\epsilon_x^2$,
\[
N_{\mathrm{PP}}^{\mathrm{cvx}}(b)=KM
\ge\frac{2\Delta_x}{\epsilon_x^2}\mathcal P(c_G).
\]

\paragraph{(ii) The choice $b=c_G$.}
Suppose $c_G\ge1$. Then
\[
M_{\mathrm{PP}}^{\mathrm{cvx}}(c_G)=1,
\qquad
\ell_{\mathrm{cvx}}(1,c_G)
=L_{xx}^F+c_GB_{\mathrm{BLO}}+c_G(1+c_G)^2A_{\mathrm{BLO}}.
\]
Because $1+c_G\le2c_G$,
\[
\mathcal P(c_G)\le\ell_{\mathrm{cvx}}(1,c_G)
\le L_{xx}^F+c_GB_{\mathrm{BLO}}+4c_G^3A_{\mathrm{BLO}}
\le6\mathcal P(c_G).
\]
If $q:=2\Delta_x\ell_{\mathrm{cvx}}(1,c_G)/\epsilon_x^2\ge1$,
then $q\le\lceil q\rceil\le2q$. Hence
\[
\frac{2\Delta_x}{\epsilon_x^2}\mathcal P(c_G)
\le N_{\mathrm{PP}}^{\mathrm{cvx}}(c_G)
\le\frac{24\Delta_x}{\epsilon_x^2}\mathcal P(c_G).
\]
Together with part~(i), this proves the factor-$12$ comparison in this range.

For completeness, integer rounding also gives a uniform comparison when
$q<1$. For any $b>0$, let $\ell_b=\ell_{\mathrm{cvx}}
(M_{\mathrm{PP}}^{\mathrm{cvx}}(b),b)$ and
$K_b=\max\{1,\lceil2\Delta_x\ell_b/\epsilon_x^2\rceil\}$.
The bounds above give $\ell_{\mathrm{cvx}}(1,c_G)\le6\ell_b$.
Since $6K_b$ is an integer at least $1$ and at least
$2\Delta_x\ell_{\mathrm{cvx}}(1,c_G)/\epsilon_x^2$, we have
\[
N_{\mathrm{PP}}^{\mathrm{cvx}}(c_G)=K_{c_G}
\le6K_b\le6N_{\mathrm{PP}}^{\mathrm{cvx}}(b).
\]
So we can still use the stated factor-$12$ guarantee for the prescribed counts.
\end{proof}

\section{Proofs for Section~\ref{sec:strongly_convex_case}: Strongly convex lower level}
\label{app:proofs_section7_reordered}

In the proof of this section, we use
\[
  b=\beta L^G_{yy}\in(0,1],\qquad
  \kappa_G=\frac{L^G_{yy}}{\alpha},\qquad
  \rho=1-\beta\alpha=1-\frac{b}{\kappa_G},\qquad
  R_\alpha=\frac{L^G_{yx}}{\alpha}.
\]
All norms are Euclidean or induced operator norms. 

Also,
\[
  D_0=\sqrt{\frac{2D_w^G}{\alpha}},\qquad
  \log_+(u)=\log(\max\{1,u\}),\quad u\ge0.
\]
For a fixed $b$, the objective $H_M$ and the inner horizon remain fixed throughout the outer iteration.

\subsection{Proof of Lemma~\ref{lem:sc-contract}: Contractive response and Jacobian bounds}
\label{app:sc-contract}
\label{app:proof_sc_contraction}
\begin{proof}
By induction, the fixed initialization and the smooth inner update imply that every finite response map $y_t$ is continuously differentiable.
\[
  H_t(x):=\nabla^2_{yy}G(x,y_t(x)),\qquad
  C_t(x):=\nabla^2_{yx}G(x,y_t(x)).
\]
Differentiating the inner update we have
\begin{equation}
\label{eq:sc-jac-recursion-proof}
  J_{t+1}(x)=(I-\beta H_t(x))J_t(x)-\beta C_t(x),
  \qquad J_0(x)=0.
\end{equation}
Since $\alpha I\preceq H_t(x)\preceq L^G_{yy}I$ and
$0<\beta\le1/L^G_{yy}$, the eigenvalues of $I-\beta H_t(x)$
belong to $[0,\rho]$. Thus,
\[
  \|I-\beta H_t(x)\|\le\rho,
  \qquad
  \|J_{t+1}(x)\|\le\rho\|J_t(x)\|+\beta L^G_{yx}.
\]
Unrolling from $J_0=0$ and using $1-\rho=\beta\alpha$ we get,
for $1\le t\le M$,
\begin{equation}
\label{eq:sc-jac}
  \|J_t(x)\|
  \le\beta L^G_{yx}\sum_{s=0}^{t-1}\rho^s
  =R_\alpha(1-\rho^t)\le R_\alpha.
\end{equation}
At $t=0$, the norm is zero. For the response map, we first fix $x_1,x_2\in\mathcal X$. Since $\mathcal X$
is convex, integrate $J_t$ along the segment from $x_2$ to $x_1$. The bound that we just proved shows
\begin{equation}
\label{eq:sc-response}
  \|y_t(x_1)-y_t(x_2)\|
  \le R_\alpha(1-\rho^t)\|x_1-x_2\|,
  \qquad 1\le t\le M.
\end{equation}
The response difference at $t=0$ is zero because $y_0$ is independent of $x$. In particular, $\operatorname{Lip}_{\mathcal X}(y_M)\le R_\alpha$.

Now we need to bound the variation of $J_M$. Let
$d_x:=\|x_1-x_2\|$, $J_t^i:=J_t(x_i)$,
$H_t^i:=H_t(x_i)$, and $C_t^i:=C_t(x_i)$.
Subtracting the two recursions in \eqref{eq:sc-jac-recursion-proof} gives
\[
\begin{aligned}
  J_{t+1}^1-J_{t+1}^2
  ={}&(I-\beta H_t^1)(J_t^1-J_t^2)\\
  &-\beta(H_t^1-H_t^2)J_t^2-\beta(C_t^1-C_t^2).
\end{aligned}
\]
The second-derivative Lipschitz bounds and \eqref{eq:sc-response} imply that
\[
\begin{aligned}
  \|H_t^1-H_t^2\|,\ \|C_t^1-C_t^2\|
  &\le\bar L_2^G\bigl(d_x+\|y_t(x_1)-y_t(x_2)\|\bigr)\\
  &\le\bar L_2^G(1+R_\alpha)d_x.
\end{aligned}
\]
Consequently, with $\Delta_t:=\|J_t^1-J_t^2\|$,
\[
  \Delta_{t+1}
  \le\rho\Delta_t+\beta\bar L_2^G(1+R_\alpha)^2d_x.
\]
Since $\Delta_0=0$, the same geometric sum gives
\[
  \Delta_M
  \le\frac{\bar L_2^G}{\alpha}(1+R_\alpha)^2
       (1-\rho^M)d_x
  \le\frac{\bar L_2^G}{\alpha}(1+R_\alpha)^2d_x.
\]
This proves \eqref{eq:sc-jaclip-exact}.

Finally, $R_\alpha=\kappa_GR_G$, $\kappa_G\ge1$, and
\[
  (1+\kappa_GR_G)^2
  \le\kappa_G^2(1+R_G)^2
  \le4\kappa_G^2\max\{1,R_G^2\}.
\]
Using $1/\alpha=\kappa_G/L^G_{yy}$ and the definition of $A_J^G$, we obtain
\begin{equation}
\label{eq:sc-jaclip-simple}
  \|J_M(x_1)-J_M(x_2)\|
  \le4\kappa_G^3A_J^G\|x_1-x_2\|.
\end{equation}
\end{proof}

\subsection{Proof of Theorem~\ref{thm:sc-smoothness}: Strongly-convex case smoothness}
\label{app:sc-smoothness}
\label{app:proof_sc_smoothness}
\begin{proof}
Fix $x_1,x_2\in\mathcal X$ and write
$z_i=(x_i,y_M(x_i))$, $J_i=J_M(x_i)$, and
$d_x=\|x_1-x_2\|$. By the hypergradient identity,
\[
\begin{aligned}
  \nabla H_M(x_1)-\nabla H_M(x_2)
  ={}&\nabla_xF(z_1)-\nabla_xF(z_2)\\
  &+(J_1-J_2)^\top\nabla_yF(z_1)\\
  &+J_2^\top[\nabla_yF(z_1)-\nabla_yF(z_2)].
\end{aligned}
\]
We bound the first term with the help of upper-level smoothness and Lemma~\ref{lem:sc-contract}
\[
  \|\nabla_xF(z_1)-\nabla_xF(z_2)\|
  \le(L^F_{xx}+L^F_{xy}R_\alpha)d_x.
\]
For the second term, \eqref{eq:sc-jaclip-exact} gives
\[
  \|(J_1-J_2)^\top\nabla_yF(z_1)\|
  \le L_y^{0,F}\frac{\bar L_2^G}{\alpha}(1+R_\alpha)^2d_x.
\]
The third term satisfies
\[
  \|J_2^\top[\nabla_yF(z_1)-\nabla_yF(z_2)]\|
  \le R_\alpha(L^F_{yx}+L^F_{yy}R_\alpha)d_x.
\]
Adding these estimates
\[
  \|\nabla H_M(x_1)-\nabla H_M(x_2)\|
  \le\widehat L^{\mathrm{sc}}\|x_1-x_2\|,
\]
which proves \eqref{eq:sc-smooth-exact}.

For the coefficient comparison, use
\[
  (L^F_{xy}+L^F_{yx})R_\alpha=\kappa_GB_{\mathrm{BLO}}
\]
and the coefficient estimate in the proof of
\eqref{eq:sc-jaclip-simple}. The definition of $A_{\mathrm{BLO}}$ and $\kappa_G\ge1$ give
\[
\begin{aligned}
  L^F_{yy}R_\alpha^2
  +L_y^{0,F}\frac{\bar L_2^G}{\alpha}(1+R_\alpha)^2
  &\le \kappa_G^3
     \bigl[L^F_{yy}R_G^2+4L_y^{0,F}A_J^G\bigr]\\
  &\le4\kappa_G^3A_{\mathrm{BLO}}.
\end{aligned}
\]
As a result,
\begin{equation}
\label{eq:sc-smooth-simple}
  L_{H_M}\le\widehat L^{\mathrm{sc}}
  \le4\mathcal G^{\mathrm{sc}},
  \qquad
  \mathcal G^{\mathrm{sc}}
  =L^F_{xx}+\kappa_GB_{\mathrm{BLO}}+\kappa_G^3A_{\mathrm{BLO}}.
\end{equation}
Both comparison quantities depend only on the problem constants and are independent of $M$ and $b$.
\end{proof}

\subsection{Proof of Lemma~\ref{lem:sc-exact-response}: Exact lower-level response}
\label{app:sc-exact-response}
\label{app:proof_sc_exact_response}
\begin{proof}
Fix a parameter $x$ covered by the lemma, assume the strong convexity on the entire nonempty, closed, convex set $\mathcal Y$. For $y_0\in\mathcal Y$, strong convexity gives
\[
  G(x,y)\ge G(x,y_0)
  +\langle\nabla_yG(x,y_0),y-y_0\rangle
  +\frac{\alpha}{2}\|y-y_0\|^2,
  \qquad y\in\mathcal Y.
\]
The right-hand side tends to $+\infty$ as $\|y-y_0\|\to\infty$. Thus, $G(x,\cdot)$ is bounded below and its sublevel sets in $\mathcal Y$ are bounded. By continuity and closedness, a minimizing sequence has a convergent subsequence whose limit belongs to $\mathcal Y$ and achieves
the minimum.

By contradiction, if there are two distinct minimizers, strong convexity at their midpoint will give a value strictly below the minimum. Hence the minimizer $y^\star(x)$ is unique.
\end{proof}

\subsection{Proof of Lemma~\ref{lem:sc-horizon}: Final-iterate residual and number of steps}
\label{app:sc-horizon}
\label{app:proof_sc_horizon}
\begin{proof}
Fix $x\in\mathcal X$ and abbreviate $y_t=y_t(x)$ and
$y^\star=y^\star(x)$. Points from interiority give that $\nabla_yG(x,y^\star)=0$.
The mean-value representation of the inner update is
\[
  y_{t+1}-y^\star
  =\left[I-\beta\int_0^1
       \nabla^2_{yy}G(x,y^\star+s(y_t-y^\star))\,ds\right]
       (y_t-y^\star).
\]
The averaged Hessian has eigenvalues in $[\alpha,L^G_{yy}]$, so the matrix here has norm at most $\rho$. Also, strong convexity gives
\[
  \frac{\alpha}{2}\|y_0-y^\star\|^2
  \le G(x,y_0)-G(x,y^\star)\le D_w^G.
\]
Then with the iteration we have
\begin{equation}
\label{eq:sc-distance}
  \|y_t(x)-y^\star(x)\|
  \le\rho^t\|y_0-y^\star(x)\|
  \le\rho^tD_0,\qquad 1\le t\le M.
\end{equation}
With the bound is $\|y_0-y^\star(x)\|\le D_0$ at $t=0$.
From $D_0^2=2D_w^G/\alpha$ and
$c_G=D_w^GL^G_{yy}/\epsilon_y^2$, with smoothness and stationarity at $y^\star$, we have
\begin{equation}
\label{eq:sc-residual}
  \|\nabla_yG(x,y_t(x))\|
  \le L^G_{yy}\rho^tD_0
  =\rho^t\sqrt{2\kappa_Gc_G}\,\epsilon_y,
  \qquad 1\le t\le M.
\end{equation}

If $2\kappa_Gc_G\le1$, the same smoothness estimate at $t=0$ shows that the residual target already holds all the time. For $0<\rho<1$, a sufficient condition in all cases is
\begin{equation}
\label{eq:sc-horizon-exact}
  M\ge\frac{\log_+(2\kappa_Gc_G)}{2\log(1/\rho)}.
\end{equation}
Indeed, when $2\kappa_Gc_G>1$, we can rewrite the condition as $\rho^M\sqrt{2\kappa_Gc_G}\le1$.
Since
\[
  \log(1/\rho)=-\log\left(1-\frac{b}{\kappa_G}\right)
  \ge\frac{b}{\kappa_G},
\]
the sufficient integer horizon in \eqref{eq:sc-horizon-safe} implies
\eqref{eq:sc-horizon-exact}. If $\rho=0$, the contraction estimate gives $y_1=y^\star$, valid for any $M\ge1$. This proves the final-iterate residual guarantee, including the cases $D_w^G=0$ and $\rho=0$.

Finally, strong monotonicity and Cauchy--Schwarz give
\[
  \alpha\|y_M-y^\star\|^2
  \le\langle\nabla_yG(x,y_M),y_M-y^\star\rangle
  \le\|\nabla_yG(x,y_M)\|\,\|y_M-y^\star\|.
\]
We can get the conclusion directly if $y_M=y^\star$. Otherwise, we divide the expression by
$\|y_M-y^\star\|$ to get the same conclusion. Thus, with the targeted residuals, we can prove that
\begin{equation}
\label{eq:sc-distance-from-residual}
  \|y_M(x)-y^\star(x)\|\le\frac{\epsilon_y}{\alpha}.
\end{equation}
\end{proof}

\subsection{Proof of Theorem~\ref{thm:sc-complexity}: Complexity under lower-level strong convexity}
\label{app:sc-complexity}
\label{app:proof_sc_complexity}
\begin{proof}
Fix $b\in(0,1]$ and set $M=M^{\mathrm{sc}}(b)$ and $\ell=\widehat L^{\mathrm{sc}}>0$. Lemma~\ref{lem:sc-horizon} gives
\[
\|\nabla_yG(x,y_M(x))\|\le\epsilon_y \qquad\text{for every }x\in\mathcal X.
\]
which holds at every outer iterate.

By Theorem~\ref{thm:sc-smoothness}, $\ell\ge L_{H_M}$. The projected outer update satisfies
\[
\begin{aligned}
x_{k+1} &=\Pi_{\mathcal X} \left(x_k-\frac1\ell\nabla H_M(x_k)\right)\\
&=\arg\min_{u\in\mathcal X} \left\{ \langle\nabla H_M(x_k),u-x_k\rangle +\frac{\ell}{2}\|u-x_k\|^2 \right\},
\end{aligned}
\]
where the second equality holds by completing the square. Thus, the definition of $\mathcal D_\ell$ gives
\[
\langle\nabla H_M(x_k),x_{k+1}-x_k\rangle +\frac{\ell}{2}\|x_{k+1}-x_k\|^2 =-\frac{\mathcal D_\ell H_M(x_k)}{2\ell}.
\]
Since $u=x_k$ is feasible in the minimization, its minimum is nonpositive, so $\mathcal D_\ell H_M(x_k)\ge0$.

Smoothness of $H_M$ now shows
\[
\begin{aligned}
H_M(x_{k+1}) &\le H_M(x_k) +\langle\nabla H_M(x_k),x_{k+1}-x_k\rangle +\frac{L_{H_M}}{2}\|x_{k+1}-x_k\|^2\\
&\le H_M(x_k) +\langle\nabla H_M(x_k),x_{k+1}-x_k\rangle +\frac{\ell}{2}\|x_{k+1}-x_k\|^2\\
&=H_M(x_k) -\frac{\mathcal D_\ell H_M(x_k)}{2\ell}.
\end{aligned}
\]
Summing over $k=0,\ldots,K-1$ therefore gives
\[
\begin{aligned}
\frac1{2\ell} \sum_{k=0}^{K-1}\mathcal D_\ell H_M(x_k) &\le \sum_{k=0}^{K-1} \bigl[H_M(x_k)-H_M(x_{k+1})\bigr]\\
&=H_M(x_0)-H_M(x_K)\\
&\le H_M(x_0)-\inf_{x\in\mathcal X}H_M(x)\\
&\le\Delta_x.
\end{aligned}
\]
For the positive integer $K$ prescribed in \eqref{eq:sc-outer-horizon}, it follows that
\[
\min_{0\le k<K}\mathcal D_\ell H_M(x_k) \le \frac1K\sum_{k=0}^{K-1}\mathcal D_\ell H_M(x_k) \le\frac{2\ell\Delta_x}{K} \le\epsilon_x^2.
\]
Choose
\[
k_{\mathrm{out}} \in\arg\min_{0\le k<K}\mathcal D_\ell H_M(x_k), \qquad x_{\mathrm{out}}:=x_{k_{\mathrm{out}}}.
\]
The outer stationarity bound and the uniform inner residual bound then hold at the same output:
\[
\mathcal D_\ell H_M(x_{\mathrm{out}})\le\epsilon_x^2, \qquad \|\nabla_yG(x_{\mathrm{out}}, y_M(x_{\mathrm{out}}))\|\le\epsilon_y.
\]
The choice $K\ge1$ ensures that the output set is nonempty even when $\Delta_x=0$. To bound the prescribed count $N^{\mathrm{sc}}(b)=KM^{\mathrm{sc}}(b)$,
we use $\kappa_G/b\ge1$ and the ceiling inequalities:
\[
\begin{aligned}
  M^{\mathrm{sc}}(b)
  &\le1+\frac{\kappa_G}{2b}\log_+(2\kappa_Gc_G)\\
  &\le\frac{\kappa_G}{b}\left[1+\log_+(2\kappa_Gc_G)\right],
\end{aligned}
\qquad
  K\le1+\frac{2\Delta_x\widehat L^{\mathrm{sc}}}{\epsilon_x^2}.
\]
Multiplication proves \eqref{eq:sc-budget-safe}.
If $2\Delta_x\widehat L^{\mathrm{sc}}/\epsilon_x^2\ge1$, then
\eqref{eq:sc-smooth-simple} gives
\begin{equation}
\label{eq:sc-budget-asymptotic}
  N^{\mathrm{sc}}(b)
  \lesssim\frac{\Delta_x}{\epsilon_x^2}\frac{\kappa_G}{b}
  \left[1+\log_+(2\kappa_Gc_G)\right]\mathcal G^{\mathrm{sc}}.
\end{equation}

Now we look at the stepsize comparison. Use a common upper bound $\Delta_x$ on the initial gaps for all compared choices of $b$. Since $\widehat L^{\mathrm{sc}}$ is also independent of $b$, the prescribed outer horizon $K$ is fixed. Also,
\[
M^{\mathrm{sc}}(b) = \max\left\{ 1, \left\lceil \frac{\kappa_G}{2b}\log_+(2\kappa_Gc_G) \right\rceil \right\}
\]
is nonincreasing on $(0,1]$. Thus,
\[
N^{\mathrm{sc}}(1) =K M^{\mathrm{sc}}(1) \le K M^{\mathrm{sc}}(b) =N^{\mathrm{sc}}(b) \qquad\text{for every }b\in(0,1].
\]
So the endpoint $b=1$ in \eqref{eq:sc-parameter-choice} minimizes the prescribed count. 

If $2\Delta_x\widehat L^{\mathrm{sc}}/\epsilon_x^2\ge1$, substituting $b=1$ into the budget bound and using the simplified smoothness estimate we can get
\[
\begin{aligned}
N^{\mathrm{sc}}(1) \lesssim{}& \frac{\Delta_x}{\epsilon_x^2}\kappa_G \left[1+\log_+(2\kappa_Gc_G)\right]\\
&\times \left( L^F_{xx} +\kappa_G B_{\mathrm{BLO}} +\kappa_G^3 A_{\mathrm{BLO}} \right).
\end{aligned}
\]
For three nonnegative terms, we have the sum
\begin{equation}
\label{eq:sc-rate}
\begin{aligned}
N^{\mathrm{sc}}(1) \lesssim{}& \frac{\Delta_x}{\epsilon_x^2}\kappa_G \left[1+\log_+(2\kappa_Gc_G)\right]\\
&\times\max\left\{ L^F_{xx},\ \kappa_G B_{\mathrm{BLO}}, \ \kappa_G^3 A_{\mathrm{BLO}} \right\}.
\end{aligned}
\end{equation}
When the condition on the outer budget does not hold, we get \eqref{eq:sc-budget-safe}.

\end{proof}

\subsection{Proof of Proposition~\ref{prop:sc-transfer}: Gradient transfer to the exact objective}
\label{app:proof_sc_transfer}
\begin{proof}
Since $y^\star(x)$ is an interior lower-level minimizer, the first-order optimality condition gives
\[
\nabla_yG(x,y^\star(x))=0.
\]
Strong convexity implies
\[
\nabla^2_{yy}G(x,y^\star(x))\succeq\alpha I,
\]
so this Hessian is invertible and
\[
\bigl\|[\nabla^2_{yy}G(x,y^\star(x))]^{-1}\bigr\| \le\frac1\alpha.
\]
Applying the implicit-function theorem to $\nabla_yG(x,y)=0$ we get a continuously differentiable local solution through each $(x,y^\star(x))$. By continuity, this solution remains in $\operatorname{int}\mathcal Y$ on a sufficiently small neighborhood. For the parameters nearby in $\mathcal X$, strong convexity makes it unique. Hence the local solution coincides with $y^\star$.

Differentiating the stationarity identity with respect to $x$ yields
\[
\nabla^2_{yx}G(x,y^\star(x)) +\nabla^2_{yy}G(x,y^\star(x))J^\star(x)=0,
\]
where $J^\star(x)=D_xy^\star(x)$. Therefore
\begin{equation}
\label{eq:exact-jacobian}
\begin{aligned}
J^\star(x) &=-[\nabla^2_{yy}G(x,y^\star(x))]^{-1} \nabla^2_{yx}G(x,y^\star(x)),\\
\|J^\star(x)\| &\le\frac{L^G_{yx}}{\alpha}=R_\alpha.
\end{aligned}
\end{equation}
The chain rule then gives
\begin{equation}
\label{eq:exact-hypergradient}
\nabla H(x) =\nabla_xF(x,y^\star(x)) +J^\star(x)^\top\nabla_yF(x,y^\star(x)).
\end{equation}

Fix $x\in\mathcal X$ and abbreviate $y_M=y_M(x)$, $y^\star=y^\star(x)$, $J_M=J_M(x)$, and $J^\star=J^\star(x)$. Subtracting the unrolled hypergradient from \eqref{eq:exact-hypergradient} gives
\[
\begin{aligned}
\nabla H(x)-\nabla H_M(x) ={}&\nabla_xF(x,y^\star)-\nabla_xF(x,y_M)\\
&+(J^\star)^\top [\nabla_yF(x,y^\star)-\nabla_yF(x,y_M)]\\
&+(J^\star-J_M)^\top\nabla_yF(x,y_M).
\end{aligned}
\]
The derivative bounds and $\|J^\star\|\le R_\alpha$ imply
\[
\begin{aligned}
\|\nabla H(x)-\nabla H_M(x)\| \le{}& L^F_{xy}\|y_M-y^\star\| +R_\alpha L^F_{yy}\|y_M-y^\star\|\\
&+L_y^{0,F}\|J_M-J^\star\|\\
={}& (L^F_{xy}+R_\alpha L^F_{yy})\|y_M-y^\star\| +L_y^{0,F}\|J_M-J^\star\|.
\end{aligned}
\]

To express the response error in terms of the inner residual, strong monotonicity gives
\[
\begin{aligned}
\alpha\|y_M-y^\star\|^2 &\le \langle \nabla_yG(x,y_M)-\nabla_yG(x,y^\star), y_M-y^\star \rangle\\
&=\langle\nabla_yG(x,y_M),y_M-y^\star\rangle\\
&\le \|\nabla_yG(x,y_M)\|\|y_M-y^\star\|.
\end{aligned}
\]
If $y_M\ne y^\star$, division by $\alpha\|y_M-y^\star\|$ yields
\[
\|y_M-y^\star\| \le\frac{\|\nabla_yG(x,y_M)\|}{\alpha}.
\]
The same inequality holds trivially when $y_M=y^\star$. Thus, whenever $\|\nabla_yG(x,y_M)\|\le\epsilon_y$,
\begin{equation}
\label{eq:transfer-residual}
\begin{aligned}
\|\nabla H(x)-\nabla H_M(x)\| \le{}& (L^F_{xy}+R_\alpha L^F_{yy}) \frac{\epsilon_y}{\alpha}\\
&+L_y^{0,F}\|J_M(x)-J^\star(x)\|.
\end{aligned}
\end{equation}

For the uniform estimate below, use instead the distance contraction \eqref{eq:sc-distance}:
\[
\|y_M(x)-y^\star(x)\|\le D_0\rho^M.
\]
Substitution into the hypergradient difference bound gives
\[
\begin{aligned}
\|\nabla H(x)-\nabla H_M(x)\| \le{}& (L^F_{xy}+R_\alpha L^F_{yy})D_0\rho^M\\
&+L_y^{0,F}\|J_M(x)-J^\star(x)\|.
\end{aligned}
\]
This estimate holds for every $M\ge1$, without requiring the inner residual to have reached a prescribed tolerance. 

Now we bound the Jacobian error. We first  we denote
\[
\begin{aligned}
  H_t&=\nabla^2_{yy}G(x,y_t),& C_t&=\nabla^2_{yx}G(x,y_t),\\
  H_\star&=\nabla^2_{yy}G(x,y^\star),&
  C_\star&=\nabla^2_{yx}G(x,y^\star).
\end{aligned}
\]
The identity $H_\star J^\star+C_\star=0$ implies
\[
  J^\star=(I-\beta H_\star)J^\star-\beta C_\star.
\]
Subtracting from the unrolled recursion to get
\[
\begin{aligned}
  J_{t+1}-J^\star
  ={}&(I-\beta H_t)(J_t-J^\star)\\
  &-\beta(H_t-H_\star)J^\star-\beta(C_t-C_\star).
\end{aligned}
\]
The Hessian Lipschitz estimates along the segment to $y^\star$ give
\[
  \|J_{t+1}-J^\star\|
  \le\rho\|J_t-J^\star\|
     +\beta\bar L_2^G(1+R_\alpha)\|y_t-y^\star\|.
\]
For $0<\rho<1$, use \eqref{eq:sc-distance} and $J_0=0$
\[
\begin{aligned}
  \|J_M-J^\star\|
  \le{}&\rho^M\|J^\star\|\\
  &+\beta\bar L_2^G(1+R_\alpha)\|y_0-y^\star\|
    \sum_{t=0}^{M-1}\rho^{M-1-t}\rho^t.
\end{aligned}
\]
Thus
\begin{equation}
\label{eq:jacobian-error}
\begin{aligned}
  \|J_M(x)-J^\star(x)\| \le\rho^{M-1}\bigl[&\rho R_\alpha\\
  &+\beta M\bar L_2^G(1+R_\alpha)  \|y_0-y^\star(x)\|\bigr],\qquad 0<\rho<1.
\end{aligned}
\end{equation}
When $\rho=0$, the distance recurrence gives $y_t=y^\star$ for $t\ge1$,
and the error recurrence gives directly
\[
  \|J_1-J^\star\|
  \le\beta\bar L_2^G(1+R_\alpha)\|y_0-y^\star\|,
  \qquad J_M=J^\star\quad(M\ge2).
\]

For $0<\rho<1$, the exponential estimates become
\begin{equation}
\label{eq:elementary-rho-bounds}
\begin{aligned}
  \rho^M&\le e^{-bM/\kappa_G}\le e^{-bM/(2\kappa_G)},\\
  M\rho^{M-1}&\le\frac{2e\kappa_G}{b}
       e^{-bM/(2\kappa_G)}.
\end{aligned}
\end{equation}

Now we will prove the second inequality, pick $s=b/\kappa_G=\beta\alpha\in(0,1)$. Since $\rho\le e^{-s}$ and $u e^{-u/2}\le2$ for $u\ge0$,
\[
  M\rho^{M-1}
  \le e^s M e^{-sM}
  =\frac{e^s}{s}(sM e^{-sM/2})e^{-sM/2}
  \le\frac{2e}{s}e^{-sM/2}.
\]
WIth $\|y_0-y^\star(x)\|\le D_0$ and
$\beta(2e\kappa_G/b)=2e/\alpha$, we obtain
\[
\begin{aligned}
  L_y^{0,F}\|J_M-J^\star\|
  \le\left[L_y^{0,F}R_\alpha
  +\frac{2e}{\alpha}L_y^{0,F}\bar L_2^G(1+R_\alpha)D_0\right]
  e^{-bM/(2\kappa_G)}.
\end{aligned}
\]
The response contribution is at most
\[
  (L^F_{xy}+R_\alpha L^F_{yy})D_0\rho^M
  \le (L^F_{xy}+R_\alpha L^F_{yy})D_0 e^{-bM/(2\kappa_G)}.
\]
Adding the two estimates gives \eqref{eq:transfer-geometric} with
$\Theta_{\mathrm{sc}}$ as in \eqref{eq:transfer-constant}.

It remains to consider $\rho=0$. Since $\rho=1-\beta\alpha=1-b/\kappa_G$, this implies
\[
\beta=\frac1\alpha, \qquad \frac{b}{\kappa_G}=1.
\]
The response contraction gives
\[
\|y_{t+1}(x)-y^\star(x)\| \le\rho\|y_t(x)-y^\star(x)\|=0.
\]
Hence $y_M(x)=y^\star(x)$ for every $M\ge1$. At this point, the Jacobian-error recursion reduces to
\[
\|J_{t+1}(x)-J^\star(x)\| \le \beta\bar L_2^G(1+R_\alpha) \|y_t(x)-y^\star(x)\|.
\]
For $t=0$, using $\beta=1/\alpha$ and $\|y_0-y^\star(x)\|\le D_0$ shows
\[
\|J_1(x)-J^\star(x)\| \le \frac{\bar L_2^G}{\alpha}(1+R_\alpha)D_0.
\]
Since the response error is zero at $M=1$,
\[
\begin{aligned}
\|\nabla H(x)-\nabla H_1(x)\| &\le \frac{L_y^{0,F}\bar L_2^G}{\alpha} (1+R_\alpha)D_0\\
&\le\Theta_{\mathrm{sc}}e^{-1/2}.
\end{aligned}
\]
The last inequality holds because $\frac{2e}{\alpha} L_y^{0,F}\bar L_2^G(1+R_\alpha)D_0$ and $2e\,e^{-1/2}>1$. For $t\ge1$, the response error in the Jacobian-error recursion is zero. Thus, $J_M(x)=J^\star(x)$ for every $M\ge2$, and
\[
\nabla H_M(x)=\nabla H(x).
\]
Combining the cases $M=1$ and $M\ge2$, with $b/\kappa_G=1$ and when $\rho=0$, we now prove that
\[
\|\nabla H(x)-\nabla H_M(x)\| \le \Theta_{\mathrm{sc}} \exp\left(-\frac{bM}{2\kappa_G}\right)
\]
\end{proof}

\subsection{Proof of Corollary~\ref{cor:sc-transfer}: Explicit horizon}
\label{app:sc-corollary}
\begin{proof}
Fix $\delta>0$ and $b\in(0,1]$, and let the integer horizon satisfy $M\ge M^{\mathrm{tr}}(\delta;b)$. By \eqref{eq:transfer-geometric},
\[
\|\nabla H(x)-\nabla H_M(x)\| \le \Theta_{\mathrm{sc}} \exp\left(-\frac{bM}{2\kappa_G}\right) \qquad\text{for every }x\in\mathcal X.
\]
Thus, the right-hand side is at most $\delta$ with the chosen number of steps.

If $0\le\Theta_{\mathrm{sc}}\le\delta$, then
\[
\Theta_{\mathrm{sc}} \exp\left(-\frac{bM}{2\kappa_G}\right) \le\Theta_{\mathrm{sc}}\le\delta
\]
for every $M\ge1$. In particular, when $\Theta_{\mathrm{sc}}=0$, the gradient error is zero and no logarithm needs to be evaluated. Now, suppose that $\Theta_{\mathrm{sc}}>\delta$. Then $\log(\Theta_{\mathrm{sc}}/\delta)>0$, and the definition \eqref{eq:transfer-horizon} gives
\[
\begin{aligned}
M &\ge \left\lceil \frac{2\kappa_G}{b} \log\left(\frac{\Theta_{\mathrm{sc}}}{\delta}\right) \right\rceil\\
&\ge \frac{2\kappa_G}{b} \log\left(\frac{\Theta_{\mathrm{sc}}}{\delta}\right).
\end{aligned}
\]
Thus,
\[
\begin{aligned}
\|\nabla H(x)-\nabla H_M(x)\| &\le \Theta_{\mathrm{sc}} \exp\left(-\frac{bM}{2\kappa_G}\right)\\
&\le \Theta_{\mathrm{sc}} \exp\left( -\log\left(\frac{\Theta_{\mathrm{sc}}}{\delta}\right) \right)\\
&=\delta.
\end{aligned}
\]
The number of steps depends only on constants uniform over $\mathcal X$, so the same choice of $M$ guarantees the bound for every $x\in\mathcal X$.
\end{proof}

\subsection{Proof of Lemma~\ref{lem:pp-sc-contract}: Proximal contractive response and Jacobian bounds}
\label{app:proof_sc_pp_response_jacobian}

\begin{proof}
Fix $b>0$, and define
\[
q:=\frac1{1+\beta\alpha}
=\left(1+\frac b{\kappa_G}\right)^{-1}\in(0,1),
\qquad R_\alpha:=\frac{L_{yx}^G}{\alpha}.
\]
We use $q$ here to distinguish the proximal contraction factor from
the gradient-descent factor $\rho$ in Section~\ref{sec:strongly_convex_case}.
The proximal objective is $(1/\beta+\alpha)$-strongly convex.
The interior optimality equation and the implicit-function theorem give
continuously differentiable response maps and
\[
(I+\beta H_{t+1}(x))J_{t+1}(x)
=J_t(x)-\beta C_{t+1}(x),
\]
where
\[
H_{t+1}(x):=\nabla_{yy}^2G(x,y_{t+1}(x)),\qquad
C_{t+1}(x):=\nabla_{yx}^2G(x,y_{t+1}(x)).
\]
Strong convexity implies
\[
\|(I+\beta H_{t+1}(x))^{-1}\|\le q.
\]

\paragraph{Jacobian norm and response bound.}
Since $J_0=0$,
\[
\|J_{t+1}(x)\|\le q\|J_t(x)\|+q\beta L_{yx}^G.
\]
Unrolling this recursion, and using $1-q=q\beta\alpha$, gives
\[
\|J_t(x)\|
\le q\beta L_{yx}^G\sum_{j=0}^{t-1}q^j
=R_\alpha(1-q^t)\le R_\alpha.
\]
Integration along segments in $\mathcal X$ therefore yields
\[
\|y_t(x_1)-y_t(x_2)\|\le R_\alpha\|x_1-x_2\|.
\]

\paragraph{Jacobian Lipschitz bound.}
Use the two-trajectory notation of the proof of Lemma~\ref{lem:pp-cvx-response}, with
$\Delta_t=J_t(x_1)-J_t(x_2)$ and $d_x=\|x_1-x_2\|$.
Subtracting the implicit equations gives
\[
(I+\beta H_{t+1}^1)\Delta_{t+1}
=\Delta_t-\beta(H_{t+1}^1-H_{t+1}^2)J_{t+1}^2
-\beta(C_{t+1}^1-C_{t+1}^2).
\]
The response bound and derivative Lipschitz constants give
\[
\|H_{t+1}^1-H_{t+1}^2\|,\ \|C_{t+1}^1-C_{t+1}^2\|
\le\bar L_2^G(1+R_\alpha)d_x.
\]
Consequently,
\[
\|\Delta_{t+1}\|
\le q\|\Delta_t\|+q\beta\bar L_2^G(1+R_\alpha)^2d_x.
\]
Summing the geometric series from $\Delta_0=0$ gives
\[
\|\Delta_M\|
\le\frac{q\beta}{1-q}\bar L_2^G(1+R_\alpha)^2d_x
=\frac{\bar L_2^G}{\alpha}(1+R_\alpha)^2d_x.
\]
Finally, $R_\alpha=\kappa_GR_G$, $\kappa_G\ge1$, and
\[
1+\kappa_GR_G\le2\kappa_G\max\{1,R_G\}
\]
imply
\[
\frac{\bar L_2^G}{\alpha}(1+R_\alpha)^2
\le4\kappa_G^3A_J^G.
\]
This proves the claimed horizon-independent bounds for every $b>0$.
\end{proof}

\subsection{Proof of Theorem~\ref{thm:pp-sc-smoothness}: Proximal smoothness under strong convexity}
\label{app:proof_sc_pp_smoothness}

\begin{proof}
By Lemma~\ref{lem:pp-sc-contract},
\[
\operatorname{Lip}_{\mathcal X}(y_M)\le R_\alpha,
\quad\sup_{x\in\mathcal X}\|J_M(x)\|\le R_\alpha,
\quad\operatorname{Lip}_{\mathcal X}(J_M)
\le\frac{\bar L_2^G}{\alpha}(1+R_\alpha)^2.
\]
Substituting into Lemma~\ref{lem:smoothness_transfer} gives
\[
L_{H_M}\le L_{xx}^F+(L_{xy}^F+L_{yx}^F)R_\alpha
+L_{yy}^F R_\alpha^2
+L_y^{0,F}\frac{\bar L_2^G}{\alpha}(1+R_\alpha)^2
=\widehat L^{\mathrm{sc}}.
\]
This constant is independent of $b$ and $M$, as claimed.
\end{proof}

\subsection{Proof of Lemma~\ref{lem:pp-sc-horizon}: Proximal final-iterate residual under strong convexity}
\label{app:proof_sc_pp_residual}

\begin{proof}
Fix $x\in\mathcal X$, and write $y^\star:=y^\star(x)$.
The interior exact response satisfies $\nabla_yG(x,y^\star)=0$.
Strong convexity and the lower-level gap give
\[
\frac\alpha2\|y_0-y^\star\|^2
\le G(x,y_0)-G(x,y^\star)\le D_w^G,
\qquad
\|y_0-y^\star\|\le D_0:=\sqrt{\frac{2D_w^G}{\alpha}}.
\]
Subtracting $y^\star$ from the proximal optimality equation yields
\[
y_t-y^\star
=y_{t+1}-y^\star+\beta\bigl(\nabla_yG(x,y_{t+1})
-\nabla_yG(x,y^\star)\bigr).
\]
Taking the inner product with $y_{t+1}-y^\star$ and using strong
monotonicity of $\nabla_yG(x,\cdot)$ gives
\[
(1+\beta\alpha)\|y_{t+1}-y^\star\|^2
\le\langle y_t-y^\star,y_{t+1}-y^\star\rangle
\le\|y_t-y^\star\|\|y_{t+1}-y^\star\|.
\]
It follows, including the zero-distance case, that
\[
\|y_{t+1}-y^\star\|\le q\|y_t-y^\star\|,
\qquad q:=\left(1+\frac b{\kappa_G}\right)^{-1}.
\]
By induction,
\[
\|y_t-y^\star\|\le q^tD_0.
\]
Lower-level smoothness along the segment to $y^\star$ then gives
\[
\|\nabla_yG(x,y_M)\|^2
\le(L_{yy}^G)^2D_0^2q^{2M}
=2\kappa_Gc_G\epsilon_y^2
\left(1+\frac b{\kappa_G}\right)^{-2M}.
\]
If $2\kappa_Gc_G\le1$, the right-hand side is at most $\epsilon_y^2$
for every $M\ge1$. Otherwise, the sufficient condition is
\[
M\ge\frac{\log(2\kappa_Gc_G)}{2\log(1+b/\kappa_G)}.
\]
Both cases are covered by the prescribed integer horizon
$M_{\mathrm{PP}}^{\mathrm{sc}}(b)$, proving the uniform residual bound.

For completeness, $M_{\mathrm{PP}}^{\mathrm{sc}}(b)=1$ whenever
\[
1+\frac b{\kappa_G}\ge\sqrt{2\kappa_Gc_G},
\]
which is the stated one-step condition. If $2\kappa_Gc_G\le1$,
this condition holds for every $b>0$.
\end{proof}

\subsection{Proof of Theorem~\ref{thm:pp-sc-complexity}: Proximal complexity under strong convexity}
\label{app:proof_sc_pp_complexity}

\begin{proof}
Fix $b>0$, set $M=M_{\mathrm{PP}}^{\mathrm{sc}}(b)$, and choose
$\ell=\widehat L^{\mathrm{sc}}>0$. By Lemma~\ref{lem:pp-sc-horizon} and Theorem~\ref{thm:pp-sc-smoothness},
\[
\|\nabla_yG(x,y_M(x))\|\le\epsilon_y\quad(x\in\mathcal X),
\qquad L_{H_M}\le\ell.
\]
Corollary~\ref{cor:budget_identity}, with
\[
K=\max\left\{1,\left\lceil\frac{2\Delta_x\widehat L^{\mathrm{sc}}}
{\epsilon_x^2}\right\rceil\right\},
\]
therefore gives an output satisfying both claimed accuracy requirements and
\[
N_{\mathrm{PP}}^{\mathrm{sc}}(b)=KM_{\mathrm{PP}}^{\mathrm{sc}}(b)
\le\left(1+\frac{2\Delta_x\widehat L^{\mathrm{sc}}}{\epsilon_x^2}\right)
M_{\mathrm{PP}}^{\mathrm{sc}}(b).
\]

Under the one-step condition of Lemma~\ref{lem:pp-sc-horizon}, $M=1$ and
$N_{\mathrm{PP}}^{\mathrm{sc}}(b)=K$.
The nonnegative terms defining $\widehat L^{\mathrm{sc}}$ imply
\[
\widehat L^{\mathrm{sc}}\ge\max\{L_{xx}^F,\kappa_GB_{\mathrm{BLO}}\},
\]
because $(L_{xy}^F+L_{yx}^F)R_\alpha=\kappa_GB_{\mathrm{BLO}}$.
Hence
\[
N_{\mathrm{PP}}^{\mathrm{sc}}(b)
\ge\frac{2\Delta_x}{\epsilon_x^2}
\max\{L_{xx}^F,\kappa_GB_{\mathrm{BLO}}\}.
\]
For the upper bound, Lemma~\ref{lem:pp-sc-contract} gives
\[
L_y^{0,F}\frac{\bar L_2^G}{\alpha}(1+R_\alpha)^2
\le4\kappa_G^3L_y^{0,F}A_J^G,
\qquad L_{yy}^FR_\alpha^2=\kappa_G^2L_{yy}^FR_G^2.
\]
Using $\kappa_G\ge1$ and the definition of $A_{\mathrm{BLO}}$,
\begin{align*}
\widehat L^{\mathrm{sc}}
&\le L_{xx}^F+\kappa_GB_{\mathrm{BLO}}
   +\kappa_G^3\bigl(
      4L_y^{0,F}A_J^G+L_{yy}^FR_G^2
     \bigr)\\
&\le 4\bigl(
     L_{xx}^F+\kappa_GB_{\mathrm{BLO}}
     +\kappa_G^3A_{\mathrm{BLO}}
     \bigr)\\
&\le 12\mathcal P(\kappa_G).
\end{align*}
If $q_x:=2\Delta_x\widehat L^{\mathrm{sc}}/\epsilon_x^2\ge1$,
then $K\le2q_x$, so
\[
N_{\mathrm{PP}}^{\mathrm{sc}}(b)=K
\le\frac{4\Delta_x}{\epsilon_x^2}\widehat L^{\mathrm{sc}}
\le\frac{48\Delta_x}{\epsilon_x^2}\mathcal P(\kappa_G).
\]
This proves the displayed one-step budget bounds.
\end{proof}

\subsection{Proof of Proposition~\ref{prop:pp-sc-transfer}: Proximal gradient transfer}
\label{app:proof_sc_pp_gradient_transfer}

\begin{proof}
Fix $x\in\mathcal X$, and write $y^\star:=y^\star(x)$,
$J^\star:=D_xy^\star(x)$, and
\[
q:=\left(1+\frac b{\kappa_G}\right)^{-1}\in(0,1).
\]
The interior exact response satisfies $\nabla_yG(x,y^\star)=0$.
Since $\nabla_{yy}^2G(x,y^\star)\succeq\alpha I$, the implicit-function
theorem and uniqueness of the exact minimizer give
\[
J^\star=-[\nabla_{yy}^2G(x,y^\star)]^{-1}\nabla_{yx}^2G(x,y^\star),
\qquad \|J^\star\|\le R_\alpha.
\]
In particular, $H(x)=F(x,y^\star(x))$ is continuously differentiable and
\[
\nabla H(x)=\nabla_xF(x,y^\star)+(J^\star)^\top\nabla_yF(x,y^\star).
\]

\paragraph{Response and hypergradient errors.}
By Lemmas~7.6 and~7.8,
\[
\|J_M\|\le R_\alpha,\qquad \|y_M-y^\star\|\le D_0q^M.
\]
Adding and subtracting $J_M^\top\nabla_yF(x,y^\star)$, and using the
derivative bounds for $F$, gives
\[
\|\nabla H(x)-\nabla H_M(x)\|
\le(L_{xy}^F+R_\alpha L_{yy}^F)D_0q^M
+L_y^{0,F}\|J_M-J^\star\|.
\]

\paragraph{Jacobian error.}
Let $\Delta_t:=J_t-J^\star$, and write
\[
H_{t+1}:=\nabla_{yy}^2G(x,y_{t+1}),\quad
C_{t+1}:=\nabla_{yx}^2G(x,y_{t+1}),
\]
and $H_\star:=\nabla_{yy}^2G(x,y^\star)$,
$C_\star:=\nabla_{yx}^2G(x,y^\star)$.
Since $H_\star J^\star+C_\star=0$,
\[
(I+\beta H_\star)J^\star=J^\star-\beta C_\star.
\]
Subtracting this identity from the proximal Jacobian equation yields
\[
(I+\beta H_{t+1})\Delta_{t+1}
=\Delta_t-\beta(H_{t+1}-H_\star)J^\star
-\beta(C_{t+1}-C_\star).
\]
The inverse bound and derivative Lipschitz estimates along the segment
joining $y_{t+1}$ to $y^\star$ imply
\[
\|\Delta_{t+1}\|
\le q\|\Delta_t\|
+q\beta\bar L_2^G(1+R_\alpha)\|y_{t+1}-y^\star\|.
\]
Using $\Delta_0=-J^\star$ and $\|y_{t+1}-y^\star\|\le D_0q^{t+1}$,
we obtain
\begin{align*}
\|\Delta_M\|
&\le q^MR_\alpha
+\beta\bar L_2^G(1+R_\alpha)D_0
\sum_{t=0}^{M-1}q^{M-1-t}q^{t+2}\\
&=q^MR_\alpha
+\beta Mq^{M+1}\bar L_2^G(1+R_\alpha)D_0.
\end{align*}

\paragraph{Geometric transfer bound.}
Let $a:=-\log q>0$. Since $1-q\le a$ and $\beta q=(1-q)/\alpha$,
\[
\beta Mq^{M+1}
=\frac{M(1-q)}{\alpha}q^M
\le\frac1\alpha(aM e^{-aM/2})q^{M/2}
\le\frac2\alpha q^{M/2},
\]
where we used $v e^{-v/2}\le2$ for $v\ge0$.
Also, $q^M\le q^{M/2}$. Combining the estimates gives
\begin{align*}
\|\nabla H(x)-\nabla H_M(x)\|
\le\Bigl[&(L_{xy}^F+R_\alpha L_{yy}^F)D_0+L_y^{0,F}R_\alpha\\
&+\frac2\alpha L_y^{0,F}\bar L_2^G(1+R_\alpha)D_0\Bigr]q^{M/2}.
\end{align*}
The bracket is bounded by the paper's constant
\[
\Theta_{\mathrm{sc}}
:=(L_{xy}^F+R_\alpha L_{yy}^F)D_0+L_y^{0,F}R_\alpha
+\frac{2e}{\alpha}L_y^{0,F}\bar L_2^G(1+R_\alpha)D_0.
\]
Therefore,
\[
\|\nabla H(x)-\nabla H_M(x)\|
\le\Theta_{\mathrm{sc}}q^{M/2}
=\Theta_{\mathrm{sc}}\left(1+\frac b{\kappa_G}\right)^{-M/2}.
\]
All bounds are uniform over $x$, and the argument holds for every $b>0$
and every integer $M\ge1$.
\end{proof}

\section{Proofs and verifications for Section~\ref{sec:minmax_reduction}: Min--max corollaries}
\label{app:proofs_section8_reordered}

\subsection{Proof of Lemma~\ref{lem:minmax_identification}: Exactness of the reduction}
\label{app:proof_minmax_identification}
\begin{proof}
We verify the three parts under $F=f$ and $G=-f$.

\paragraph{(i) Trajectories, objectives, and inner accuracy.}
Since $\nabla_yG=-\nabla_yf$, the inner update satisfies
\[
y_{t+1}(x) = y_t(x)-\beta\nabla_yG(x,y_t(x)) = y_t(x)+\beta\nabla_yf(x,y_t(x)).
\]
The two recursions have the same initialization, so induction gives identical iterates for $t=0,\ldots,M$. Consequently,
\[
H_M(x) = F(x,y_M(x)) = f(x,y_M(x)) = \widehat h_M(x).
\]
Moreover, at every inner iterate,
\[
\|\nabla_yG(x,y_t(x))\| = \|\nabla_yf(x,y_t(x))\|.
\]
Taking the minimum over $0\le t<M$ proves the equivalence of the inner accuracy criteria.

For completeness, the exact lower-level solution sets satisfy
\[
\arg\min_{y\in\mathcal Y}G(x,y) = \arg\max_{y\in\mathcal Y}f(x,y).
\]
Whenever this set is nonempty, any selection $y^\star(x)$ therefore gives
\[
F(x,y^\star(x)) = f(x,y^\star(x)) = \phi(x),
\]
irrespective of whether the maximizer is unique.

\paragraph{(ii) Jacobian and hypergradient.}
The fixed initialization gives $J_0(x)=0$. The identities
\[
\nabla^2_{yy}G=-\nabla^2_{yy}f, \qquad \nabla^2_{yx}G=-\nabla^2_{yx}f
\]
transform \eqref{eq:jacobian_recursion} into
\[
J_{t+1}(x) = \bigl(I+\beta\nabla^2_{yy}f(x,y_t(x))\bigr)J_t(x) + \beta\nabla^2_{yx}f(x,y_t(x)).
\]
Substituting $F=f$ into \eqref{eq:hypergradient} yields
\[
\nabla H_M(x) = \nabla_xf(x,y_M(x)) + J_M(x)^\top\nabla_yf(x,y_M(x)).
\]
Together with $H_M=\widehat h_M$, this proves the asserted hypergradient identity.

\paragraph{(iii) Constants and normalized parameters.}
The upper-level identities follow from $F=f$. In particular, equality of mixed partial derivatives gives
\[
\nabla^2_{xy}f = \bigl(\nabla^2_{yx}f\bigr)^\top.
\]
The spectral norm is invariant under transposition, so the corresponding cross-Hessian constants satisfy $L^F_{xy}=L^F_{yx}=L_{yx}$.

Multiplication by $-1$ preserves derivative norms and Lipschitz bounds. Hence $G=-f$ gives
\[
L^G_{yy}=L_{yy}, \qquad L^G_{yx}=L_{yx}, \qquad \bar L^G_2=\bar L_2.
\]
The initialization gap satisfies
\[
\begin{aligned}
D_w^G &= \sup_{x\in\mathcal X} \left( G(x,y_0)-\inf_{y\in\mathcal Y}G(x,y) \right) \\
&= \sup_{x\in\mathcal X} \left( \sup_{y\in\mathcal Y}f(x,y)-f(x,y_0) \right) = D_w,
\end{aligned}
\]
where the supremum equals the maximum whenever the inner optimum is attained. This proves \eqref{eq:minmax_dictionary}.

Substitution into the definitions of the normalized parameters gives
\[
b=\beta L_{yy}, \qquad R_G=\frac{L_{yx}}{L_{yy}}, \qquad c_G=\frac{D_wL_{yy}}{\epsilon_y^2}=c, \qquad M(b)=\frac{c}{b(1-b/2)}.
\]
Finally, \eqref{eq:AJ} becomes
\[
A_J^G = \frac{\bar L_2}{L_{yy}} \max\left\{1,\left(\frac{L_{yx}}{L_{yy}}\right)^2\right\}.
\]
Comparing this expression with \eqref{eq:minmax_BA} gives $A=L_y^0A_J^G$.
\end{proof}

\subsection{Proof of Theorem~\ref{thm:minmax_recovery}: Recovery of the min--max results}
\label{app:proof_minmax_recovery}

\begin{proof}
Throughout, write \(q:=1+b\in(1,2]\). Under the identification
\[ F(x,y)=f(x,y), \qquad G(x,y)=-f(x,y), \]
Lemma~\ref{lem:minmax_identification} gives
\[ L^F_{xx}=L_{xx}, \qquad L^F_{xy}=L^F_{yx}=L_{yx}, \qquad L^F_{yy}=L_{yy}, \qquad L_y^{0,F}=L_y^0, \]
and
\[ L^G_{yy}=L_{yy}, \qquad L^G_{yx}=L_{yx}, \qquad R_G=\frac{L_{yx}}{L_{yy}}, \qquad L_y^{0,F}A_J^G=A, \qquad c_G=c. \]
It also gives \(H_M=\widehat h_M\) for every \(M\ge1\), so every bound on \(H_M\) below is a bound on \(\widehat h_M\).

\paragraph{Reduction of the coefficients.}
Substituting the min--max constants into the definition of \(B_{\mathrm{BLO}}\) gives
\[
B_{\mathrm{BLO}}
= \left(L^F_{xy}+L^F_{yx}\right)R_G
= 2L_{yx}\frac{L_{yx}}{L_{yy}}
= \frac{2L_{yx}^2}{L_{yy}}
= B.
\]
Substituting them into the definition~\eqref{eq:ABLO} of \(A_{\mathrm{BLO}}\) gives
\[
\begin{aligned}
A_{\mathrm{BLO}}
&= L_y^{0,F}A_J^G + 2L_{yy}^FR_G^2 \\
&= A + 2L_{yy}\left(\frac{L_{yx}}{L_{yy}}\right)^2
= A+\frac{2L_{yx}^2}{L_{yy}}
= A+B.
\end{aligned}
\]

\paragraph{The moderate term is strictly dominated.}
Assume \(A,B>0\). For every \(c>0\),
\[
\frac{(A+B)e^{2c}}{Be^{c}} = \left(1+\frac{A}{B}\right)e^{c} > 1,
\]
and therefore
\begin{equation}\label{eq:minmax_moderate_dominated}
Be^{c} < (A+B)e^{2c} \qquad (c>0).
\end{equation}
This comparison is used in parts~\emph{(ii)} and~\emph{(iii)}.

\paragraph{Part (i), the smoothness envelope.}
By Lemma~\ref{lem:smoothness_transfer},
\[
L_{H_M} \le L^F_{xx} + L^F_{xy}\,\mathrm{Lip}_{\mathcal X}(y_M)
+ \sup_{x\in\mathcal X}\|J_M(x)\|\left(L^F_{yx}+L^F_{yy}\,\mathrm{Lip}_{\mathcal X}(y_M)\right)
+ L_y^{0,F}\,\mathrm{Lip}_{\mathcal X}(J_M).
\]
By Lemma~\ref{lem:gd-jac-norm}, \(\mathrm{Lip}_{\mathcal X}(y_M)\le R_Gq^M\) and \(\sup_x\|J_M(x)\|\le R_Gq^M\). By Lemma~\ref{lem:gd-jac-lip}, \(\mathrm{Lip}_{\mathcal X}(J_M)\le A_J^Gq^{2M-1}\). Hence
\[
L_{H_M} \le L^F_{xx} + \left(L^F_{xy}+L^F_{yx}\right)R_G\,q^M + L^F_{yy}R_G^2\,q^{2M} + L_y^{0,F}A_J^G\,q^{2M-1}.
\]
Under the dictionary, \(\left(L^F_{xy}+L^F_{yx}\right)R_G=B\), \(L^F_{yy}R_G^2=L_{yx}^2/L_{yy}\), and \(L_y^{0,F}A_J^G=A\). Therefore
\begin{equation}\label{eq:minmax_four_term}
L_{\widehat h_M} \le L_{xx} + B(1+b)^M + \frac{L_{yx}^2}{L_{yy}}(1+b)^{2M} + A(1+b)^{2M-1},
\end{equation}
which is the four-term envelope of the original min--max analysis~\citep{fiez2021minimax}.

We now fold the quadratic response term into the dominant coefficient. Because \(b\in(0,1]\), we have \(q\le2\), so
\[
\begin{aligned}
\frac{L_{yx}^2}{L_{yy}}(1+b)^{2M}
&= \frac{L_{yx}^2}{L_{yy}}(1+b)\,(1+b)^{2M-1} \\
&\le \frac{2L_{yx}^2}{L_{yy}}(1+b)^{2M-1}
= B(1+b)^{2M-1}.
\end{aligned}
\]
Combining this term with \(A(1+b)^{2M-1}\) shows that the right-hand side of~\eqref{eq:minmax_four_term} is at most
\[
L_{xx} + B(1+b)^M + (A+B)(1+b)^{2M-1}.
\]
Hence
\[
L_{\widehat h_M} \le L_{xx} + B(1+b)^M + (A+B)(1+b)^{2M-1},
\]
which is~\eqref{eq:minmax_envelope_recovered}. This is also the bound of Theorem~\ref{thm:gd-smooth} after substituting \(L^F_{xx}=L_{xx}\), \(B_{\mathrm{BLO}}=B\), and \(A_{\mathrm{BLO}}=A+B\) from Step~1. Since the four-term envelope is at most the right-hand side of~\eqref{eq:minmax_envelope_recovered}, the latter upper-bounds it. This proves part~\emph{(i)}.

\paragraph{Part (ii), the rates.}
By Lemma~\ref{lem:minmax_identification}, \(c_G=c\) and
\[
M(b)=\frac{c}{b(1-b/2)},
\]
so the candidates \(b_P^\star,b_M^\star,b_D^\star\) and the exponent estimates of Lemma~\ref{lem:exponent} are those of the bilevel analysis with \(c_G\) replaced by \(c\). The specialized reduced cost is
\[
N_{\mathrm{BLO}}(b) = \frac{2\Delta_x}{\epsilon_x^2}\,M(b)\left[L_{xx} + B(1+b)^{M(b)} + (A+B)(1+b)^{2M(b)-1}\right],
\]
and \(N^\star\) is its minimum over the three candidates.

Assume \(c\ge1\). Corollary~\ref{cor:gd-nonconvex}, with \(L^F_{xx}=L_{xx}\), \(B_{\mathrm{BLO}}=B\), and \(A_{\mathrm{BLO}}=A+B\), places an instance in regime~P when
\[
L_{xx}\ge\max\left\{Be^{c},\,(A+B)e^{2c}\right\},
\]
and in regime~D when
\[
(A+B)e^{2c}\ge\max\left\{L_{xx},\,Be^{c}\right\}.
\]
By~\eqref{eq:minmax_moderate_dominated}, \(Be^c<(A+B)e^{2c}\) for every \(c\ge1\). Hence each of these conditions reduces to a single comparison:
\[
\text{regime P} \iff L_{xx}\ge(A+B)e^{2c},
\qquad
\text{regime D} \iff (A+B)e^{2c}\ge L_{xx}.
\]
In particular, the moderate condition \(Be^c\ge\max\{L_{xx},(A+B)e^{2c}\}\) of Corollary~\ref{cor:gd-nonconvex} never holds, so no moderate-regime rate arises.

\emph{Polynomial regime.} If \(L_{xx}\ge(A+B)e^{2c}\), the polynomial case of Corollary~\ref{cor:gd-nonconvex} gives
\[
\frac{\Delta_x}{\epsilon_x^2}\,cL_{xx} \lesssim N^\star \lesssim \frac{\Delta_x}{\epsilon_x^2}\,c^{3/2}L_{xx}.
\]
If, in addition,
\[
B\,2^{2c}\le L_{xx} \qquad\text{and}\qquad (A+B)\,2^{4c-1}\le L_{xx},
\]
then the endpoint conditions of Corollary~\ref{cor:gd-nonconvex} hold with \(B_{\mathrm{BLO}}=B\) and \(A_{\mathrm{BLO}}=A+B\). The endpoint candidate \(b_P^\star=1\) then gives
\[
N^\star = \Theta\left(\frac{\Delta_x}{\epsilon_x^2}\,cL_{xx}\right).
\]

\emph{Dominant-exponential regime.} If \((A+B)e^{2c}\ge L_{xx}\), the dominant case of Corollary~\ref{cor:gd-nonconvex} gives
\[
N^\star = \Theta\left(\frac{\Delta_x}{\epsilon_x^2}\,(A+B)\,c^{3/2}e^{2c}\right).
\]
At the tie \(L_{xx}=(A+B)e^{2c}\) both statements apply and agree, since then \(c^{3/2}(A+B)e^{2c}=c^{3/2}L_{xx}\). This proves part~\emph{(ii)}.

\paragraph{Part (iii), the classifier.}
Assume \(L_{xx},A,B>0\). After Step~1, the specialized coefficient envelope is
\[
G_{\mathrm{BLO}}(c) = \max\left\{L_{xx},\,Be^{c},\,(A+B)e^{2c}\right\}.
\]
Its pairwise crossing thresholds are obtained by solving \(L_{xx}=Be^c\), \(Be^c=(A+B)e^{2c}\), and \(L_{xx}=(A+B)e^{2c}\):
\[
c_{12} = \log\frac{L_{xx}}{B}, \qquad
c_{23} = \log\frac{B}{A+B}, \qquad
c_{13} = \frac12\log\frac{L_{xx}}{A+B}.
\]
Since \(0<B<A+B\), we have \(B/(A+B)<1\), and therefore
\[
c_{23}<0.
\]

By~\eqref{eq:minmax_moderate_dominated}, \(Be^c<(A+B)e^{2c}\) for every \(c>0\). So on \(c>0\) the moderate term is never a maximizer of the envelope, and
\[
G_{\mathrm{BLO}}(c) = \max\left\{L_{xx},\,(A+B)e^{2c}\right\} \qquad (c>0).
\]
Since \(c\mapsto(A+B)e^{2c}\) is strictly increasing, the remaining comparison is
\[
(A+B)e^{2c}\le L_{xx}
\quad\Longleftrightarrow\quad
e^{2c}\le\frac{L_{xx}}{A+B}
\quad\Longleftrightarrow\quad
c\le c_{13}.
\]

\emph{Case \(c_{13}>0\).} The constant term is maximal on \(0<c\le c_{13}\), and the dominant term is strictly maximal on \(c>c_{13}\). Assigning the tie at \(c=c_{13}\) to regime~P gives
\[
\mathrm P:\ 0<c\le c_{13}, \qquad \mathrm M:\ \varnothing, \qquad \mathrm D:\ c>c_{13}.
\]

\emph{Case \(c_{13}\le0\).} For every \(c>0\) we have \(c>c_{13}\), so \((A+B)e^{2c}>L_{xx}\) and the dominant term is strictly maximal. Hence
\[
\mathrm P:\ \varnothing, \qquad \mathrm M:\ \varnothing, \qquad \mathrm D:\ c>0.
\]

The two cases combine into
\[
\mathrm P:\ 0<c\le c_{13}, \qquad \mathrm M:\ \varnothing, \qquad \mathrm D:\ c>\max\{0,c_{13}\},
\]
with the interval for~P empty when \(c_{13}\le0\).

\emph{Consistency with Theorem~\ref{thm:gd-partition}.} This is the specialization of the exact partition with coefficients \((L_{xx},B,A+B)\).
\begin{itemize}
\item In Scenario~A, \(B^2>L_{xx}(A+B)\), so \(c_{12}<c_{13}<c_{23}<0\). The P and M intervals of Theorem~\ref{thm:gd-partition} lie in \(c\le c_{23}<0\), and every \(c>0\) lies in~D, as above.
\item In Scenario~B, \(B^2\le L_{xx}(A+B)\), so \(c_{23}\le c_{13}\le c_{12}\). Theorem~\ref{thm:gd-partition} gives P for \(c\le c_{13}\) and D for \(c>c_{13}\); intersecting with \(c>0\) gives the display above.
\end{itemize}
This proves part~\emph{(iii)} and completes the proof.
\end{proof}

\subsection{Proof of Corollary~\ref{cor:minmax_curvature}: Min--max specializations of other inner maps and curvature classes}
\label{app:proof_minmax_curvature_specializations}

\begin{proof}
Under $F=f$ and $G=-f$, Lemma~\ref{lem:minmax_identification} gives
\[
H_M=\widehat h_M,\qquad c_G=c,\qquad
L_{xx}^F=L_{xx},\qquad B_{\mathrm{BLO}}=B,\qquad
A_{\mathrm{BLO}}=A+B.
\]
For proximal steps, the same substitution gives
\begin{align*}
y_{t+1}(x)
&=\arg\min_{y\in\mathcal Y}
\left\{-f(x,y)+\frac1{2\beta}\|y-y_t(x)\|^2\right\}\\
&=\arg\max_{y\in\mathcal Y}
\left\{f(x,y)-\frac1{2\beta}\|y-y_t(x)\|^2\right\}.
\end{align*}
Thus proximal descent for $G$ is exactly proximal ascent for $f$.
With the same initialization, its iterates, response Jacobians, and
unrolled objectives coincide under the substitution.

\paragraph{(i) Nonconcave, proximal ascent.}
The min--max dictionary transforms the general surrogate envelope into
\[
\max\{L_{xx},Be^c,(A+B)e^{2c}\}.
\]
Applying Proposition~\ref{prop:pp-lower} and Corollary~\ref{cor:pp-nonconvex}, with $c_G=c\ge1$, gives
\begin{align*}
\frac{\Delta_x}{\epsilon_x^2}c
\max\{L_{xx},Be^c,(A+B)e^{2c}\}
&\lesssim N_{\mathrm{BLO}}^{\star,\mathrm{PP}}\\
&\lesssim\frac{\Delta_x}{\epsilon_x^2}c^2
\max\{L_{xx},Be^c,(A+B)e^{2c}\}.
\end{align*}
The comparison constants are absolute, as in the cited bilevel results.

\paragraph{(ii) Concave lower-level maximization.}
If $f(x,\cdot)$ is concave, then $G(x,\cdot)=-f(x,\cdot)$ is convex.
The polynomial envelope becomes
\[
\mathcal P(s)=\max\{L_{xx},sB,s^3(A+B)\}.
\]
By Theorem~\ref{thm:cvx-regime}, gradient ascent with $b=1$ satisfies
\[
N_{\mathrm{red}}^{\mathrm{cvx}}(1)
\asymp\frac{\Delta_x}{\epsilon_x^2}c\mathcal P(c).
\]
For proximal ascent, Proposition~\ref{prop:pp-cvx-stepsize} with $b=c\ge1$ gives a single inner
proximal step and, provided $2\Delta_x\ell_{\mathrm{cvx}}(1,c)/\epsilon_x^2\ge1$,
\[
N_{\mathrm{PP}}^{\mathrm{cvx}}(c)
\asymp\frac{\Delta_x}{\epsilon_x^2}\mathcal P(c).
\]
These are respectively gradient-step and exact-proximal-step counts.

\paragraph{(iii) Strongly concave lower-level maximization.}
If $f(x,\cdot)$ is $\alpha$-strongly concave, then $G(x,\cdot)$
is $\alpha$-strongly convex. Its unique exact minimizer is the unique
maximizer of $f(x,\cdot)$. Under the interior-response assumption,
\[
H(x)=F(x,y^\star(x))=f(x,y^\star(x))=\phi(x).
\]
The implicit-function theorem applied to the interior stationarity
equation shows that $H=\phi$ is continuously differentiable.
The dictionary gives
\[
R_\alpha=\frac{L_{yx}}\alpha,\qquad
\kappa_G=\frac{L_{yy}}\alpha,\qquad
L_y^{0,F}=L_y^0,\qquad\bar L_2^G=\bar L_2.
\]
Substituting into Theorems~7.2 and~7.7 yields, for both inner methods,
\[
L_{\widehat h_M}
\le L_{xx}+2L_{yx}R_\alpha+L_{yy}R_\alpha^2
+L_y^0\frac{\bar L_2}{\alpha}(1+R_\alpha)^2.
\]
Similarly, Propositions~5 and~6 give
\[
\|\nabla\phi(x)-\nabla\widehat h_M(x)\|
\le\Theta_{\mathrm{sc}}\exp\left(-\frac{bM}{2\kappa_G}\right)
\]
for gradient ascent, and
\[
\|\nabla\phi(x)-\nabla\widehat h_M(x)\|
\le\Theta_{\mathrm{sc}}\left(1+\frac b{\kappa_G}\right)^{-M/2}
\]
for proximal ascent. The constant is precisely the paper's
$\Theta_{\mathrm{sc}}$ after applying the dictionary; explicitly,
\[
\Theta_{\mathrm{sc}}
=(L_{yx}+R_\alpha L_{yy})D_0+L_y^0R_\alpha
+\frac{2e}{\alpha}L_y^0\bar L_2(1+R_\alpha)D_0,
\qquad D_0=\sqrt{\frac{2D_w}{\alpha}}.
\]

\paragraph{Comparison of the coupling and dominant scales.}
Finally, $A+B\ge B$ implies, for $c\ge0$,
\[
Be^c\le(A+B)e^{2c}.
\]
For $s\ge1$, we likewise have
\[
sB\le s^3(A+B).
\]
Thus the coupling scale never exceeds the dominant scale on the stated
domains, proving the final assertion.
\end{proof}

\subsection{Proof of Lemma~\ref{lem:gap-diameter}: Gap--diameter relation}
\label{app:proof_gap_diameter}

\begin{proof}
Let $D=\operatorname{diam}(\mathcal Y)$ and let $y_0\in\mathcal Y$
be the fixed initialization. We prove the estimate for finite $D$;
when $D=\infty$, the displayed diameter bounds are understood as
extended bounds and give no finite estimate without further information.
Fix $x\in\mathcal X$ and $y\in\mathcal Y$.
Since $\mathcal Y$ is convex, the segment from $y_0$ to $y$ remains
in $\mathcal Y$. The fundamental theorem of calculus gives
\[
f(x,y)-f(x,y_0)
=\int_0^1\left\langle\nabla_yf(x,y_0+t(y-y_0)),y-y_0\right\rangle\,dt.
\]
By the definition of $G_y$,
\[
f(x,y)-f(x,y_0)\le G_y\|y-y_0\|\le G_yD.
\]
Taking the supremum over $y$ and then over $x$ proves
\[
D_w\le G_yD.
\]

Independently, $L_{yy}$-smoothness gives
\begin{align*}
f(x,y)-f(x,y_0)
&\le\langle\nabla_yf(x,y_0),y-y_0\rangle
+\frac{L_{yy}}2\|y-y_0\|^2\\
&\le G_y^0D+\frac{L_{yy}}2D^2.
\end{align*}
Taking the same suprema and combining the bounds yields
\[
D_w\le\min\left\{G_yD,\ G_y^0D+\frac{L_{yy}}2D^2\right\}.
\]
The argument uses a supremum and therefore does not require attainment
of the inner maximum.

\paragraph{The stated upper-bound scales.}
The linear estimate $D_w\le G_yD$ holds for every $D$, in particular
in the small-diameter range $D\lesssim G_y/L_{yy}$.
In the large-diameter range, if $D\ge\gamma G_y/L_{yy}$ for a fixed
absolute $\gamma>0$, the same estimate gives
\[
D_w\le G_yD\le\frac1\gamma L_{yy}D^2
=\frac2\gamma\left(\frac{L_{yy}}2D^2\right).
\]
This proves the stated quadratic upper-bound scale under
$D\gtrsim G_y/L_{yy}$. These are upper bounds, not matching lower bounds
or an assertion that the gap must grow at either rate.
In particular, the linear bound remains valid in the large-diameter range.
\end{proof}

\subsection{Proof of Proposition~\ref{prop:balance-window}:
\texorpdfstring{$L_{yy}$}{Lyy} balance window}
\label{app:proof_Lyy_balance_window}

\begin{proof}
Keep $D_w,\epsilon_y,L_{xx},L_{yx}$ fixed and positive, and write
\[
a:=\frac{D_w}{\epsilon_y^2}>0,\qquad
\tau:=\frac{2L_{yx}^2}{L_{xx}}>0,\qquad z:=L_{yy}>0.
\]
Since $c=az$ and $B=2L_{yx}^2/z$,
\[
c_{12}=\log\frac{L_{xx}}B=\log\frac z\tau.
\]
Thus $c\le c_{12}$ is exactly
\[
az\le\log\frac z\tau.
\]
The left-hand side is strictly positive, so the right-hand side must be
strictly positive. Consequently, every feasible $z$ satisfies $z>\tau$,
which proves the necessary lower bound.

\paragraph{Existence and boundedness of the window.}
Define
\[
h(z):=\log\frac z\tau-az,\qquad z>0.
\]
Then
\[
h'(z)=\frac1z-a,\qquad h''(z)=-\frac1{z^2}<0.
\]
Hence $h$ is strictly concave, increases on $(0,1/a)$, and decreases
on $(1/a,\infty)$. Moreover,
\[
\lim_{z\downarrow0}h(z)=-\infty,\qquad
\lim_{z\to\infty}h(z)=-\infty,
\qquad h(1/a)=\log\frac1{a\tau}-1.
\]
There are three cases.

If $a\tau>e^{-1}$, then $h(1/a)<0$, so $h(z)<0$ for every $z>0$.
The feasible window is empty.

If $a\tau=e^{-1}$, the maximum equals zero and is attained only
at $z=1/a$. The feasible window is the single point $\{1/a\}$.

If $a\tau<e^{-1}$, then $h(1/a)>0$. The limits and strict
monotonicity on either side of $1/a$ give exactly two roots
\[
z_-<\frac1a<z_+,
\qquad h(z_-)=h(z_+)=0.
\]
The exact feasible set is $[z_-,z_+]$. Also,
$h(\tau)=-a\tau<0$ and $\tau<1/a$, so $z_->\tau$.

Thus, whenever the feasible set is nonempty, its largest root
\[
\overline L_{yy}:=z_+
\]
is finite, with the convention $z_+=1/a$ in the single-root case.
Every feasible $L_{yy}$ therefore satisfies
\[
\frac{2L_{yx}^2}{L_{xx}}<L_{yy}
\le\overline L_{yy}(D_w,\epsilon_y,L_{xx},L_{yx}).
\]
This proves the displayed confinement window. The displayed interval
is a necessary containing interval; when there are two roots,
the exact admissible interval is $[z_-,z_+]$.
Equivalently, the window is nonempty precisely when
\[
\frac{2D_wL_{yx}^2}{\epsilon_y^2L_{xx}}\le e^{-1}.
\]
This condition concerns $c\le c_{12}$ alone; the full polynomial-regime
condition also requires comparison with the dominant scale.
\end{proof}

\subsection{Verification of Example~\ref{ex:regime1}}

\label{app:example_1_ver}

For $f(x,y) = -45x^2+10\sin x+10^{-2}xy+50\cos y$, we take the differentiation to get
\[
\nabla_{xx}^2 f(x,y) = -90-10\sin x, \qquad \nabla_{xy}^2 f(x,y) = 10^{-2},
\]
and
\[
\nabla_y f(x,y) = 10^{-2}x-50\sin y, \qquad \nabla_{yy}^2 f(x,y) = -50\cos y, \qquad \nabla_{yyy}^3 f(x,y) = 50\sin y.
\]
Thus, we choose $L_{xx}=100$, $L_{yx}=\mu=10^{-2}$, $L_{yy}=\bar\lambda_1=50$, and $\rho_1=50$ on $\mathcal X=[0.1,1]$ and $\mathcal Y=[-50,50]$, and we have $D=\operatorname{diam}(\mathcal Y)=100$, with the  uniform upper bound $L_{xx}=100$. Also, $\nabla_{xx}^2f<0$ on $\mathcal X$, so $f$ is not convex in $x$, while $\nabla_{yy}^2f=-50\cos y$ changes sign on $\mathcal Y$, so $f$ is not concave in $y$. Thus, the example belongs to the nonconvex--nonconcave setting.

\paragraph{Location of the global inner maximizer.}
Fix $x\in\mathcal X$ and set
\[
a=10^{-2}x\in[10^{-3},10^{-2}], \qquad z=\frac{a}{50}\in[2\times10^{-5},\,2\times10^{-4}], \qquad \theta_x=\arcsin z.
\]
The terms depending on $y$ are $\psi_a(y)=ay+50\cos y$, with stationary points satisfying $\sin y=z$. These give the local maximizers $y=2k\pi+\theta_x$, where $\nabla_{yy}^2f=-50\cos\theta_x<0$, and local minimizers $y=(2k+1)\pi-\theta_x$ with $\nabla_{yy}^2f=50\cos\theta_x>0$. The values at the maximizers strictly increase with $k$, because
\[
\psi_a\big(2(k+1)\pi+\theta_x\big)-\psi_a\big(2k\pi+\theta_x\big) = 2\pi a>0,
\]
which uses $a>0$, guaranteed by $x\ge0.1$. Since $16\pi>50$, the largest maximizer contained in $\mathcal Y$ is $14\pi+\theta_x$. Then compare with the endpoints of $\mathcal Y$. Since $z\le2\times10^{-4}$,
\[
\cos\theta_x=\sqrt{1-z^2}>0.9999999,
\]
whereas $\cos 50<0.965$. Therefore,
\[
\psi_a(14\pi+\theta_x)-\psi_a(50) = a(14\pi+\theta_x-50)+50(\cos\theta_x-\cos50) > -0.061+50(0.9999999-0.965) > 0,
\]
and the comparison with $-50$ is even larger since $\psi_a(50)-\psi_a(-50)=100a>0$. Thus, $y^\star(x)=14\pi+\theta_x$ is the global maximizer over $\mathcal Y$.

\paragraph{Fixed-initialization gap.}
With the fixed initialization $y_0=14\pi$,
\[
\psi_a(y^\star(x))-\psi_a(14\pi) = a\theta_x+50(\cos\theta_x-1) = 50\left[z\arcsin z+\sqrt{1-z^2}-1\right] =: 50\,r(z).
\]
Then $r(0)=0$ and $r'(z)=\arcsin z$. For $0\le s\le z$, $\arcsin s\le s/\sqrt{1-z^2}$, so
\[
r(z) = \int_0^z\arcsin s\,ds \le \frac{z^2}{2\sqrt{1-z^2}}.
\]
Using $z\le2\times10^{-4}$,
\[
D_w \le 50\cdot\frac{(2\times10^{-4})^2}{2\sqrt{1-(2\times10^{-4})^2}} < 1.1\times10^{-6} < 10^{-4}.
\]

\paragraph{Uniform interior trajectory.}
Let $\beta=\frac{b}{50}$ with $b\in(0,1]$, and write $y_t=14\pi+\delta_t$. The ascent update becomes
\[
\delta_{t+1} = \delta_t+\frac{b}{50}\left(a-50\sin\delta_t\right) = \delta_t+b\left(z-\sin\delta_t\right), \qquad \delta_0=0.
\]
Suppose $0\le\delta_t\le\theta_x$. Since $z=\sin\theta_x$ and $\sin$ is nondecreasing and $1$-Lipschitz on $[0,\theta_x]\subset[0,\pi/2]$,
\[
0 \le z-\sin\delta_t = \sin\theta_x-\sin\delta_t \le \theta_x-\delta_t.
\]
we have
\[
0 \le \delta_t \le \delta_{t+1} \le \delta_t+b(\theta_x-\delta_t) \le \theta_x.
\]
Induction from $\delta_0=0$ therefore gives $\delta_t\in[0,\theta_x]$ for every $t\ge0$, and hence
\[
y_t(x) \in [14\pi,\,14\pi+\theta_x] \subset \operatorname{int}\mathcal Y
\]
uniformly over $x\in\mathcal X$, $t\ge0$, and $b\in(0,1]$. Thus, the fixed-initialization and uniform interior-trajectory assumptions hold.

\paragraph{Failure of the small-domain condition.}
The coupling branch of the small-domain condition equals
\[
\mu D = 10^{-2}\cdot100 = 1,
\]
but the higher-order branch is
\[
\sqrt{\frac{\bar\lambda_1\rho_1D^2}{100}} = \sqrt{\frac{50\cdot50\cdot100^2}{100}} = 500.
\]
Both values are much larger than the target accuracy $\epsilon=10^{-2}$. The coupling branch by two orders of magnitude and the higher-order branch by nearly five. Thus, it does not satisfy any branch of the small-domain condition.

\paragraph{Verification of the regime classifier.}
The first-order coupling coefficient is
\[
B = \frac{2L_{yx}^2}{L_{yy}} = \frac{2(10^{-2})^2}{50} = 4\times10^{-6}.
\]
With the proven gap $D_w\le1.1\times10^{-6}$ and $\epsilon_y=1$,
\[
c = \frac{D_wL_{yy}}{\epsilon_y^2} \le 1.1\times10^{-6}\cdot50 = 5.5\times10^{-5}.
\]
Because $\nabla_{xy}^2f$ is constant, $L_{yxx}^2=L_{yxy}^2=0$, but $L_{yyy}^2=50$. Also,
\[
L_y^0 = \sup_{(x,y)\in\mathcal X\times\mathcal Y} \left|10^{-2}x-50\sin y\right| \le 50.01.
\]
Since $\left(\frac{L_{yx}}{L_{yy}}\right)^2 =\left(\frac{10^{-2}}{50}\right)^2<1$, the higher-order coefficient satisfies
\[
A = L_y^0\, \frac{\max\{L_{yxx}^2,L_{yxy}^2,L_{yyy}^2\}}{L_{yy}} \max\left\{1,\left(\frac{L_{yx}}{L_{yy}}\right)^2\right\} \le 50.01\cdot\frac{50}{50} = 50.01,
\]
and hence $A+B\le50.0101$. The two thresholds are
\[
\log\frac{L_{xx}}{B} = \log\left(\frac{100}{4\times10^{-6}}\right) > 17 \qquad \text{and} \qquad \frac12\log\frac{L_{xx}}{A+B} \ge \frac12\log\left(\frac{100}{50.02}\right) > 0.34.
\]
Therefore,
\[
c \le 5.5\times10^{-5} < 0.34 \le \min\left\{ \log\frac{L_{xx}}{B}, \frac12\log\frac{L_{xx}}{A+B} \right\}.
\]
Thus, the instance lies in the polynomial-dominated regime. With
\[
Be^c \le 4\times10^{-6}e^{5.5\times10^{-5}} < 4.01\times10^{-6} \qquad \text{and} \qquad (A+B)e^{2c} \le 50.0101\,e^{1.1\times10^{-4}} < 50.02,
\]
both smaller than $L_{xx}=100$, so
\[
G(c) = \max\left\{L_{xx},Be^c,(A+B)e^{2c}\right\} = L_{xx} = 100.
\]

\subsection{Verification of Example~\ref{ex:regime2}}

\label{app:example_2_ver}

For $f(x,y) = -45x^2+10\sin x+5xy-25y^2+\frac1{10}\cos y$, we take the differentiation to get
\[
\nabla_{xx}^2 f(x,y) = -90-10\sin x, \qquad \nabla_{xy}^2 f(x,y) = 5,
\]
and
\[
\nabla_y f(x,y) = 5x-50y-\frac1{10}\sin y, \qquad \nabla_{yy}^2 f(x,y) = -50-\frac1{10}\cos y, \qquad \nabla_{yyy}^3 f(x,y) = \frac1{10}\sin y.
\]
Because $\cos y \ge \cos(1/2) > 0.87$ on $\mathcal Y=[-\tfrac12,\tfrac12]$,
\[
-50.1 \le \nabla_{yy}^2 f(x,y) \le -50-\frac{0.87}{10} < -50.08, \qquad \left|\nabla_{yyy}^3 f(x,y)\right| \le \frac{\sin(1/2)}{10} < 0.048.
\]
Thus, we choose $L_{xx}=100$, $L_{yx}=\mu=5$, and $L_{yy}=50.1$ on $\mathcal X=[0.1,1]$ and $\mathcal Y=[-\tfrac12,\tfrac12]$, and we have $D=\operatorname{diam}(\mathcal Y)=1$, where the bound $L_{xx}=100$ is a uniform upper bound. Also, $\nabla_{xx}^2f<0$ on $\mathcal X$, so $f$ is not convex in $x$, while $\nabla_{yy}^2f<-50.08$ on $\mathcal Y$, so $f(x,\cdot)$ is strongly concave. Thus, the example is nonconvex in $x$ with a strongly concave inner problem of balanced smoothness.

\paragraph{Location of the inner maximizer.}
Define $\varphi_x(y):=\nabla_yf(x,y)=5x-50y-\frac1{10}\sin y$. Since $\varphi_x'(y)=\nabla^2_{yy}f(x,y)<0$, the function $\varphi_x$ is strictly decreasing. Also, $\varphi_x(0)=5x>0$. For $x\le1$,
\[
\varphi_x\left(\frac1{10}\right) = 5x-5-\frac1{10}\sin\left(\frac1{10}\right) < 0,
\]
so $f(x,\cdot)$ has a unique interior maximizer $y^\star(x)\in(0,\tfrac1{10})$. The stationarity condition is
\[
5x = 50y^\star(x)+\frac1{10}\sin y^\star(x),
\]
and $0\le\sin y^\star(x)\le y^\star(x)$ gives $50y^\star(x)\le5x\le50.1y^\star(x)$. Consequently,
\[
y^\star(x) \in \left[\frac{5x}{50.1},\frac{x}{10}\right] \subset \left[\frac5{501},\frac1{10}\right] \subset \operatorname{int}\mathcal Y.
\]

\paragraph{Fixed-initialization gap.}
With the fixed initialization $y_0=\frac{11}{200}=0.055$, the bounds give
\[
\left|y_0-y^\star(x)\right| \le \max\left\{0.055-\frac5{501},\;\frac1{10}-0.055\right\} < 0.0451.
\]
Since $\nabla_yf(x,y^\star(x))=0$ and $|\nabla_{yy}^2f|\le L_{yy}=50.1$ on the segment connecting $y_0$ and $y^\star(x)$, Taylor's theorem gives
\[
f(x,y^\star(x))-f(x,y_0) \le \frac{50.1}{2}\left|y^\star(x)-y_0\right|^2 \le \frac{50.1}{2}(0.0451)^2 < 0.051.
\]
Taking the supremum over $x\in\mathcal X$ proves $D_w<0.051$.

\paragraph{Uniform interior trajectory.}
Let $\beta=\frac{b}{50.1}$ with $b\in(0,1]$, and define the ascent map
\[
T_{x,b}(y) = y+\frac{b}{50.1}\left(5x-50y-\frac1{10}\sin y\right).
\]
Its derivative satisfies
\[
T_{x,b}'(y) = 1-\frac{b}{50.1}\left(50+\frac1{10}\cos y\right) \ge 1-\frac{b}{50.1}(50.1) = 1-b \ge 0,
\]
so $T_{x,b}$ is nondecreasing on $\mathcal Y$, and $y^\star(x)$ is its unique fixed point. If $y_t\le y^\star(x)$, then $\nabla_yf(x,y_t)\ge0$ because $\nabla_yf(x,\cdot)$ is decreasing, so $y_{t+1}=T_{x,b}(y_t)\ge y_t$. Also, by monotonicity of $T_{x,b}$, $y_{t+1}\le T_{x,b}(y^\star(x))=y^\star(x)$. Similarly, if $y_t\ge y^\star(x)$, then $y^\star(x)\le y_{t+1}\le y_t$. By the induction from the fixed initialization $y_0=0.055$ we have
\[
y_t(x) \in \left[\min\{y_0,y^\star(x)\},\max\{y_0,y^\star(x)\}\right] \subseteq \left[\frac5{501},\frac1{10}\right] \subset \operatorname{int}\mathcal Y
\]
uniformly over $x\in\mathcal X$, $t\ge0$, and $b\in(0,1]$. Thus, the fixed-initialization and uniform interior-trajectory assumptions hold.

\paragraph{Failure of the small-domain conditions.} The notation with $\mathrm{SD}$ stands for the constants of the small-domain. For $k=1$,
\[
\rho_1^{\mathrm{SD}} = \operatorname{Lip}_y(\nabla_yf) = \sup_{\mathcal X\times\mathcal Y}\left|\nabla_{yy}^2f\right| = 50.1, \qquad \sigma_1^{\mathrm{SD}} = \operatorname{Lip}_x(\nabla_yf) = 5, \qquad \tau_1^{\mathrm{SD}}=0.
\]
Taking $\lambda=100$, $\mu=5$, and $D=1$ gives $\bar\lambda_1^{\mathrm{SD}}=100$ and
\[
\bar\mu_1^{\mathrm{SD}}D = \mu D+\frac{2\sigma_1^{\mathrm{SD}}D}{1!} = 5+10 = 15, \qquad \left(\frac{\bar\lambda_1^{\mathrm{SD}}\rho_1^{\mathrm{SD}}D^2}{50(2!)}\right)^{1/2} = \left(\frac{100(50.1)}{100}\right)^{1/2} = \sqrt{50.1} > 7.
\]
For $k=2$,
\[
\rho_2^{\mathrm{SD}} = \operatorname{Lip}_y(\nabla_y^2f) = \sup_{\mathcal X\times\mathcal Y}\left|\nabla_{yyy}^3f\right| = \frac{\sin(1/2)}{10},
\]
and, because $\nabla_{yy}^2f$ is independent of $x$ and $\nabla_{xy}^2f$ is constant, $\sigma_2^{\mathrm{SD}}=\tau_2^{\mathrm{SD}}=0$. Thus, $\bar\lambda_2^{\mathrm{SD}}=100$, $\bar\mu_2^{\mathrm{SD}}D=5$, and
\[
\left(\frac{\bar\lambda_2^{\mathrm{SD}}\rho_2^{\mathrm{SD}}D^3}{50(3!)}\right)^{1/2} = \left(\frac{100\left[\sin(1/2)/10\right]}{300}\right)^{1/2} = \sqrt{\frac{\sin(1/2)}{30}} > 0.12.
\]
Finally,
\[
\frac{\epsilon}{24} = \frac{10^{-2}}{24} < 4.2\times10^{-4}.
\]
For both $k=1$ and $k=2$, the coupling and higher-order quantities strictly exceed $\epsilon/24$. Thus, none of the sufficient conditions with the computationally tractable $k=1$ and $k=2$ Taylor reductions of the small-domain framework can be satisfied.

\paragraph{Verification of the regime classifier.}
The first-order coupling coefficient is
\[
B = \frac{2L_{yx}^2}{L_{yy}} = \frac{2(5)^2}{50.1} = \frac{500}{501} < 1.
\]
With the proven gap $D_w<0.051$ and $\epsilon_y=9/8$,
\[
c = \frac{D_wL_{yy}}{\epsilon_y^2} \le 0.051\cdot50.1\cdot\frac{64}{81} \le 2.02.
\]
Because $\nabla_{xy}^2f$ is constant and $\nabla_{yy}^2f$ is independent of $x$, $L_{yxx}^2=L_{yxy}^2=0$, but $L_{yyy}^2=\frac{\sin(1/2)}{10}<0.048$. Also,
\[
L_y^0 = \sup_{(x,y)\in\mathcal X\times\mathcal Y} \left|5x-50y-\frac1{10}\sin y\right| \le 5+25+\frac1{20} = 30.05.
\]
Since $\left(\frac{L_{yx}}{L_{yy}}\right)^2= \left(\frac{5}{50.1}\right)^2<1$, the higher-order coefficient satisfies
\[
A = L_y^0\, \frac{\max\{L_{yxx}^2,L_{yxy}^2,L_{yyy}^2\}}{L_{yy}} \max\left\{1,\left(\frac{L_{yx}}{L_{yy}}\right)^2\right\} \le \frac{30.05(0.048)}{50.1} < 0.029,
\]
and hence $A+B<1.03$. The two thresholds are
\[
\log\frac{L_{xx}}{B} = \log(100.2) > 4.60 \qquad \text{and} \qquad \frac12\log\frac{L_{xx}}{A+B} > \frac12\log\left(\frac{100}{1.03}\right) > 2.28.
\]
Therefore,
\[
c \le 2.02 < 2.28 < \min\left\{ \log\frac{L_{xx}}{B}, \frac12\log\frac{L_{xx}}{A+B} \right\}.
\]
Thus, the example is in the polynomial-dominated regime. With
\[
Be^c < e^{2.02} < 7.6 \qquad \text{and} \qquad (A+B)e^{2c} < 1.03\,e^{4.04} < 58.6,
\]
both smaller than $L_{xx}=100$, so
\[
G(c) = \max\left\{L_{xx},Be^c,(A+B)e^{2c}\right\} = L_{xx} = 100.
\]

\subsection{Verification of Example~\ref{ex:regime3}}

\label{app:example_3_ver}

For $f(x,y) = -45x^2+10\sin x+xy-\frac52y^2+\frac14\cos y$, we take the differentiation to get
\[
\nabla_{xx}^2 f(x,y) = -90-10\sin x, \qquad \nabla_{xy}^2 f(x,y) = 1,
\]
and
\[
\nabla_y f(x,y) = x-5y-\frac14\sin y, \qquad \nabla_{yy}^2 f(x,y) = -5-\frac14\cos y, \qquad \nabla_{yyy}^3 f(x,y) = \frac14\sin y.
\]
On $\mathcal Y=[-1,1]$,
\[
-5.25 \le \nabla_{yy}^2 f(x,y) \le -4.75 < 0, \qquad \left|\nabla_{yyy}^3 f(x,y)\right| \le \frac14.
\]
Thus, we choose $L_{xx}=100$, $L_{yx}=\mu=1$, $L_{yy}=\bar\lambda_1=5.25$, and $\rho_1=0.25$ on $\mathcal X=[0.1,1]$ and $\mathcal Y=[-1,1]$, and we have $D=\operatorname{diam}(\mathcal Y)=2$, where the bound $L_{xx}=100$ is a uniform upper bound. Also, $\nabla_{xx}^2f<0$ on $\mathcal X$, so $f$ is not convex in $x$, while $\nabla_{yy}^2f\le-4.75$, so $f(x,\cdot)$ is strongly concave. Thus, the instance is nonconvex in $x$ with a strongly concave inner problem.

\paragraph{Location of the inner maximizer.}
Since $\nabla_{yy}^2f<0$, the map $y\mapsto\nabla_yf(x,y)$ is strictly decreasing. At the endpoints of $\mathcal Y$,
\[
\nabla_yf(x,-1) = x+5+\frac14\sin1 > 0, \qquad \nabla_yf(x,1) = x-5-\frac14\sin1 < 0,
\]
so $f(x,\cdot)$ has a unique interior maximizer $y^\star(x)\in(-1,1)$.

\paragraph{Fixed-initialization gap.}
Let $q_x(y)=xy-\frac52y^2+\frac14\cos y$ be the terms depending on $y$. Because $x\in[0.1,1]$ and $y^\star(x)\in[-1,1]$,
\[
q_x(y^\star(x)) \le \left|x\,y^\star(x)\right|+\frac14 \le 1.25,
\]
while at the boundary point $-1$,
\[
q_x(-1) = -x-\frac52+\frac14\cos1 \ge -1-\frac52+\frac14\cos1 > -3.365.
\]
Consequently,
\[
q_x(y^\star(x))-q_x(-1) < 1.25+3.365 < 4.62.
\]
For $y\in[-1,-0.999]$,
\[
q_x'(y) = x-5y-\frac14\sin y > 0,
\]
since each term is positive there. Hence $q_x(-0.999)>q_x(-1)$, and with the fixed initialization $y_0=-0.999$,
\[
D_w = \sup_{x\in\mathcal X} \left[q_x(y^\star(x))-q_x(-0.999)\right] \le \sup_{x\in\mathcal X} \left[q_x(y^\star(x))-q_x(-1)\right] < 4.62.
\]

\paragraph{Uniform interior trajectory.}
Let $\beta=\frac{b}{5.25}$ with $b\in(0,1]$, and define the ascent map
\[
T_{x,b}(y) = y+\frac{b}{5.25}\left(x-5y-\frac14\sin y\right).
\]
Taking the derivative 
\[
T_{x,b}'(y) = 1-\frac{b}{5.25}\left(5+\frac14\cos y\right) \ge 1-\frac{b}{5.25}(5.25) = 1-b \ge 0,
\]
since $5+\frac14\cos y\le5.25$, so $T_{x,b}$ is nondecreasing on $[-1,1]$. At the endpoints,
\[
T_{x,b}(-1) = -1+\frac{b}{5.25}\left(x+5+\frac14\sin1\right) > -1, \qquad T_{x,b}(1) = 1+\frac{b}{5.25}\left(x-5-\frac14\sin1\right) < 1.
\]
Therefore, for every $y\in(-1,1)$,
\[
-1 < T_{x,b}(-1) \le T_{x,b}(y) \le T_{x,b}(1) < 1,
\]
so $T_{x,b}$ maps $(-1,1)$ into itself. Because $y_0=-0.999\in(-1,1)$, induction yields
\[
y_t(x)\in(-1,1)
\]
uniformly over $x\in\mathcal X$, $t\ge0$, and $b\in(0,1]$. Thus, the fixed-initialization and uniform interior-trajectory assumptions hold.

\paragraph{Failure of the small-domain condition.}
The coupling branch of the small-domain condition equals
\[
\mu D = 1\cdot2 = 2,
\]
but the higher-order branch is
\[
\sqrt{\frac{\bar\lambda_1\rho_1D^2}{100}} = \sqrt{\frac{5.25\cdot0.25\cdot4}{100}} = \sqrt{0.0525} \approx 0.229.
\]
which exceed the target accuracy $\epsilon=10^{-2}$. Thus, it does not meet the the small-domain condition.

\paragraph{Verification of the regime classifier.}
The first-order coupling coefficient is
\[
B = \frac{2L_{yx}^2}{L_{yy}} = \frac{2(1)^2}{5.25} = \frac8{21} < 0.381.
\]
With the proven gap $D_w\le4.62$ and the decoupled inner accuracy $\epsilon_y=3.5$,
\[
c = \frac{D_wL_{yy}}{\epsilon_y^2} \le \frac{4.62\cdot5.25}{3.5^2} = 1.98.
\]
Because $\nabla_{xy}^2f$ is constant and $\nabla_{yy}^2f$ is independent of $x$, $L_{yxx}^2=L_{yxy}^2=0$, but $L_{yyy}^2=\frac14$. Also,
\[
L_y^0 = \sup_{(x,y)\in\mathcal X\times\mathcal Y} \left|x-5y-\frac14\sin y\right| \le 1+5+\frac14 = 6.25.
\]
Since $\left(\frac{L_{yx}}{L_{yy}}\right)^2 =\left(\frac{1}{5.25}\right)^2<1$, the higher-order coefficient satisfies
\[
A = L_y^0\, \frac{\max\{L_{yxx}^2,L_{yxy}^2,L_{yyy}^2\}}{L_{yy}} \max\left\{1,\left(\frac{L_{yx}}{L_{yy}}\right)^2\right\} \le 6.25\cdot\frac{0.25}{5.25} = \frac{25}{84} < 0.298,
\]
and hence
\[
A+B \le \frac{25}{84}+\frac8{21} = \frac{19}{28} < 0.679.
\]
The two thresholds are
\[
\log\frac{L_{xx}}{B} = \log(262.5) > 5.57 \qquad \text{and} \qquad \frac12\log\frac{L_{xx}}{A+B} \ge \frac12\log\left(\frac{2800}{19}\right) > 2.49.
\]
Therefore,
\[
c \le 1.98 < 2.49 \le \min\left\{ \log\frac{L_{xx}}{B}, \frac12\log\frac{L_{xx}}{A+B} \right\}.
\]
Thus, the instance lies in the polynomial-dominated regime. With
\[
Be^c \le \frac8{21}e^{1.98} < 2.77 \qquad \text{and} \qquad (A+B)e^{2c} \le \frac{19}{28}e^{3.96} < 35.7,
\]
both smaller than $L_{xx}=100$, so
\[
G(c) = \max\left\{L_{xx},Be^c,(A+B)e^{2c}\right\} = L_{xx} = 100.
\]

\clearpage
\bibliographystyle{plainnat}
\bibliography{references}

\end{document}